\documentclass[12pt, reqno]{amsart}

\usepackage{fullpage}
\usepackage{amsmath}
\usepackage{amssymb}
\usepackage{dsfont}
\usepackage{tikz}
\usepackage{tikz-3dplot}
\usepackage{babel}
\usetikzlibrary{calc}
\usepackage{bm}
\usepackage{pgfplots}
\pgfplotsset{compat=1.18}
\usepackage{microtype}
\usepackage{mathtools}
\usepackage{extarrows}
\usepackage{booktabs}
\usepackage{amsthm}
\usepackage{hyperref}
\usepackage{cleveref}
\usepackage{subcaption}
\usepackage{mwe}
\usetikzlibrary{backgrounds,datavisualization.formats.functions}
\usepackage{todonotes}

\newcommand{\KK}{\mathbb{K}}
\newcommand{\NN}{\mathbb{N}}
\newcommand{\QQ}{\mathbb{Q}}
\newcommand{\RR}{\mathbb{R}}

\newcommand{\ZZ}{\mathbb{Z}}

\newcommand{\mc}{\mathcal}

\newcommand{\conv}{\operatorname{conv}}
\newcommand{\codeg}{\operatorname{codeg}}
\newcommand{\cone}{\text{cone}}
\newcommand{\Ehr}{\text{Ehr}}
\newcommand{\Hilb}{\text{Hilb}}
\newcommand{\initial}{\text{in}}
\newcommand{\link}{\text{lk}}

\newcommand{\reli}{\text{relint}}

\newcommand{\Pyr}{\text{Pyr}}
\newcommand{\Pos}{\text{Pos}}
\newcommand{\ev}{\text{ev}}
\newcommand{\Fan}{\operatorname{Fan}}
\newcommand{\depth}{\operatorname{depth}}
\newcommand{\bs}{\boldsymbol}

\newtheorem{lemma}{Lemma}[section]
\newtheorem{theorem}[lemma]{Theorem}
\newtheorem{corollary}[lemma]{Corollary}
\newtheorem{proposition}[lemma]{Proposition}
\newtheorem{conjecture}[lemma]{Conjecture}
\theoremstyle{definition}

\newtheorem{example}[lemma]{Example}

\newtheorem{remark}[lemma]{Remark}

\definecolor{brickred}{RGB}{0.8, 0.25, 0.33}
\definecolor{myblue}{RGB}{0,0,230}
\definecolor{leftch}{HTML}{3279A8}
\definecolor{midch}{HTML}{369688}
\definecolor{rightch}{HTML}{CD8535}
\definecolor{bluech}{HTML}{327398}
\definecolor{greench}{HTML}{398C7A}
\definecolor{orangech}{HTML}{C2833A}
\definecolor{purplech}{HTML}{86669C}

\definecolor{tcNavy}{RGB}{9,45,94}
\definecolor{tcInk}{RGB}{42,52,65}
\definecolor{tcMuted}{RGB}{92,104,119}
\definecolor{tcCyan}{RGB}{24,184,220}
\definecolor{tcBlue}{RGB}{25,111,205}
\definecolor{tcLine}{RGB}{178,186,196}
\definecolor{tcSoftCyan}{RGB}{226,248,252}
\definecolor{tcSoftBlue}{RGB}{232,242,255}
\definecolor{sectionblue}{RGB}{32,112,166}
\definecolor{facetorange}{RGB}{210,91,36}

\definecolor{myred}{HTML}{900D09}
\definecolor{myrose}{HTML}{E3242B}

\tikzset{
  pt/.style={circle,fill=black,inner sep=1.1pt},
  bpt/.style={circle,fill=myblue,inner sep=1.1pt},
  lpt/.style={circle,fill=myblue,inner sep=1.3pt},
  opt/.style={circle,draw=purple,fill=white,inner sep=1.1pt},
  blue line/.style={myblue,thick},
  dash line/.style={purple,thick,dashed},
  purple line/.style={purple,thick},
  weight line/.style={blue,thick,dashed},
}
\newcommand{\defpts}{%
    \coordinate (A) at (0,0); \coordinate (B) at (3,0);
    \coordinate (C) at (3,1); \coordinate (D) at (3,3);
    \coordinate (E) at (0,3); \coordinate (F) at (0,1);
    \coordinate (X) at (2,2); \coordinate (Y) at (1.3,0.5);
    \coordinate (X1) at (2,1.9); \coordinate (X2) at (2.1,1.95);
    \coordinate (X3) at (2.1,2.05); \coordinate (X4) at (2,2.1);
    \coordinate (X5) at (1.9,2.05); \coordinate (X6) at (1.9,1.95);
    \coordinate (B1) at (3,0.2); \coordinate (C1) at (3,1.2);
    \coordinate (D1) at (2.8,3); \coordinate (E1) at (0.2,3);
    \coordinate (F1) at (0,1.2); \coordinate (A1) at (0,0.2);}
\newcommand{\defptstwo}{%
    \coordinate (A) at (0,0); \coordinate (B) at (1,1);
    \coordinate (C) at (0,1); \coordinate (D) at (0,2);
    \coordinate (E) at (0,3); \coordinate (F) at (1,2);
    \coordinate (G) at (1,3); \coordinate (H) at (2,2);
    \coordinate (I) at (2,3); \coordinate (J) at (3,2);
    \coordinate (K) at (3,3); \coordinate (L) at (4,3);}

\numberwithin{equation}{section}

\title{Weighted Ehrhart theory for symmetric decompositions of $h^\ast$-polynomials: An algebraic approach}

\author[M.~Juhnke]{Martina Juhnke}
\address{Universit\"at Osnabr\"uck, Fakult\"at f\"ur Mathematik,
  Albrechtstraße 28a, 49076 Osnabr\"uck, Germany}
\email{martina.juhnke@uni-osnabrueck.de}

\author[S.~Schlie]{Steffen Schlie}
\address{Universit\"at Osnabr\"uck, Fakult\"at f\"ur Mathematik,
  Albrechtstraße 28a, 49076 Osnabr\"uck, Germany}
\email{steffen.schlie@uni-osnabrueck.de}

\begin{document}

\begin{abstract}
In classical Ehrhart theory, the connection to commutative algebra arises from interpreting the Ehrhart series of a rational polytope $P$ as the Hilbert series of its Ehrhart ring. In this paper, we establish an analogous connection between weighted Ehrhart theory and commutative algebra by realizing weighted Ehrhart series as Hilbert series of so-called relative toric face modules. This algebraic perspective allows us to investigate the coefficientwise non-negativity and monotonicity of weighted $h^\ast$-polynomials and to derive relative versions of a famous theorem by Betke and McMullen. In doing so, we extend the non-negativity and monotonicity  results of Bajo et al. \cite{BajoDavis+2024} and further characterize the conditions under which the weighted $h^\ast$-vector is an $M$-sequence.

Moreover, we turn to symmetric decompositions of weighted $h^\ast$-polynomials, which naturally lead us to investigate their two components, namely the weighted boundary $h^\ast$-polynomial and the weighted interior polynomial. Here, our algebraic approach proves particularly fruitful, as it overcomes limitations of classical geometric and combinatorial methods, allowing us, among other results, to establish the coefficientwise non-negativity of both components for a distinguished class of weight functions. 

We also show that the weighted $h^\ast$-polynomial and its two symmetric components can be recognized as classical $h^\ast$-polynomials of half-open chimney polytopes and associated polyhedral complexes.
\end{abstract}
\maketitle

%\tableofcontents

%%%--------------------------------------------------------------------------------%%%
%%%                           S E C T I O N     1                                  %%%
%%%--------------------------------------------------------------------------------%%%
\section{Introduction}
Let $P \subseteq \RR^d$ be a $d$-dimensional rational polytope (i.e., the convex hull of finitely many points in $\QQ^d$) and let $n$ be a positive integer. First introduced in 1962, classical Ehrhart theory studies the number of lattice points in $nP$ through the numerator polynomial of the corresponding Ehrhart series \cite{Beck2015,Ehrhart1962}. In a generalized setting, lattice points are counted with polynomial weights, given by a polynomial function $\omega : \RR^{d+1}\to\RR$, often called a weight function. The sum of the weighted lattice points in $nP$ is given by the \emph{weighted Ehrhart function} $L_{P,\omega}(n) \coloneqq \sum_{\bs{x} \in nP \cap \ZZ^d} \omega(\bs{x},n)$, while its generating function
\[
\Ehr_{P,\omega}(z) = \sum_{n\geq 0} L_{P,\omega}(n)z^n
\]
is called the \emph{weighted Ehrhart series}. Assuming that $\omega$ has degree $m$, this function is a rational function of the form
\[
\Ehr_{P,\omega}(z) = \frac{h^\ast_{P,\omega}(z)}{(1-z^q)^{d+m+1}},
\]
where $h^\ast_{P,\omega}(z)$ is a polynomial of degree less than $q(d+m+1)$, called the \emph{weighted $h^\ast$-polynomial} of $P$, and $q$ denotes the smallest positive integer such that $qP$ is a lattice polytope, called the \emph{denominator} of $P$ (cf.\ \cite[Proposition 2.4]{BajoDavis+2024}). Weighted sums of the above type have been studied in various settings, for example in the context of Euler-Maclaurin formulas \cite{BrionVergne1996} or $q$-theory \cite{Chapoton2016} (see \cite{BajoDavis+2024} for more examples) and find application throughout all mathematical sciences (see, e.g., \cite{AndrewsPauleRise2001,BaldonieBerlineDeLoeraKloeppeVergne2011,ChenDinwoodieDobraHuber2005,DeLoeraEscobarKaplanWang2023,DeLoeraHemmeckeKloeppeWeismantel2006,DiaconisGangolli1995}).
A natural starting point in studying weighted $h^\ast$-polynomials is to ask about properties known to be true for the classical $h^\ast$-polynomial. For instance, a famous theorem by Stanley \cite{Stanley1976,Stanley1993} states that the coefficients of $h^\ast_P(z)$ are non-negative and, more generally, satisfy a monotonicity condition. The first work in this realm was recently published by Bajo, Davis, De Loera, Garber, Garzón Mora, Jochemko and Yu \cite{BajoDavis+2024}, proving non-negativity of all coefficients of $h^\ast_{P,\omega}(z)$ for homogeneous weight functions that are sums of products of linear forms in the dual cone of $C(P)$. Extending this class, denoted by $R_P$, to homogeneous sums of non-negative products of linear forms on $P$, which will be denoted by $S_P$, at least gives non-negativity of evaluations of $h^\ast_{P,\omega}(z)$ for $z\geq 0$ \cite[Theorem 2.6]{BajoDavis+2024}. For lattice polygons, however, this result is strengthened. Here, coefficientwise non-negativity holds for any $\omega = \ell^2$, where $\ell$ is an arbitrary linear form. With regard to monotonicity under containment $P\subseteq Q$, they showed coefficientwise monotonicity for homogeneous weight functions in $R_Q$ \cite[Theorem 2.8]{BajoDavis+2024}, while monotonicity for homogeneous weight functions in $S_Q$ again only holds at the level of function evaluations at non-negative inputs \cite[Theorem 2.9]{BajoDavis+2024}. \\

In this paper we build on the aforementioned work and explore additional fundamental properties of the coefficient vector of $h^\ast_{P,\omega}(z)$. Our \emph{ansatz} is to study the components of its so-called symmetric decomposition, which is derived from the following fact: Every polynomial $p$ of degree $d$ can be uniquely decomposed as $p=a+xb$ where $a$ and $b$ are symmetric with respect to $d$ and $d-1$, respectively (see \cite[Lemma 2.1]{BraendenSolus2021})\footnote{Understanding distributional properties of coefficients of polynomials that arise in algebraic, topological, and geometric combinatorics is a long-standing endeavor beyond mere Ehrhart theory, see e.g., \cite{Braun2016,Braenden2015,Brenti1989,Stanley1989}.}. Within classical Ehrhart theory, the most general result available today is due to Beck, Braun and Vindas-Meléndez \cite{BeckBraunVindasMelendez2022} who showed that $h^\ast_P(z)$ can be decomposed as 
\begin{align}\label{eq:symmDecomposition}
    \frac{1+z+\cdots+z^{\ell -1}}{1+z+\cdots+z^{q -1}}h_P^\ast(z) = a(z) + z^\ell b(z),
\end{align}
where $a(z)$ and $b(z)$ are unique \emph{palindromic} polynomials with symmetry degrees $qd$ and $qd-\ell$, respectively, and non-negative integer coefficients and $\ell$ is the so-called \emph{codegree} of $P$, i.e.,  the smallest positive integer such that $\ell P$ contains a lattice point in its interior. It is worth emphasizing that this not only refines Stanley's non-negativity theorem, but is a stronger statement than the aforementioned symmetric decomposition for a polynomial $p$, which does not automatically imply that the coefficients of $a$ and $b$ are non-negative. The cases $q=\ell=1$ and $q=1$ of \Cref{eq:symmDecomposition} were already proved earlier by Betke and McMullen \cite{BetkeMcMullen1985} and Stapledon \cite{Stapledon2009}, respectively. However, all proofs rely on local $h$-vectors of a triangulation, their non-negativity, and the Dehn-Sommerville relations. Recently, Bajo and Beck \cite{BajoBeck2023} introduced an alternative approach by studying $h^\ast_{\partial P}(z)$, the $h^\ast$-polynomial of the boundary of a rational polytope $P$. In doing so, they showed that $a(z)$ equals $h^\ast_{\partial P}(z)$ for any $q$ and $\ell$, hence $h^\ast_{\partial P}(z)$ is palindromic with non-negative integer coefficients. 

It is an easy exercise to check that a symmetric decomposition as in \eqref{eq:symmDecomposition} exists for homogeneous weights as well. In the first part of this paper, our goal is to study properties of the weighted counterparts $h^\ast_{P,\omega}(z),a_\omega(z)$ and $b_\omega(z)$ of $h^\ast_P(z),a(z)$ and $b(z)$ when $\omega$ is in $R_P$. We apply tools and techniques from \cite{BajoBeck2023} and \cite{BajoDavis+2024}, which can be seen as a \emph{geometric-combinatorial} perspective. This allows us to show that $a_\omega(z)$ equals $h^\ast_{\partial P,\omega}(z)$, the weighted $h^\ast$-polynomial of the boundary of $P$ (\Cref{th:FirstSummandEqualsBD}) and its coefficientwise non-negativity (\Cref{cor:non-negativityweightedA(z)}). As an immediate consequence, we obtain weighted Hibi-type inequalities \cite[Theorem 1]{Hibi1990} satisfied by the coefficients of $h^\ast_{P,\omega}(z)$ (\Cref{cor:weightedHibi}). Unfortunately, the geometric-combinatorial approach has limitations when studying $b_\omega(z)$. We find that $b_\omega(z)$ has non-negative coefficients whenever the codegree $\ell$ divides the denominator $q$ of $P$ (\Cref{th:non-negativityWeightedB(z)}). The first part concludes with a conjecture by the authors that this should still hold when the condition on $\ell$ and $q$ is dropped (see Conjecture \ref{conj:JS}). \\

In the second part, we develop an \emph{algebraic} perspective on weighted Ehrhart theory. It is well-known that in classical  Ehrhart theory, techniques from commutative algebra can be applied since the Ehrhart series is actually the Hilbert series of a graded algebra. Prime examples that make use of this correspondence are due to Hibi \cite{Hibi1990,Hibi1994}, Stanley \cite{Stanley1976,Stanley1991} or Brun and R\"omer \cite{BrunRömer2005}. Even more recently, this connection was used by some of the authors \cite{JuhnkeSchlie2025} to give alternative proofs of famous results by Betke and McMullen \cite{BetkeMcMullen1985} and Stapledon \cite{Stapledon2009} in the regular unimodular setting. For weighted Ehrhart theory, Bajo et al.\
\cite{BajoDavis+2024} noted that an obvious connection
between their nonnegativity results and methods of
commutative algebra was missing.
Related lifting constructions, transforming weighted
lattice-point sums into ordinary lattice-point counts, were studied by De Loera, Escobar, Kaplan and Wang \cite{DeLoeraEscobarKaplanWang2023} and
De Loera, Valencia, Villarreal and Wang \cite{DeLoeraValenciaVillarrealWang2026}. The latter article introduces certain semigroup algebras whose Hilbert series 
are the weighted Ehrhart series for weights of the form $\prod_i(\ell_i+1)$. For a single linear weight, Corollary~5.4(a) also gives a relative counting interpretation.  Recovering the homogeneous product $\prod_i \ell_i$ gives an alternating sum of such series, which does not by itself identify the desired weighted
Ehrhart series as the Hilbert series of a graded module. 

Our contribution is a Cohen-Macaulay module interpretation for homogeneous products of integral linear forms non-negative on $C(P)$. Using half-open chimney polytopes,
we realize the corresponding weighted Ehrhart series as Hilbert series of maximal Cohen-Macaulay relative toric face modules. Their Artinian reductions recover
known non-negativity results, while their graded
generators yield criteria for shifted sums of $M$-sequences. We also develop boundary and interior analogues and apply the construction chamberwise
to weights in $S_P$.

Let $\omega = \ell_1 \cdots \ell_m \in R_P$ be a homogeneous degree $m$-weight whose factors are nonzero integral linear forms non-negative on $C(P)$. Our central object is the \emph{$\omega$-lifted cone} of $P$ defined as
\[
C_\omega(P) \coloneqq \{(\bs{u},\bs{\lambda})~:~ \bs{u} \in C(P),\ 0 \leq \lambda_i \leq\ell_i(\bs{u}) \text{ for } 1 \leq i \leq m\} \subseteq C(P) \times \RR^m \subseteq \RR^{d+m+1},
\]
which we consider as a pointed rational polyhedral fan by taking all its faces. Together with the subfan $C_0(P)$ with support
\[
|C_0(P)| \coloneqq \bigcup_{i=1}^m (C_{\omega}(P) \cap \{\lambda_i=0\})
\]
it forms a relative fan, whose relative toric face module is set to be
\[
\KK_\omega[P] \coloneqq \KK[C_\omega(P),C_0(P)] = \bigoplus_{\substack{(\bs{u},\bs{\lambda})\in (C(P) \cap\ZZ^{d+1}) \times \ZZ^m\\ 0<\lambda_i\leq \ell_i(\bs{u}) \text{ for }1\leq i\leq m}}\KK x^{(\bs{u},\bs{\lambda})}.
\]
relative toric face  modules for $\partial P$ and $P^\circ$ are defined similarly. Having these algebraic objects at hand, we are able to identify their Hilbert series with the corresponding weighted Ehrhart series. Using Artinian reductions, and for $b_\omega(z)$ a quotient of the interior module by a translated copy of $\KK_\omega[P]$, we derive coefficientwise non-negativity of $h^\ast_{P,\omega}(z),a_\omega(z)$ and $b_\omega(z)$ for $\omega \in R_P$ (\Cref{thm:M,th:algebraic boundary module,th:algebraic interior module}). This reproves Theorem 2.6 (1) in \cite{BajoDavis+2024} as well as \Cref{cor:non-negativityweightedA(z)} and \Cref{th:non-negativityWeightedB(z)}. Moreover, it answers the aforementioned Conjecture \ref{conj:JS} in the affirmative and yields weighted Stanley-type inequalities (\Cref{cor:weightedStanley}). For weight functions $\omega \in S_P$, the crucial idea is to subdivide the rational polytope $P$  into so-called \emph{chamber polytopes} via a particular hyperplane arrangement associated to each product in a homogeneous decomposition of the weight $\omega$. This allows us to apply the machinery for $\omega \in R_P$  to each chamber polytope. We recover Theorem 2.6 (2) in \cite{BajoDavis+2024} and describe particularly useful situations, in which we can say more than just non-negativity of evaluations (\Cref{cor:weights in S_P properties of h}, \Cref{thm: non-negativity S_P}). Even more, we also recover the monotonicity results in \cite[Theorems 2.8, 2.9]{BajoDavis+2024} and extend them by allowing an additional monotonicity of the weight functions (\Cref{thm:monotonicity}).

The relative-module realization also retains information about graded generators that a lattice-point counting identity alone does not supply. For instance, for products of non-negative integral linear forms, we can recognize $h^\ast_{P,\omega}$ as the $h^\ast$-vector of a nice rational half-open polytope, namely the $m$\textsuperscript{th} iterated chimney polytope of $P$ (\Cref{prop:chimney}). Another question we ask is the following: Which conditions need to be satisfied by $P$ or $\KK_\omega[P]$ such that a sequence of weighted $h^\ast$-coefficients is a shifted sum of $M$-sequences or even a shifted $M$-sequence? For lattice polytopes and the integral product weights considered above, a sufficient condition is that $\KK_\omega[P]$ be generated in a single degree $e$ as a module over the algebra generated by the degree $1$-part of $\KK[C_\omega(P)]$ (\Cref{cor:Msequence}). If the module is nonzero and cyclic over this subalgebra, the shifted coefficient vector is an $M$-sequence. Following this, we find a number of properties (IDP, Gorenstein, level) of $P$ implying, under suitable conditions on the weight, that this condition is satisfied for $\KK_\omega[P]$. Interestingly, there also exist weighted analogues of the classical theorem by Betke and McMullen \cite[Theorem 1]{BetkeMcMullen1985} and the Betke-McMullen-type decomposition of $h^\ast_P(z)$. We derive \emph{relative weighted} versions of these results for both $h^\ast_{P,\omega}(z)$ and $h^\ast_{\partial P,\omega}(z)$, with our main result in this direction being a weighted Betke-McMullen theorem for general homogeneous weights (\Cref{thm:weightedBMbound,thm: weighted Betke McMullen}).

All of the above is also of interest in the context of $a_\omega(z) = h^\ast_{\partial P,\omega}(z)$ and $b_\omega(z)$. The non-negativity results for $a_\omega(z)$ with $\omega \in R_P$ are extended to evaluations for weight functions in $S_P$, and to coefficients under suitable denominator conditions (\Cref{thm:weights in S_P of boundary h}) and we derive monotonicity results for $h^\ast_{P^\circ,\omega}(z)$ (\Cref{thm:Interior monotonicity general weights}). One cannot hope for general monotonicity results under containment for $\partial P$, as a simple counterexample in \cite{BajoBeck2023} shows.  
Moreover,  generation criteria yielding $M$-sequences for $h^\ast_{P,\omega}(z)$ directly translate into corresponding results for $h^\ast_{\partial P,\omega}(z)$, but in a lot of cases, the assumptions needed can be weakened (see \Cref{prop:boundaryIDP,prop:only boundary $M$-sequence}). For $b_\omega(z)$, nice situations, in which the coefficient sequence is a sum of $M$-sequences, are provided in \Cref{cor:intGorenstein} and \Cref{cor:intIDPlevel}.  

Finally, for lattice polytopes $P$ of positive dimension, we investigate the extent to which the set of homogeneous degree $m$-weight functions that yield non-negative coefficients of $h^\ast_{P,\omega}(z)$ coincides with the cone $\operatorname{Pos}_m(P)$ of homogeneous degree $m$-weight functions that are non-negative on $C(P)$. We show that this  is only true in the degenerate case $m=0$, but false in every other case (\Cref{thm:non-negative cones equality}). \\

This paper is structured as follows: \Cref{sec:prelim} covers fundamental notation and preliminaries from Ehrhart theory, geometry and (commutative) algebra used throughout the remaining sections. In \Cref{sec:combinatorial perspective}, we establish the combinatorial-geometric perspective described above. After that, the next two sections introduce the newly established algebraic interpretation. The fundamental results on non-negativity of $h^\ast_{P,\omega}(z)$ and a detour on chimney polytopes are the contents of \Cref{sec:algebraic interpretation}. Hence, all results on $h^\ast_{P,\omega}(z)$ regarding $M$-sequences can be found in \Cref{sec:M sequence}, whereas \Cref{sec:Monotonicity BM} covers monotonicity and triangulations. The investigations of $h^\ast_{\partial P,\omega}(z) = a_\omega(z)$ and $b_\omega(z)$ are laid out in \Cref{sec:boundary} and \Cref{sec:interior}, respectively. \Cref{sect: cones} is a rather short concluding section on non-negativity cones, followed by a final section containing additional examples.

%%%--------------------------------------------------------------------------------%%%
%%%                           S E C T I O N     2                                  %%%
%%%--------------------------------------------------------------------------------%%%
\section{Preliminaries}\label{sec:prelim}
To make our work accessible and enjoyable for readers from both Ehrhart theory and commutative algebra, a fairly comprehensive section on common notations and preliminaries is unavoidable. Though it may be advisable to start by reading only the definitions one is unfamiliar with, the reader might skip large parts of this section at first read and return at a later time to look up details.

\subsection{Ehrhart theory and weight functions}
Let $P \subseteq \RR^d$ be a \emph{rational $d$-polytope}, i.e., the convex hull of finitely many points in $\QQ^d$ whose affine hull has dimension $d$. We denote by $q$ the smallest positive integer such that $qP$ is a lattice polytope, and call $q$ the \emph{denominator} of $P$. The \emph{boundary} and the \emph{interior} of a rational polytope are denoted by $\partial P$ and $P^\circ$, respectively. Since $P$ does not necessarily need to contain an integer point in its interior, we set $\ell \coloneqq \min(m \in\NN~:~ (m P)^\circ \cap \ZZ^d \neq \emptyset)$ and call it the \emph{codegree} of $P$. 

In order to introduce the notation for weighted Ehrhart theory, we begin with the concept of cones. A \emph{rational pointed cone} $C \subseteq \RR^d$ is a set generated by finitely many vectors $\bs{v}_1,\dots,\bs{v}_s$ with rational coordinates
\[
C = \cone(\bs{v}_1,\dots,\bs{v}_s) = \biggl\{ \sum_{i=1}^s \alpha_i \bs{v}_i ~:~ \alpha_i \in \RR_{\geq 0}\biggr\},
\]
that additionally satisfies $C \cap (-C) = \{0\}$. Let $\partial C$ and $C^\circ$ denote the \emph{boundary} and \emph{interior} of $C$, while $C^\vee$ denotes the \emph{dual cone} of $C$. The cone $C$ is called \emph{simplicial} if it can be generated by linearly independent vectors. Given a rational polytope $P$ with vertices $\bs{v}_1,\dots,\bs{v}_s$, we will frequently consider the \emph{homogenization} $C(P)$ of $P$ obtained by embedding $P$ in $\RR^{d+1}$ at height $x_{d+1}=1$ and taking the cone over $P\times\{1\}$ with apex the origin, i.e.,
\[
C(P) \coloneqq \biggl\{ \sum_{i=1}^s \alpha_i (\bs{v}_i,1)~:~ \alpha_i \geq 0 \; \forall i \biggr\}.
\]
In the case where $P$ is a simplex, hence $C(P)$ is a simplicial cone generated by $d+1$ linearly independent vectors $\bs{w}_1,\dots,\bs{w}_{d+1} \in \QQ^{d+1}$, every point $\bs{p} \in C(P)$ can be written uniquely as 
\[
\bs{p} = \bs{x} + s_1\bs{w}_1+\cdots+s_{d+1}\bs{w}_{d+1}
\]
where $s_1,\dots,s_{d+1}$ are non-negative integers, and $\bs{x}$ lies in the \emph{fundamental parallelepiped}
\[
\mc{F}_P \coloneqq \{\alpha_1 \bs{w}_1+\cdots+\alpha_{d+1}\bs{w}_{d+1}~:~0\leq \alpha_1,\dots,\alpha_{d+1}<1\}.
\]
Let $\omega:\RR^{d+1} \to \RR$ be a polynomial function of degree $m$, often referred to as a weight function. For any such polynomial weight $\omega$, the \emph{weighted Ehrhart function} counts the lattice points in $nP$ with weights:
\[
L_{P,\omega}(n) \coloneqq \sum_{\bs{x} \in nP\cap\ZZ^d} \omega(\bs{x},n), \hspace{2em} n \geq 0.
\]
Its interior and boundary counterparts are defined for $n \geq 1$ as
\[
L_{P^\circ,\omega}(n) \coloneqq \sum_{\bs{x} \in (nP)^\circ\cap\ZZ^d} \omega(\bs{x},n) \hspace{2em} n \geq 1,
\]
and
\[
L_{\partial P,\omega}(0) \coloneqq \omega(\bs{0}),\hspace{0.5em} L_{\partial P,\omega}(n) \coloneqq \sum_{\bs{x} \in \partial(nP)\cap\ZZ^d} \omega(\bs{x},n) \hspace{2em} n \geq 1.
\]
The \emph{weighted Ehrhart series} of $P$ can be expressed in two equivalent ways, namely
\begin{align*}
    \Ehr_{P,\omega}(z) \coloneqq \sum_{n\geq 0} L_{P,\omega}(n) z^n = \sum_{\bs{x} \in C(P) \cap \ZZ^{d+1}} \omega(\bs{x}) z^{x_{d+1}}.
\end{align*}
Again, their boundary and interior analogues are defined accordingly. Throughout the paper, we will stick to the second expression relying on cones, where the last coordinate $x_{d+1}$ denotes the height of a point $\bs{x}$  inside $C(P)$. It was shown in \cite[Proposition 2.4]{BajoDavis+2024} that $\Ehr_{P,\omega}(z)$ is a rational function of the form
\[
\Ehr_{P,\omega}(z) = \frac{h^\ast_{P,\omega}(z)}{(1-z^q)^{d+m+1}}.
\]
The numerator polynomial has degree at most $q(d+m+1)-1$ and is called the \emph{weighted $h^\ast$-polynomial} of $P$. Whenever we generalize objects from the non-weighted to the weighted case, for instance the palindromic polynomials $a(z)$ and $b(z)$ in \eqref{eq:symmDecomposition}, we will distinguish them with a subscript $\omega$. The weight $\omega=1$ recovers the classical Ehrhart quasipolynomial, Ehrhart series and $h^\ast$-vector.

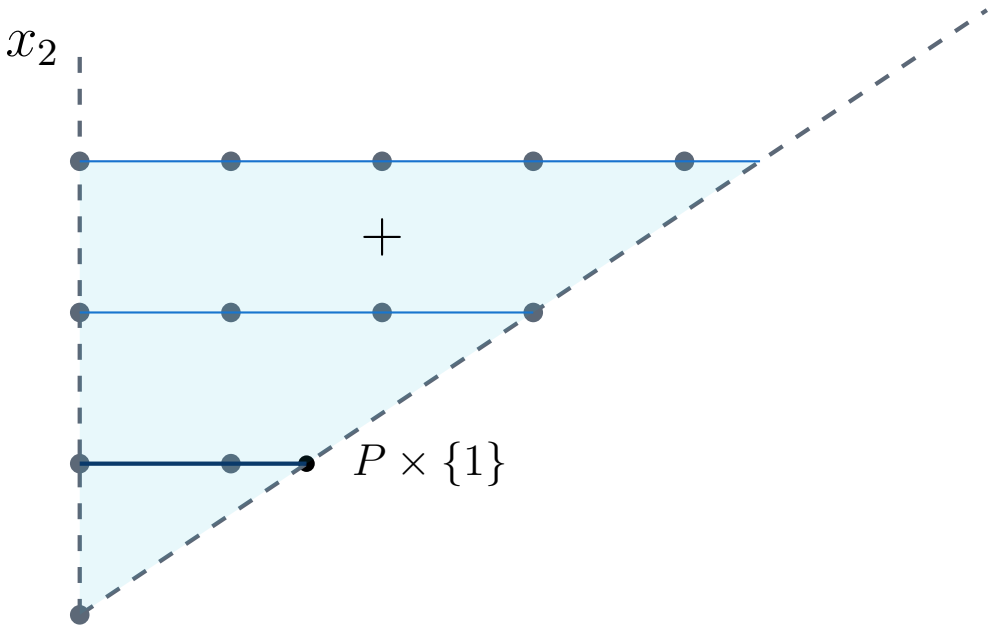
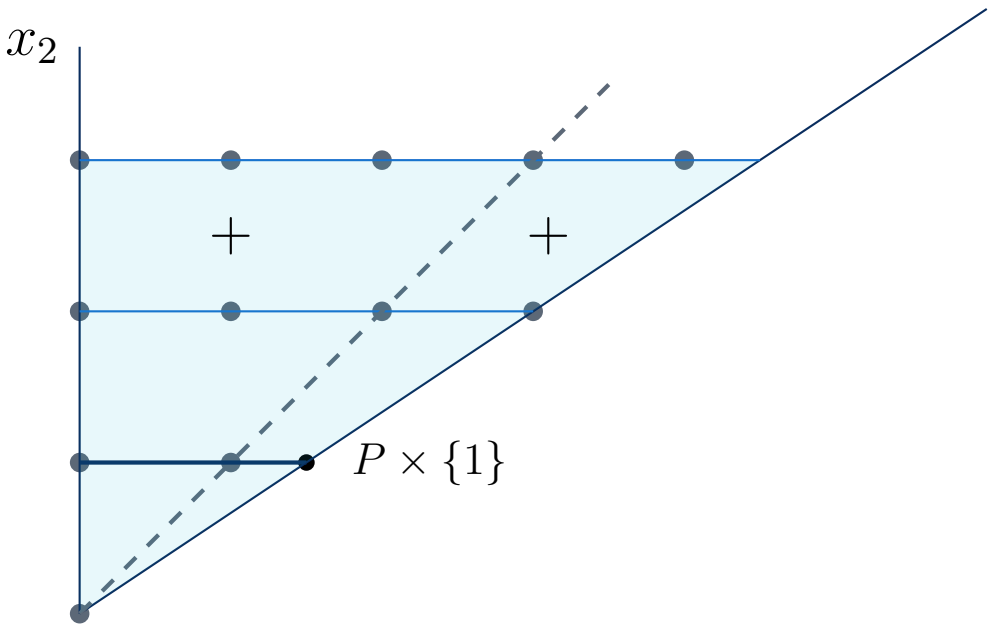
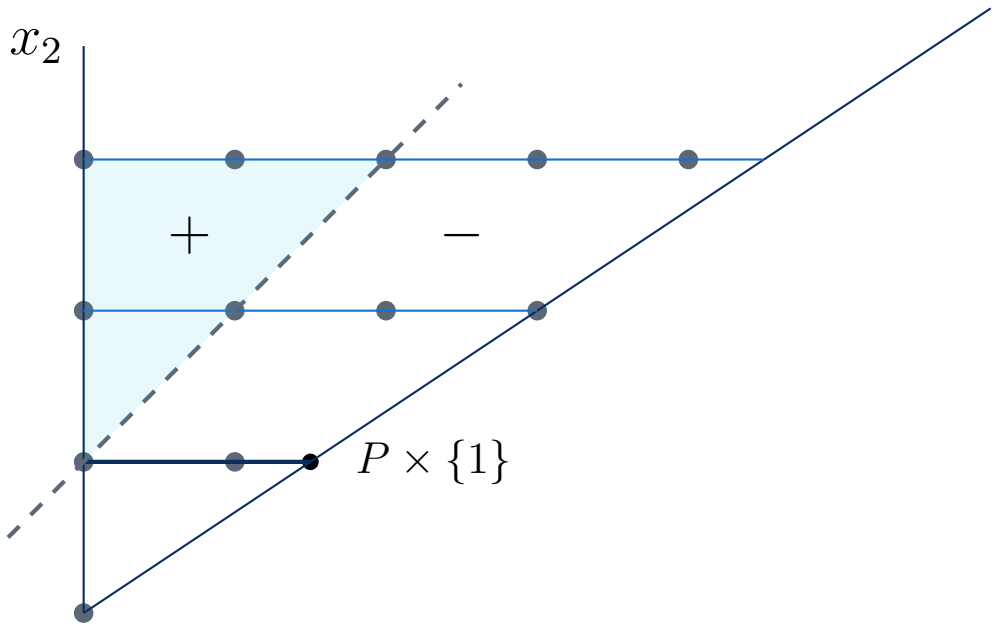
\begin{figure*}[h]
    \centering
    \begin{subfigure}[b]{0.475\textwidth}
        \centering
        \begin{tikzpicture}[scale=1]
            %------- panel 1: pos weight x -------
            \begin{scope}
                \defptstwo
                \node[pt] at (1.5,1) {};
                \foreach \p in {A,B,C,D,E,F,G,H,I,J,K,L} \node[circle,fill=tcMuted,inner sep=1.3pt] at (\p) {};
                \draw[tcMuted,thick,dashed] (A)--(6,4);
                \draw[tcMuted,thick,dashed] (A)--(0,3.75);
                \draw[tcNavy,thick] (C)--(1.5,1);
                \draw[tcBlue] (D)--(J);
                \draw[tcBlue] (E)--(4.5,3);
                \node[left,scale=0.9] at (0,3.75) {$x_2$};
                \node[right,scale=0.7] at (1.7,1) {$P \times \{1\}$};
                \fill[tcCyan,opacity=0.1] (A)--(4.5,3)--(0,3)--cycle;
                \node[scale=0.9,color=black] at (2,2.5) {$+$};
            \end{scope}
        \end{tikzpicture}
        \caption[]%
        {{\small $\omega = x_1(3x_2-2x_1) \in R_P$}}    
    \end{subfigure}
    \hfill
    \begin{subfigure}[b]{0.475\textwidth}  
        \centering 
        \begin{tikzpicture}[scale=1]
            %------ panel 3: half-open simplices ------
            \begin{scope}[shift={(0,-5)}]
                \defptstwo
                \node[pt] at (1.5,1) {};
                \foreach \p in {A,B,C,D,E,F,G,H,I,J,K,L} \node[circle,fill=tcMuted,inner sep=1.3pt] at (\p) {};
                \draw[tcNavy] (A)--(0,3.75); \draw[tcNavy] (A)--(6,4);
                \draw[tcNavy,thick] (C)--(1.5,1);
                \draw[tcBlue] (D)--(J);
                \draw[tcBlue] (E)--(4.5,3);
                \draw[tcMuted,thick,dashed] (A)--(3.5,3.5);
                \node[left,scale=0.9] at (0,3.75) {$x_2$};
                \node[right,scale=0.7] at (1.7,1) {$P \times \{1\}$};
                \fill[tcCyan,opacity=0.1] (A)--(4.5,3)--(0,3)--cycle;
                \node[scale=0.9,color=black] at (1,2.5) {$+$};
                \node[scale=0.9,color=black] at (3.1,2.5) {$+$};
            \end{scope}
        \end{tikzpicture}
        \caption[]%
        {{\small $\omega = (x_2-x_1)^2 \in S_P\setminus R_P$}}    
    \end{subfigure}
    \vskip\baselineskip
    \begin{subfigure}[b]{0.475\textwidth}   
        \centering 
        \begin{tikzpicture}[scale=1]
            %------ panel 4: boundary simplices -------
            \begin{scope}[shift={(7.5,-5)}]
                \defptstwo
                \node[pt] at (1.5,1) {};
                \foreach \p in {A,B,C,D,E,F,G,H,I,J,K,L} \node[circle,fill=tcMuted,inner sep=1.3pt] at (\p) {};
                \draw[tcNavy] (A)--(0,3.75); \draw[tcNavy] (A)--(6,4);
                \draw[tcNavy,thick] (C)--(1.5,1);
                \draw[tcBlue] (D)--(J);
                \draw[tcBlue] (E)--(4.5,3);
                \draw[tcMuted,thick,dashed] (A)--(3.5,3.5);
                \draw[tcMuted,thick,dashed] (A)--(2.25,6.75/2);
                \node[left,scale=0.9] at (0,3.75) {$x_2$};
                \node[right,scale=0.7] at (1.7,1) {$P \times \{1\}$};
                \fill[tcCyan,opacity=0.1] (A)--(0,3)--(2,3)--cycle;
                \fill[tcCyan,opacity=0.1] (A)--(3,3)--(4.5,3)--cycle;
                \node[scale=0.9,color=black] at (1,2.5) {$+$};
                \node[scale=0.9,color=black] at (3.1,2.5) {$+$};
                \node[scale=0.9,color=black] at (2.05,2.5) {$-$};
            \end{scope}
        \end{tikzpicture}
        \caption[]%
        {{\small $\omega=(x_2-x_1)(2x_2-3x_1) \notin S_P$ homogeneous}}    
    \end{subfigure}
    \hfill
    \begin{subfigure}[b]{0.475\textwidth}   
        \centering 
        \begin{tikzpicture}[scale=1]
            %------ panel 2: pos weight 3n/2 - x -----
            \begin{scope}[shift={(7.5,0)}]
                \defptstwo
                \node[pt] at (1.5,1) {};
                \foreach \p in {A,B,C,D,E,F,G,H,I,J,K,L} \node[circle,fill=tcMuted,inner sep=1.3pt] at (\p) {};
                \draw[tcNavy] (A)--(0,3.75); \draw[tcNavy] (A)--(6,4);
                \draw[tcNavy,thick] (C)--(1.5,1);
                \draw[tcBlue] (D)--(J);
                \draw[tcBlue] (E)--(4.5,3);
                \draw[tcMuted,thick,dashed] (-0.5,0.5)--(2.5,3.5);
                \node[left,scale=0.9] at (0,3.75) {$x_2$};
                \node[right,scale=0.7] at (1.7,1) {$P \times \{1\}$};
                \fill[tcCyan, opacity=0.1] (0,1)--(0,3)--(2,3)--cycle;
                \node[scale=0.9,color=black] at (0.7,2.5) {$+$};
                \node[scale=0.9,color=black] at (2.5,2.5) {$-$};
            \end{scope}
        \end{tikzpicture}
        \caption[]%
        {{\small $\omega = x_2-x_1-1\notin S_P$} non-homogeneous}    
    \end{subfigure}
    \caption{Non-negativity-behavior of different weight functions (dashed lines) on $C([0,\frac{3}{2}])$. It is $\omega(x_1,x_2) = 0$ for points lying on a dashed line.} 
    \label{fig:weightfunctionsoncone}
\end{figure*}

We consider two families of weight functions first introduced in \cite{BajoDavis+2024} (see \Cref{fig:weightfunctionsoncone}), as they turn out to be well-suited for our algebraic approach below. We will adopt the relevant definitions. The dual cone $C(P)^\vee$ of $C(P)$ consists of linear functions on $\RR^{d+1}$ which are non-negative on $C(P)$. If $C(P)$ is defined by linear inequalities $\ell_1 \geq 0,\dots,\ell_s\geq 0$, then $C(P)^\vee$ is a polyhedral cone generated by non-negative linear combinations of $\ell_1,\dots,\ell_s$. The first family of polynomials in $d+1$ variables is the semiring $R_P$. It consists of sums of products of linear forms in $C(P)^\vee$. Each element of $R_P$ has the form $c_1\ell^{a_1} + \cdots + c_k \ell^{a_k}$ where $c_1,\dots,c_k$ are positive real numbers and $\ell^{a_1},\dots,\ell^{a_k}$ are monomials in the generators $\ell_1,\dots,\ell_s$ of $C(P)^\vee$. The second family is the semiring $S_P$ consisting of sums of non-negative products of linear forms on $P$. Each element of $S_P$ has the form $s_1\ell^{a_1}+\cdots+s_k\ell^{a_k}$ where $s_1,\dots,s_k$ are squares of products of any linear forms and, as for $R_P$, $\ell^{a_1},\dots,\ell^{a_k}$ are monomials in the generators $\ell_1,\dots,\ell_s$ of $C(P)^\vee$. Note that $R_P \subseteq S_P$. For more details we refer to \cite{BajoDavis+2024,Marshall2008}.

%%%--------------------------------Subsection -------------------------------------%%%
\subsection{Background on lattice polytopes}
Let $P\subseteq\RR^d$ be a $d$-dimensional lattice polytope, i.e., all its vertices belong to $\ZZ^d$. We say that $P$ has the \emph{integer decomposition property} (or that $P$ \emph{is IDP}, for short) if for every $k\in \NN$ and every $\bs{p}\in kP\cap \ZZ^d$ there exist $\bs{p}_1,\ldots,\bs{p}_k\in P\cap \ZZ^d$ such that $\bs{p}=\bs{p}_1+\cdots +\bs{p}_k$. Moreover, $P$ is called \emph{reflexive} if $0\in P^\circ$ and  $P$ has a hyperplane description of the form $P=\{\bs{x}\in \RR^d~:~\alpha_j(\bs{x})\geq -1\}$, where the  $\alpha_j$ are the primitive inner facet normals of $P$. 

A lattice polytope $P$ is called \emph{Gorenstein of index $r$} if there exists $\bs{p}\in (rP)^\circ\cap\ZZ^d$ such that
$rP-\bs{p}$ is reflexive. Equivalently,
\begin{equation}\label{eq:Gorenstein}
    C(P)^\circ\cap\ZZ^{d+1}
    =
    (\bs{p},r)+\bigl(C(P)\cap\ZZ^{d+1}\bigr)
\end{equation}
(see e.g., \cite[Definition 12, Proposition 14]{BraunCorn}). 
Moreover, one has $\widetilde{\alpha}_j(\bs{p},r)=1$ for all $j$, where $\widetilde{\alpha}_j$ is the primitive inner facet normal of $C(P)$ corresponding to $\alpha_j$.  In this situation, $r$ equals the codegree of $P$ and $\bs{p}$ is the unique lattice point in the interior of $rP$.  Note that the codegree can be equivalently defined as the smallest positive integer $\ell$ such that $h^\ast_{P,d+1-\ell}\neq 0$. We sometimes write $\codeg(P)$ for the codegree of $P$. Algebraically, Gorenstein means that the toric ring $\KK[P]$ is a Gorenstein semigroup ring, or equivalently,  that its  canonical module 
\[
\omega_{\KK[P]}\coloneqq \bigoplus_{\bs{u}\in C(P)^\circ\cap \ZZ^{d+1}}\KK x^{\bs{u}}
\]
is principal (see e.g., \cite[Theorem 6.3.5]{BrunsHerzog1998} and \cite{Danilov1978}), i.e., it is generated by one element. 

A notion that generalizes the Gorenstein property in a natural way is so-called levelness. $P$ is called \emph{level} if there exists $r\in \NN$ such that  
\begin{equation}\label{eq:level}
    C(P)^\circ\cap \ZZ^{d+1}=\{(\bs{u},r)~:~\bs{u}\in  (rP)^\circ\cap\ZZ^d\}+\left(C(P)\cap\ZZ^{d+1}\right).
\end{equation}
As for the Gorenstein property, levelness can be interpreted algebraically via the canonical module. Indeed, levelness means that the canonical module is generated in one degree.
% for every $k\in \NN$ and every $u\in kP$ there exists $v\in rP^\circ\cap \ZZ^d$ and $w\in(k-r)P\cap \ZZ^d$ such that $u=v+w$.

A lattice $d$-simplex $P\subseteq \RR^d$ is \emph{unimodular} if it has normalized volume $1$. Equivalently, the edge vectors at every vertex form a lattice basis for $\ZZ^d$.
For a lattice $d$-simplex $P$ on vertex set $V$, its \emph{local $h^\ast$-polynomial} is defined by
\[
\ell^\ast_P(z)
 \coloneqq\sum_{G\subseteq V}(-1)^{d+1-|G|}h^\ast_{\conv(G)}(z),
\]
where we set $h^\ast_\emptyset(z)=1$. In particular, $\ell^\ast_\emptyset(z)=1$. Alternatively, one can also compute via the open-parallelepiped; namely,
\[
\ell^\ast_P(z)=\sum_{\bs u\in \mathcal{F}_P^\circ\cap\ZZ^{d+1}}z^{u_{d+1}}.
\]

%%%--------------------------------Subsection -------------------------------------%%%
\subsection{Algebraic background}
Throughout, $\KK$ denotes a field and all simplicial complexes and polyhedral fans are finite. We refer to \cite{BrunsGubeladze2009} and \cite{BrunsHerzog1998} for more details concerning the algebraic notions. 

\subsubsection{Fans}
Let $C\subseteq \RR^d$ be a rational pointed cone. Since it will be important to distinguish between (the boundary of) a cone and its set of faces, we will denote the \emph{set of faces} of $C$ and $\partial C$ by $\Fan(C)$ and $\Fan(\partial C)$, respectively. A \emph{rational pointed fan} $\Sigma$ is a finite collection of rational pointed cones in $\mathbb{R}^d$ such that (i) for $C' \subseteq C$ with $C\in \Sigma$ we have that $C'$ is a face of $C$ if and only if $C'\in \Sigma$, and (ii) if $C,C'\in \Sigma$, then $C\cap C'$ is a common face of both $C$ and $C'$. Its \emph{support} is $|\Sigma|\coloneqq \bigcup_{C \in \Sigma} C$ and its dimension is $\dim\Sigma \coloneqq \max_{C \in \Sigma} \dim C$. A fan is \emph{pure} if all its facets have the same dimension, and \emph{simplicial} if all its cones are simplicial. A subcollection $\Gamma \subseteq \Sigma$ is a \emph{subfan} if it is closed under taking faces.

\subsubsection{Graded algebras and modules}
Let
\[
A = \bigoplus_{j \geq 0} A_j
\]
be a finitely generated graded $\KK$-algebra with $A_0 = \KK$, and let $M = \bigoplus_{j \geq 0} M_j$ be a non-zero finitely generated graded $A$-module. We write
\[
\Hilb(M;z) = \sum_{j \geq 0} \dim_\KK(M_j) z^j
\]
for its \emph{Hilbert series}. The algebra $A$ is \emph{standard graded} if it is generated by $A_1$, and $M$ is \emph{generated in degree $e$} if $M = A M_e$.

We write $\mathfrak{m} = A_+ = \bigoplus_{j > 0} A_j$ for the maximal homogeneous ideal in $A$. A sequence of homogeneous elements $\theta_1,\dots,\theta_s \in \mathfrak{m}$ is \emph{$M$-regular} if multiplication by $\theta_i$ is injective on $M/(\theta_1,\dots,\theta_{i-1})M$ for every $i$, and $M/(\theta_1,\dots,\theta_{i-1})M \neq 0$. The \emph{depth} of $M$, denoted by $\depth_A M$, is the maximal length of such a sequence. The \emph{(Krull) dimension} of $M$ (as an $A$-module) is
\[
\dim_A M \coloneqq \dim(A/\operatorname{ann}_A(M))
\]
where $\operatorname{ann}_A(M)=\{a\in A ~:~am=0\text{ for every }m\in M\}$.
Equivalently, it can be defined as the order of the pole of its Hilbert series $\Hilb(M;z)$ at $z=1$ (see \cite[Section~6.D]{BrunsGubeladze2009}). 
The module $M$ is \emph{Cohen-Macaulay} if $\depth_A M = \dim_A M$, and \emph{maximal Cohen-Macaulay} if $\depth_A M = \dim A$. Since $\depth_A M\leq \dim_A M\leq \dim A$, every maximal Cohen-Macaulay module is Cohen-Macaulay. More precisely, $M$ is maximal Cohen--Macaulay if and only if it is Cohen-Macaulay and $\dim_A M=\dim A$.
The algebra $A$ is \emph{Cohen-Macaulay} if it is Cohen-Macaulay as a module over itself.

One of the crucial results we will need is the so-called Depth Lemma. 
\begin{lemma}\cite{BrunsHerzog1998}\label{depth lemma}
    Let $R$ be a ring and let $0\rightarrow L\rightarrow M\rightarrow N\rightarrow 0$ be a short exact sequence of finite graded $R$-modules. Then
    \begin{itemize}
        \item[(1)] $\depth M \geq \min(\depth L,\depth N)$,
        \item[(2)] $\depth L \geq \min(\depth M,\depth N+1)$,
        \item[(3)] $\depth N \geq \min(\depth L-1,\depth M)$.
    \end{itemize}
    In particular, if $\depth M=\depth N+1$, then $\depth L=\depth M$.
\end{lemma}

Let $r = \dim_A M$. A sequence of homogeneous elements $\theta_1,\dots,\theta_r \in A_+$ is a \emph{homogeneous system of parameters} (\emph{h.s.o.p.}\ in short) for $M$ if $\dim_\KK M/(\theta_1,\dots,\theta_r)M < \infty$. It is a \emph{linear system of parameters} (\emph{l.s.o.p.}\ in short) if every $\theta_i$ has degree one. Over an infinite field, a finitely generated graded module over a standard graded algebra always admits an l.s.o.p. 

An $A$-module $M$ is Cohen-Macaulay precisely when some, equivalently every, h.s.o.p.\ is an $M$-regular sequence. Consequently, if $M$ is Cohen-Macaulay and $\deg \theta_i = a_i$ for $1\leq i\leq r$, then
\[
\Hilb(M;z) = \frac{\Hilb(M/(\theta_1,\dots,\theta_r)M;z)}{\prod_{i=1}^r (1-z^{a_i})}.
\]
The numerator has non-negative integer coefficients because it is the Hilbert series of a finite-dimensional graded vector space. In particular, an h.s.o.p.\ consisting of degree-$q$ elements gives
\[
(1-z^q)^r \Hilb(M;z) = \Hilb(M/(\theta_1,\dots,\theta_r)M;z).
\]
For a standard graded Cohen-Macaulay algebra, reduction modulo an l.s.o.p.\ produces again a standard graded algebra. Its Hilbert function is therefore an $M$-sequence, meaning that it is the Hilbert function of a standard graded Artinian, i.e., $0$-dimensional, algebra (see the beginning of \Cref{sec:M sequence} for more details on $M$-sequences). For modules, an Artinian reduction establishes non-negativity.

\subsubsection{Toric face rings}
Let $\Sigma$ be a rational pointed fan in $\mathbb{R}^d$. We recall the definition of shellable fans from \cite{IchimRoemer2007}. Assume $\Sigma$ to be a pure $k$-dimensional fan. $\Sigma$ is called \emph{shellable} if there exists a linear ordering $C_1,\ldots,C_s$ of the facets of $\Sigma$ such that either $k=0$, or the following two conditions are satisfied:
\begin{itemize}
    \item[(1)] $\Fan(\partial C_1)$ is shellable.
    \item[(2)] For $2\leq j\leq s$, the fan $\Fan(\partial C_j)$ is pure and of dimension $k-1$ and there exists a shelling $D_1,\ldots,D_{t_j}$ of $\Fan(\partial C_j)$ such that
    \[
    \emptyset\neq \bigcup_{i=1}^{j-1}\left(\Fan(C_i)\cap\Fan(C_j)\right)=\bigcup_{\ell=1}^{r_j}\Fan(D_\ell) \quad \text{for some } 1\leq r_j\leq t_j.
    \] 
\end{itemize}
For simplicial fans, this definition agrees with shellability of the associated simplicial complex, see below.

The \emph{toric face ring} $\mathbb{K}[\Sigma]$ (see \cite{BrunRömer2005,IchimRoemer2007,Stanley1987}) of $\Sigma$ over $\KK$ is defined as follows. It is the $\ZZ^d$-graded $\KK$-algebra, that, as a $\KK$-vector space, has basis $\{x^{\bs{a}}~:~\bs{a}\in |\Sigma|\cap \ZZ^d\}$ and where multiplication is defined as
\[
x^{\bs{a}}\cdot x^{\bs{b}}=\begin{cases}
    x^{\bs{a}+\bs{b}}, \quad & \text{if } \bs{a},\bs{b}\in C\text{ for some }C\in \Sigma\\
    0, \quad &\text{otherwise} 
\end{cases}
\]
Theorem 3.2 in Ichim-Römer \cite{IchimRoemer2007} states that the toric face ring of a shellable rational pointed fan is Cohen-Macaulay over every field. In the case that the fan $\Sigma$ is the set of faces of the cone $C(P)$ over a rational polytope $P$, the toric face ring is just the usual Ehrhart ring (or toric ring) of $P$ and, in particular, it is finitely generated (as a $\KK$-algebra) in this situation.

Though we assume the following statement to be well-known, we could not find it in the literature directly.
\begin{lemma}\label{lem:hsop}
    Let $P\subseteq \RR^d$ be a $d$-dimensional rational polytope of denominator $q$ and let $\KK$ be an infinite field. Then $\KK[C(P)]$ admits a  homogeneous system of parameters $\theta_1,\ldots,\theta_{d+1}$  of degree $q$, where the grading is given by $\deg(x^{\bs{u}})=u_{d+1}$.
\end{lemma}

\begin{proof}
    We consider the \emph{Veronese subalgebra}  
    \[
    A^{(q)}\coloneqq \KK[x^{\bs{u}}~:~\bs{u}\in C(P),~\deg(x^{\bs{u}})\in q\ZZ]
    \]
    together with the rescaled grading $\deg_{A^{(q)}}(x^{\bs{u}})=\frac{\deg(\bs{u})}{q}$. The isomorphism $A^{(q)}\cong \KK[C(qP)]$ further implies that $\dim A^{(q)}=d+1$. Since $qP$ is a lattice polytope, $A^{(q)}$ is module-finite over its subalgebra generated by $(A^{(q)})_1$, see \cite[Corollary~2.10 and Proposition~2.7(b)]{BrunsGubeladze2009}. This implies that $\KK[(A^{(q)})_1]$ is a standard graded $\KK$-algebra of dimension $d+1$. Using Noether normalization (see e.g., \cite[Theorem 1.5.12]{BrunsHerzog1998}), we conclude that there exists a linear system of parameters $\theta_1,\ldots,\theta_{d+1}\in (A^{(q)})_1$ for this subalgebra. Since  $A^{(q)}$ is module-finite over this subalgebra and $\KK[C(P)]$ is module-finite over $A^{(q)}$  (see e.g., the proof of Proposition 8.1 in \cite{HigashitaniMurai2025}), it follows from \cite[Theorem 1.5.17(a)]{BrunsHerzog1998} that $\theta_1,\ldots,\theta_{d+1}$ is also  a homogeneous system of parameters for $\KK[C(P)]$ of degree $q$.
\end{proof}

\subsubsection{Relative simplicial complexes, $h$-vectors and Stanley-Reisner modules} 
A \emph{simplicial complex} $\Delta$ on a finite ground set $V$ is a collection of subsets of $V$ closed under taking subsets. Its elements are called \emph{faces} and a face $F$ has \emph{dimension} $|F|-1$. The \emph{dimension} of $\Delta$ is defined as $\dim\Delta \coloneqq  \max( \dim F~:~F\in \Delta)$. We distinguish the void complex $\emptyset$, which has no faces, from $\{\emptyset\}$, which consists only of the empty face. Given a sub-complex $\Gamma \subseteq \Delta$, a \emph{relative simplicial complex} is a pair $\Psi = (\Delta,\Gamma)$, whose faces are the elements of $\Delta\setminus\Gamma$. It is \emph{pure} if all inclusion-maximal relative toric face s have the same dimension. 

For $F \subseteq V$, its \emph{link} in $\Delta$ is $\link_\Delta(F) = \{G \subseteq V\setminus F~:~F \cup G \in \Delta\}$. In particular, $\link_\Delta(\emptyset) = \Delta$. The \emph{relative link} is
\[
\link_{(\Delta,\Gamma)}(F) = (\link_\Delta(F),\link_\Gamma(F)).
\]
Note that this definition also applies to faces $F \in \Gamma$, which is useful when considering boundary faces.

Let $\Psi=(\Delta,\Gamma)$ have dimension $r-1$, and write $f_{i-1}(\Psi) = \#\{F \in \Delta\setminus\Gamma~:~|F|=i\}$. The \emph{$h$-polynomial} is defined by
\[
h(\Psi;z) = \sum_{i=0}^r f_{i-1}(\Psi)z^i (1-z)^{r-i} = \sum_{i=0}^r h_i(\Psi)z^i,
\]
where $h(\Psi) = (h_0(\Psi),\dots,h_r(\Psi))$ is called the \emph{$h$-vector} of $\Psi$. We set $h(\emptyset;z)=0$ and $h(\{\emptyset\};z) = 1$. Let $S = \KK[x_v~:~v \in V]$, with $\deg x_v = 1$, and define the ideal
\[
I_\Delta = \left( \prod_{v \in F} x_v~:~F \subseteq V,~ F \notin \Delta \right).
\]
The \emph{Stanley-Reisner ring} is $\KK[\Delta] = S/I_\Delta$, and the \emph{relative Stanley-Reisner module} is $\KK[\Delta,\Gamma] = I_\Gamma / I_\Delta$, where $I_\emptyset = S$. Its monomial basis consists of the monomials whose supports belong to $\Delta \setminus \Gamma$. Consequently,
\[
\Hilb(\KK[\Delta,\Gamma];z) = \sum_{F \in \Delta\setminus\Gamma} \left( \frac{z}{1-z} \right)^{|F|} = \frac{h((\Delta,\Gamma);z)}{(1-z)^r}.
\]
We call $(\Delta,\Gamma)$ \emph{Cohen-Macaulay} over $\KK[\Delta]$ if its relative Stanley-Reisner module is Cohen-Macaulay over $\KK[\Delta]$. In this case, its $h$-vector is the Hilbert function of an Artinian reduction and therefore has non-negative coefficients.

%%%--------------------------------------------------------------------------------%%%
%%%                           S E C T I O N     3                                  %%%
%%%--------------------------------------------------------------------------------%%%
\section{Symmetric decomposition of weighted $h^\ast$-polynomials via half-open partitions}\label{sec:combinatorial perspective}
A priori it is not clear that the rational function 
\begin{align}\label{eq:termForh-star}
    \frac{1+z+\cdots+z^{\ell-1}}{1+z+\cdots+z^{q-1}} h^\ast_{P,\omega}(z)
\end{align}
is even a polynomial, which is required for a symmetric decomposition into palindromic polynomials to exist. However, since $P$ is assumed to be full-dimensional and the leading coefficient of the weighted Ehrhart quasi-polynomial $L_{P,\omega}(n)$ is equal to the integral of $\omega$ over $P$, i.e., constant (see \cite{BajoDavis+2024}), $z=1$ is the unique pole with maximal order of the rational function $\Ehr_{P,\omega}(z)$ (see, e.g., \cite[Theorem 4.1.1]{Stanley2012}). Thus, $1+z+\cdots+z^{q-1}$ divides $h^\ast_{P,\omega}(z)$ and the decomposition of \eqref{eq:termForh-star} into two unique palindromic polynomials $a_\omega(z)$ and $b_\omega(z)$ of the form
\begin{align}\label{eq:weighted symm decomposition}
    \frac{1+z+\cdots+z^{\ell-1}}{1+z+\cdots+z^{q-1}} h^\ast_{P,\omega}(z) = a_\omega(z) + z^\ell b_\omega(z),
\end{align}
with $a_\omega(z)=z^{q(d+m)}a_\omega(z^{-1})$ and $b_\omega(z)=z^{q(d+m)-\ell}b_\omega(z^{-1})$, is an easy exercise. 

In this section, we prove that $a_\omega(z)$ equals $h^\ast_{\partial P,\omega}(z)$ for any degree $m$-weight and that it has non-negative coefficients whenever $\omega \in R_P$. The applied methods further allow us to show that the coefficient-vector of $b_\omega(z)$ is non-negative if $\ell$ divides $q$. Throughout this section, unless stated otherwise, $\omega$ is assumed to be a homogeneous element in $R_P$, because \grqq [...] adding Ehrhart series corresponding to weights of different degrees may introduce negative coefficients to the $h^\ast$-polynomial since the rational functions have different denominators\grqq\ \cite{BajoDavis+2024}.

%%%--------------------------------Subsection -------------------------------------%%%
\subsection{Weighted boundary $h^\ast$-polynomial and non-negativity}
Our first main result is the following theorem:
\begin{theorem}\label{th:FirstSummandEqualsBD}
    Let $P \subseteq \RR^d$ be a $d$-dimensional rational polytope with denominator $q$ and let $\ell$ be the codegree of $P$. Further, let $\omega$ be any degree $m$-form on $C(P)$ and let the unique symmetric decomposition of $h^\ast_{P,\omega}(z)$ be given as in \eqref{eq:weighted symm decomposition}. Then, $a_\omega(z) = h^\ast_{\partial P,\omega}(z)$.
\end{theorem}

In order to prove \Cref{th:FirstSummandEqualsBD}, we need a weighted analogue of the classical Ehrhart-Macdonald reciprocity due to Brion and Vergne \cite{BrionVergne1997}.
\begin{theorem}\label{th:BrionVergneReci}
  %  $L_{P,\omega}(n)$ is a polynomial in $n$ (of degree at most $d+m$ with constant term $\omega(\bs{0})$) that satisfies
   % \[
    %L_{P^\circ,\omega}(n) = (-1)^{d+m} L_{P,\omega}(-n),
    %\]
    %for $n \geq 1$.
    Let $P\subseteq\RR^d$ be a $d$-dimensional rational polytope with denominator $q$, and let $\omega\neq 0$ be a homogeneous polynomial of degree $m$ on $\RR^{d+1}$. Then $L_{P,\omega}(n)$ is a quasipolynomial in $n$ of degree at most $d+m$ and period dividing $q$, with $L_{P,\omega}(0)=\omega(\bs{0})$.
    Moreover, for every integer $n\geq1$,
    \[
    L_{P^\circ,\omega}(n)
    =
    (-1)^{d+m}L_{P,\omega}(-n).
    \]
    If $P$ is a lattice polytope, then $L_{P,\omega}(n)$ is a polynomial.
\end{theorem}

At the level of generating functions and weighted $h^\ast$-polynomials, \Cref{th:BrionVergneReci} translates to
\begin{align}\label{eq:reciprocity Ehrhart series}
    \Ehr_{P^\circ,\omega}(z) = (-1)^{d+m+1} \Ehr_{P,\omega}\left(\frac{1}{z}\right),
\end{align}
where
\[
\Ehr_{P^\circ,\omega}(z) \coloneqq \sum_{n\geq 1} L_{P^\circ,\omega}(n) z^n = \sum_{\bs{x} \in C(P)^\circ \cap \ZZ^{d+1}} \omega(\bs{x}) z^{x_{d+1}}
\]
is the weighted Ehrhart series of the interior of $P$. Expanding both sides of \eqref{eq:reciprocity Ehrhart series} gives
\begin{align*}
    \frac{h^\ast_{P^\circ,\omega}(z)}{(1-z^q)^{d+m+1}} &= (-1)^{d+m+1} \frac{h^\ast_{P,\omega}(1/z)}{(1-z^{-q})^{d+m+1}} \\ &= (-1)^{d+m+1} \frac{h^\ast_{P,\omega}(1/z)}{(-1)^{d+m+1} z^{-q(d+m+1)} (1-z^q)^{d+m+1}} \\ &= z^{q(d+m+1)} \frac{h^\ast_{P,\omega}(1/z)}{(1-z^q)^{d+m+1}},
\end{align*}
which implies 
\begin{align}\label{eq:weightedReci}
    h^\ast_{P^\circ,\omega}(z) = z^{q(d+m+1)} h^\ast_{P,\omega}(1/z). 
\end{align}

As a final preparation we will show that the weighted Ehrhart series of the boundary of $P$, defined via
\[
\Ehr_{\partial P,\omega}(z) \coloneqq \sum_{\bs{x} \in \partial C(P) \cap \ZZ^{d+1}} \omega(\bs{x}) z^{x_{d+1}},
\]
is a rational function with $h^\ast_{\partial P,\omega}(z)$ being its numerator polynomial of degree at most $q(d+m)-1$. We stick close to the proof of Proposition 2.4 in \cite{BajoDavis+2024}, with little additional effort needed to obtain a \emph{partition of the boundary of} $P$ \emph{into half-open simplices}. In order to keep everything readable, we quickly recall the definitions and constructions needed (they can also be found in Section 2 of \cite{BajoDavis+2024}). 

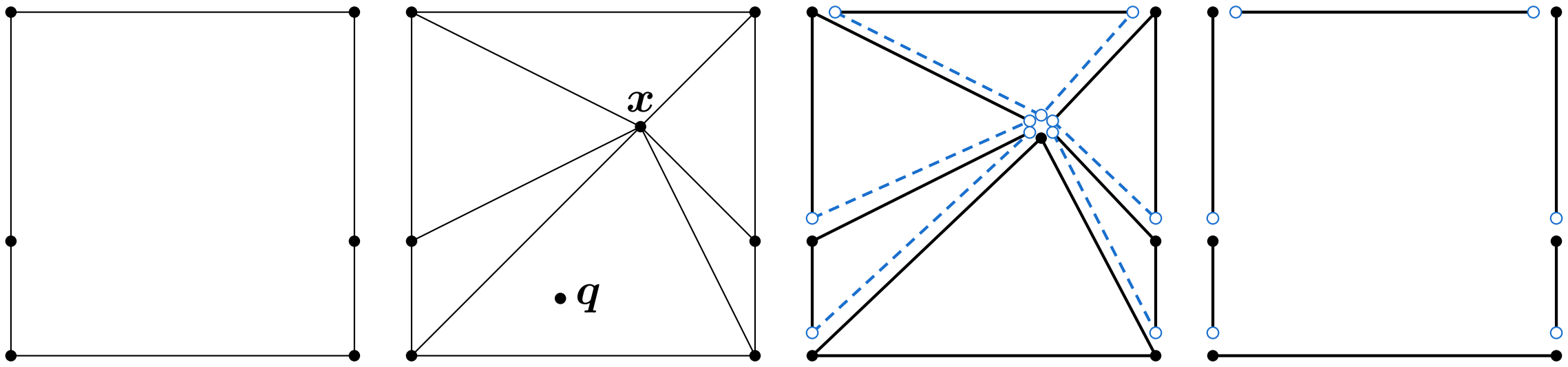
\begin{figure}[h]
    \centering
    \begin{tikzpicture}[scale=1.1]
        %------- panel 1: polygon -------
        \begin{scope}
            \defpts
            \draw (A)--(B)--(C)--(D)--(E)--(F)--cycle;
            \foreach \p in {A,B,C,D,E,F} \node[pt] at (\p) {};
        \end{scope}
    
        %------ panel 2: triangulation from x -----
        \begin{scope}[shift={(3.5,0)}]
            \defpts
            \draw (A)--(B)--(C)--(D)--(E)--(F)--cycle;
            \foreach \p in {A,B,C,D,E,F} \draw (X)--(\p);
            \foreach \p in {A,B,C,D,E,F,X} \node[pt] at (\p) {};
            \node[pt] at (Y) {};
            \node[above] at (X) {$\bs{x}$};
            \node[right] at (Y) {$\bs{q}$};
        \end{scope}
    
        %------ panel 3: half-open simplices ------
        \begin{scope}[shift={(7,0)}]
            \defpts
            \draw[black,thick] (A)--(B)--(X1)--cycle;
            \draw[black,thick] (B1)--(C)--(X2);
            \draw[black,thick] (C1)--(D)--(X3);
            \draw[black,thick] (D1)--(E1);
            \draw[black,thick] (F1)--(E)--(X5);
            \draw[black,thick] (A1)--(F)--(X6);
            \draw[tcBlue,thick,densely dashed] (A1)--(X6);
            \draw[tcBlue,thick,densely dashed] (F1)--(X5);
            \draw[tcBlue,thick,densely dashed] (E1)--(X4)--(D1);
            \draw[tcBlue,thick,densely dashed] (X3)--(C1);
            \draw[tcBlue,thick,densely dashed] (X2)--(B1);
            \foreach \p in {A,B,C,D,E,F,X1} \node[circle,fill=black,inner sep=1.1pt] at (\p) {};
            \foreach \p in {X2,X3,X4,X5,X6,A1,B1,C1,D1,E1,F1} \node[circle,draw=tcBlue,fill=white,inner sep=1.1pt] at (\p) {};
        \end{scope}
    
        %------ panel 4: boundary simplices -------
        \begin{scope}[shift={(10.5,0)}]
            \defpts
            \draw[black,thick] (A)--(B);
            \draw[black,thick] (B1)--(C);
            \draw[black,thick] (C1)--(D);
            \draw[black,thick] (D1)--(E1);
            \draw[black,thick] (F1)--(E);
            \draw[black,thick] (A1)--(F);
            \foreach \p in {A,B,C,D,E,F} \node[circle,fill=black,inner sep=1.1pt] at (\p) {};
            \foreach \p in {A1,B1,C1,D1,E1,F1} \node[circle,draw=tcBlue,fill=white,inner sep=1.1pt] at (\p) {};
        \end{scope}
    \end{tikzpicture}
    \caption{Boundary partition into half-open simplices.}
    \label{fig:halfopenBoundaryPartition}
\end{figure}

Let $T$ be a triangulation of $\partial P$ and let $T_1,\dots,T_k$ be the maximal cells of $T$ of dimension $d-1$. We construct a partition of $\partial P$ into half-open simplices analogous to the one in \cite{BajoDavis+2024}, which is a special case of a result by K\"oppe and Verdoolaege \cite{KoeppeVerdoolaege2008} (see \Cref{fig:halfopenBoundaryPartition}): extend $T$ to a triangulation $T^\prime$ of $P$ by coning over $T$ with any point  $\bs{x}$ in the interior of $P$, i.e., 
\[
T^\prime\coloneqq\{\mathrm{Pyr}(\bs{x},\Delta)~:~\Delta\in T\}=\{S_1,\dots,S_k\}.
\]
Here, $\Pyr(\bs x,\Delta)$ denotes the pyramid over $\Delta$ with apex $\bs{x}$. 
By following the concept of visibility with respect to a generic point $\boldsymbol{q} \in P^\circ$, we obtain a partition of $P$ into disjoint half-open simplices 
\[
P = H_{\boldsymbol{q}}S_1 \uplus H_{\boldsymbol{q}}S_2 \uplus \cdots \uplus H_{\boldsymbol{q}}S_k.
\]
Restricting this partition to the boundary of $P$ automatically results in a partition of $\partial P$ into disjoint half-open $(d-1)$-dimensional simplices,
\begin{align}\label{eq:partitionBoundary}
    \partial P = H_{\boldsymbol{q}}T_1 \uplus H_{\boldsymbol{q}}T_2 \uplus \cdots \uplus H_{\boldsymbol{q}}T_k.
\end{align}
This construction was also used in \cite{BajoBeck2023} (see Construction 3.2 therein).

We are now ready to prove the following proposition:
\begin{proposition}\label{prop:rationalityWeightedBoundaryES}
    For any $d$-dimensional rational polytope $P$ and any homogeneous degree $m$-weight  $\omega\neq 0$ on $C(P)$, the weighted Ehrhart series of $\partial P$ is a rational function of the form
    \[
    \operatorname{Ehr}_{\partial P,\omega}(z) = \frac{h^\ast_{\partial P,\omega}(z)}{(1-z^q)^{d+m}},
    \]
    where $h^\ast_{\partial P,\omega}(z)$ is a polynomial of degree at most $q(d+m)-1$. 
\end{proposition}

\Cref{prop:rationalityWeightedBoundaryES} implies that $h^\ast_{\partial P,\omega}(z)=\sum_{i=0}^{q(d+m)}h^\ast_{\partial P,\omega,i}z^i$ for some $h^\ast_{\partial P,\omega,i}\in \RR$. We will call $h^\ast_{\partial P,\omega}=(h^\ast_{\partial P,\omega,0},\ldots,h^\ast_{\partial P,\omega,q(d+m}))$ the \emph{weighted boundary $h^\ast$-vector} of $P$. 

\begin{proof}
    Let $T_1,\dots,T_k$ be the maximal cells of a triangulation $T$ of $\partial P$ using no new vertices and let 
    \[
    \partial P = H_{\boldsymbol{q}}T_1 \uplus H_{\boldsymbol{q}}T_2 \uplus \cdots \uplus H_{\boldsymbol{q}}T_k
    \]
    be the partition into half-open simplices described above. Since
    \[
    C(\partial P) = C(H_{\boldsymbol{q}}T_1) \uplus C(H_{\boldsymbol{q}}T_2) \uplus \cdots \uplus C(H_{\boldsymbol{q}}T_k),
    \]
    we have
    \[
    \Ehr_{\partial P,\omega}(z) = \sum_{j=1}^k \Ehr_{C(H_{\boldsymbol{q}}T_j),\omega}(z).
    \]
    Hence, it suffices to prove the statement for all half-open simplices in the partition. Now the proof follows that of  Proposition 2.4 in \cite{BajoDavis+2024}. However, we formulate it again in order to be able to later reference some objects which are part of the proof of \Cref{cor:non-negativityweightedA(z)}.

    Let $\Delta = H_{\boldsymbol{q}}T_j$ be such a simplex, $C(\Delta)$ the half-open cone over $\Delta$ and denote by $\bs{v}_1,\dots,\bs{v}_d\in \ZZ^{d+1}$ its generators. Since the triangulation of $\partial P$ uses only vertices from $\partial P$, we can choose $\bs{v}_1,\dots,\bs{v}_d \in \ZZ^{d+1}$ such that their last coordinates are all equal to $q$. Moreover, let $J(\Delta)$ be the set of indices $1\leq i\leq d$ such that the facet opposite $\bs v_i$ has been removed in the half-open decomposition. 

    Now, assume $\omega$ is a product of linear forms $\ell_1,\dots,\ell_m$. Setting $r+1$ equal to $d$ and substituting $z_1 = \cdots = z_d =1$ and $z_{d+1} = z$ into the generating function in Lemma 2.2 in \cite{BajoDavis+2024}, we obtain
    \[
    \Ehr_{\Delta,\omega}(z) = \sum_{\bs{x} \in \mathcal{F}_\Delta \cap \ZZ^{d+1}} \left( z^{x_{d+1}} \sum_{I_1 \uplus \cdots \uplus I_d = [m]} \prod_{i \in I_1} \ell_i(\bs{v}_1) \cdots \prod_{i \in I_d} \ell_i(\bs{v}_d) \prod_{j=1}^d \frac{A_{|I_j|}^{\lambda_j(\bs{x})}(z^q)}{(1-z^q)^{|I_j|+1}} \right)
    \]
    where 
    \[
    \mathcal{F}_\Delta\coloneqq \left\{\sum_{i=1}^{d}\lambda_i\bs v_i~:~
    \begin{array}{ll}
    0<\lambda_i\le1,&i\in J(\Delta),\\
    0\le\lambda_i<1,&i\notin J(\Delta)
    \end{array}
    \right\}
    \]
    is the half-open parallelepiped in $C(\Delta)$ and each $\bs{x} \in \mathcal{F}_\Delta$ is written $\bs{x} = \lambda_1(\bs{x})\bs{v}_1 + \cdots + \lambda_d(\bs{x})\bs{v}_d$.

    Since $|I_1| + \cdots + |I_d| + d = m +d$, we have
    \begin{align*}
        \prod_{j=1}^d \frac{1}{(1-z^q)^{|I_j|+1}} = \frac{1}{(1-z^q)^{d+m}}.
    \end{align*}
    This then yields
    \begin{align}\label{eq:weightedh*simplex}
        h^\ast_{\Delta,\omega}(z) = \sum_{\bs{x} \in \mathcal{F}_\Delta \cap \ZZ^{d+1}} \left( z^{x_{d+1}} \sum_{I_1 \uplus \cdots \uplus I_d = [m]} \prod_{i \in I_1} \ell_i(\bs{v}_1) \cdots \prod_{i \in I_d} \ell_i(\bs{v}_d) \prod_{j=1}^d A_{|I_j|}^{\lambda_j(\bs{x})}(z^q) \right).
    \end{align}
    By linearity, this extends to all homogeneous polynomial weight. Thus the claim follows with $h^\ast_{\partial P,\omega}(z) = h^\ast_{H_{\boldsymbol{q}}T_1,\omega}(z) + \cdots + h^\ast_{H_{\boldsymbol{q}}T_k,\omega}(z)$. 
\end{proof}
We want to remark that a summand in \eqref{eq:weightedh*simplex} attains the maximum degree $q(d+m)$ only if $\lambda_i(\bs{x})=1$ for all $1\leq i\leq d$. If $m>0$, however, there always exists $j$ with $I_j\neq \emptyset$. Hence, $\deg A_{|I_j|}^{1}\leq |I_j|-1$, showing that the degree bound is strict.

Now, everything is set to prove \Cref{th:FirstSummandEqualsBD}.

\begin{proof}[Proof of \Cref{th:FirstSummandEqualsBD}]
    With the usual consistent convention for the constant term, we express
    \[
    \Ehr_{\partial P,\omega}(z) = \Ehr_{P,\omega}(z) - \Ehr_{P^\circ,\omega}(z).
    \]
    Using the definition of $\Ehr_{P,\omega}(z)$ as well as weighted Ehrhart reciprocity in \eqref{eq:weightedReci}, we get
    \[
    \frac{h^\ast_{\partial P, \omega}(z)}{(1-z^q)^{d+m}} = \frac{h^\ast_{P,\omega}(z) - z^{q(d+m+1)}h^\ast_{P,\omega}(1/z)}{(1-z^q)^{d+m+1}},
    \]
    from which we obtain $h^\ast_{\partial P,\omega}(z)$ by multiplying both sides by $(1-z^q)^{d+m}$:
    \begin{align}\label{eq:expressionBDh-star}
        h^\ast_{\partial P,\omega}(z) = \frac{h^\ast_{P,\omega}(z) - z^{q(d+m+1)}h^\ast_{P,\omega}(1/z)}{1-z^q}.
    \end{align}
    Replacing $z$ by $1/z$ in \eqref{eq:expressionBDh-star},
    \begin{align*}
        h^\ast_{\partial P,\omega}(1/z) &= \frac{h^\ast_{P,\omega}(1/z) - z^{-q(d+m+1)}h^\ast_{P,\omega}(z)}{1-z^{-q}} \\ &= - \frac{z^q h^\ast_{P,\omega}(1/z) - z^{-q(d+m)}h^\ast_{P,\omega}(z)}{1-z^q}.
    \end{align*}
    and multiplying by $z^{q(d+m)}$ shows palindromicity of $h^\ast_{\partial P,\omega}(z)$,
    \begin{align*}
        z^{q(d+m)}h^\ast_{\partial P,\omega}(1/z) &= - \frac{z^{q(d+m+1)} h^\ast_{P,\omega}(1/z) - h^\ast_{P,\omega}(z)}{1-z^q} \\ &= \frac{h^\ast_{P,\omega}(z) - z^{q(d+m+1)} h^\ast_{P,\omega}(1/z)}{1-z^q} \\ &= h^\ast_{\partial P,\omega}(z).
    \end{align*}
    We now construct a decomposition of the left-hand side of \eqref{eq:weighted symm decomposition}, where $a_\omega(z)$ equals $h^\ast_{\partial P,\omega}(z)$. Using \eqref{eq:expressionBDh-star}, we subtract $h^\ast_{\partial P,\omega}(z)$ from $(1-z^\ell) h^\ast_{P,\omega}(z) /(1-z^q)$ and obtain
    \begin{align*}
        \frac{1-z^\ell}{1-z^q}h^\ast_{P,\omega}(z) - h^\ast_{\partial P,\omega}(z) &= \frac{1-z^\ell}{1-z^q}h^\ast_{P,\omega}(z) - \frac{h^\ast_{P,\omega}(z) - h^\ast_{P^\circ,\omega}(z)}{1-z^q} \\ &= \frac{h^\ast_{P^\circ,\omega}(z) - z^\ell h^\ast_{P,\omega}(z)}{1-z^q}.
    \end{align*}
    Factoring out $z^\ell$ gives
    \[
    \frac{1-z^\ell}{1-z^q}h^\ast_{P,\omega}(z) - h^\ast_{\partial P,\omega}(z) = z^\ell \underbrace{\frac{z^{-\ell} h^\ast_{P^\circ,\omega}(z) - h^\ast_{P,\omega}(z)}{1-z^q}}_{=:\; b_\omega(z)}.
    \]
    Since there are no interior lattice points below height $\ell$, $z^\ell$ divides $h^\ast_{P^\circ,\omega}(z)$ and it follows that $b_\omega(z)$ is indeed a polynomial. An easy computation shows that 
  \[
    a_\omega(z)=z^{q(d+m)}a_\omega(1/z),\qquad\text{and }\qquad 
    b_\omega(z)=z^{q(d+m)-\ell}b_\omega(1/z).
    \]
    The desired statement then follows from the uniqueness of the symmetric decomposition.
\end{proof}

The next two results follow almost immediately from the proof of the above theorem.
\begin{corollary}\label{cor:non-negativityweightedA(z)}
    $h^\ast_{\partial P, \omega}(z)$ has non-negative coefficients for all homogeneous $\omega \in R_P$.
\end{corollary}

\begin{proof}
    Let $\omega$ be a product of linear forms in $C(P)^\vee$. Every generator $\bs{v}_j$ of every cone over a boundary simplex is still contained in $C(P)$. Hence $\ell_i(\bs{v}_j) \geq 0$. Every factor in \eqref{eq:weightedh*simplex} has non-negative coefficients, and so does $h^\ast_{\partial P,\omega}(z)$ as the sum of these polynomials. By linearity, this extends to all homogeneous $\omega \in R_P$.
\end{proof}

\begin{corollary}[Weighted Hibi inequalities]\label{cor:weightedHibi}
    If $\omega \in R_P$ is homogeneous of degree $m$, then
    \[
    \sum_{j=0}^{\lfloor i/q \rfloor} h^\ast_{P,\omega,i-jq} \; \geq \; \sum_{j=0}^{\lfloor (i-1)/q \rfloor} h^\ast_{P,\omega,q(d+m+1)-i+jq}
    \]
    for $0 \leq i \leq q(d+m)$. In particular, for $q=1$ and $\omega=1$, this recovers Hibi's inequalities \cite[Theorem 1]{Hibi1990}.
\end{corollary}
For $i=0$, the sum on the right-hand side above is interpreted as being empty.

\begin{proof}
    Write $g_i \coloneqq h^\ast_{\partial P,\omega,i}$ and set $g_i \coloneqq 0$ for $i < 0$. 
    
    \Cref{th:BrionVergneReci} gives $h^\ast_{P^\circ,\omega}(z) = z^{q(d+m+1)}h^\ast_{P,\omega}(1/z)$, hence
    \begin{align}\label{eq:weightedHSEQ1}
        h^\ast_{P^\circ,\omega,k} = h^\ast_{P,\omega,q(d+m+1)-k}
    \end{align}
    for $1\leq k \leq q(d+m+1)$ and $h^\ast_{P^\circ,\omega,0} = 0$. Comparing coefficients of $z^i$ in $h^\ast_{\partial P,\omega}(z) (1-z^q) = h^\ast_{P,\omega}(z) - h^\ast_{P^\circ,\omega}(z)$ yields $g_i - g_{i-q} = h^\ast_{P,\omega,i} - h^\ast_{P^\circ,\omega,i}$ for $i\geq 0$. Iterating along $i,i-q,i-2q,\dots$ until the index becomes negative gives
    \[
    g_i = \sum_{j=0}^{\lfloor i/q \rfloor} \left( h^\ast_{P,\omega,i-jq} - h^\ast_{P^\circ,\omega,i-jq} \right).
    \]
    By \eqref{eq:weightedHSEQ1}, the subtracted term equals $h^\ast_{P,\omega,q(d+m+1)-i+jq}$ precisely when $i-jq \geq 1$, i.e., when $j \leq \lfloor (i-1)/q \rfloor$, and vanishes for $i-jq = 0$. This gives
    \begin{align*}
        h^\ast_{\partial P,\omega,i} = \sum_{j=0}^{\lfloor i/q \rfloor} h^\ast_{P,\omega,i-jq} - \sum_{j=0}^{\lfloor (i-1)/q \rfloor} h^\ast_{P,\omega,q(d+m+1)-i+jq}.
    \end{align*}
    Note that all occurring indices lie in $\{0,\dots,q(d+m+1)-1\}$. By \Cref{cor:non-negativityweightedA(z)}, the desired statement immediately follows for homogeneous $\omega \in R_P$.
    The second part of the corollary is easy to check.
\end{proof}

%%%--------------------------------Subsection -------------------------------------%%%
\subsection{Weighted interior polynomials} 
In this subsection we want to investigate the question when $b_\omega(z)$ has non-negative coefficients for any homogeneous $\omega \in R_P$. Using the approach laid out in this section, we can answer this question in the affirmative in the case when $\ell$ divides $q$.

We further note that, as mentioned at several instances in the previous sections, it suffices to consider degree $m$-weights of the form $\omega = \ell_1^{a_1} \cdots \ell_k^{a_k}$ with $a_1,\dots,a_k \in \NN_{\geq 0}$ and $m = a_1 + \cdots + a_k$. 

\begin{theorem}\label{th:non-negativityWeightedB(z)}
    Let $P\subseteq\RR^d$ be a $d$-dimensional rational polytope with denominator $q$ and codegree $\ell$. If $\omega \in R_P$ is a homogeneous degree $m$-weight and $\ell$ divides $q$, then $b_\omega(z)$ has non-negative coefficients.
\end{theorem}

\begin{proof}
    By linearity, it suffices to show the statement for $\omega=\ell_1\cdots\ell_m$, where $\ell_i\in C(P)^\vee$ for $1\leq i\leq m$. Let
    \[
    \partial P = \biguplus_{i=1}^k H_{\boldsymbol{q}}T_i
    \]
    be a partition of the boundary of $P$ into half-open  simplices of dimension $d-1$ coming from a triangulation of $\partial P$ using only vertices of $P$. We use $T$ to denote this partition. Further, let $\bs{p} \in (\ell P)^\circ \cap \ZZ^d$. Then $\bs{x}\coloneqq \frac{1}{\ell}\bs{p} \in P^\circ$. For any $\Delta = H_{\boldsymbol{q}}T_i$, we denote by $\Pyr(\bs x,\Delta)$ the pyramid over $\Delta$ with apex $\bs{x}$.  Those half-open pyramids yield a  partition of $P$. Its fundamental parallelepiped in the homogenization $C(\Pyr(\bs{x},\Delta))$ is denoted by $\mc{F}_{\Pyr(\bs{x},\Delta)}$. 

    Hence, every $\bs{y} \in \mc{F}_{\Pyr(\bs{x},\Delta)}$ can be written uniquely as
    \[
    \bs{y} = \lambda_1(\bs{y})\bs{v}_1 + \cdots + \lambda_d(\bs{y})\bs{v}_d + \beta(\bs{y}) \Tilde{\bs{x}},
    \]
    with $\bs{v}_1,\dots,\bs{v}_d \in \ZZ^d \times \{q\}$ being the generators of $C(\Delta)$ at height $q$ and $\Tilde{\bs{x}} = (\ell \bs{x}, \ell) \in \ZZ^{d+1}$ the additional apex generator. The central expression for the Ehrhart series of $\Pyr(\bs{x},\Delta)$ stems from \cite[Equation (8)]{BajoDavis+2024}:
    \begin{align}\label{eq:generalExpressionPyramid}
        \begin{split}
            \Ehr_{\Pyr(\bs{x},\Delta),\omega}(z) = \sum_{\bs{y} \in \mc{F}_{\Pyr(\bs{x},\Delta)} \cap \ZZ^{d+1}} &z^{y_{d+1}} \sum_{I_1 \uplus \cdots \uplus I_d \uplus I_{d+1} = [m]} \prod_{i \in I_1} \ell_i(\bs{v}_1) \cdots \prod_{i \in I_d} \ell_i(\bs{v}_d) \prod_{i \in I_{d+1}}\ell_i(\Tilde{\bs{x}}) \\ &\times \prod_{j=1}^d \frac{A_{|I_j|}^{\lambda_j(\bs{y})}(z^q)}{(1-z^q)^{|I_j|+1}} \cdot \frac{A_{|I_{d+1}|}^{\beta(\bs{y})}(z^\ell)}{(1-z^\ell)^{|I_{d+1}|+1}}.
        \end{split}
    \end{align}

    We follow an approach similar to the one in the proof of \cite[Theorem 1.2]{BajoBeck2023}, where the authors split the contributions to the above Ehrhart series (of course in the non-weighted case) according to whether a lattice point comes from $\mc{F}_\Delta$ or $
    \mc F_{\Pyr(\bs x,\Delta)}\setminus\mc F_\Delta$.

    Please note that it is not sufficient to only distinguish the cases $\beta(\bs{y}) = 0$ and $\beta(\bs{y}) > 0$, since weights can still be assigned to the ray corresponding to $\Tilde{\bs{x}}$, even though $\beta(\bs{y}) = 0$. Henceforth we distinguish four cases, from which the first will be recovered as the Ehrhart series of $\Delta$ (the boundary part in the decomposition), while all other three are contributions to the  residual term $z^\ell b_\omega(z)$. To keep everything readable, we abbreviate $\prod_{i \in I_1} \ell_i(\bs{v}_1) \cdots \prod_{i \in I_d} \ell_i(\bs{v}_d)$ by $C_{d,\bs{y}}$: \\

    \noindent\textbf{Case 1:} $\beta(\bs{y}) = 0, I_{d+1} = \emptyset$. 
    \begin{align*}
        \sum_{\bs{y} \in \mc{F}_{\Pyr(\bs{x},\Delta)} \cap \ZZ^{d+1}\atop \beta(\bs{y}) = 0} &z^{y_{d+1}} \sum_{I_1 \uplus \cdots \uplus I_{d+1} = [m]\atop I_{d+1}=\emptyset} C_{d,\bs{y}} \prod_{i \in \emptyset}\ell_i(\Tilde{\bs{x}}) \cdot \prod_{j=1}^d \frac{A_{|I_j|}^{\lambda_j(\bs{y})}(z^q)}{(1-z^q)^{|I_j|+1}} \cdot \frac{A_0^0(z^\ell)}{(1-z^\ell)} \\ &= \sum_{\bs{y} \in \mc{F}_\Delta \cap \ZZ^{d+1}} z^{y_{d+1}} \sum_{I_1 \uplus \cdots \uplus I_{d} = [m]} C_{d,\bs{y}} \cdot \prod_{j=1}^d \frac{A_{|I_j|}^{\lambda_j(\bs{y})}(z^q)}{(1-z^q)^{|I_j|+1}} \cdot \frac{1}{(1-z^\ell)} \\ &= \frac{h^\ast_{\Delta,\omega}(z)}{(1-z^q)^{d+m}(1-z^\ell)}. 
    \end{align*}\\
    \vspace{0.7 em}
    
    \noindent\textbf{Case 2:} $\beta(\bs{y}) = 0, I_{d+1} \neq \emptyset$. Set $s:= |I_{d+1}| \in \{1,\dots,m\}$. Then, for every such $s$ we have
    \begin{align*}
        \sum_{\bs{y} \in \mc{F}_{\Pyr(\bs{x},\Delta)} \cap \ZZ^{d+1}\atop \beta(\bs{y}) = 0} &z^{y_{d+1}} \sum_{I_1 \uplus \cdots \uplus I_{d+1} = [m]\atop |I_{d+1}|=s} C_{d,\bs{y}} \prod_{i \in I_{d+1}}\ell_i(\Tilde{\bs{x}}) \cdot \prod_{j=1}^d \frac{A_{|I_j|}^{\lambda_j(\bs{y})}(z^q)}{(1-z^q)^{|I_j|+1}} \cdot \frac{A_s^0(z^\ell)}{(1-z^\ell)^{s+1}} \\ &= \frac{\sum_{\bs{y} \in \mc{F}_\Delta \cap \ZZ^{d+1}} z^{y_{d+1}} \sum_{I_1 \uplus \cdots \uplus I_{d+1} = [m]\atop |I_{d+1}|=s} C_{d,\bs{y}} \prod_{i \in I_{d+1}}\ell_i(\Tilde{\bs{x}}) \cdot \prod_{j=1}^d A_{|I_j|}^{\lambda_j(\bs{y})}(z^q) \cdot A_s^0(z^\ell)}{(1-z^q)^{d+m-s}(1-z^\ell)^{s+1}}.
    \end{align*}
    Now, $A_s^0(z^\ell)$ is the ordinary Eulerian polynomial $A_s(z^\ell)$ with additional factor $z^\ell$, hence $A_s^0(z^\ell) = z^\ell A_s(z^\ell) \in \RR_{\geq 0}[z]$.
    Let $z^\ell N_{\Delta,\omega,0}^s (z)$ denote the numerator above. Then $N_{\Delta,\omega,0}^s(z)$ has non-negative coefficients and the overall term is
    \begin{align*}
        z^\ell \sum_{s=1}^m \frac{N_{\Delta,\omega,0}^s (z)}{(1-z^q)^{d+m-s}(1-z^\ell)^{s+1}}.
    \end{align*}\\
    \vspace{0.7 em}

    \noindent\textbf{Case 3:} $\beta(\bs{y}) > 0, I_{d+1} = \emptyset$. Since $\beta(\bs{y})>0$ and $\Tilde{\bs{x}}\in C(P)^\circ$, we have $\bs{y}\in C(P)^\circ$. And  by the definition of the codegree, it follows that  $y_{d+1}\geq\ell$. Thus,
    \begin{align*}
        \sum_{\bs{y} \in \mc{F}_{\Pyr(\bs{x},\Delta)} \cap \ZZ^{d+1}\atop \beta(\bs{y}) > 0} &z^{y_{d+1}} \sum_{I_1 \uplus \cdots \uplus I_{d+1} = [m]\atop I_{d+1}=\emptyset} C_{d,\bs{y}} \prod_{i \in \emptyset}\ell_i(\Tilde{\bs{x}}) \cdot \prod_{j=1}^d \frac{A_{|I_j|}^{\lambda_j(\bs{y})}(z^q)}{(1-z^q)^{|I_j|+1}} \cdot \frac{A_0^{\beta(\bs{y})}(z^\ell)}{(1-z^\ell)} \\ &= z^\ell \sum_{\bs{y} \in 
        \mc F_{\Pyr(\bs x,\Delta)}\setminus\mc F_\Delta
        \cap \ZZ^{d+1}} z^{y_{d+1}-\ell} \sum_{I_1 \uplus \cdots \uplus I_d = [m]} C_{d,\bs{y}}  \frac{\prod_{j=1}^d A^{\lambda_j(\bs{y})}_{|I_j|}(z^q)}{(1-z^q)^{d+m}(1-z^\ell)} \\ &= \frac{z^\ell N_{\Delta,\omega,+}^0(z)}{(1-z^q)^{d+m}(1-z^\ell)},
    \end{align*}
    where $N_{\Delta,\omega,+}^0 (z)$ has non-negative coefficients.\\
    \vspace{0.7 em}

    \noindent\textbf{Case 4:} $\beta(\bs{y}) > 0, I_{d+1} \neq \emptyset$. For $s \coloneq |I_{d+1}| \in \{1,\dots,m\}$ we have
    \begin{align*}
        & \sum_{\bs{y} \in \mc{F}_{\Pyr(\bs{x},\Delta)} \cap \ZZ^{d+1}\atop \beta(\bs{y}) > 0} z^{y_{d+1}} \sum_{I_1 \uplus \cdots \uplus I_{d+1} = [m]\atop |I_{d+1}|=s} C_{d,\bs{y}} \prod_{i \in I_{d+1}}\ell_i(\Tilde{\bs{x}}) \cdot \prod_{j=1}^d \frac{A_{|I_j|}^{\lambda_j(\bs{y})}(z^q)}{(1-z^q)^{|I_j|+1}} \cdot \frac{A_s^{\beta(\bs{y})}(z^\ell)}{(1-z^\ell)^{s+1}} \\ = &\frac{\sum_{\bs{y} \in 
        \mc F_{\Pyr(\bs x,\Delta)}\setminus\mc F_\Delta
         \cap \ZZ^{d+1}} z^{y_{d+1}} \sum_{\substack{
        I_1\uplus\cdots\uplus I_{d+1}=[m]\\
        |I_{d+1}|=s}} C_{d,\bs{y}} \prod_{i \in I_{d+1}}\ell_i(\Tilde{\bs{x}}) \cdot \prod_{j=1}^d A_{|I_j|}^{\lambda_j(\bs{y})}(z^q) A_s^{\beta(\bs{y})}(z^\ell)}{(1-z^q)^{d+m-s}(1-z^\ell)^{s+1}}.
    \end{align*}
    As in Case 2, let $z^\ell N_{\Delta,\omega,+}^s(z)$ denote the numerator above, which has non-negative coefficients. Then, the overall term is
    \begin{align*}
        z^\ell \sum_{s=1}^m \frac{N_{\Delta,\omega,+}^s(z)}{(1-z^q)^{d+m-s}(1-z^\ell)^{s+1}}.
    \end{align*}
    The four cases above split the expression \eqref{eq:generalExpressionPyramid} as follows:
    \begin{align}
        \begin{split}
            \Ehr_{\Pyr(\bs{x},\Delta),\omega}(z)  &= \frac{h^\ast_{\Delta,\omega}(z)}{(1-z^q)^{d+m}(1-z^\ell)} + \frac{z^\ell N_{\Delta,\omega,+}^0(z)}{(1-z^q)^{d+m}(1-z^\ell)} \\&+ z^\ell \sum_{s=1}^m \frac{N_{\Delta,\omega,0}^s(z) + N_{\Delta,\omega,+}^s(z)}{(1-z^q)^{d+m-s}(1-z^\ell)^{s+1}}.
        \end{split}
    \end{align}
    In order to obtain an expression for $b_\omega(z)$, we first sum the pyramids corresponding to $\Delta\in T$. This yields
    \begin{align}\label{eq:ESNewExp}
        \begin{split}
            \Ehr_{P,\omega}(z) &= \sum_{\Delta \in T} \Ehr_{\Pyr(\bs{x},\Delta),\omega}(z) \\ &= \frac{\sum_{\Delta \in T} h^\ast_{\Delta,\omega}(z)}{(1-z^q)^{d+m}(1-z^\ell)} + \frac{z^\ell \sum_{\Delta \in T} N_{\Delta,\omega,+}^0(z)}{(1-z^q)^{d+m}(1-z^\ell)} \\ &+ z^\ell \sum_{s=1}^m \frac{\sum_{\Delta \in T} \left(N_{\Delta,\omega,0}^s(z) + N_{\Delta,\omega,+}^s(z)\right)}{(1-z^q)^{d+m-s}(1-z^\ell)^{s+1}}.
        \end{split}
    \end{align}
    The first summand is exactly the weighted Ehrhart series of $\partial P$ divided by $(1-z^\ell)$. From the existence of the symmetric decomposition in \eqref{eq:weighted symm decomposition} we know that
    \begin{align*}
        (1-z^\ell)\Ehr_{P,\omega}(z)-\Ehr_{\partial P,\omega}(z)
        &=\frac{z^\ell b_\omega(z)}{(1-z^q)^{d+m}}\\
        &=z^\ell\left(
        \frac{N_\omega^0(z)}{(1-z^q)^{d+m}}
        +\sum_{s=1}^m
        \frac{N_\omega^s(z)}
             {(1-z^q)^{d+m-s}(1-z^\ell)^s}
        \right)
    \end{align*}
    where we set $N_\omega^0(z)=\sum_{\Delta\in T}N_{\Delta,\omega,+}^0(z)$ and $N_\omega^s(z)= \sum_{\Delta\in T}\bigl(N_{\Delta,\omega,0}^s(z)+N_{\Delta,\omega,+}^s(z)\bigr)$. Canceling $z^\ell$ and multiplying both sides by $(1-z^q)^{d+m}$ yields
    \[
    b_\omega(z) = N^0_\omega(z) + \sum_{s=1}^m  N^s_\omega(z) \left( \frac{1-z^q}{1-z^\ell} \right)^s,
    \]
    from which~--~using that $\ell$ divides $q$~--~ one can immediately deduce the desired statement.
\end{proof}

\begin{remark}
    It is straightforward to check that for the constant weight function $\omega = 1$ everything collapses to the classical expression obtained by the authors in \cite{BajoBeck2023}. The third summand in \eqref{eq:ESNewExp} simply does not occur because $I_1 = \cdots = I_{d+1} = \emptyset$ is the unique partition of $[m]$. Furthermore, the numerator of the second summand recovers exactly the lattice points $\bs{y} \in \mc F_{\Pyr(\bs x,\Delta)}\setminus\mc F_\Delta$, due to the same arguments as in \cite{BajoBeck2023}. 
\end{remark}

Although we are not yet able to prove \Cref{th:non-negativityWeightedB(z)} for all $\ell$ and $q$ with the above approach, numerous calculations have not shown a single instance where $b_\omega(z)$ has negative coefficients. At this point, we are simply providing an example.
\begin{example}
    Let $P = [0,\frac{1}{2}] \subset \RR$ be a rational polytope. We have $q=2$ and $\ell = 3$. Choose $\omega(x_1,x_2) = x_1^2 (\frac{1}{2}x_2-x_1) \in R_P$, where $\ell_1 = x_1$ and $\ell_2 = \frac{1}{2}x_2-x_1$ are the facet-defining linear forms of $C(P)$. Since $\omega(0,x_2)=\omega(x_2/2,x_2)=0$ for even $x_2$, it follows that $\Ehr_{\partial P,\omega}(z) = 0$. Computing $h^\ast_{P,\omega}(z)$ with standard tools and using the weighted symmetric decomposition  gives
    \[
    b_\omega(z) = \frac{1}{2} + z + \frac{3}{2}z^2 + \frac{3}{2}z^3 + z^4 + \frac{1}{2}z^5.
    \]
\end{example}

As we will see in \Cref{sec:interior}, the algebraic interpretation for weighted $h^\ast$-polynomials introduced in the next section allows us to answer the following conjecture.
\begin{conjecture}\label{conj:JS}
    $b_\omega(z)$ has non-negative coefficients for any homogeneous $\omega \in R_P$. 
\end{conjecture}
\vspace{0.5em}

\section{Algebraic interpretations for weighted $h^\ast$-vectors via relative toric face modules}\label{sec:algebraic interpretation}

In classical Ehrhart theory, the lattice points $S=C(P) \cap \ZZ^{d+1}$ form an affine semigroup, whose semigroup algebra $\KK[S]$ is naturally graded by the height, i.e., the degree of the last coordinate. Its Hilbert function tracks lattice-point counts. Passing to a graded quotient connects the graded piece dimensions directly to the $h^\ast$-vector of $P$, showing why all entries $h^\ast_{P,j}$ are non-negative\footnote{Although this is well-known in the community, there is no clear reference in the literature that articulates this connection. However, a rather broad summary can be found in \cite[Section 3.1]{JuhnkeSchlie2025}.}. 

With regard to weighted Ehrhart theory, such an algebraic approach had not been known. The goal of this section is to provide this exact interpretation for the weighted Ehrhart series. In particular, we will obtain the weighted Ehrhart series as the  Hilbert series of a graded Cohen-Macaulay module over a toric face ring and the weighted $h^\ast$-vector as the Hilbert function of an Artinian reduction. This will not only enable us to show non-negativity of the corresponding coefficient vectors for  weight functions in $R_P$ and non-negativity of evaluations for weight functions in $S_P$ (and strengthenings), but also paves the way for investigating non-negativity of $a_\omega(z)$ and $b_\omega(z)$ from the symmetric decomposition later.

%%%--------------------------------Subsection -------------------------------------%%%
\subsection{Relative fans and relative toric face modules} \label{sect:relativeCones}
The aim of this subsection is to lay the foundations for the main results of this section. Throughout this section, we let $\mathbb{K}$ be an arbitrary field. Our main tool will be the notion of a relative fan and a relative toric face module. 

Let $\Sigma$ be a rational pointed fan in $\mathbb{R}^d$ and let $\KK[\Sigma]$ be the corresponding toric face module. 
% i.e., $\Sigma$ is a finite collection of rational pointed cones in $\mathbb{R}^d$ such that for $C' \subseteq C$ with $C\in \Sigma$ we have that $C'$ is a face of $C$ if any only if $C'\in \Sigma$, and if $C,C'\in \Sigma$, then $C\cap C'$ is a common face of both $C$ and $C'$. 
% The \emph{toric face ring} $\mathbb{K}[\Sigma]$ (see \cite{BrunRömer2005,IchimRoemer2007,Stanley1987}) of $\Sigma$ over $\KK$ is defined as follows. It is the $\ZZ^d$-graded $\KK$-algebra, that, as a $\KK$-vector space, has basis $\{x^{\mathbf{a}}~:~\mathbf{a}\in \bigcup_{C\in \Sigma}C\cap\ZZ^d\}$ and where multiplication is defined as
% \[
% x^{\mathbf{a}}\cdot x^{\mathbf{b}}=\begin{cases}
%     x^{\mathbf{a}+\mathbf{b}}, \quad & \text{if } \mathbf{a},\mathbf{b}\in C\text{ for some }C\in \Sigma\\
%     0, \quad &\text{otherwise} 
% \end{cases}
% \]
% In the case that the fan $\Sigma$ is the set of faces of the cone $C(P)$ over a rational polytope $P$, the toric face ring is just the usual Ehrhart ring (or toric ring) of $P$ and, in particular, it is finitely generated (as a $\KK$-algebra) in this situation.
In the following, we restrict to the case that $\KK[\Sigma]$ is finitely generated. Let $\mathrm{Gen}(\Sigma)\subseteq |\Sigma|\cap \ZZ^d$ such that $\{x^{\bs{a}}~:~\bs{a}\in \mathrm{Gen}(\Sigma)\}$ is a minimal set of generators of $\KK[\Sigma]$. 
We now explain how to get a representation of $\KK[\Sigma]$ as a quotient of a polynomial ring and a homogeneous ideal. Let $S_{\Sigma}\coloneqq \KK[u_{\bs{a}}~:~\bs{a}\in\mathrm{Gen}(\Sigma)]$ and consider the surjective $\KK$-algebra homomorphism 
\[
\phi_{\Sigma}:S_{\Sigma}\to \KK[\Sigma]: u_{\bs{a}}\mapsto x^{\bs{a}}.
\]
Its kernel $I_\Sigma\coloneqq \ker(\phi_\Sigma)$ is a homogeneous ideal and it was shown in \cite[Proposition 4.8]{EisenbudSturmfels1996} (see also \cite{BrunRömer2005}) that 
\begin{align}\label{eq:ideal representation}
    I_\Sigma=\sum_{C\in \Sigma \text{ maximal}}I_C S_\Sigma +J_{\Sigma},
\end{align}
where $J_\Sigma\subseteq S_\Sigma$ is the squarefree monomial ideal such that $u^{\bs{a}}\notin J_\Sigma$ if and only if there exists $C\in \Sigma$ such that $u^{\bs{a}}\in S_C$. 
Note that, for $C\in \Sigma$,  the corresponding kernel $I_C$ of $\phi_C$ does not have a component $J_C$. We call $I_\Sigma$ the \emph{toric ideal} of $\Sigma$. By construction, we have
\[
\KK[\Sigma]\cong S_\Sigma/I_\Sigma.
\]

In the upcoming sections, it will not be enough to look at fans but rather relative fans.
A pair of rational pointed fans $\Sigma$ and $\Gamma$ with $\Gamma\subseteq \Sigma$ will be called a \emph{relative fan}. We write $(\Sigma,\Gamma)$ for a relative fan. The \emph{cones} of $(\Sigma,\Gamma)$ are the cones in $\Sigma\setminus \Gamma$. A typical example of a relative fan is the cone over a rational polytope with some of its facets removed.

The first crucial ingredient we need is a generalization of the toric face ring of a fan to relative fans. This is done the same way as the Stanley-Reisner module of a relative simplicial complex generalizes the usual Stanley-Reisner ring \cite{AdiprasitoSanyal2016}. More precisely, for a relative fan $\Psi=(\Sigma,\Gamma)$ we define
\[
\KK[\Psi]=\ker(\KK[\Sigma] \twoheadrightarrow\KK[\Gamma])\cong I_\Gamma/I_\Sigma\subseteq \KK[\Sigma].
\]
Here, both ideals are considered over the same polynomial ring. 
We call $\KK[\Psi]$ the \emph{relative toric face module} of $\Psi$ and regard it as a module over $S_\Sigma$.

\begin{example}
    Consider the lattice points $\bs{a}_0 = (0,1),~\bs{a}_1=(1,1),~\bs{a}_2=(2,1),~\bs{a}_3=(3,1)$ and the cones $C_1 = \cone(\bs{a}_0,\bs{a}_2)$ and $C_2=\cone(\bs{a}_2,\bs{a}_3)$. Then,
    \[
    \Sigma = \{ \{0\},\RR_{\geq 0}\bs{a}_0,\RR_{\geq 0}\bs{a}_2,\RR_{\geq 0}\bs{a}_3,C_1,C_2\}
    \]
    is a rational pointed fan. The lattice-point semigroups of the maximal cones are
    \[
    C_1 \cap \ZZ^2 = \NN \bs{a}_0 + \NN \bs{a}_1 + \NN \bs{a}_2, \hspace{2em} C_2 \cap \ZZ^2 = \NN \bs{a}_2 + \NN \bs{a}_3.
    \]
    Consequently, $\operatorname{Gen}(\Sigma) = \{\bs{a}_0,\bs{a}_1,\bs{a}_2,\bs{a}_3\}$, which is minimal because all four points have height one. Set $S_\Sigma = \KK[u_0,u_1,u_2,u_3]$, where $ u_i\coloneqq u_{\boldsymbol{a}_i}$, and consider
    \[
    \phi_\Sigma : S_\Sigma \longrightarrow \KK[\Sigma], \hspace{1em} u_i \longmapsto x^{\bs{a}_i}.
    \]
    For $C_1$, the polynomial ring and its toric ideal are $S_{C_1} = \KK[u_0,u_1,u_2]$ and $I_{C_1} = \langle u_0 u_2 - u_1^2\rangle$, which comes from $\bs{a}_0+\bs{a}_2 = 2\bs{a}_1$. For $C_2$, we have $S_{C_2} = \KK[u_2,u_3]$ and $I_{C_2} = 0$, because $\bs{a}_2,\bs{a}_3$ form a lattice basis.

    The monomial ideal is $J_\Sigma = \langle u_0 u_3,u_1u_3\rangle$. Then, the ideal representation of \eqref{eq:ideal representation} becomes
    \[
    I_\Sigma = I_{C_1}S_\Sigma + I_{C_2}S_\Sigma + J_\Sigma = \langle u_0u_2 - u_1^2, u_0u_3,u_1u_3\rangle,
    \]
    and hence
    \[
    \KK[\Sigma] \cong \frac{\KK[u_0,u_1,u_2,u_3]}{\langle u_0u_2 - u_1^2, u_0u_3,u_1u_3\rangle}.
    \]
    To illustrate the relative objects as well, take the boundary subfan $\Gamma = \{\RR_{\geq 0}\bs{a}_0, \RR_{\geq 0}\bs{a}_3, \{0\}\}$ and set $\Psi = (\Sigma,\Gamma)$. Then, $|\Sigma| \setminus |\Gamma| = \{(x_1,x_2)~:~x_2>0, 0<x_1<3x_2\}$. The boundary ring is
    \[
    \KK[\Gamma] \cong \frac{\KK[u_0,u_3]}{\langle u_0u_3\rangle}.
    \]
    Let $\overline{u_i} := u_i + I_\Sigma \in S_\Sigma/I_\Sigma$ denote the residue class of $u_i$ modulo $I_\Sigma$. The natural map $\KK[\Sigma] \rightarrow \KK[\Gamma]$ sends $u_1,u_2$ to zero and preserves $u_0,u_3$. Therefore,
    \[
    \KK[\Psi] = \ker(\KK[\Sigma] \twoheadrightarrow \KK[\Gamma]) = \langle\overline{u_1},\overline{u_2}\rangle \subseteq \KK[\Sigma].
    \]
    For completeness, counting lattice points at each height gives
    \[
    \Hilb(\KK[\Sigma];z) = \frac{1+2z}{(1-z)^2}, \hspace{2em} \Hilb(\KK[\Psi];z) = \frac{2z+z^2}{(1-z)^2}.
    \]
\end{example}\

%%%--------------------------------Subsection -------------------------------------%%%
\subsection{Lifted cones and non-negativity results for weight functions in $R_P$}\label{subse: lifted cones} Throughout this subsection we consider a $d$-dimensional rational polytope $P\subseteq \RR^d$ together with a homogeneous degree $m$-weight $\omega=\ell_1\cdots \ell_m\in R_P$, where we allow a linear form $\ell_i$ more than once. We want to emphasize that we do not require $\ell_1,\ldots,\ell_m$ to be generators of $C(P)^\vee$, but any linear forms in $C(P)^\vee$ taking integral values on $C(P)\cap \ZZ^{d+1}$. This greater generality will slightly simplify the arguments in \Cref{subsect:weight in S_P}. We let
\[
C_\omega(P)\coloneqq \{(\bs{u},\bs{\lambda})~:~\bs{u}\in C(P),\;0\leq \lambda_i\leq \ell_i(\bs{u})\;\text{for } 1\leq i\leq m\}\subseteq C(P)\times \RR^m\subseteq \RR^{d+1+m}
\]
and call this the \emph{$\omega$-lifted cone} of $P$. We will also need the following subfan
\[
C_0(P)\coloneqq \bigcup_{i=1}^m\left(C_\omega(P)\cap \{\lambda_i=0\}\right).
\]

\begin{figure}[b]
    \centering
    \tdplotsetmaincoords{80}{125}
    \begin{tikzpicture}[scale=3.2, tdplot_main_coords, axis/.style={->,black}, 
                        vector/.style={-stealth,tcNavy,very thick}, 
                        vector guide/.style={dashed,tcNavy,thick}]
        \begin{scope}
            \coordinate (0) at (0,0,0);
            % draw axes
            \draw[axis] (0,0,0)--(1.5,0,0) node[anchor=north east]{$x_1$};
            \draw[axis] (0,0,0)--(0,1.2,0) node[anchor=north west]{$\lambda_1$};
            \draw[axis] (0,0,0)--(0,0,2) node[anchor=south]{$x_2$};
            % lifted cone
            \node[scale=0.9,tcNavy] at (0.85,0,1.7) {$C_0(P) \cong C(P)$};
            % draw cone(P)
            \draw[vector] (0)--(1.5,0,1.5);
            \draw[vector] (0)--(0,0,1.5);
            \fill[tcNavy, opacity=0.12] (0)--(1.5,0,1.5)--(0,0,1.5)--cycle;
            \node[pt,color=tcNavy] at (1,0,1) {};
            \node[pt,color=tcNavy] at (0,0,1) {};
            \draw[color=tcNavy,thick,opacity=0.7] (1,0,1)--(0,0,1);
            \node[above,scale=0.8,tcNavy] at (0.5,0,1) {$P$};
            % draw lift by lambda
            \draw[vector, color=tcCyan] (0)--(1.5,1.5,1.5);
            \fill[tcCyan, opacity=0.1] (0)--(1.5,0,1.5)--(1.5,1.5,1.5)--cycle;
            \fill[tcCyan, opacity=0.1] (0)--(0,0,1.5)--(1.5,1.5,1.5)--cycle;
            \node[pt,tcCyan] at (1,1,1) {};
            \node[right,scale=0.8,tcCyan] at (1,1.1,1) {$(1,1,1)$};
            % draw fibres 
            \draw[tcCyan, dashed] (1,0,1)--(1,1,1);
            \draw[tcCyan, dashed] (0.75,0,1)--(0.75,0.75,1);
            \draw[tcCyan, dashed] (0.5,0,1)--(0.5,0.5,1);
            \draw[tcCyan, dashed] (0.25,0,1)--(0.25,0.25,1);
        \end{scope}
        \begin{scope}[shift={(-4.2,0.2,-0.57)}]
            \coordinate (0) at (0,0,0);
            % draw axes
            \draw[axis] (0,0,0)--(1.5,0,0) node[anchor=north east]{$x_1$};
            \draw[axis] (0,0,0)--(0,1.2,0) node[anchor=north west]{$\lambda_1$};
            \draw[axis] (0,0,0)--(0,0,2) node[anchor=south]{$x_2$};
            % lifted cone
            \node[scale=0.9,tcNavy] at (0.85,0,1.7) {$C_0(P) \cong C(P)$}; 
            % draw cone(P)
            \draw[vector] (0)--(1.5,0,1.5);
            \draw[vector] (0)--(0,0,1.5);
            \fill[tcNavy, opacity=0.1] (0)--(1.5,0,1.5)--(0,0,1.5)--cycle;
            \node[pt,color=tcNavy] at (1,0,1) {};
            \node[pt,color=tcNavy] at (0,0,1) {};
            \draw[color=tcNavy,thick,opacity=0.7] (1,0,1)--(0,0,1);
            \node[above,scale=0.8,tcNavy] at (0.5,0,1) {$P$};
            % draw lift by lambda
            \draw[vector, color=tcCyan] (0)--(0,1.5,1.5);
            \fill[tcCyan, opacity=0.1] (0)--(1.5,0,1.5)--(0,1.5,1.5)--cycle;
            \fill[tcCyan, opacity=0.1] (0)--(0,0,1.5)--(0,1.5,1.5)--cycle;
            \node[pt,color=tcCyan] at (0,1,1) {};
            \node[right,scale=0.8,tcCyan] at (0,1.1,1) {$(0,1,1)$};
            % draw fibres 
            \draw[color=tcCyan, dashed] (0,0,1)--(0,1,1);
            \draw[color=tcCyan, dashed] (0.75,0,1)--(0.75,0.25,1);
            \draw[color=tcCyan, dashed] (0.5,0,1)--(0.5,0.5,1);
            \draw[color=tcCyan, dashed] (0.25,0,1)--(0.25,0.75,1);
        \end{scope}
    \end{tikzpicture}
    \caption{$C_\omega(P)$ of $P=[0,1]$ for $\omega=x_1$ (left) and $\omega=x_2-x_1$ (right).}
    \label{fig:liftedCone}
\end{figure}
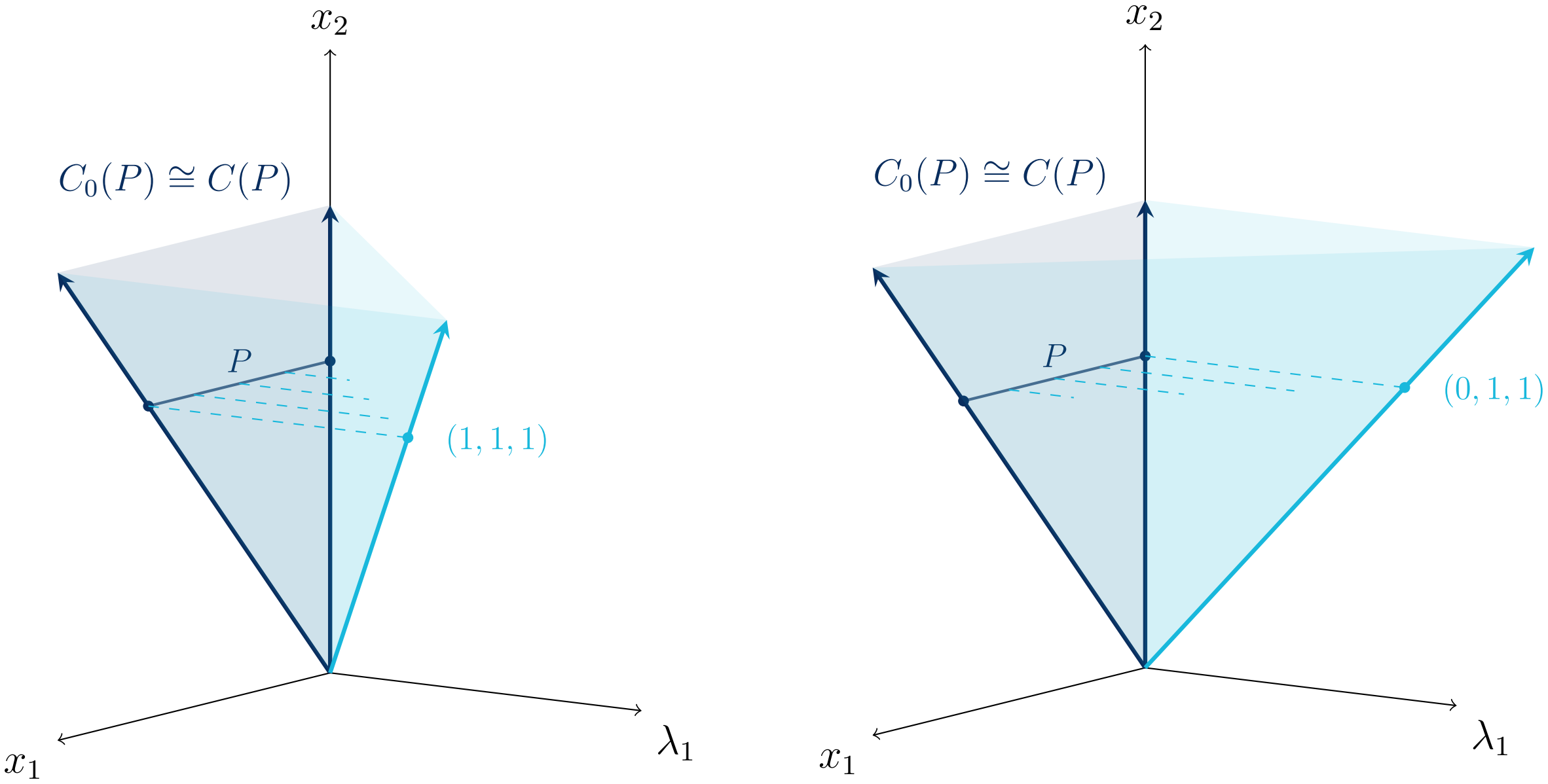

In the following, we consider $C_\omega(P)$ and $C_0(P)$ as  pointed rational polyhedral fans (see \Cref{fig:liftedCone}). The next statement will be crucial for \Cref{thm:M}. 
\begin{proposition}\label{prop:shellable fan}
    $C_0(P)$ is a pure shellable subfan of $C_\omega(P)$ of co-dimension $1$. In particular, its toric face ring $\KK[C_0(P)]$ is Cohen-Macaulay over $\KK$ of dimension $\dim\KK[C_\omega(P)]-1$. Moreover, $(C_\omega(P),C_0(P))$ is a relative fan.
\end{proposition}
\begin{proof}
For $1\leq j\leq m$ let $F_j\coloneqq C_\omega(P)\cap \{\lambda_j=0\}$.
   Since $\ell_j\neq 0$ for any $1\leq j\leq m$ and since the $\ell_j$ only involve the coordinates corresponding to $P$, we have $\dim F_j=\dim C_\omega(P)-1$ and $\dim (F_\ell\cap F_j)=\dim C_\omega(P)-2=\dim F_j-1$ for $\ell\neq j$. 
   Hence, $C_0(P)$ is a union of facets of $C_\omega(P)$ and thus a pure co-dimension $1$ subfan of $C_\omega(P)$. 
   It remains to show that $C_0(P)$ is shellable. We claim that the ordering $F_1,\ldots,F_m$ is a shelling of $C_0(P)$. First, note that $\Fan(\partial F_1)$ is  shellable. It remains to show  that for all $2\leq j\leq m$ there exists a shelling of $\Fan(\partial F_j)$ with an initial segment that is a shelling of 
   \[
   \left(\bigcup_{\ell=1}^{j-1}\Fan(F_\ell)\right)\cap \Fan(F_j)=\bigcup_{\ell=1}^{j-1}(\Fan(F_\ell)\cap\Fan( F_j)).
   \]
   To do so, we will use a line shelling argument. Fix $2\leq j\leq m$. Choose $\bs p\in P^\circ$ and $\bs z=(\bs p,1,z_1,\ldots,z_m)$ such that $z_j=0$, $z_i<0$ for $i<j$, and $0<z_i<\ell_i(\bs p,1)$ for $i>j$. $\bs z$ lies in the affine hull of $F_j\cap\{u_{d+1}=1\}$ and its visible facets are precisely $F_j\cap F_i\cap\{u_{d+1}=1\}$ with $i<j$. By the Bruggesser--Mani line-shelling theorem, these form an initial segment of a shelling of its boundary. Coning this shelling gives the required shelling of $\operatorname{Fan}(\partial F_j)$. The statement about the Cohen-Macaulay property of the toric face ring $\KK[C_0(P)]$ follows from \cite[Theorem 3.2]{IchimRoemer2007}.
\end{proof}

\Cref{prop:shellable fan} allows us to consider the relative toric face module of $(C_\omega(P),C_0(P))$. To simplify notation, we set
\begin{equation}\label{eq: toric face ring}
    \KK_\omega[P]\coloneqq \KK[C_\omega(P),C_0(P)]=\bigoplus_{\substack{(\bs{u},\bs{\lambda})\in (C(P) \cap \ZZ^{d+1})\times \ZZ^m\\ 0<\lambda_i\leq \ell_i(\bs{u}) \text{ for }1\leq i\leq m}}\KK x^{(\bs{u},\bs{\lambda})}.
\end{equation}
We consider $\KK_\omega[P]$ as a graded $\KK[C_\omega(P)]$-module, where the grading is given by the usual $x_{d+1}$-degree of a monomial, i.e., $\deg(x^{(\bs{u},\bs{\lambda})})=u_{d+1}$. 

We want to note that $\KK[C_\omega(P)]$ agrees with the so-called \emph{$r$-weighted Ehrhart ring} of \cite[Definition~1.6 and Theorem~4.6]{DeLoeraValenciaVillarrealWang2026}. As already used in the latter article, its fibers have cardinality $\prod_{i=1}^m(\ell_i(\bs u)+1)$. 
Passing to the relative module $\KK_\omega[P]$ removes the lower fiber faces and therefore realizes the homogeneous product $\omega=\ell_1\cdots\ell_m$ and as we will see next, this module has further desirable properties. 

We can now state our first main result, which in particular recovers  Theorem 2.6 (1) in \cite{BajoDavis+2024}:

\begin{theorem}\label{thm:M}
    Let $P\subseteq \RR^d$ be a $d$-dimensional rational polytope and let $\omega=\ell_1\cdots \ell_m\in R_P$ be  a homogeneous degree $m$-weight such that $\ell_i$ takes non-negative integral values on the lattice points of $C(P)$ for $1\leq i\leq m$.  Then:
    \begin{itemize}
        \item[(1)] $\KK_\omega[P]$ is a maximal Cohen-Macaulay $\KK[C_\omega(P)]$-module.
        \item[(2)] $\mathrm{Hilb}(\KK_\omega[P];z)=\mathrm{Ehr}_{P,\omega}(z)$.
        \item[(3)] $h^\ast_{P,\omega}$ is the Hilbert function of a graded $\KK[C_\omega(P)]$-module, where $\KK$ is an infinite field.  
    \end{itemize}
    In particular, the weighted $h^\ast$-vector $h^\ast_{P,\omega}$ is non-negative. Moreover,  $h^\ast_{P,\omega}$ is non-negative for any homogeneous weight function $\omega\in R_P$.
\end{theorem}

\begin{proof}
    We first show (1). 
    Since $C_\omega(P)$ is a rational polyhedral cone,  $C_\omega(P)\cap\ZZ^{d+m+1}$ is saturated, see e.g., \cite[Chapter 1.3]{CoxLittleOShea2025}. Hochster's Theorem  \cite[Proposition 1, Theorem 1]{Hochster1972} implies that $\KK[C_\omega(P)]$ is a Cohen-Macaulay ring over $\KK$. In particular, $\depth \KK[C_\omega(P)]=\dim \KK[C_\omega(P)]=\dim C_\omega(P)=d+m+1$. Since, by \Cref{prop:shellable fan}, $\KK[C_0(P)]$ is Cohen-Macaulay of dimension $\dim \KK[C_\omega(P)]-1$, it follows that $\depth \KK[C_0(P)]=d+m$. We now consider the following exact sequence of $\KK[C_\omega(P)]$-modules:
    \begin{equation}\label{eq:exact sequence}
        0\rightarrow \KK_\omega[P]\rightarrow \KK[C_\omega(P)]\rightarrow \KK[C_0(P)]\rightarrow 0.
    \end{equation}
    Applying the Depth \Cref{depth lemma} yields
    \[
    \depth \KK_\omega[P]= \depth \KK[C_\omega(P)]=d+m+1.
    \]
    Since $\KK_\omega[P]$ is a finitely generated $\KK[C_\omega(P)]$-module, it follows that 
    \[
    d+m+1=\depth \KK_\omega[P]\leq \dim \KK_\omega[P]\leq \dim \KK[C_\omega(P)]=d+m+1.
    \]
    Hence, $\dim \KK_\omega[P]=d+m+1=\depth \KK_\omega[P]$, which implies that $\KK_\omega[P]$ is a maximal Cohen-Macaulay $\KK[C_\omega(P)]$-module. 
    
    We now show (2). It directly follows from the direct sum decomposition of $\KK_\omega[P]$ in \eqref{eq: toric face ring} that there are $\ell_1(\bs{u})\cdots \ell_m(\bs{u})=\omega(\bs{u})$ many summands involving a fixed $\bs{u}\in C(P)$. This implies
    \[
    \Hilb(\KK_\omega[P];z)=\sum_{\bs{u}\in C(P)} \omega(\bs{u})z^{u_{d+1}}=\Ehr_{P,\omega}(z).
    \]
    
    It remains to show non-negativity of the weighted $h^\ast$-vector. In the following, assume that $P$ is rational with denominator $q$. \Cref{lem:hsop} implies that there exists a homogeneous system of parameters $\Theta=(\theta_1,\ldots,\theta_{d+m+1})$ for $\KK[C_\omega(P)]$. Since $\dim \KK_\omega[P]=d+m+1$, and since $\KK_\omega[P]$ is a finitely generated $\KK[C_\omega(P)]$-module, it follows that $\Theta$ is a homogeneous system of parameters of degree $q$ for $\KK_\omega[P]$ as well. Since we have already seen that $\KK_\omega[P]$ is Cohen-Macaulay, it follows that $\Theta$ is  a regular sequence for $\KK_\omega[P]$. This fact combined with (2), in particular, implies that 
    \begin{equation}\label{eq:Hilbert}
        \Hilb(\KK_\omega[P]/\Theta\KK_\omega[P];z)=(1-z^q)^{d+m+1}\Ehr_{P,\omega}(z)=h^\ast_{P,\omega}(z),
    \end{equation}
    which shows (3). 
    Consequently, $h^\ast_{P,\omega,j}=\dim_\KK \left(\KK_\omega[P]/\Theta\KK_\omega[P]\right)_j\geq 0$. 
    
    Finally, consider an arbitrary homogeneous degree $m$-weight function $\omega\in R_P$. Since $R_P$ is generated by monomials in the facet-defining linear forms $\ell_1,\ldots,\ell_s$ (which after scaling we can assume to be integral), there exist $c_i\geq 0$ such that  $\omega=\sum_{i=1}^s c_i \ell_{i_1}\cdots \ell_{i_{m}}\in R_P$. Since $h^\ast_{P,\omega}$ is linear in $\omega$, non-negativity of $h^\ast_{P,\omega}$ follows.
\end{proof}

\begin{remark}
    Let $\omega=\sum_{i=1}^s c_i \ell_{i_1}\cdots \ell_{i_{m}}\in R_P$ be a homogeneous degree $m$-weight with $c_i\in \NN$. Set $\omega_i\coloneqq\ell_{i_1}\cdots \ell_{i_m}$ for $1\leq i\leq s$. The proof of \Cref{thm:M} shows that in this case
    \[
    \Ehr_{P,\omega}(z)=\Hilb\left(\bigoplus_{i=1}^{s}\KK_{\omega_i}[P]^{\otimes c_i};z\right),
    \]
    where $\KK_{\omega_i}[P]^{\otimes c_i}$ means that we have $c_i$ direct summands isomorphic to $\KK_{\omega_i}[P]$. Note that it follows from \Cref{thm:M} (1) and (2) that each summand $\KK_{\omega_i}[P]$ is a maximal Cohen-Macaulay $\KK[C_{\omega_i}(P)]$-module. 
\end{remark}

\Cref{thm:M} also enables us to deduce some further consequences for the weighted $h^\ast$-vector.

\begin{corollary}\label{cor:consequences}
    Let $P\subseteq \RR^d$ be a $d$-dimensional rational polytope of denominator $q$ and let $\omega=\ell_1\cdots \ell_m\in R_P$ be  a homogeneous degree $m$-weight such that $\ell_i$ takes non-negative integral values on the lattice points of $C(P)$ for $1\leq i\leq m$. Furthermore, let 
    \[
    s=\min (t~:~(C_\omega(P)\setminus C_0(P))\cap \{x_{d+1}=t\}\cap \ZZ^{d+m+1}\neq \emptyset).
    \]
    Then:
    \begin{itemize}
        \item[(1)] $h^\ast_{P,\omega,i}=0$ for $0\leq i<s$ and $h^\ast_{P,\omega,s}\neq 0$.
        \item[(2)] $h^\ast_{P,\omega,i}=0$ for $i\geq q(d+m+1)$.
    \end{itemize}
\end{corollary}

\begin{proof}
    Note that by definition, $s$ is the minimal degree of a homogeneous generator of $\KK_\omega[P]$. 
    \eqref{eq:Hilbert} together with \Cref{thm:M} (2) implies that 
    \[
    h^\ast_{P,\omega,i}=\sum_{j=0}^{m+d+1}(-1)^j\binom{m+d+1}{j}\dim_\KK \left(\KK_{\omega}[P]\right)_{i-jq}.
    \]
    The claim in (1) now follows from the above interpretation of $s$.

    For (2), using \eqref{eq:exact sequence}, we obtain that $\Ehr_{P,\omega}(z)$
    is the difference of the lattice-point generating series of $C_\omega(P)$ and $C_0(P)$.
    As the former is a cone of dimension $d+m+1$ over a rational polytope of denominator $q$, the numerator of its generating series has degree $<q(d+m+1)$.
    
    Similarly, $C_0(P)$ has dimension $d+m$ and it is the union of the lower facets $C_\omega(P)\cap\{\lambda_i=0\}$ of $C_\omega(P)$.
    An intersection of $r$ distinct lower facets is a cone of dimension $d+m+1-r$ over a rational polytope of
    denominator $q$. Using inclusion-exclusion, its generating series can therefore be written with denominator $(1-z^q)^{d+m}$.  Indeed, after passing to this common denominator, each term has numerator degree strictly less than $q(d+m+1-r)+q(r-1)=q(d+m)$ and hence so has the numerator for $C_0(P)$.
    Finally, passing to the denominator $(1-z^q)^{d+m+1}$ multiplies the latter numerator by
    $1-z^q$, implying that (after multiplication) its degree is strictly smaller than $q(d+m+1)$. 
    This proves the claimed vanishing.
\end{proof}
We note that (2) was also shown in \cite[Proposition 2.4]{BajoDavis+2024}. 
Moreover, the integer $s$ in the statement of the previous corollary can also be expressed as 
\begin{equation*}
    s=\min(t~:~\exists \bs{p}\in tP\cap \ZZ^{d} \text{ such that } \ell_i(\bs{p},t)\geq 1 \text{ for all } 1\leq i\leq m).
\end{equation*}

\subsection{Chimney polytopes}\label{subs:chimney} Although the weighted $h^\ast$-vector for weight functions in $R_P$ of degree at least $1$ will never be the classical $h^\ast$-vector of a rational polytope, the previous constructions allow us to recognize it as the $h^\ast$-vector of a particular nice rational half-open polytope. In order to describe the polytope in question explicitly, we need to recall the definition of a chimney polytope. 

Given a rational polytope $P\subseteq \RR^d$ and two affine linear functionals $b$ and $t$ from $\RR^d$ to $\RR$ with integer coefficients such that $b \leq t$ on $P$, the polytope
\[
\mathrm{Chim}(P; b, t) \coloneqq \{(\bs{x},\lambda)\in\RR^{d}\times \RR~:~ \bs{x} \in P,~b(\bs{x})\leq \lambda \leq t(\bs{x})\} \subseteq\RR^{d+1}
\]
is called the \emph{chimney polytope} of $P$ with respect to $b$ and $t$. 
Given families of affine integral linear functionals $\bs{b}=(b_1,\ldots,b_r)$ and $\bs{t}=(t_1,\ldots, t_r)$ with $b_i\leq t_i$ on $P$ for all $1\leq i \leq r$, we may iterate this construction. We set $P_0=P$ and define
\begin{align*}
    P_i&=\operatorname{Chim}(P_{i-1};b_i,t_i)\\&=\{(\bs{x},\lambda_1,\dots,\lambda_i)~:~(\bs{x},\lambda_1,\dots,\lambda_{i-1}) \in P_{i-1},~ b_i(\bs{x})\leq \lambda_i \leq t_i(\bs{x})\} \subseteq\RR^{d+i},
\end{align*}
where we extend $b_i$ and $t_i$ to $\RR^{d+i-1}$ via the canonical projection onto the first $d$ coordinates. We set \(\operatorname{Chim}^{(r)}(P;\bs{b},\bs{t})\coloneqq P_r\) and call this the \emph{$r$\textsuperscript{th} iterated chimney polytope} of $P$ with respect to $\bs{b}$ and $\bs{t}$. 
It is immediate from the construction that (under a genericity assumption avoiding degeneracies) the hyperplanes $\{\bs t_i(\bs x)=\lambda_i\}$ and $\{\lambda_i=\bs b_i(\bs x)\}$ define facets of the iterated chimney polytopes. We will refer to them as the \emph{upper} and \emph{lower} facets, respectively.
We note that this construction also makes sense if $P$ is not a polytope but any set in $\RR^d$. In particular, we can apply it to the boundary of a polytope. This will be of significance in \Cref{subsubsec: triang}. Our next result is visualized in \Cref{fig:chimneyPoly} below. 

\begin{proposition}\label{prop:chimney}
    Let $P\subseteq \RR^d$ be a $d$-dimensional rational polytope and let $\omega=\ell_1\cdots \ell_m\in R_P$ be  a homogeneous degree $m$-weight such that $\ell_i$ takes integral non-negative values on the lattice points of $C(P)$ for $1\leq i\leq m$. The polytope $P_\omega\coloneqq C_\omega(P)\cap \{x_{d+1}=1\}$ is the $m$\textsuperscript{th} iterated chimney polytope of $P\times \{1\}$ with respect to $\boldsymbol{0}=(0,\ldots,0)$ and $\boldsymbol{\ell}=(\ell_1,\ldots,\ell_m)$, i.e.,
    \[
    P_\omega=\operatorname{Chim}^{(m)}(P\times \{1\};\boldsymbol{0},\boldsymbol{\ell}).%\setminus\left(\bigcup_{i=1}^r\{\ell_i=0\}\right).
    \]
    Moreover, setting $\Tilde{\ell}_i(\bs{x}) := \ell_i(\bs{x},1)$ for $1\leq i \leq m$, $h^\ast_{P,\omega}$ is equal to the $h^\ast$-vector of the half-open chimney polytope $\operatorname{Chim}^{(m)}(P;\bs{0},\bs{\Tilde{\ell}})\setminus \left(\bigcup_{i=1}^m\{\lambda_i=0\}\right)$.
\end{proposition}
 We note that the definition of the chimney polytope depends on the chosen factorization of the weight. However, we only use it, when the factorization is clear.
\begin{proof}
    By definition, we have
    \[
    P_\omega=\{(\bs{x},1,\bs{\lambda})~:~\bs{x}\in P,~0\leq \lambda_i\leq \ell_i(\bs{x},1) \text{ for } 1\leq i\leq m \},
    \]
    which equals $\operatorname{Chim}^{(m)}(P\times \{1\};\bs{0},\bs{\ell})$ as claimed. 
    Since $\operatorname{Chim}^{(m)}(P\times \{1\};\bs{0},\bs{\ell})$ and $\operatorname{Chim}^{(m)}(P;\bs{0},\bs{\Tilde{\ell}})$ are unimodularly equivalent and  
    \[
    C\left(P_\omega\right)\setminus\left(\bigcup_{i=1}^m\{\lambda_i=0\}\right)=C_\omega(P)\setminus C_0(P),
    \]
    the second statement follows.
\end{proof}

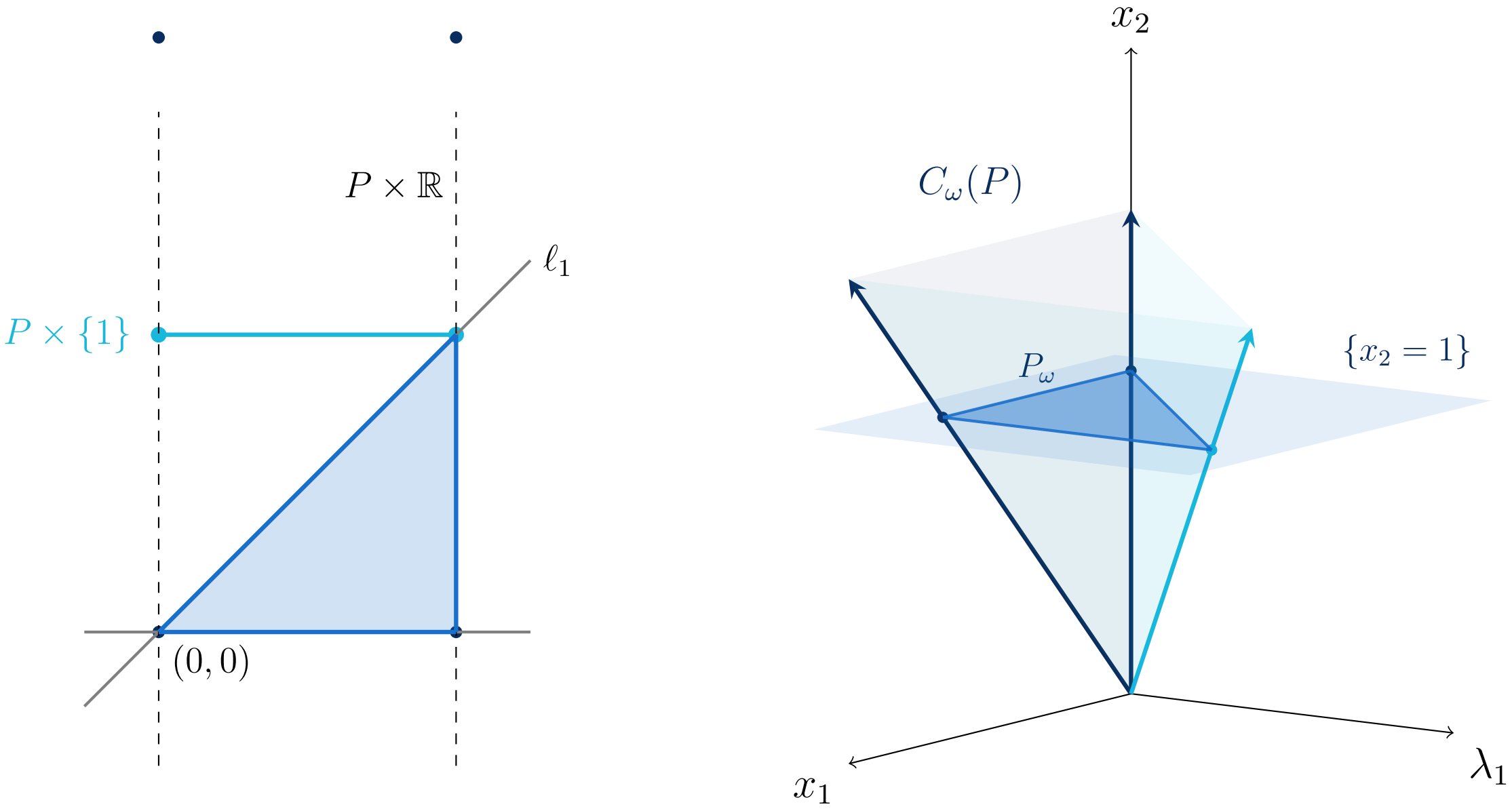
\begin{figure}[h]
    \centering
    \raisebox{0.5cm}{%
    \begin{subfigure}{0.45\textwidth}
        \centering
        \begin{tikzpicture}[scale=2.9,axis/.style={->,gray}]
            % draw lattice points
            \foreach \x in {0,1}
                \foreach \y in {0,1,2}
                    {\node[pt,color=tcNavy,scale=1.1] at (\x,\y) {};}
            % draw polytope P=[0,1]at height 1
            \node[pt,color=tcCyan,scale=1.4] at (0,1){};
            \node[pt,color=tcCyan,scale=1.4] at (1,1){};
            \draw[very thick,tcCyan] (0,1)--(1,1);
            \node[left, scale=0.85,color=tcCyan] at (-.05,1) {$P \times \{1\}$};
            % draw affine linear functionals b and t
            \draw[color=gray,thick] (-0.25,-.25)--(1.25,1.25);
            \draw[color=gray,thick] (-0.25,0)--(1.25,0);
            \node[right,scale=0.85,color=black] at (1.25,1.25) {$\ell_1$};
            \node[below right,scale=0.85,color=black] at (0,0) {$(0,0)$};
            % draw chimney over P
            \draw[dashed,color=black] (0,-.45)--(0,1.75);
            \draw[dashed,color=black] (1,-.45)--(1,1.75);
            \node[left,scale=0.85,color=black] at (1,1.5) {$P \times \RR$};
            % chimney polytope
            \fill[tcBlue,opacity=0.2] (0,0)--(1,1)--(1,0)--cycle;
            % \node[blue,right,scale=0.85] at (0,1.5) {$\operatorname{Chim}(P;b_1,t_1)$};
            \draw[color=tcBlue,very thick] (0,0)--(1,1);
            \draw[color=tcBlue,very thick] (0,0)--(1,0);
            \draw[color=tcBlue,very thick] (1,0)--(1,1);
        \end{tikzpicture}
        
        % \subcaption{$P_1=\operatorname{Chim}(P;b_1,t_1)$}
    \end{subfigure}}
    \hfill%
    \begin{subfigure}{0.53\textwidth}
        \centering
        \tdplotsetmaincoords{80}{125}
        \begin{tikzpicture}[scale=3.2, tdplot_main_coords, axis/.style={->,black}, 
                            vector/.style={-stealth,tcNavy,very thick}, 
                            vector guide/.style={dashed,tcNavy,thick}]
            \coordinate (0) at (0,0,0);
            % draw axes
            \draw[axis] (0,0,0)--(1.5,0,0) node[anchor=north east]{$x_1$};
            \draw[axis] (0,0,0)--(0,1.2,0) node[anchor=north west]{$\lambda_1$};
            \draw[axis] (0,0,0)--(0,0,2) node[anchor=south]{$x_2$};
            % lifted cone
            \node[scale=0.9,tcNavy] at (0.85,0,1.7) {$C_\omega(P)$};
            % draw cone(P)
            \draw[vector] (0)--(1.5,0,1.5);
            \draw[vector] (0)--(0,0,1.5);
            \fill[tcNavy, opacity=0.06] (0)--(1.5,0,1.5)--(0,0,1.5)--cycle;
            \node[pt,color=tcNavy] at (1,0,1) {};
            \node[pt,color=tcNavy] at (0,0,1) {};
            % \draw[color=tcNavy,thick,opacity=0.7] (1,0,1)--(0,0,1);
            \node[above,scale=0.8,tcNavy] at (0.5,0,1) {$P_\omega$};
            % draw lift by lambda
            \draw[vector, color=tcCyan] (0)--(1.5,1.5,1.5);
            \fill[tcCyan, opacity=0.06] (0)--(1.5,0,1.5)--(1.5,1.5,1.5)--cycle;
            \fill[tcCyan, opacity=0.06] (0)--(0,0,1.5)--(1.5,1.5,1.5)--cycle;
            \node[pt,tcCyan] at (1,1,1) {};
            % \node[right,scale=0.8,tcCyan] at (1,1.1,1) {$(1,1,1)$};
            % draw fibres 
            % \draw[tcCyan, dashed] (1,0,1)--(1,1,1);
            % \draw[tcCyan, dashed] (0.75,0,1)--(0.75,0.75,1);
            % \draw[tcCyan, dashed] (0.5,0,1)--(0.5,0.5,1);
            % \draw[tcCyan, dashed] (0.25,0,1)--(0.25,0.25,1);
            % draw hyperplane at height 1 and P_\omega
            \fill[tcBlue, opacity=0.12] (-0.2,-0.2,1)--(1.4,-0.2,1)--(1.4,1.2,1)--(-0.2,1.2,1)--cycle;
            \draw[tcBlue, thick,opacity=0.9] (1,0,1)--(0,0,1);
            \draw[tcBlue, thick,opacity=0.9] (1,0,1)--(1,1,1);
            \draw[tcBlue, thick,opacity=0.9] (1,1,1)--(0,0,1);
            \fill[tcBlue, opacity=0.4] (1,0,1)--(1,1,1)--(0,0,1)--cycle;
            \node[above right,scale=0.8,tcNavy] at (-0.2,0.6,1) {$\{x_2=1\}$};
        \end{tikzpicture}
        
        % \subcaption{$P_2=\operatorname{Chim}(P_1;b_2,t_2)$}
    \end{subfigure}
    \caption{Chimney polytope $\operatorname{Chim}^{(1)}(P\times\{1\};0,x_1)$ (left) equals $P_\omega$ (right) for $P=[0,1]$ and $\omega = \ell_1 = x_1$ as stated by \Cref{prop:chimney}.}
    \label{fig:chimneyPoly}
\end{figure}

\begin{remark}
    We want to remark that for linear weights, i.e., weights of degree $1$, the interpretation of the weighted $h^\ast$-vector as the $h^\ast$-vector of a half-open chimney polytope in \Cref{prop:chimney} was already shown in 
    \cite[Corollary~5.4(a)]{DeLoeraValenciaVillarrealWang2026}. 
    This construction is also related to \cite[Theorem~1.1]{DeLoeraEscobarKaplanWang2023}, which constructs closed lifts from parametric families of polytopes. Their general construction need not commute with
    dilations, but they establish this compatibility when the constant parameter term vanishes. 
    In our setting, the homogeneous inequalities $0<\lambda_i\leq\ell_i(\bs u)$ are preserved under positive dilation which enables us to realize the entire
    weighted Ehrhart series with just one chimney polytope.
\end{remark}

\begin{remark}
    \Cref{prop:chimney} can be used to provide yet another proof of Theorem 2.6 (1) in \cite{BajoDavis+2024} for lattice polytopes. Indeed, let $\bs{p}=(\bs{0},1-\varepsilon_1,\ldots,1-\varepsilon_m)$ for small $\varepsilon_i>0$. It is not hard to see that the facets of the iterated chimney polytope $P_\omega$ visible from $\bs{p}$ are exactly the lower facets $P_\omega \cap \{\lambda_i=0\}$ for $1\leq i\leq m$. One can then use a combination of results in \cite{JochemkoSanyal2018}, in particular, Corollary 3.4, the proof of Theorem 3.6 and Corollary 3.7, to conclude non-negativity. The main ingredients are half-open decompositions \cite{KoeppeVerdoolaege2008}. 
\end{remark}

%%%--------------------------------Subsection -------------------------------------%%%
\subsection{Non-negativity results for weight functions in $S_P$}\label{subsect:weight in S_P}
In this subsection, we turn our attention to weight functions in the semiring $S_P$, which consists of sums of non-negative products of linear forms on $P$. 

It was shown in \cite[Theorem 2.6 (2)]{BajoDavis+2024} that, though, in this situation the weighted $h^\ast$-polynomial does not need to have non-negative coefficients (see \cite[Example 3.7]{BajoDavis+2024}), all evaluations at non-negative numbers are non-negative. The goal of this section is to use our algebraic approach to show that, for homogeneous degree $m$-weights, after multiplication of the weighted $h^\ast$-polynomial with $(1+z+\cdots +z^s)^{d+m+1}$ (where $s$ depends on $P$ and the chosen weight), the resulting polynomial has only non-negative coefficients. \cite[Theorem 2.6 (2)]{BajoDavis+2024} follows as an immediate consequence. Moreover, we will be able to identify particularly nice situations in which the weighted $h^\ast$-polynomial itself has non-negative coefficients.
%
%We first recall that elements of $S_P$ are of the form $s_1\ell^{a_1}+\cdots+s_k\ell^{a_k}$, where $s_1,\ldots,s_k$ are squares of products of any linear forms and $\ell^{a_1},\ldots,\ell^{a_k}\in R_P$ are arbitrary weights in $R_P$ (see \cite[Section 1.1]{BajoDavis+2024}). 

In the following, we will first consider weights $\omega=s_1\cdots s_m\in S_P$, where $s_1,\ldots,s_m$ are arbitrary linear forms (that might take negative values on $C(P)$ but are integral) such that $\omega\geq 0$ on $C(P)$. Moreover, we will assume that $\omega$ takes integral values on the lattice points of $C(P)$. In particular, this is true if all appearing linear factors have integral coefficients. 

\begin{figure}[h]
    \centering
    \begin{tikzpicture}[>=stealth, every node/.style={font=\small}]
        \begin{scope}[x={(1.8cm,-.65cm)},y={(1.25cm,.9cm)},z={(0cm,3.2cm)}]
            % % Outer rays continue beyond the displayed slice
            % \foreach \a/\b in {-1/-1,1/-1,1/1,-1/1}
            %     \draw[gray!50,->] (0,0,0)--({1.6*\a},{1.6*\b},1.6);
            % The slice t=1, subdivided into four closed rectangles
            \fill[tcBlue!50,opacity=0.6] (-1,-1,1)--(-.5,-1,1)--(-.5,.5,1)--(-1,.5,1)--cycle;
            \fill[tcCyan!50,,opacity=0.6] (-.5,-1,1)--(1,-1,1)--(1,.5,1)--(-.5,.5,1)--cycle;
            \fill[tcBlue,opacity=0.6] (-1,.5,1)--(-.5,.5,1)--(-.5,1,1)--(-1,1,1)--cycle;
            \fill[tcCyan,opacity=0.6] (-.5,.5,1)--(1,.5,1)--(1,1,1)--(-.5,1,1)--cycle;
            \draw (-1,-1,1)--(1,-1,1)--(1,1,1)--(-1,1,1)--cycle;
            \draw[gray,thick] (-.5,-1,1)--(-.5,1,1);
            \draw[gray,thick] (-1,.5,1)--(1,.5,1);
            % Portions of the planes inside the cone, truncated at t=1.5
            \fill[bluech,opacity=.12] (0,0,0)--(-.75,-1.5,1.5)--(-.75,1.5,1.5)--cycle;
            \fill[bluech,opacity=.12] (0,0,0)--(-1.5,.75,1.5)--(1.5,.75,1.5)--cycle;
            % Shared ray of all four maximal cones
            \draw[densely dashed, thick, tcNavy] (0,0,0)--(-.8,.8,1.6);
            \fill (-.5,.5,1) circle[radius=1.4pt];
            \fill (0,0,0) circle[radius=1.4pt];
            \node[below,scale=0.9] at (0,0,0) {$0$};
            % \node[anchor=west] at (1,1,1) {$P\times\{1\}$};
            \draw[->,thick] (1.25,1.25,1)--(1.7,1.58,1);
            % Short coordinate axes at the apex
            \draw[->,gray] (0,0,0)--(.8,0,0) node[right,text=black,scale=0.9] {$x_1$};
            \draw[->,gray] (0,0,0)--(0,.8,0) node[right,text=black,scale=0.9] {$x_2$};
            % \draw[->,gray] (0,0,0)--(0,0,.6) node[left,text=black] {$t$};
            \node[above,scale=0.9] at (1,1,1.4) {$s_1$};
            \node[above,scale=0.9] at (-1,-1,1.4) {$s_2$};
        \end{scope}

        \begin{scope}[shift={(8cm,3.2cm)},x=2cm,y=2cm]
            \fill[tcBlue!50,opacity=0.6] (-1,-1) rectangle (-.5,.5);
            \fill[tcCyan!50,opacity=0.6] (-.5,-1) rectangle (1,.5);
            \fill[tcBlue,opacity=0.6] (-1,.5) rectangle (-.5,1);
            \fill[tcCyan,opacity=0.6] (-.5,.5) rectangle (1,1);
            \draw (-1,-1) rectangle (1,1);
            \draw[gray, thick] (-.5,-1)--(-.5,1);
            \draw[gray, thick] (-1,.5)--(1,.5);
            \fill (-.5,.5) circle[radius=1.4pt];
            \node[font=\scriptsize] at (-.65,-.25) {$-$};
            \node[font=\scriptsize] at (-.85,.4) {$-$};
            \node[font=\scriptsize] at (-.35,-.25) {$+$};
            \node[font=\scriptsize] at (.25,.4) {$-$};
            \node[font=\scriptsize] at (-.85,.62) {$+$};
            \node[font=\scriptsize] at (-.65,.75) {$-$};
            \node[font=\footnotesize] at (.25,.62) {$+$};
            \node[font=\footnotesize] at (-.35,.75) {$+$};
            \node[below=5pt,scale=0.9] at (1.15,-.9) {$x_1$};
            \node[left=5pt,scale=0.9] at (-.9,1.15) {$x_2$};
        \end{scope}
    \end{tikzpicture}
    \caption{Construction of $s$-chamber polytopes $P_{\bs s}^{(-,-)},P_{\bs s}^{(+,-)}, P_{\bs s}^{(-,+)}$ and $P_{\bs s}^{(+,+)}$ of $P=[-1,1]^2$ for $s_1(x_1,x_2,x_3)=2x_1+x_3$ and $s_2(x_1,x_2,x_3)=2x_2-x_3$.}
    \label{fig:chamberPolytope3D}
\end{figure}
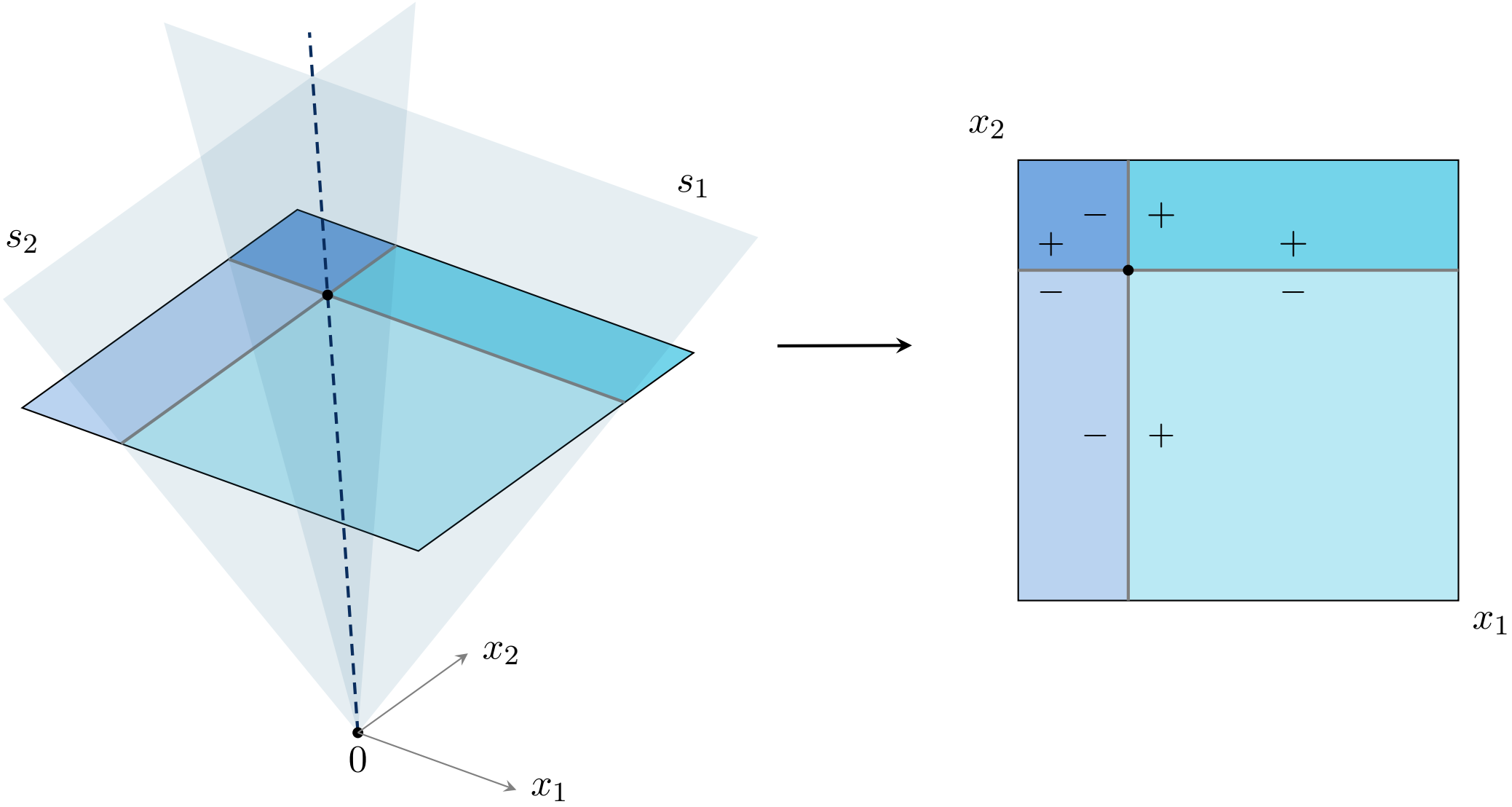

Since we cannot use the algebraic approach from  \Cref{subse: lifted cones} directly, we will now describe how to generalize it appropriately. The key idea is to construct a rational fan that subdivides $C(P)$ such that on each maximal cone we can apply the construction from \Cref{subse: lifted cones}. To make this idea more precise, let $\omega=s_1\cdots s_m\in S_P$ be a product of linear forms $s_1,\ldots,s_m$  that take integral values on the lattice points of $C(P)$. These forms naturally give rise to the following central hyperplane arrangement:
\[
\mathcal{A}_{\bs{s}}\coloneqq\{\{s_i=0\}~:~1\leq i\leq m\}\subseteq \mathbb{R}^{d+1},
\]
where $\bs s\coloneqq(s_1,\ldots,s_m)$. 
Given a vector $\bs{\epsilon}\in \{-1,1\}^m$, we let 
\[
C_{\bs s}^{\bs{\epsilon}}\coloneqq \{\bs{x}\in \mathbb{R}^{d+1}~:~\epsilon_i s_i(\bs{x})\geq 0 \text{ for } 1\leq i\leq m\}
\]
be the closed chamber of $\mathcal{A}_{\bs{s}}$ consisting of those points $\bs{x}\in \mathbb{R}^{d+1}$ satisfying $s_i(\bs{x})\geq0$ if $\epsilon_i=1$ and $s_i(\bs{x})\leq 0$ if $\epsilon_i=-1$. We will also refer to $C_{\bs s}^{\bs{\epsilon}}$ as a \emph{chamber cone}. We note that some of these cones  might be lower-dimensional.
Intersecting the chambers of $\mathcal{A}_{\bs{s}}$ with $C(P)$, we obtain a pointed rational polyhedral fan that subdivides $C(P)$. More precisely, for $\bs{\epsilon} \in \{-1,1\}^m$ we set
\begin{equation}\label{eq:decompositionCone}
C_{\bs s}^{\bs{\epsilon}}(P)\coloneqq C(P)\cap  C_{\bs s}^{\bs{\epsilon}}
\end{equation}
and we let $\mathcal{C}_{\bs s}(P)$ be the fan with maximal cones 
\[
\{C_{\bs s}^{\bs{\epsilon}}(P)~:~\bs{\epsilon} \in \{-1,1\}^m \text{ with }\dim C^{\bs{\epsilon}}_{\bs s}(P)=d+1\}.
\]
Moreover, the restriction of the hyperplane arrangement $\mathcal{A}_{\bs{s}}$ to $\RR^d\times \{1\}$ induces a subdivision of $P$ into $d$-polytopes. More precisely, for $\bs{\epsilon} \in \{-1,1\}^m$, we let
\begin{equation}\label{eq:decompositionPolytope}
    P_{\bs s}^{\bs{\epsilon}}\times \{1\}\coloneqq C_{\bs s}^{\bs{\epsilon}}(P)\cap \{x_{d+1}=1\}.
\end{equation}
We will refer to $P_{\bs s}^{\bs{\epsilon}}$ as an \emph{$\bs s$-chamber polytope} of $P$ (see \Cref{fig:chamberPolytope3D}). We want to emphasize that these chamber polytopes do not only depend on $\omega$ but rather the way $\omega$ is written. 

The following lemma is immediate.

\begin{lemma}\label{lem:easy properties of decomposition}
    Let $P\subseteq \RR^{d}$ be a rational $d$-polytope and let $\omega=s_1\cdots s_m\in S_P$ be a product of rational linear forms $s_1,\ldots,s_m$  that take integral values on the lattice points of $C(P)$.
    Then,  $\{P_{\bs s}^{\bs{\epsilon}}~:~\bs{\epsilon}\in \{-1,1\}^m \textnormal{ such that } \dim P_{\bs s}^{\bs{\epsilon}}=d\}$ is a collection of rational $d$-polytopes subdividing $P$. Moreover, for any $\bs{\epsilon}\in \{-1,1\}^m$ with $\dim P_{\bs s}^{\bs{\epsilon}}=d$, we have:
    \begin{itemize}
        \item[(1)] $P_{\bs s}^{\bs{\epsilon}}=\{\bs{x}\in P~:~\epsilon_i s_i(\bs{x},1)\geq 0 \textnormal{ for } 1\leq i\leq m\}$
        \item[(2)] $P_{\bs s}^{\bs{\epsilon}}$ is a rational $d$-polytope and $C(P^{\bs s}_{\bs{\epsilon}})=C_{\bs s}^{\bs{\epsilon}}(P)$.
        \item[(3)] $\epsilon_is_i\in R_{P_{\bs s}^{\bs{\epsilon}}}$ for all $1\leq i\leq m$. In particular,  $\omega_{\bs{\epsilon}}\coloneqq\prod_{i=1}^m(\epsilon_is_i)\in R_{P^{\bs s}_\epsilon}$ and $\omega_{\bs \epsilon}=\omega$ as weight in $R_{P^{\bs s}_\epsilon}$.
        \item[(4)] $\KK_{\omega_{\bs{\epsilon}}}[P^{\bs s}_{\bs{\epsilon}}]$ is a maximal Cohen-Macaulay $\KK[C_{\omega_{\bs{\epsilon}}}(P_{\bs \epsilon}^{\bs s})]$-module.
    \end{itemize}
\end{lemma}

\begin{proof}
    The first statement holds by construction.
    
    (1) and the second part of (2) directly follow from \eqref{eq:decompositionCone} and \eqref{eq:decompositionPolytope}. Since the linear forms $s_i$ are rational, rationality of $P_{\bs s}^{\bs{\epsilon}}$ follows from (1). 
    
    The first part of (3) is a consequence of (1) and the second part is a direct consequence of the first part. For the last statement note that $\epsilon_i s_i$ is strictly positive on  the interior of
    $C_{\bs s}^{\bs{\epsilon}}(P)$. Since $\omega$ is non-negative, this implies $\prod_{i=1}^m\epsilon_i=1$, and hence
    $\omega_{\bs{\epsilon}}=\left(\prod_{i=1}^m\epsilon_i\right)\omega=\omega$.

    Applying \Cref{thm:M} to $P_{\bs s}^{\bs{\epsilon}}$ and $\omega_{\bs{\epsilon}}$ directly yields (4).
\end{proof}

We remark that the condition of $s_1,\ldots,s_m$ taking integral values on lattice points of $C(P)$ is technically only needed for (4) of \Cref{lem:easy properties of decomposition}. The other parts of this lemma only need rationality of the linear forms.

The missing ingredient to control the coefficients of the weighted $h^\ast$-polynomial for weights in $S_P$ is provided by the following result: 
\begin{proposition}\label{prop:weights in S_P}
    Let $P\subseteq \RR^{d}$ be a $d$-dimensional rational polytope and let $\omega=s_1\cdots s_m\in S_P$ be a product of rational linear forms $s_1,\ldots,s_m$  that take integral values on the lattice points of $C(P)$. Then, 
    \[
    \mathrm{Ehr}_{P,\omega}(z)=\sum_{\substack{\bs{\epsilon}\in \{-1,1\}^m: \\ \dim P_{\bs s}^{\bs{\epsilon}}=d}}\mathrm{Ehr}_{P_{\bs s}^{\bs{\epsilon}},\omega_{\bs{\epsilon}}}(z).
    \]
\end{proposition}
\begin{proof}
    The first statement of \Cref{lem:easy properties of decomposition} directly yields that we can compute $\mathrm{Ehr}_{P,\omega}(z)$ via inclusion-exclusion of the collection of $(d+1)$-cones in $\mathcal{C}_s(P)$. Let $D$ denote the set of lattice points in $C(P)$ contained in at least two cones in $\mathcal{C}_s(P)$ and for $\bs x\in D$ let $\nu(x)\coloneqq\#\left\{\bs{\epsilon}~:~\dim P_{\bs s}^{\bs{\epsilon}}=d,\ \bs{x}\in C_\omega^{\bs{\epsilon}}(P)\right\}$. Then,
    \begin{equation}\label{eq:inclusion-exclusion}
       \mathrm{Ehr}_{P,\omega}(z)=\sum_{\substack{\bs{\epsilon}\in \{-1,1\}^m: \\ \dim P_{\bs{s}}^{\bs{\epsilon}}=d}}\mathrm{Ehr}_{P_{\bs s}^{\bs{\epsilon}},\omega_{\bs{\epsilon}}}(z)-\sum_{\bs{x}\in D}(\nu(\bs{x})-1)\omega(\bs{x})z^{x_{d+1}}.
    \end{equation}
    Let $\bs{x}\in D$, i.e., there exist distinct $\bs{\epsilon},\bs{\delta}\in \{-1,1\}^m$ such that $\bs{x}\in C_{\bs s}^{\bs{\epsilon}}(P)\cap C_{\bs s}^{\bs{\delta}}(P)$ (and $\dim  C_{\bs s}^{\bs{\epsilon}}(P)=\dim C_{\bs s}^{\bs{\delta}}(P)=d+1)$. As $\bs{\epsilon}\neq \bs{\delta}$, there exists $1\leq i\leq m$ such that $\epsilon_i\neq \delta_i$ which implies $s_i(\bs{x})=0$ and hence $\omega(\bs{x})=0$. This shows that the second sum on the right-hand side in \eqref{eq:inclusion-exclusion} is identically $0$. The claim follows.
\end{proof}

\Cref{prop:weights in S_P} allows us to write the weighted Ehrhart series of $P$ for monomial weights in $S_P$ as a sum of Hilbert series of maximal Cohen-Macaulay modules. Aiming to find situations in which the weighted $h^\ast$-vector remains non-negative, we first reformulate \Cref{prop:weights in S_P} in terms of the weighted $h^\ast$-vector. More precisely, we have the following immediate result which also reproves and  generalizes \cite[Theorem 2.6(2)]{BajoDavis+2024}.

\begin{corollary}\label{cor:weights in S_P properties of h}
    Let $P\subseteq \RR^{d}$ be a $d$-dimensional rational polytope with denominator $q$  and let $\omega=s_1\cdots s_m\in S_P$ be a product of rational linear forms $s_1,\ldots,s_m$  that take integral values on the lattice points of $C(P)$. For $\bs{\epsilon}\in \{-1,1\}^m$ with $\dim P_{\bs s}^{\bs \epsilon}=d$, let $q_{\bs{\epsilon}}$ denote the denominator of the chamber polytope $P_{\bs s}^{\bs{\epsilon}}$. Let $Q=\mathrm{lcm}(q,q_{\bs{\epsilon}}~:~\bs{\epsilon}\in\{-1,1\}^m\textnormal{ s.t. }\dim P_{\bs s}^{\bs{\epsilon}}=d)$. Then,
    \begin{align*}
        h^\ast_{P,\omega}(z)=&\sum_{\substack{\bs{\epsilon}\in\{-1,1\}^m\\ \dim P_{\bs s}^{\bs{\epsilon}}=d}}\left(\frac{(1-z^q)^{d+m+1}}{(1-z^{q_{\bs{\epsilon}}})^{d+m+1}}h^\ast_{P_{\bs s}^{\bs{\epsilon}},\omega_{\bs{\epsilon}}}(z)\right)\\
        =&\left(\sum_{j=0}^{Q/q-1}z^{jq}\right)^{-(d+m+1)}\left(\sum_{\substack{\bs{\epsilon}\in\{-1,1\}^m\\ \dim P_{\bs s}^{\bs{\epsilon}}=d}}h^\ast_{P_{\bs s}^{\bs{\epsilon}},\omega_{\bs{\epsilon}}}(z)\left(\sum_{\ell=0}^{Q/q_{\bs{\epsilon}}-1}z^{\ell q_{\bs \epsilon}}\right)^{d+m+1}\right).
    \end{align*}
    In particular, 
    \[
    \left(\sum_{j=0}^{Q/q-1}z^{jq}\right)^{d+m+1}h^\ast_{P,\omega}(z)
    \]
    has only non-negative coefficients. Moreover, $h^\ast_{P,\omega}(t)\geq 0$ for any homogeneous degree $m$-weight $\omega \in S_P$, and all $t\geq 0$.
\end{corollary}

\begin{proof}
    A standard computation shows that $\frac{1-z^Q}{1-z^a}=\sum_{j=0}^{Q/a-1}z^{ja}$ for $a\in \{q,q_{\bs \epsilon 0}~:~\bs{\epsilon}\in\{-1,1\}^m\}$, implying that the two last expressions above coincide after multiplying the second by $1=\frac{(1-z^Q)^{d+m+1}}{(1-z^Q)^{d+m+1}}$. 
    The first equality is an immediate consequence  of \Cref{prop:weights in S_P}. Indeed, we have
    \begin{align*}
        \Ehr_{P,\omega}(z)=\frac{h^\ast_{P,\omega}(z)}{(1-z^q)^{d+m+1}}
        =\sum_{\substack{\bs{\epsilon}\in\{-1,1\}^m\\ \dim P_{\bs s}^{\bs{\epsilon}}=d}}\frac{h^\ast_{P_{\bs s}^{\bs{\epsilon}},\omega_{\bs{\epsilon}}}(z)}{(1-z^{q_{\bs{\epsilon}}})^{d+m+1}}
    \end{align*}
    and the claimed expression for $h^\ast_{P,\omega}(z)$ follows by multiplying this expression with $(1-z^q)^{d+m+1}$.
    
    Combining \Cref{thm:M} and \Cref{lem:easy properties of decomposition}, we conclude that $h^\ast_{P_{\bs s}^{\bs{\epsilon}}}(z)$ has non-negative coefficients for all $\bs{\epsilon}\in \{-1,1\}^m$. Non-negativity of the coefficients of $\left(\sum_{j=0}^{Q/q-1}z^{jq}\right)^{d+m+1}h^\ast_{P,\omega}(z)$ then directly follows since 
    \[
    \left(\sum_{j=0}^{Q/q-1}z^{jq}\right)^{d+m+1}h^\ast_{P,\omega}(z)=\sum_{\substack{\bs{\epsilon}\in\{-1,1\}^m\\ \dim P_{\bs s}^{\bs{\epsilon}}=d}}h^\ast_{P_{\bs s}^{\bs{\epsilon}},\omega_{\bs{\epsilon}}}(z)\left(\sum_{\ell=0}^{Q/q_{\bs{\epsilon}}-1}z^{\ell q_{\bs \epsilon}}\right)^{d+m+1}
    \]
    and since we have just seen that all coefficients on the right-hand side are non-negative. 
    For every $t\geq0$, all terms on the right-hand side are non-negative. Since also $\sum_{k=0}^{Q/q-1}t^{jq}>0$, we conclude that $h^\ast_{P,\omega}(t)\geq0$. 
    If $\omega\in S_P$ is a general homogeneous weight, we write it as $\omega=\sum_{k=1}^r s_k^2{\bs \ell}^{{\bs a}_k}$, where $\bs \ell^{{\bs a}_k}$ is a monomial in the (integral) generators of the dual cone $C(P)^\vee$ and  $s_k$ is a product of linear forms. Every such linear form can be approximated by rational linear forms and, doing so, we obtain homogeneous weights $\omega_n\in S_P$ of degree $m$ converging coefficientwise
    to $\omega$. Using the previous case and linearity we obtain $h^\ast_{P,\omega_n}(t)\geq0$
    for every $t\geq0$. Since each coefficient of $h^\ast_{P,\omega}(z)$ depends linearly and continuously on $\omega$, passing to the limit proves the assertion.
\end{proof}

\Cref{cor:weights in S_P properties of h} now directly allows us to identify particular good situations, in which we can say more than just non-negativity of evaluations. 
% The next statement which allows us to conclude non-negativity of the coefficients is an almost immediate consequence of \Cref{cor:weights in S_P properties of h}.

\begin{theorem}\label{thm: non-negativity S_P}
     Let $P\subseteq \RR^{d}$ be a $d$-dimensional rational polytope with denominator $q$  and let $\omega=s_1\cdots s_m\in S_P$ be a product of rational linear forms $s_1,\ldots,s_m$  that take integral values on the lattice points of $C(P)$. If the denominator $q_{\bs{\epsilon}}$ divides $q$ for every $d$-dimensional chamber polytope $P_{\bs s}^{\bs{\epsilon}}$, then $h^\ast_{P,\omega}$ is non-negative.
 \end{theorem}

 \begin{proof}
     This statement is immediate since in this case $Q=q$ and the factor $(\sum_{j=0}^{Q/q-1}z^{jq})^{d+m+1}$ is equal to $1$. The claim now follows directly from \Cref{cor:weights in S_P properties of h}.
 \end{proof}
     
It was shown in \cite[Theorem 3.3]{BajoDavis+2024} that for a lattice polygon $P$ and every linear form $\ell$, the weighted $h^\ast$-polynomial $h^\ast_{P,\ell^2}(z)$ has only non-negative coefficients. Additionally, \cite[Example 3.7]{BajoDavis+2024} showed that the assumptions on the dimension cannot be removed. Since the weight function in question is an element of $S_P\setminus R_P$, we want to apply our machinery of this section to observe the reason why negative coefficients occur.

\begin{example}[\cite{BajoDavis+2024}, Example 3.7]
    The authors in \cite{BajoDavis+2024} considered the $19$-dimensional simplex $\Delta = \conv(\bs{u}_0,\dots,\bs{u}_{19})$, where $\bs{u}_0$ is the origin, $\bs{u}_1,\dots,\bs{u}_{18}$ are the standard basis vectors $\bs{e}_1,\dots,\bs{e}_{18}$ and 
    \begin{align*}
        \bs{u}_{19} &= (1,1,1,1,1,1,1,1,1,-1,-1,-1,-1,-1,-1,-1,-1,-1,3) \\ &= 3\bs{e}_{19} +\bs{e}_1+\cdots+\bs{e}_9 - \bs{e}_{10}-\cdots-\bs{e}_{18}.
    \end{align*}
    The $20$-dimensional simplex of interest is the pyramid $\Delta^\prime = \conv(\bs{0}\cup \Delta \times 1) \in \RR^{20}$ with vertices ${\bs 0}$ and $\bs{v}_i \coloneqq (\bs{u}_i,1),\ 0\leq i \leq 19$. Let $\ell:\RR^{20}\to \RR$ be the linear functional defined by 
    \[
    \ell(\bs{v}_i) = \begin{cases}
        1, & \text{if } 0 \leq i \leq 9 \\ -1, & \text{if } 10\leq i \leq 19,
    \end{cases}
    \]
    and set $\omega(\bs{x}) = \ell(\bs{x})^2 \in S_{\Delta^\prime}\setminus R_{\Delta^\prime}$. An easy computation shows that $\ell(x)=x_{20}-2\sum_{i=10}^{18}x_i-\frac{20}{3}x_{19}$. Since $3\ell$ has integral coefficients, we can apply \Cref{cor:weights in S_P properties of h} to $9\omega=(3\ell)^2$.
    Using  $h^\ast_{\Delta',9\omega}(z)=9h^\ast_{\Delta',\omega}(z)$, the conclusions of \Cref{cor:weights in S_P properties of h} remain valid for $\omega$.
    
    To see the negativity of the coefficient in front of $z^{11}$ of $h^\ast_{\Delta^\prime,\omega}(z)$, we observe, using our notation from the current section, that $m=2,s_1=s_2=\ell$ and $\mathcal{A}_{\bs{s}} = \{\{ s_1=0\}\} \subseteq \RR^{21}$. The two full-dimensional chamber cones are
    \[
    C_{\bs{s}}^+(\Delta^\prime) = C(\Delta^\prime) \cap \{s_1 \geq 0\}, \hspace{2em} C_{\bs{s}}^-(\Delta^\prime) = C(\Delta^\prime) \cap \{s_1\leq 0\}.
    \]
    Both have dimension $21$ and $\mathcal{C}_{\bs{s}}(\Delta^\prime) = \{C_{\bs{s}}^+(\Delta^\prime), C_{\bs{s}}^-(\Delta^\prime)\}$. Their corresponding height-one sections are $(\Delta^\prime)_{\bs{s}}^+ = \Delta^\prime \cap \{s_1\geq 0\}$ and $(\Delta^\prime)_{\bs{s}}^- = \Delta^\prime \cap \{s_1 \leq 0\}$, which can be explicitly described as
    \begin{align*}
        (\Delta^\prime)_{\bs{s}}^+ = \conv\left( \{\bs{0}\} \cup \{\bs{v}_i:0\leq i \leq 9\} \cup \biggl\{ \frac{\bs{v}_i+\bs{v}_j}{2}:0\leq i\leq 9,\ 10 \leq j \leq 19 \biggr\} \right)
    \end{align*}
    and 
    \begin{align*}
        (\Delta^\prime)_{\bs{s}}^- = \conv\left( \{\bs{0}\} \cup \{\bs{v}_j:10\leq j \leq 19\} \cup \biggl\{ \frac{\bs{v}_i+\bs{v}_j}{2}:0\leq i\leq 9,\ 10 \leq j \leq 19 \biggr\} \right).
    \end{align*}
    Both chamber polytopes have denominator $2$. The non-negative factors prescribed in \Cref{lem:easy properties of decomposition} are $s_1$ on $C_{\bs{s}}^+(\Delta^\prime)$ and $-s_1$ on $C_{\bs{s}}^-(\Delta^\prime)$, thus
    \[
    \omega_+ = s_1 \cdot s_1 \in R_{(\Delta^\prime)_{\bs{s}}^+}, \hspace{1.5em} \omega_- = (-s_1)(-s_1) \in R_{(\Delta^\prime)_{\bs{s}}^-}.
    \]
    By our \Cref{prop:weights in S_P},
    \[
    \Ehr_{\Delta^\prime,\omega}(z) = \Ehr_{(\Delta^\prime)_{\bs{s}}^+,\omega_+}(z) + \Ehr_{(\Delta^\prime)_{\bs{s}}^-,\omega_-}(z).
    \]
    The positive and negative chamber series are equal. In the barycentric description, exchanging the positive and negative vertex groups also exchanges the two nonzero parallelepiped representatives $\bs{y}_1$ and $\bs{y}_2$ \cite[Example 3.7]{BajoDavis+2024}. It was computed that both these representatives contribute  $-20/9 < 0$ to the coefficient of $z^{11}$, resulting in
    \[
    h^\ast_{\Delta^\prime,\omega,11} = -\frac{40}{9} < 0.
    \]
    However, it follows from \Cref{cor:weights in S_P properties of h} that
    \[
    (1+z)^{23}h^\ast_{\Delta',\omega}(z)
    =
    h^\ast_{(\Delta')_{\mathbf s}^{+},\omega_+}(z)
    +
    h^\ast_{(\Delta')_{\mathbf s}^{-},\omega_-}(z)
    =
    2h^\ast_{(\Delta')_{\mathbf s}^{+},\omega_+}(z).
    \]
    and, in particular, that all coefficients of $(1+z)^{23}h^\ast_{\Delta^\prime,\omega}(z)$ are non-negative. Indeed, an explicit  computation shows that 
    \[
    (1+z)^{23}h^\ast_{\Delta',\omega}(z)=\frac{1}{9}
    \left[
    \begin{aligned}
    &180z+4140z^2+45540z^3+318780z^4
    +1593900z^5+6056820z^6\\ &+18170460z^7+44128260z^8
    +88256520z^9+147094400z^{10}\\
    &+205936440z^{11}+243423920z^{12}+243722720z^{13}+207682640z^{14}
    \\&+153824000z^{15}+108870960z^{16}+95851580z^{17}
    +126616380z^{18}\\&+198913660z^{19}+295782300z^{20}
    +388409740z^{21}+445191220z^{22}\\
    &+445149820z^{23}+388091140z^{24}+294188400z^{25}+192856840z^{26}
    \\&+108445920z^{27}+51723320z^{28}+20614440z^{29}
    +6729800z^{30}\\
    &+1750760z^{31}+348680z^{32}+49880z^{33}+4560z^{34}+200z^{35}
    \end{aligned}
    \right].
    \]
    One can even see that multiplying by just $1+z$ already removes the negative coefficient:
    \[
    (1+z)h^\ast_{\Delta',\omega}(z)
    =20z+20z^2+\frac{200}{9}z^{10}
    +\frac{160}{9}z^{11}+\frac{160}{9}z^{12}
    +\frac{200}{9}z^{13}.
    \]
\end{example}

\subsection{General polynomial weights}\label{sec:general polynomial weights} One might ask whether any of our results can be generalized to general homogeneous polynomial weight functions that are non-negative on $C(P)$. To some extent, the algebraic considerations from the previous subsections can also be applied to this situation. More precisely, let $P\subseteq \RR^d$ be a $d$-dimensional rational polytope and let $\omega$ be a homogeneous polynomial of degree $m$ that is non-negative on $C(P)$. Let $\ell_1,\ldots,\ell_s$ be integral generators of  $C(P)^\vee$. Then there exist coefficients $c_\alpha\in \RR$ such that
\[
\omega=\sum_{\substack{\alpha\in \NN^s\\ \alpha_1+\cdots+\alpha_s=m}}c_\alpha \ell_1^{\alpha_1}\cdots\ell_s^{\alpha_s}.
\]
Each monomial $\ell_1^{\alpha_1}\cdots\ell_s^{\alpha_s}$ belongs to $R_P$ by construction and we can apply the results from \Cref{subse: lifted cones}. However, as the coefficients $c_\alpha$ might be negative, it only follows that the weighted $h^\ast$-vector is a linear combination (with possibly negative coefficients) of Hilbert functions of Cohen-Macaulay modules. In particular, this signed decomposition alone does not imply coefficientwise non-negativity.

However, using \Cref{th:BrionVergneReci} we are able to prove the following generalization of \cite[Theorem 2.6(2)]{BajoDavis+2024}.
\begin{theorem}\label{th:homogeneousWeightsPositivity}
    Let $P\subseteq \RR^d$ be a $d$-dimensional rational polytope and let $\omega$ be a homogeneous polynomial of degree $m$ that is non-negative on $C(P)$. Then
    \[
    h^\ast_{P,\omega}(t)\geq 0 \quad \text{ for all } t\geq 0.
    \]
\end{theorem}

\begin{proof}
    The reciprocity from \Cref{th:BrionVergneReci} says that
    \begin{equation}\label{eq:Pos}
        h^\ast_{P,\omega}(z)=(1-z^q)^{d+m+1}\Ehr_{P,\omega}(z)=(z^q-1)^{d+m+1}\Ehr_{P^\circ,\omega}\left(\frac{1}{z}\right),
    \end{equation}
    where $q$ is the denominator of $P$. By definition, both series $\Ehr_{P,\omega}(z)$ and $\Ehr_{P^\circ,\omega}(z)$ have non-negative coefficients. Moreover, since, by \Cref{th:BrionVergneReci}, $L_{P,\omega}(z)$ and $L_{P^\circ,\omega}(z)$ are quasipolynomials of degree at most $d+m$ (see \cite[Corollary 5.2(a)]{DeLoeraValenciaVillarrealWang2026}), it follows that $\Ehr_{P,\omega}(z)$ and  $\Ehr_{P^\circ,\omega}(z)$) are absolutely convergent for $|z|<1$. Evaluating $h^\ast_{P,\omega}(z)$ at $z=t$ for $0\leq t<1$, we conclude (from the first equality of \eqref{eq:Pos}) that $h^\ast_{P,\omega}(t)\geq 0$ for $0\leq t<1$. For $t>1$, we have $0<\frac{1}{t}<1$ and using absolute convergence of $\Ehr_{P^\circ,\omega}(\frac{1}{z})$ this time, it follows from the second equality of \eqref{eq:Pos}  that $h^\ast_{P,\omega}(t)\geq 0$ for $ t>1$. Finally, $h^\ast_{P,\omega}(1)\geq 0$ follows by continuity.
\end{proof}

%%%--------------------------------------------------------------------------------%%%
%%%                           S E C T I O N     5                                  %%%
%%%--------------------------------------------------------------------------------%%%
\section{Towards an $M$-sequence interpretation}\label{sec:M sequence}

As it was done by numerous works in non-weighted Ehrhart theory, it is now natural to ask when the weighted $h^\ast$-vector satisfies restrictions beyond non-negativity. Being the Hilbert function of a finite-dimensional graded module usually only forces non-negativity. If the module is generated in a single degree over a standard graded polynomial ring, then the  Hilbert function of an Artinian reduction is a sum of $M$-sequences with a common shift. We use this observation to obtain stronger restrictions on weighted $h^\ast$-vectors.
%Similarly, one can also try to decompose the module as a direct sum of  Artinian $\KK$-algebras that are standard graded up to a degree shift. If the degree shifts coincide, then one can also conclude that the Hilbert function is a sum of shifted $M$-sequences with the same degree shift. 
As it turns out, polytopes that have the integer decomposition property are particularly rich in this setting.

Any polynomial ring in this section is always assumed to be standard graded, i.e.,  every variable is of degree one.

We start by recalling some algebraic background. A vector $\bs{a}=(a_0,a_1,\ldots,a_d)\in \mathbb{N}^{d+1}$ is called an \emph{$M$-sequence} if it is the Hilbert function of a finite dimensional standard graded algebra. It is well known and essentially due to Macaulay that $M$-sequences can be characterized numerically (see e.g.,  \cite[p. 56]{Stanley1983}). In order to provide this characterization, we need to introduce several notions. 
Given positive integers $a$ and $i$, there exist (uniquely determined) integers  $m_i>m_{i-1}>\cdots >m_j\geq j \geq 1$ such that 
\[
a=\binom{m_i}{i}+\binom{m_{i-1}}{i-1}+\cdots +\binom{m_j}{j}.
\]
This expression is often called the \emph{$i$-binomial expansion of $a$}. We set $a^{\langle i\rangle}\coloneqq \binom{m_i+1}{i+1}+\binom{m_{i-1}+1}{i}+\cdots +\binom{m_j+1}{j+1} $ and $0^{\langle i \rangle}\coloneqq 0$. 
We can now provide the characterization of $M$-sequences.
\begin{proposition}\cite{Macaulay1927}
    A sequence $\bs{a}=(a_0,a_1,\ldots,a_d)$ of non-negative integers is an $M$-sequence if and only if 
    $a_0=1$ and $a_{i+1}\leq a_i^{\langle i\rangle}$ for all $1\leq i\leq d-1$.
\end{proposition}

Since we will not only encounter $M$-sequences but more generally sums of $M$-sequences, we recall Proposition 4.3  from \cite{LarsonStapledon2026}.

\begin{proposition}\label{prop:gradedModule}
    For a sequence $\bs{a}=(a_0,a_1,\ldots,a_d)$ of non-negative integers the following are equivalent:
    \begin{itemize}
        \item[(1)] $\bs{a}=(a_0,a_1,\ldots,a_d)$ is a sum of $M$-sequences.
        \item[(2)] Either the sequence is identically $0$, or $a_0>0$ and $(1,a_1,\ldots,a_d)$ is an $M$-sequence.
        \item[(3)] $\bs a$ is the Hilbert function of a possibly zero, finite-dimensional graded module generated in degree $0$ over a standard graded polynomial ring in finitely many variables.
    \end{itemize}
\end{proposition}
We want to add that sequences satisfying (3) have been classified before by Hulett \cite{Hulett1995} in characteristic $0$, and by Blancafort and Elias \cite{BlancafortElias2000} in arbitrary characteristic.

%%%--------------------------------Subsection -------------------------------------%%%
\subsection{Weight functions in $R_P$}\label{subs:algebraicR_P} As we did in the previous section, we begin by considering weight functions in $R_P$. The first step is to interpret $\KK_\omega[P]/\Theta\KK_\omega[P]$ as a module which is generated over a polynomial ring in finitely many variables. The second step then consists in identifying situations, in which all generators have the same degree. 
In the following, we assume that $P$ is a lattice polytope and $\KK$ will be an infinite field. The idea is to consider $\KK_\omega[P]$ as a module over $\KK[M_1]$, the smallest subalgebra of $\KK[C_\omega(P)]$ that contains 
\[
M_1\coloneqq \{x^{(\bs{u},\bs{\lambda})}~:~(\bs{u},\bs{\lambda})\in C_\omega(P)\cap \ZZ^{d+m+1},~\deg(x^{(\bs{u},\bs{\lambda})})=1\}, 
\]
where the degree is the usual height grading. Let $M_1=\{f_1,\ldots,f_n\}$ and set $S=\KK[x_1,\ldots,x_n]$. Then  $S$ acts on $\KK_\omega[P]$ through the graded surjection
\[
S\twoheadrightarrow\KK[M_1],
\qquad x_i\longmapsto f_i.
\] It follows that $\KK_\omega[P]$ is generated by the same set of minimal generators as module over $\KK[M_1]$ and as module over $S$.  Using that $P_\omega$ is a lattice polytope in the prescribed setting, it follows that $\KK[C_\omega(P)]$ is module-finite over $\KK[M_1]$ and therefore over $S$. As $\KK_\omega[P]$ is a finitely generated $\KK[C_\omega(P)]$-module, it is therefore finitely generated over $\KK[M_1]$ and over $S$.
Now, consider a linear system of parameters $\Theta=(\theta_1,\ldots,\theta_{d+m+1})$ for $\KK_\omega[P]$ with $\theta_i\in\KK[M_1]_1$ and let $\widetilde{\theta}_i\in S_1$ be the preimage of $\theta_i$ under the natural surjection. Set $\widetilde{\Theta}=(\widetilde{\theta}_1,\ldots,\widetilde{\theta}_{d+m+1})$ Then, $\KK_\omega[P]/\Theta\KK_\omega[P]$ is a finitely generated module over $S/\widetilde{\Theta} \cong \KK[y_1,\ldots,y_{n-d-m-1}]$. Since $\Theta\KK_\omega[P]\subseteq \KK[M_1]_{+} \KK_\omega[P]$, we have
\[
\KK_\omega[P]/S_+\KK_\omega[P]\cong \left(\KK_\omega[P]/\Theta\KK_\omega[P]\right)/\left(\KK[y_1,\ldots,y_{n-d-m-1}]_+\left(\KK_\omega[P]/\Theta\KK_\omega[P]\right)\right).
\]
This implies that the degrees of the minimal generators of $\KK_\omega[P]/\Theta\KK_\omega[P]$ as  $\KK[y_1,\ldots,y_{n-d-m-1}]$-module are the same as the ones of $\KK_\omega[P]$ as $S$-module (and as $\KK[M_1]$-module). Since $\KK_\omega[P]$ is Cohen-Macaulay, $\Theta$ is a regular sequence, and hence
\[
\Hilb(\KK_\omega[P]/\Theta\KK_\omega[P];z)
=(1-z)^{d+m+1}\Ehr_{P,\omega}(z)
=h^\ast_{P,\omega}(z).
\]

Using \Cref{prop:gradedModule} we obtain the following immediate consequence.

\begin{corollary}\label{cor:Msequence}
    Let $P\subseteq \RR^d$ be a $d$-dimensional lattice polytope. Let $\omega=\ell_1\cdots\ell_m\in R_P$ be a degree $m$-weight whose linear factors take non-negative integral values on the lattice points of $C(P)$. If $\KK_\omega[P]$ is generated in a single degree $e$ as a $\KK[M_1]$-module, then $h^\ast_{P,\omega}=(0,\ldots,0,h_{P,\omega,e}^\ast,\ldots, h_{P,\omega,d+m}^\ast)$ is a shifted sum of $M$-sequences. In particular, $(1,h_{P,\omega,e+1}^\ast,\ldots, h_{P,\omega,d+m}^\ast)$ is an $M$-sequence. 
\end{corollary}

With \Cref{cor:Msequence} in mind, we are now aiming at finding natural settings in which $\KK_\omega[P]$ is generated in a single degree as $\KK[M_1]$-module.

We start off by proving the following easy transfer lemma which allows us to connect generators of the lifted relative cone (i.e., the one of the iterated chimney polytope) to generators of the corresponding unlifted relative cone, under the assumption that the polytope has the integer decomposition property. More precisely, we have the following statement.

\begin{lemma}\label{lem:transfer}
    Let $P\subseteq \RR^d$ be a $d$-dimensional lattice polytope and let $\omega=\ell_1\cdots\ell_m\in R_P$ be a degree $m$-weight whose linear factors take non-negative integral values on the lattice points of $C(P)$. Set $T=\{(\bs{v},t)\in C(P)\cap\ZZ^{d+1} ~:~ \ell_i(\bs{v},t)\geq 1 \textnormal{ for all } i\}$. 
    Then, for every positive integer $e$, statements (2), (3) and (4) below are equivalent, and (1) implies them:
    \begin{itemize}
        \item[(1)] $\KK_\omega[P]$ is generated in degree $e$ as $\KK[M_1]$-module.
        \item[(2)] $\bigoplus_{(\bs{v},t)\in T} \KK x^{(\bs{v},t)}$ is generated in degree $e$ as $\KK[C(P)]$-module.
        \item[(3)] $T=T_e+(C(P)\cap \ZZ^{d+1})$, where $T_e=\{(\bs{v},t)\in T~:~t=e\}$.
     \item[(4)] $\KK_\omega[P]$ is generated in degree $e$ as $\KK[C_\omega(P)]$-module.
    \end{itemize}
    If $P$ has the integer decomposition property, then all four statements are equivalent.
\end{lemma}

\begin{proof} 
    Since $\KK[M_1]$ is a subalgebra of $\KK[C_\omega(P)]$, (1) implies (4). Moreover, if $P$ is IDP, then so is  the chimney polytope $P_\omega$ \cite{HaasePaffenholzPiechnikSantos2021}. For the subalgebra $\KK[M_1]$, this means that $\KK[M_1]=\KK[C_\omega(P)]$. Consequently, (1) and  (4) are equivalent under this additional assumption.
    
    The equivalence of (2) and (3) is obvious, as (3) is just a rephrasing of (2) in terms of lattice points. 
    
    We now show ``$(3)\Rightarrow (4)$''. Let $x^{(\bs{u},\bs{\lambda})}\in \KK_\omega[P]$ be a monomial, where $\bs{u}\in C(P)\cap\ZZ^{d+1} $ and $\bs{\lambda}=(\lambda_1,\ldots,\lambda_m)$ with $1\leq \lambda_i\leq \ell_i(\bs u)$. By (3), there exists $(\bs{v},e)\in T_e$ and $\bs{z}\in C(P)\cap \ZZ^{d+1}$ such that $\bs{u}=(\bs{v},e)+\bs{z}$. Define $\mu_i=\max(1,\lambda_i-\ell_i(\bs{z}))$ for $1\leq i\leq m$. Since $1\leq \mu_i\leq \ell_i(\bs{v},e)$ and $0\leq \lambda_i-\mu_i\leq \ell_i(\bs{z})$, it follows that $x^{(\bs{v},e,\bs{\mu})}\in \KK_\omega[P]$ and that $x^{(\bs{v},e,\bs{\mu})}$ divides $x^{(\bs{u},\bs{\lambda})}$. As $x^{(\bs{u},\bs{\lambda})-(\bs{v},e,\bs{\mu})}=x^{(\bs{z},\bs{\lambda}-\bs{\mu})}\in  \KK[C_\omega(P)]$, the claim follows.
    
    It remains to show ``$(4)\Rightarrow (3)$''.  Let $(\bs{u},t)\in T$. Since $\ell_i(\bs{u},t)\geq 1$ for every $i$, we have $x^{(\bs{u},t,1,\ldots,1)}\in \KK_\omega[P]$ and by (4) there exists $(\bs{v},e)\in T_e$ such that $x^{(\bs{v},e,1,\ldots,1)}$ divides $x^{(\bs{u},t,1,\ldots,1)}$ and 
    $\frac{x^{(\bs{u},t,1,\ldots,1)}}    {x^{(\bs{v},e,1,\ldots,1)}}=x^{(\bs{u}-\bs{v},t-e,\bs{0})}
    \in\KK[C_\omega(P)]$.
     Since $x^{(\bs{u}-\bs{v},t-e,\bs{0})}\in\KK[C_\omega(P)]$, it follows that $(\bs{u},t)=(\bs{v},e)+(\bs{u}-\bs{v},t-e)\in (\bs{v},e)+ \left(C(P)\cap\ZZ^{d+1}\right)\subseteq T_e+\left(C(P)\cap\mathbb Z^{d+1}\right)$. 
    The reverse inclusion is straightforward.
\end{proof}

\subsubsection{Polytopes with the integer decomposition property} In this subsection, we focus on lattice polytopes with the integer decomposition property. In that case, \Cref{cor:Msequence} combined with \Cref{lem:transfer} gives the following simple criterion for $h^\ast_{P,\omega}$ being a shifted sum of $M$-sequences.

\begin{corollary}\label{cor:MsequenceIDP}
    Let $P\subseteq \RR^d$ be a $d$-dimensional lattice polytope that has the integer decomposition property. Let $\omega=\ell_1\cdots\ell_m\in R_P$ be a degree $m$-weight whose linear factors take non-negative  integral values on the lattice points of $C(P)$. If $\KK_\omega[P]$ is generated in a single degree $e$ as a $\KK[C_\omega(P)]$-module, then $h^\ast_{P,\omega}=(0,\ldots,0,h_{P,\omega,e}^\ast,\ldots, h_{P,\omega,d+m}^\ast)$ is a shifted sum of $M$-sequences. In particular, $(1,h_{P,\omega,e+1}^\ast,\ldots, h_{P,\omega,d+m}^\ast)$ is an $M$-sequence. 
\end{corollary}

\begin{remark}\label{rem:Multiplication by positive forms ok}
    We want to remark that, assuming that $P$ is IDP, the proof of \Cref{lem:transfer} shows that the set of degrees occurring among minimal monomial generators of $\KK_\omega[P]$ depends only on
    \[
    C(P)\cap\left(\bigcup_{i=1}^m\{\ell_i=0\}\right)
    \cap\ZZ^{d+1}.
    \]
    In particular, weight functions $ \ell_1\cdots \ell_m$  and $a\cdot\ell\cdot \ell_1^{t_1}\cdots \ell_m^{t_m}$ for $a, t_i\in \NN_{>0}$ and $\ell$ a product of linear forms taking strictly positive integral values on the lattice points of $C(P)$  will yield the same set of degrees, with possibly different multiplicities.
\end{remark}

As a first step towards identifying situations, in which \Cref{cor:MsequenceIDP} can be applied, we provide a simple upper bound on the degrees of the generators of $\KK_\omega[P]$ as $\KK[C_\omega(P)]$-module for lattice polytopes with the integer decomposition property.

\begin{lemma}\label{lemma:IDPMaxGen}
    Let $P\subseteq \RR^d$ be a $d$-dimensional lattice polytope. Let $\omega=\ell_1^{m_1}\cdots\ell_s^{m_s}\in R_P$ be a degree $m$-weight whose factors take non-negative integral values on the lattice points of $C(P)$ and assume that $\ell_i\neq \ell_j$ for $1\leq i<j\leq s$. Let $1\leq e_1\leq e_2\leq \cdots \leq e_N$ be the degrees of a minimal monomial generating set of $\KK_\omega[P]$ as $\KK[C_\omega(P)]$-module. If $P$ has the integer decomposition property, then $e_j\leq s$ for all $1\leq j\leq N$.
\end{lemma}

\begin{proof}
    Let $t>s$ and let $x^{(\bs u,t,\bs\lambda)}\in\KK_\omega[P]$. Since $P$ is IDP, there exist $\bs{p}_1,\ldots,\bs{p}_t\in P\cap \ZZ^d$ such that $\bs{p}=\bs{p}_1+\cdots +\bs{p}_t$. Moreover, as $\ell_i$ takes integral values on lattice points of $P$, there exists $1\leq j_i\leq t$ such that $\ell_{i}(\bs{p}_{j_i},1)\geq 1$. After possibly renumbering, we can assume $\{\bs{p}_{j_1},\bs{p}_{j_2},\ldots,\bs{p}_{j_s}\}=\{\bs{p}_1,\ldots,\bs{p}_r\}$. (Note that we might have $j_i=j_\ell$ for $i\neq j$ which would cause $r<s$.) Let $\widetilde{\bs{p}}=\bs{p}_1+\cdots +\bs{p}_r\in rP\cap \ZZ^d$. By construction, we have $\ell_i(\widetilde{\bs{p}},r)\geq 1$ for every $i$ and \[
    (\bs u,t)-(\widetilde{\bs p},r)
    =\sum_{j=r+1}^t(\bs p_j,1)
    \in C(P)\cap\ZZ^{d+1}.
    \]
    The same argument as in the proof of \Cref{lem:transfer} implies that there exists a monomial $x^{(\widetilde{\bs p},r,\bs\mu)}\in\KK_\omega[P]$ that divides $x^{(\bs u,t,\bs\lambda)}$ such that their  quotient belongs to $\KK[C_\omega(P)]$. 
    Since $r\leq s <t$, it follows that $x^{(\bs{u},t,\bs \lambda)}$ is not a minimal generator for $\KK_\omega[P]$. In particular, $\KK_\omega[P]$ is generated in degree at most $s$ as $\KK[C_\omega(P)]$-module.  
    \end{proof}

%The next statement is an easy consequence of \Cref{lemma:IDPMaxGen} and \Cref{cor:MsequenceIDP}.
%\martina{Evtl. weglassen, da das auch schon aus Prop 5.9 bzw direkter Corollary 5.10 folgt ...}
%\begin{corollary}\label{cor: IDP+m=1 gives Msequence}
 % Let $P\subseteq \RR^d$ be a $d$-dimensional lattice polytope and let $s\geq 1$. Let $\omega=\ell^s\cdot\ell_1\cdots \ell_{m-s} \in R_P$ be a degree $m$-weight whose factors take integral  values on the lattice points of $C(P)$. If $\ell_1,\ldots,\ell_{m-s}$ are strictly positive on $C(P)\setminus\{\mathbf{0}\}$ and $P$ is IDP, then $\KK_\omega[P]$ is generated in degree $1$ and $(1,h^\ast_{P,\omega,2},\ldots,h^\ast_{P,\omega,d+m})$ is an $M$-sequence.
%\end{corollary}
%
%\begin{proof}
%By \Cref{rem:Multiplication by positive forms ok}, it is enough to show the statement for $m=s=1$.\\
%
%In this situation, \Cref{lemma:IDPMaxGen} implies that $\KK_\omega[P]$ is generated  in degree $1$ as $\KK[C_\omega(P)]$-module.  The claim is now a direct consequence of \Cref{cor:MsequenceIDP}.
%\end{proof}

In the following, we aim at finding geometric criteria on $C(P)\cap\left(\bigcup_{i=1}^m\{\ell_i=0\}\right)$  that guarantee generation of $\KK_\omega[P]$ in a single degree. The first such example occurs if these faces have a unique maximal  element. More precisely, we have the following statement.
\begin{proposition}\label{prop:common zero face}
    Let $P\subseteq\RR^d$ be a $d$-dimensional lattice polytope that has the integer decomposition property. Let $\omega=\ell_1\cdots\ell_m\in R_P$ be a degree $m$-weight whose linear factors take non-negative integral values on the lattice points of $C(P)$. If there exists $1\leq i\leq m$ such that $C(P)\cap\{\ell_j=0\}\subseteq C(P)\cap \{\ell_i=0\}$ for all $1\leq j\leq m$, then $\KK_\omega[P]$ is generated in degree $1$ as $\KK[C_\omega(P)]$-module. In particular, $(1,h_{P,\omega,2}^\ast,\ldots,h^\ast_{P,\omega,d+m})$ is an $M$-sequence.
\end{proposition}

\begin{proof}
    Let $F\coloneqq C(P)\cap \{\ell_i=0\}$. By maximality of $F$, it follows that $T=C(P)\setminus F\cap \ZZ^{d+1}$, where $T= \{(\bs{v},s)\in \ZZ^d\times \ZZ~:~\ell_j(\bs{v},s)\geq 1 \text{ for all }j\}$ (as in \Cref{lem:transfer}).
    Let $(\bs{v},s)\in T$. Since $P$ is IDP, there exist $\bs{v}_1,\ldots,\bs{v}_s\in P\cap \ZZ^d$ such that $\bs{v}=\bs{v}_1+\cdots +\bs{v}_s$. Since $(\bs{v},s)\notin F$, there has to exist $1\leq j\leq s$ such that $(\bs{v}_j,1)\notin F$. Without loss of generality, we can assume that $(\bs{v}_1,1)\notin F$. It follows that 
    \[
    (\bs{v},s)=\underbrace{(\bs{v}_1,1)}_{\in T_1}+\underbrace{(\bs{v}_2,1)+\cdots +(\bs{v}_s,1)}_{\in C(P)\cap \ZZ^{d+1}}\in T_1+\left(C(P)\cap \ZZ^{d+1}\right).
    \]
    \Cref{lem:transfer} implies that $\KK_\omega[P]$ is generated in degree $1$. The last claim follows from \Cref{cor:Msequence}.
\end{proof}

We now list some nice and easy situations in which the conditions of \Cref{prop:common zero face} hold.

\begin{corollary}\label{cor:IDP 1}
    Let $P\subseteq\RR^d$ be a $d$-dimensional lattice polytope that has the integer decomposition property. Let $\omega\in R_P$ be a homogeneous degree $m$-weight whose linear factors take non-negative integral values on $C(P)$. Then, $\KK_\omega[P]$ is generated in degree $1$ as $\KK[C_\omega(P)]$-module if one of the following cases occurs:
    \begin{itemize}
        \item[(1)] $\omega=\ell^m$,
        \item[(2)] $\omega=\ell_1\cdots \ell_m$ with $\ell_i>0$ on $C(P)\setminus\{\mathbf{0}\}$,
        \item[(3)] $\omega=\ell^j\ell_1\cdots\ell_{m-j}$ for some $j>0$ and $\ell_i>0$ on $C(P)\setminus\{\mathbf{0}\}$.
    \end{itemize}
    In all these cases, $(1,h_{P,\omega,2}^\ast,\ldots,h_{P,\omega,d+m})$ is an $M$-sequence.
\end{corollary}
It is easy to see that (1) and  (3) can also be derived from \Cref{lemma:IDPMaxGen}. 

\begin{proof}
    If $\omega=\ell^m$, then all zero faces $C(P)\cap\{\ell_i=0\}$ agree.
    If $\omega=\ell_1\cdots \ell_m$ and $\ell_i>0$ on $C(P)\setminus\{\bs{0}\}$ for all $1\leq i\leq m$, then we have $C(P)\cap \{\ell_i=0\}=\{\bs 0\}$ for all $1\leq i\leq m$.
    In all three cases, the set of zero faces has a maximal element and the claim follows directly from \Cref{prop:common zero face}. 
    %Part (3) follows from the first case combined with \Cref{rem:Multiplication by positive forms ok}.
\end{proof}

One might wonder whether generation of $\KK_\omega[P]$ in a single degree is already forced by the integer decomposition property. However, the next example shows that this is not even true if the weight function is a product of generators of the dual cone.

\begin{example}
    Let $P=\conv((0,0),(3,0),(0,2))\subseteq \RR^2$. Since $P$ is a lattice polygon, it is IDP. The cone over $P$ has the hyperplane description
    \[
    C(P)=\{(x_1,x_2,x_3)\in \RR^3~:~x_1\geq 0,~x_2\geq 0,~-2x_1-3x_2+6x_3\geq 0\}.
    \]
    Now let $\ell_1(x_1,x_2,1)=x_1$, $\ell_2(x_1,x_2,1)=x_2$ and $\omega=\ell_1\cdot \ell_2$. In particular, $\ell_1$ and $\ell_2$ are both primitive generators of the dual cone $C(P)^\vee$. An easy computation shows that $(1,1,1)$ is the only lattice point $\bs{p}$ of $C(P)$ at height $1$ with $\ell_1(\bs{p})>0$ and $\ell_2(\bs{p})>0$. Hence, if  $T$ (and equivalently $\KK_\omega[P]$) was generated in a single degree (cf. \Cref{lem:transfer}), it would be generated in degree $1$ with $(1,1,1)$ being the unique generator. However, we have $(3,2,2)=(0,2,1)+(3,0,1)\in T$, but $(3,2,2)-(1,1,1)=(2,1,1)\notin C(P)$. In particular, $(3,2,2)$ is a generator of $T$ of degree $2$. 
\end{example}
For the next criteria, we restrict the possible weight functions to products of the generators of the dual cone $C(P)^\vee$. 

\begin{proposition}\label{prop:special point}
    Let $P\subseteq\RR^d$ be a $d$-dimensional lattice polytope that has the integer decomposition property. Let
    \[
    C(P)=\{\bs{u}\in \RR^{d+1}~:~\alpha_j(\bs{u})\geq 0 \textnormal{ for } 1\leq j\leq s\},
    \]
    where $\alpha_1,\ldots,\alpha_s$ are the linear forms given by the primitive inner facet normals.
    Let $U\subseteq [s]$ and let $\omega=\prod_{i\in U}\alpha_i^{m_i}\in R_P$ with $m_i\in \NN_{>0}$ for $i\in U$ and $m=\sum_{i\in U} m_i$. If there exists $(\bs{p},e)\in C(P)\cap \ZZ^{d}\times \ZZ$ such that 
    \[
    \alpha_i(\bs{p},e)=\begin{cases}
    1, \quad &\text{if }i\in U\\
    0, \quad &\text{if }i\notin U
    \end{cases},
    \]
    then $\KK_\omega[P]$ is generated by the single degree $e$-generator $x^{(\bs{p},e,1,\ldots,1)}$ as  $\KK[C_\omega(P)]$-module. In particular, $(h_{P,\omega,e}^\ast,\ldots,h_{P,\omega,d+m})$ is an $M$-sequence.
\end{proposition}

\begin{proof}
    For degree $e$-generation, by \Cref{lem:transfer}, it is enough to show that $T=\{(\bs{v},s)\in C(P)\cap \ZZ^{d+1}~:~\alpha_j(\bs{v},s)\geq 1 \text{ for all }j\in U\}$ is generated by a single generator in degree $e$. Let $(\bs{v},s)\in T$  and set $\bs{w}=(\bs{v},s)-(\bs{p},e)=(\bs{v}-\bs{p},s-e)$. Since $\alpha_j(\bs{v},s)\geq 1$, we have
    \[
    \alpha_j(\bs{w})=\alpha_j(\bs{v},s)-\alpha_j(\bs{p},e)\geq 0
    \]
    for all $j\in U$.
    In particular, we have $\bs{w}\in C(P)\cap \ZZ^{d+1}$. It follows that 
    \[
    (\bs{v},s)= \underbrace{(\bs{p},e)}_{\in T_e}+\underbrace{\bs{w}}_{\in C(P)\cap \ZZ^{d+1}}\in T_e+\left(C(P)\cap \ZZ^{d+1}\right).
    \]
    This yields $T=T_e+\left(C(P)\cap \ZZ^{d+1}\right)$, as required.

    Next, we show that $T_e=\{(\bs{p},e)\}$. Assume that $(\bs{u},e)\in T_e$. Then, by definition, 
    \[
    \alpha_i(\bs{u},e)\geq \begin{cases}
     1, \quad \text{if } i\in U\\
     0, \quad \text{if } i\notin U.
     \end{cases}
    \]
    In particular, $\alpha_i(\bs{u}-\bs{p},0)\geq 0$ for all $1\leq i\leq s$ and hence, $(\bs{u}-\bs{p},0)\in C(P)$. Since the origin is the only point of $C(P)$ at height $0$, it follows that $\bs{u}=\bs{p}$. 
    The proof of \Cref{lem:transfer} further shows that the generators of $\KK_\omega[P]$ correspond to the points in the half-open chimney fibers over the generators of $T$. Since $\alpha_i(\bs{p},e)=1$ for $i\in U$, the half-open chimney fiber of $(\bs{p},e)$ consists of the single point $(\bs{p},e,1,\ldots,1)$. It follows that $\KK_\omega[P]$ is generated by $x^{(\bs{p},e,1,\ldots,1)}$ as a $\KK[C_\omega(P)]$-module.
    
    The last statement follows from \Cref{cor:MsequenceIDP}.
\end{proof}
We want to remark that \Cref{rem:Multiplication by positive forms ok} guarantees that $\KK_\omega[P]$ is still generated in a single degree $e$ (if $U\neq\emptyset$) if we multiply the weight in the previous proposition  by additional integral linear forms strictly positive on $C(P)\setminus\{\mathbf0\}$. However, there might be more than one generator. In particular, this only implies that the weighted $h^\ast$-vector is a  shifted sum of $M$-sequences  in this more general situation. 

We illustrate \Cref{prop:special point} with an example.
\begin{example}
    Consider the unit square $P=[0,1]^2.$ Note that $P$ is IDP. Its cone has primitive facet forms
    \[
    \alpha_1=x_1,\qquad \alpha_2=x_2,\qquad
    \alpha_3=x_3-x_1,\qquad \alpha_4=x_3-x_2.
    \]
    Let $U=\{1,2\}$ and $ \omega=\alpha_1\alpha_2=x_1x_2$. The point $(\bs{p},e)=(1,1,1)$ satisfies
    \[
    (\alpha_1,\alpha_2,\alpha_3,\alpha_4)(1,1,1) = (1,1,0,0)
    \]
    and we can apply \Cref{prop:special point} with $e=1$. The half-open chimney module $\KK_\omega[P]$ is generated by $x^{(1,1,1,1,1)}$ as $\KK[C_\omega(P)]$-module. The weighted Ehrhart polynomial is equal to 
    \[
    L_{P,\omega}(x_3) =\sum_{x_1,x_2=0}^{x_3}x_1x_2 =\left(\frac{x_3(x_3+1)}2\right)^2.
    \]
    and hence 
    \[
    \Ehr_{P,\omega}(z) =\frac{z+4z^2+z^3}{(1-z)^5},
    \qquad
    h^\ast_{P,\omega}(z)=z+4z^2+z^3.
    \]
    The sequence $(1,4,1)$ is easily checked to be an $M$-sequence, as predicted by \Cref{prop:special point}.
\end{example}

One might wonder once more whether the assumption in \Cref{prop:special point} that the polytope has the integer decomposition property is really needed for the $M$-sequence conclusion. The next example shows that this is even needed if one restricts to lattice simplices.

\begin{example}\label{ex:Reeve}
    Consider Reeve's tetrahedron
    \[
    P = \conv((0,0,0),(1,0,0),(0,1,0),(1,1,2)).
    \]
    This simplex is not IDP, because $(1,1,1) \in 2P \cap \ZZ^3$ cannot be expressed as the sum of two lattice points of $P$. Its primitive facet forms are 
    \begin{align*}
        \alpha_1(x_1,x_2,x_3,x_4) = x_3, &\hspace{1em} \alpha_2(x_1,x_2,x_3,x_4) = 2x_1-x_3 \\ \alpha_3(x_1,x_2,x_3,x_4) = 2x_2-x_3, &\hspace{1em} \alpha_4(x_1,x_2,x_3,x_4) = 2x_4-2x_1-2x_2+x_3.
    \end{align*}
    Set $U=[4]$ and $\omega = \alpha_1\alpha_2\alpha_3\alpha_4 \in R_P$. At the lattice point $(\bs{p},e) = (1,1,1,2)$ we have $\alpha_i(\bs{p},e) = 1$ for every $i \in [4]$. Hence all conditions of \Cref{prop:special point} except IDP are satisfied. 
    The weighted $h^\ast$-polynomial of $P$ is given by
    \[
    h^\ast_{P,\omega}(z) = z^2(1 + 4z + 22z^2 + 4z^3 + z^4).
    \]
    Even after removing the initial zero entries, the resulting vector 
    \[
    (h^\ast_{P,\omega,2},\dots,h^\ast_{P,\omega,7}) = (1,4,22,4,1,0)
    \]
    is not an $M$-sequence, because a standard graded algebra with a four-dimensional degree-one component has degree-two dimension at most $10$.
\end{example}

Again, we list two nice situations in which \Cref{prop:special point} can be applied.

\begin{corollary}\label{cor:unimodular and Gorenstein}
    \Cref{prop:special point} can be applied in the following two cases:
    \begin{itemize}
        \item[(1)] $P$ is a unimodular simplex and $\omega=\prod_{i\in U}\alpha_i^{m_i}$ for any $U\subseteq [d+1]$ and $m_i\in \NN_{>0}$; 
        \item[(2)] $P$ is Gorenstein and IDP, and $\omega=\alpha_1^{m_1}\cdots \alpha_s^{m_s}$ with $m_i\in \NN_{>0}$ contains all generators of $C(P)^\vee$. 
    \end{itemize}
    In case (1), $\KK_\omega[P]$ is generated in degree $|U|$. In case (2), $\KK_\omega[P]$ is generated in degree $\codeg(P)$ as $\KK[C_\omega(P)]$-module. In both cases, $\KK_\omega[P]$ is principal, i.e., generated by a single generator and the weighted $h^\ast$-vectors are $M$-sequences after the removal of initial $0$s.
\end{corollary}

\begin{proof}
    First assume that $P=\conv(\bs{v}_1,\ldots,\bs{v}_{d+1})$ is a unimodular simplex. For $1\leq i\leq d+1$, let $F_i$ denote the facet of $P$, that is opposite $\bs{v}_i$ and let $\alpha_i$ be the primitive (inner) facet normal of $C(P)$ corresponding to $F_i$. 
    Let $U\subseteq [d+1]$. Consider the point $\bs{p}=\sum_{j\in U}(\bs{v}_j,1)\in C(P)\cap \ZZ^{d}\times \{|U|\}$. Using that~--~due to unimodularity of $P$~--~$\alpha_j(\bs{v}_i,1)=\delta_{ij}$, we obtain
    \[
    \alpha_i(\bs{p})=\sum_{j\in U}\alpha_i(\bs{v}_j,1)=\begin{cases}
    1, \quad &\text{if }i\in U\\
    0, \quad &\text{if } i\notin U.
    \end{cases}
    \]
    Since the point $\bs{p}$ fulfills the assumptions of \Cref{prop:special point}, the claim follows.
    % Moreover, note that $p$ is the unique lattice point in $C(P)\cap \left (\ZZ^d\times \{|U|\}\right)$ that is not contained in any of the facets corresponding to $F_i$ with $i\in U$. This last statement shows that $\KK_\omega[P]$ has a single generator. 
    
    Now assume that $P$ is Gorenstein and IDP and let $e$ be the codegree of $P$. By definition,  there exists a point $\bs{p}\in (eP)^\circ \cap \ZZ^d$ such that $\alpha_j(\bs{p})=1$ for $1\leq j\leq s$. Hence, $\bs{p}$  satisfies the conditions from \Cref{prop:special point}.% Being $eP$ reflexive implies that $p$ is the unique lattice point in $eP\setminus \partial(eP)$, which in particular means that $\KK_\omega[P]$ is principal.

    %To see why the last statement holds, it suffices to note that the decomposition from  \Cref{prop:sum of Msequences} has just one summand, if $\KK_\omega[P]$ is principal.
\end{proof}

\Cref{ex:Reeve} shows that \Cref{cor:unimodular and Gorenstein} does not necessarily hold for Gorenstein polytopes. 
We also want to remark that \Cref{cor:unimodular and Gorenstein} (2) can also be deduced by combining \Cref{lem:transfer} and \eqref{eq:Gorenstein}. One could also ask, if \Cref{cor:unimodular and Gorenstein} (2) generalizes to level polytopes. The next statement shows that this is indeed the case and it even shows that this is the only \emph{good} case if all facet forms occur in the weight.

\begin{proposition}\label{prop:level}
    Let $P\subseteq\RR^d$ be a $d$-dimensional lattice polytope of codegree $e$. Let
    \[
    C(P)=\{\bs{u}\in \RR^{d+1}~:~\alpha_j(\bs{u})\geq 0 \textnormal{ for } 1\leq j\leq s\},
    \]
    where $\alpha_1,\ldots,\alpha_s$ are the linear forms given by the primitive inner facet normals. Let $\omega=\alpha_1^{m_1}\cdots \alpha_s^{m_s}\in R_P$ be a degree $m$-weight (with $m_i\in \NN_{>0}$). Then, $P$ is level if and only if $\KK_\omega[P]$ is generated in degree $e$ as $\KK[C_\omega(P)]$-module. 
    If, additionally, $P$ is IDP, then $(1,h^\ast_{P,\omega,e+1},\ldots,h^\ast_{P,\omega,d+m})$ is an $M$-sequence.
\end{proposition}

\begin{proof}
    Throughout this proof, we use the notation from \Cref{lem:transfer}.
    If all facet forms are present in the weight $\omega$, it follows that $T=C(P)^\circ\cap \ZZ^{d+1}$. By \Cref{lem:transfer} it follows that $\KK_\omega[P]$ is generated in degree $e$ if and only if 
    \[
    C(P)^\circ\cap \ZZ^{d+1}=\{(\bs{v},e)~:~(\bs{v},e)\in C(P)^\circ\cap \ZZ^{d+1}\}+\left(C(P)\cap \ZZ^{d+1}\right).
    \]
    The last equation is the same as \eqref{eq:level}, which is the definition of levelness.
    The last claim follows via \Cref{lem:transfer} and \Cref{cor:MsequenceIDP}.
\end{proof}

The last criterion for single degree generation of $\KK_\omega[P]$ is via unimodular triangulations (if existent).
\begin{proposition}\label{prop:unimodular}
    Let $P\subseteq\RR^d$ be a $d$-dimensional lattice polytope. Let $\omega=\ell_1\cdots\ell_m\in R_P$ be a degree $m$-weight, whose linear factors take non-negative integral values on the lattice points of $C(P)$. Let $\mathcal{T}$ be a  triangulation of $P$. Let
    \[
    \mathcal{T}_0\coloneqq \{F\in \mathcal{T}~:~\text{for all } i \text{ there exists } \bs{x} \in F \text{ such that }\ell_i(\bs{x},1)\neq 0 \}
    \]
    and let $\mathcal{T}_{0,\min}\coloneqq\{F\in \mathcal{T}_0~:~G\notin\mathcal{T}_0\text{ for all } G\in \mathcal{T} \text{ with } G\subsetneq F\}$ be the set of inclusion-minimal faces of $\mathcal{T}_0$. If there exists $e\in \NN$ such that $|F|=e$ for all $F\in \mathcal{T}_{0,\min}$ and all simplices in $\mathcal{T}_0$ are unimodular, then $\KK_\omega[P]$ is generated in degree $e$ as $\KK[C_\omega(P)]$-module. In particular, $(1,h^\ast_{P,\omega,e+1},\ldots,h^\ast_{P,\omega,d+m})$ is an $M$-sequence.
\end{proposition}

\begin{proof}
    First note that $P$ is IDP as it admits a unimodular triangulation.

    By \Cref{lem:transfer} it is enough to show that $T=\{(\bs{v},t)\in C(P)\cap \ZZ^{d+1}~:\ell_i(\bs{v},t)\geq 1 \text{ for all } i\}$ is generated in degree $e$. Let $(\bs{v},t)\in T$. Observe that the  unimodular triangulation $\mathcal{T}$ induces a triangulation of $C(P)$ (by taking the cones of the simplices in $\mathcal{T}$). Hence, there exists a $d$-simplex $F\in \mathcal{T}$ such that $(\bs{v},t)\in C(F)$. Since $F$ is a unimodular simplex, it follows that $(\bs{v},t)=\sum_{\bs{u}\in F\cap \ZZ^d}\lambda_{\bs{u}} (\bs{u},1)$ for some $\lambda_{\bs{u}}\in \NN$ with $\sum_{\bs{u}\in F\cap \ZZ^d}\lambda_{\bs{u}}=t$. Since $\ell_i(\bs{v},t)\geq 1$ for all $i$, it follows that $\conv(\bs u\in F~:~\lambda_{\bs u}>0)\in \mathcal T_0$. Hence, there exists $G\in \mathcal{T}_{0,\min}$ such that $G\subseteq F\cap\{u\in F~:~\lambda_{\bs u}>0\}$. Since $|G|=e$, this implies
    \[
    (\bs{v},t)=\underbrace{\sum_{\bs{u}\in G\cap \ZZ^d} (\bs{u},1)}_{\in T_e}+\underbrace{\left(\sum_{\bs{u}\in F\cap \ZZ^d}\lambda_{\bs{u}} (\bs{u},1)-\sum_{\bs{u}\in G\cap \ZZ^d} (\bs{u},1)\right)}_{\in C(P)\cap \ZZ^{d+1}}\in T_e+\left(C(P)\cap \ZZ^{d+1}\right).
    \]
    The reverse inclusion is immediate. Thus, $T=T_e+(C(P)\cap\ZZ^{d+1})$. Since $P$ is IDP, \Cref{lem:transfer} proves the first claim. 
    
    The last statement is again a consequence of \Cref{cor:Msequence}.
\end{proof}
We note that \Cref{prop:unimodular} can be seen as a relative version of the \emph{level triangulation} criterion in \cite{BrunsGubeladzeTrung1997} (see Corollary 1.2.6. therein).

\subsubsection{Polytopes without the integer decomposition property}\label{subs:nonIDP}
In view of the results of the previous subsection, it is natural to ask whether the weighted $h^\ast$-vector being a shifted sum of $M$-sequences already forces the chimney module to be generated in a single degree. 

We start with two situations in which generation in a single degree is closely related to the integer decomposition property.
 The first shows that an appropriate converse of \Cref{cor:IDP 1} (2) is true.
\begin{lemma}
    Let $P\subseteq\RR^d$ be a $d$-dimensional lattice polytope. Let $m>0$ and let $\omega\in R_P$ be a homogeneous degree $m$-weight whose linear factors take strictly positive  integral values on $C(P)\setminus\{\bs 0\}$. Then, $\KK_\omega[P]$ is generated in a single degree as $\KK[M_1]$-module if  and only if $P$ has the integer decomposition property. Moreover, the generating degree is equal to $1$.
\end{lemma}

\begin{proof}
    If $P$ is IDP, the claim is \Cref{cor:IDP 1}. 

    Conversely, assume that $\KK_\omega[P]$ is generated in a single degree over $\KK[M_1]$. Since $P$ is a lattice polytope and every factor of $\omega$ is strictly positive on $C(P)\setminus\{\bs 0\}$, it follows that $\KK_\omega[P]$ is generated in degree $1$, i.e., $e=1$.
    Consider $(\bs u,t)\in C(P)\cap\ZZ^{d+1}$. Evaluating any factor of $\omega$ at $(\bs u,t)$ gives a positive value, by assumption. Hence, $x^{(\bs u,t,\mathbf1)}\in\KK_\omega[P]$. Since $\KK_\omega[P]$ is generated in a single degree as $\KK[M_1]$-module, it follows that there exist $\bs p_1,\ldots,\bs p_t\in P\cap \ZZ^d$ such that 
    \[
    x^{(\bs u,t,\mathbf1)}=\prod_{i=1}^tx^{(\bs p_i,1,\bs \mu_i)}
    \]
    with $x^{(\bs p_i,1,\bs \mu_i)}\in \KK[M_1]$. In particular, $(\bs u,t)=(\bs p_1,1)+\cdots +(\bs p_t,1)$, which shows that $P$ is IDP.\end{proof}

    There is another situation in which generation of the chimney module in one degree over $\KK[C_\omega(P)]$ forces the polytope to have the integer decomposition property.

\begin{proposition}
    Let $P\subseteq\RR^d$ be a $d$-dimensional lattice polytope. Let $\omega\in R_P$ be a homogeneous degree $m$-weight whose linear factors take non-negative integral values on $C(P)$. Assume that $\KK_\omega[P]$ is generated in a single degree $e$ as a $\KK[C_\omega(P)]$-module. If 
    \[
    h^\ast_{P,\omega}(z)=z^e(1+bz+cz^2)
    \]
    with $0\leq c\leq b $, then $\KK[M_1]=\KK[C_\omega(P)]$. In particular, the chimney polytope $P_\omega$ is IDP, which implies that so is $P$.
\end{proposition}

\begin{proof}
    Since $h^\ast_{P,\omega,e}=1$, we know that $\KK_\omega[P]$ is generated by a single generator of degree $e$ as a $\KK[C_\omega(P)]$-module. It follows that $\KK_\omega[P]\cong\KK[C_\omega(P)](-e)$. Being the toric ring of the chimney polytope $P_\omega$, the algebra $\KK[C_\omega(P)]$ is a semi-standard graded Cohen-Macaulay domain  with Hilbert series $\frac{1+bz+cz^2}{(1-z)^{d+m+1}}$. We can assume that $\KK$ is algebraically closed, since both the Hilbert series and generation of $\KK_\omega[P]$ in a single degree will not change when passing to the algebraic closure. \cite[Theorem 1.1]{KatthaenYanagawa2022} implies that $\KK[C_\omega(P)]$ is standard graded, i.e., $\KK[C_\omega(P)]=\KK[M_1]$. This is equivalent to $P$ being IDP.
\end{proof}

The next example shows that there exist lattice polytopes that are not IDP and weight functions such that the weighted $h^\ast$-vector is a shifted sum of $M$-sequences.
\begin{example}\label{ex:nonIDP}
    We consider again Reeve's tetrahedron 
    \[
    P=\conv(0,\bs{e}_1,\bs{e}_2,(1,1,2))
    \]
    with weight function $\omega=x_3(2x_1-x_3)$. The weighted $h^\ast$-polynomial can be computed to be 
    \[
    h^\ast_{P,\omega}(z)=z^2(5+2z+z^2) =z^2\left((1+2z+z^2)+4\right).
    \]
    The sequence $(5,2,1)$ is a sum of five $M$-sequences with common shift 2. Indeed, one can verify that the half-open chimney module $\KK_\omega[P]$ is generated by 
    \[
    \left\{x^{(1,1,1,2,1,1)}\right\}
    \;\cup\;
    \left\{x^{(2,1,2,2,r,s)}~:1\leq r,s\leq 2\right\}
    \]
    as a $\KK[M_1]$-module.
\end{example}

This example motivates the following more general situation which does not require the polytope to be IDP in order to guarantee the weighted $h^\ast$-vector to be a shifted sum of $M$-sequences.

\begin{proposition}\label{prop:Msequence not IDP}
    Let $P=\conv(\bs{v}_0,\ldots,\bs{v}_d)$ be a lattice simplex whose facets are unimodular, and suppose
    \[
    h_P^\ast(z)=1+c z^a.
    \]
    Let $\alpha_i$ be the primitive facet normal opposite $\bs{v}_i$. For a subset $ U\subseteq\{0,\ldots,d\}$ with $|U|=a$,  set
    \[
    \omega=\prod_{i\in U}\alpha_i^{m_i},
    \qquad \text{ where } m_i>0
    \]
    and set $m=\sum_{i\in U}m_i$. Then $\KK_\omega[P]$ is generated in degree $a$ over $R=\KK[M_1]$. In particular, $(1,h^\ast_{P,\omega,a+1},\ldots h^\ast_{P,\omega,d+m})$ is an $M$-sequence.
\end{proposition}

\begin{proof}
    The idea is to use the half-open fundamental parallelepiped $\mathcal{F}_P$. Since every facet of $P$ is unimodular, every non-zero lattice point of $\mathcal{F}_P$ lies in $C(P)^\circ$. Moreover, since $h_{P,i}^\ast$ counts the lattice points in $\mathcal{F}_P$ at height $i$, the assumption on $h^\ast_P(z)$ implies that all such points  lie at height $a$.

    We now show that every point of $T$ is equal to a sum of  a non-negative integral combination of the ray generators $(\bs v_i,1)$ and  $\sum_{i\in U}(\bs v_i,1)$ or a lattice point of $\mathcal F_P$ at height $a$. For this, let $\bs{u}\in T$. Then, there exist $\bs{p}\in \mathcal{F}_P\cap \ZZ^{d+1}$ and $\lambda_0,\ldots,\lambda_d\in \NN$ such that
    \[
    \bs{u}=\bs{p}+\lambda_0(\bs{v}_0,1)+\cdots +\lambda_d (\bs{v}_d,1).
    \]
    If $\bs{p}\neq0$, then $\bs{p}$ has positive weight, $\bs{p}\in T_a$ and $\lambda_0(\bs{v}_0,1)+\cdots +\lambda_d (\bs{v}_d,1)$ is a sum of points at height $1$.
    If $\bs{p}=0$, then, since $\alpha_i(\bs{u})\geq 1$ for $i\in U$, it follows that $\lambda_i\geq 1 $ for $i\in U$. Let $\bs{p}_0=\sum_{i\in U}(\bs{v}_i,1)$ and $\bs{u}_0=\bs{u}-\bs{p}_0$. Then $\bs{p}_0$ has positive weight,  height $|U|=a$ and $\bs{u}_0$ is a sum of points at height $1$. The claim follows. 
    It now follows from the proof of \Cref{lem:transfer} that $\KK_\omega[P]$ is generated in degree $a$ over $\KK[M_1]$. The last statement is again a consequence of \Cref{cor:Msequence}. 
\end{proof}

It is easily seen that \Cref{ex:nonIDP} fulfills the conditions of the previous proposition.

\subsection{Squares of single-form weights and weight functions in $S_P$} In order to discuss $M$-sequence properties of $h^\ast_{P,\omega}$ for the larger class of weight functions $S_P$, one can directly use the machinery developed in  \Cref{subsect:weight in S_P}. A sufficient condition is that all  full-dimensional chamber polytopes are lattice polytopes and that their relative toric  face modules are generated in a common degree over their respective degree-one subalgebras. In this case, the weighted $h^\ast$-polynomials of the chamber polytopes are shifted sums of $M$-sequences with a common shift. The chamber decomposition then gives
the same conclusion for $h^\ast_{P,\omega}$ (see \Cref{cor:weights in S_P properties of h}).
We provide several situations where this can be guaranteed. The first strengthens  the already mentioned Theorem 3.3 from \cite{BajoDavis+2024} for lattice polygons under an additional hypothesis on the chamber decomposition.
\begin{theorem}\label{thm:square dim 2}
    Let $P\subseteq\RR^2$ be a lattice polygon and let  $\ell$ be a non-zero integral linear form such that
    the line $\{\bs x~:~\ell(\bs x,1)=0\}$ contains two distinct lattice points of $\partial P$. Then, $(1,h_{P,\ell^2,2}^\ast,\ldots,h_{P,\ell^2,4})$ is an $M$-sequence. In particular, $h^\ast_{P,\ell^2}$ is non-negative.
\end{theorem}
We want to remark that in the previous statement, the weighted $h^\ast$-vector of $P$ with respect to $\ell^2$ is of the form $(0,h_{P,\ell^2,1}^\ast,\ldots,h_{P,\ell^2,4})$. 

\begin{proof}
    By construction, $\ell$ cuts $P$ into at most two chamber polytopes $P_{(\ell,\ell)}^{-}$ and $P_{(\ell.\ell)}^+$ which are both lattice polygons.  Since every lattice polygon is IDP, it follows from \Cref{cor:IDP 1}, that $\KK_{(-\ell)^2}[P_{(\ell,\ell)}^-]$ and $\KK_{\ell^2}[P_{(\ell,\ell)}^+]$ are generated in degree $1$ and, in particular, so is their direct sum. The claim now follows from \Cref{prop:gradedModule}
\end{proof}

We can use exactly the same argument as in the previous proof to generalize \Cref{thm:square dim 2} to arbitrary dimensions and arbitrary even powers of linear forms.

\begin{theorem}\label{thm:powers}
    Let $P\subseteq\RR^d$ be a $d$-dimensional lattice polytope and let  $\ell$ be an integral linear form. If the two chamber polytopes $P_{\ell}^-$ and $P_{\ell}^+$ are lattice polytopes that are IDP, then $(1,h_{P,\ell^{2k},2}^\ast,\ldots,h_{P,\ell^{2k},d+2k})$ is an $M$-sequence for any $k\geq 1$. In particular, $h^\ast_{P,\ell^{2k}}$ is non-negative.
\end{theorem}
\begin{proof}
    The proof is verbatim the same as for \Cref{thm:square dim 2} by noting that the chamber decomposition for the weight $\ell^{2k}$ is the same as the one for $\ell^2$. It only consists of the two maximal chambers $P_{\ell^2}^-$ and $P_{\ell^2}^+$ (which might be empty).
\end{proof}

\begin{remark}\label{rem:mixture S_P}
    With the criteria from \Cref{subs:algebraicR_P} (in particular, \Cref{prop:common zero face,prop:special point}, \Cref{cor:unimodular and Gorenstein}, \Cref{prop:level} and \Cref{prop:unimodular}), it is possible to construct situations that allow to deduce that the weighted $h^\ast$-vector is a sum of $M$-sequences, even for weights in $S_P$. The underlying principle is that all chamber polytopes satisfy one of the criteria with the same generator degree of their relative toric face modules. To make this more precise, let $P$ be a lattice polytope and let $\omega=s_1\cdots s_m\in S_P$, where $s_i$ is an integral linear form. 
    If the chamber polytopes are lattice polytopes and their relative toric face modules are generated in a common degree $e$ over their respective degree-one subalgebras, then, by \Cref{cor:Msequence}, the weighted $h^\ast$-vector of each chamber polytope is a sum of $M$-sequences with shift $e$. Since  \Cref{cor:weights in S_P properties of h} implies that $h^\ast_{P,\omega}$ is just the sum of the weighted $h^\ast$-vectors of the chamber polytopes, it follows that $h^\ast_{P,\omega}$ is a sum of $M$-sequences as well. 
    The criteria from \Cref{subs:algebraicR_P} can therefore be applied chamberwise, provided their hypotheses hold and the generating degrees agree. The preceding two theorems, \Cref{thm:square dim 2} and \Cref{thm:powers}, give particularly simple instances of this principle.
    % Two more special cases that are nice and follow directly from \Cref{cor:unimodular and Gorenstein} are the following:
    % \begin{itemize}
    % \item All chamber polytopes are IDP and $\omega$ is a product of linear forms that are either strictly positive on $C(P)$ or such that they do not contain any lattice points of $C(P)$.
    % \item All chamber polytopes are unimodular simplices 

    % {\color{blue}M: diskutieren, inwiefern wir das wollen.}
    % \end{itemize}
\end{remark}

It is well-known (see e.g., \cite{BajoDavis+2024}) that any homogeneous  degree $m$-weight in $S_P$ can be written as a sum of a monomial in the generators of the dual cone $C(P)^\vee$ times a square of a product of linear forms. However, such a representation is not unique and there might also exist representations requiring fewer summands. Different decompositions might lead to different denominators of the chamber polytopes. In particular, it might be possible to deduce non-negativity of the weighted $h^\ast$-vector from a particular decomposition but not from another. The following examples make this issue of different decompositions more precise.
\begin{example}
    Consider $P=[0,\frac{1}{2}]^2$. The cone over $P$ has the hyperplane description
    \[
    C(P)=\{(x_1,x_2,x_3)\in \RR^3~:~x_1\geq 0,\, x_2\geq 0,\,x_3-2x_1\geq0,\,x_3-2x_2\geq 0\}.
    \]
    The degree $4$-weight $\omega=(x_1-x_2)^2(x_1+x_2)(x_1+4x_2)$ is non-negative on $C(P)$ and hence belongs to $S_P$. Indeed, we even have $x_1+x_2,x_1+4x_2\in R_P$. We now analyze different decompositions.
    \begin{itemize}
        \item[(1)] The chamber decomposition with respect to $x_1-x_2,x_1+x_2$ and $x_1+4x_2$ consists of the two chambers: $P^+=\conv((0,0), (\frac{1}{2},0),(\frac{1}{2},\frac{1}{2}))$ and $P^-=\conv((0,0), (0,\frac{1}{2}),(\frac{1}{2},\frac{1}{2})$, which both have denominator $2$. In particular, \Cref{thm: non-negativity S_P} implies that $h^\ast_{P,\omega}\geq 0$ coefficientwise.
        \item[(2)] Writing $\omega=(x_1-x_2)^2(x_1-2x_2)^2+9x_1x_2(x_1-x_2)^2$, we need to look at two chamber decompositions corresponding to the two summands. For the first summand the relevant hyperplanes are $x_1=x_2$ and $x_1=2x_2$. They subdivide $P$ into the three triangles $\conv((0,0),(0,\frac{1}{2}),(\frac{1}{2},\frac{1}{2}))$, $\conv((0,0),(\frac{1}{2},\frac{1}{2}),(\frac{1}{2},\frac{1}{4}))$ and $\conv((0,0),(\frac{1}{2},0),(\frac{1}{2},\frac{1}{4}))$. Since the latter two have denominator $4$ (which does not divide $2$), we can not conclude non-negativity of $h^\ast_{P,\omega}$ via \Cref{thm: non-negativity S_P}. Note also that the considered decomposition uses the dual generators of $C(P)^\vee$ and squares of linear forms.
        \item[(3)] We can rewrite the first decomposition as a sum of products of dual generators of $C(P)^\vee$ times a square and obtain:
        $\omega=x_1^2(x_1-x_2)^2+5x_1x_2(x_1-x_2)^2+4x_2^2 (x_1-x_2)^2$. Since the chamber decomposition is the same as in (1), we can again deduce non-negativity of the weighted $h^\ast$-vector.
    \end{itemize}
\end{example}
The previous example also shows that if a polytope admits a chamber decomposition with respect to a weight $\omega$ without \emph{bad} denominators, then this chamber decomposition can be realized by a decomposition of $\omega$ as a sum of terms, each consisting of a monomial in the generators of the dual cone $C(P)^\vee$ times a square of a product of linear forms, by just rewriting a non-negative linear form on $C(P)$ as a positive linear combination of the generators of $C(P)^\vee$.

At this point, it is worth emphasizing once again that the generation of the relative toric face  module in degree 1 is merely a sufficient, but by no means a necessary condition for non-negativity. This is also demonstrated by the following example.

\begin{example}
    Consider $P=[0,2]$ and $\omega(x_1,x_2) = x_1(2x_2-x_1)(x_1-x_2)^2 \in S_P\setminus R_P$ (observe that $\omega(1,1) = 0$ for $(1,1) \in C(P)^\circ$, while $\omega$ is not identically zero). Direct summation gives
    \begin{align*}
        \Ehr_{P,\omega}(z) &= \sum_{x_2 \geq 0} \sum_{x_1=0}^{2x_2} x_1(2x_2-x_1)(x_1-x_2)^2 z^{x_2} \\ &= \sum_{x_2 \geq 0} \frac{x_2(x_2-1)(x_2+1)(2x_2-1)(2x_2+1)}{15} z^{x_2} \\ &= \frac{6z^2 + 20z^3 + 6z^4}{(1-z)^6}.
    \end{align*}
    However, neither chamber relative toric face module is generated in degree $1$. The $\omega$-chambers of $P$ are $P_\omega^{-} = [0,1]$ and $P_\omega^{+} = [1,2]$. Since $C(P_\omega^{-}) = \{(x_1,x_2) ~:~ x_2 \geq 0,~0 \leq x_1 \leq x_2\}$, the corresponding set in \Cref{lem:transfer} is 
    \begin{align*}
        T^{-} &= \{(x_1,x_2) \in C(P_\omega^{-}) \cap \ZZ^2 ~:~ x_1 \geq 1,~2x_2-x_1 \geq 1,~x_2-x_1 \geq 1\} \\ &= \{(x_1,x_2) \in \ZZ^2 ~:~ x_2 \geq 2,~1\leq x_1 \leq x_2-1\}.
    \end{align*}
    At height $x_2=1$, the inequalities would require $1 \leq x_1 \leq 0$. Thus $(T^{-})_1 = \emptyset$. However, $(1,2) \in T^{-}$, because the four factors have values $(1,3,1,1)$. Consequently,
    \[
    T^{-} \neq (T^{-})_1 + (C(P_\omega^{-})\cap\ZZ^2) = \emptyset.
    \]
    Condition (3) of \Cref{lem:transfer} fails for $e=1$, so $\KK_{\omega_{-}}[P_\omega^{-}]$ is not generated in degree $1$. Similarly,
    \[
    T^{+} \neq (T^{+})_1 + (C(P_\omega^{+})\cap\ZZ^2) = \emptyset,
    \]
    proving that $\KK_{\omega_{+}}[P_\omega^{+}]$ is not generated in degree $1$ either.
    In fact, using that 
    \[
    T^-=(1,2)+\bigl(C([0,1])\cap\ZZ^2\bigr),
    \]
    and that $P_\omega^{-}$ is IDP, it follows from \Cref{lem:transfer} that $\KK_{\omega_{-}}[P_\omega^{-}]$ (and, by symmetry, also $\KK_{\omega_{+}}[P_\omega^{+}]$) is  generated in degree $2$ over its degree-one subalgebra.  Direct computation gives
    \[
    h^\ast_{P_\omega^\pm,\omega_\pm}(z)
    =3z^2+10z^3+3z^4.
    \]
    Thus the example also illustrates a common generating
    degree greater than $1$. In particular, 
    \[
    h^\ast_{P,\omega}(z)
    =z^2\bigl((1+15z+z^2)+5(1+z+z^2)\bigr),
    \]
    so its coefficient vector is a shifted sum of six
    $M$-sequences with common shift $2$.
\end{example}

\begin{remark}
    The results from \Cref{sec:M sequence} always required the individual linear factors of the weights to take integral values on $C(P)$. This can always be achieved for rational linear factors by  multiplying each factor by  the least  common multiple of its coefficient denominators.
    More precisely, let $\omega=\ell_1^{\alpha_1}\cdots \ell_r^{\alpha_r}$, where the $\ell_i$ are rational linear forms. Then, $\omega=c \widetilde{\omega}$ for some $c>0$, where $\widetilde{\omega}=\widetilde\ell_1\cdots\widetilde\ell_m$ has integral linear factors. Since $h^\ast_{P,\omega}=c\cdot h^\ast_{P,\widetilde{\omega}}$, the results from \Cref{sec:M sequence}, applied to $\widetilde{\omega}$, translate into corresponding statements for the rescaled numerator $c^{-1}h^\ast_{P,\omega}$. The same argument also applies to products of linear forms in  $S_P$. For instance, \Cref{cor:IDP 1} implies that $(1,h_{P,\widetilde{\omega},2}^\ast,\ldots,h_{P,\widetilde{\omega},d+m}^\ast)$ is an $M$-sequence. Though, this does not mean that $(1,h^\ast_{P,\omega,2},\ldots, h_{P,\omega,d+m}^\ast)$ is an $M$-sequence, it implies that so is $\frac{1}{c}(c,h^\ast_{P,\omega,2},\ldots, h_{P,\omega,d+m}^\ast)$. Any coefficientwise non-negativity result  for $h^\ast_{P,\widetilde{\omega}}$ directly translates into a non-negativity result for $h^\ast_{P,\omega}$.
\end{remark}

%%%--------------------------------------------------------------------------------%%%
%%%                           S E C T I O N     6                                  %%%
%%%--------------------------------------------------------------------------------%%%
\section{Monotonicity and weighted Betke-McMullen Theorem}\label{sec:Monotonicity BM}

%%%--------------------------------Subsection -------------------------------------%%%
\subsection{Extensions of previous results on monotonicity}\label{subs:monotonicity R_P}

Theorem 2.8 in  \cite{BajoDavis+2024} generalizes Stanley's $h^\ast$-monotonicity to weighted $h^\ast$-vectors and weight functions in $R_P$. It is natural to ask if this can also be achieved via our algebraic interpretation. The goal of this section is to show that this is indeed the case. To simplify the discussion, and since we are not aiming at reproving the results in \cite{BajoDavis+2024} but rather at demonstrating the usefulness of our interpretation, we will restrict our attention to lattice polytopes of the same dimension. In this setting, we are able to extend the monotonicity statement by allowing an additional monotonicity of the weight functions.
\begin{theorem}\label{thm:monotonicity}
    Let $P,Q\subseteq\RR^d$  be $d$-dimensional lattice polytopes with $P\subseteq Q$. Let $\omega_P=\ell_{P,1}\cdots\ell_{P,m}\in R_P$ and $\omega_Q=\ell_{Q,1}\cdots\ell_{Q,m}\in R_Q$ be degree $m$-weights whose factors take non-negative integral values on the lattice points of $C(P)$ and $C(Q)$, respectively.
    If for all $1\leq i\leq m$ we have $\ell_{P,i}\leq \ell_{Q,i}$ on $P\times \{1\}$, then
    \[
    h^\ast_{P,\omega_P}(z)\preceq h^\ast_{Q,\omega_Q}(z),
    \]
    where $\preceq$ means coefficientwise inequality.
\end{theorem}

\begin{proof}
    We only sketch the proof since it is very similar to the proof of monotonicity for $h$-vectors of Cohen-Macaulay complexes by Stanley \cite[Theorem 2.1]{Stanley1993}. We may assume that $\KK$ is an infinite field.
    Let $\Sigma_P$ be a lattice triangulation of $C_{\omega_P}(P)$ and let $\Sigma_{P,0}$ be its restriction to $C_0(P)$, i.e., $\Sigma_{P,0}=\{F\in \Sigma_P~:~F\subseteq C_0(P)\}$. Since $ C_{\omega_P}(P)\subseteq C_{\omega_Q}(Q)$, we can extend $\Sigma_P$ to a lattice triangulation $\Sigma_Q$ of $C_{\omega_Q}(Q)$ (see \cite[Lemma 4.3.2]{DeLoeraRambauSantos2010}). Let $\Sigma_{Q,0}$ be the restriction of $\Sigma_{Q}$ to $C_0(Q)$. 
    Then, $(\Sigma_P,\Sigma_{P,0})$ and  $(\Sigma_Q,\Sigma_{Q,0})$ are relative fans with $\Sigma_P\subseteq \Sigma_Q$, $\Sigma_{P,0}\subseteq \Sigma_{Q,0}$ and $\Sigma_{P,0}=\Sigma_P\cap\Sigma_{Q,0}$. We now look at the toric face modules $\KK[\Sigma_P,\Sigma_{P,0}]$ and $\KK[\Sigma_Q,\Sigma_{Q,0}]$. Restricting  $\Sigma_P$ and $\Sigma_{P,0}$ to height $1$, we obtain  triangulations of balls of dimensions $d+m$ and $d+m-1$, respectively. As such, they are  Cohen-Macaulay and \cite[Corollary~4.7]{IchimRoemer2007} implies that their toric face rings
    $\KK[\Sigma_P]$ and $\KK[\Sigma_{P,0}]$ are Cohen-Macaulay of dimensions $d+m+1$ and $d+m$,
    respectively. Applying the Depth Lemma to
    \[
    0\longrightarrow\KK[\Sigma_P,\Sigma_{P,0}]
    \longrightarrow\KK[\Sigma_P]
    \longrightarrow\KK[\Sigma_{P,0}]
    \longrightarrow0
    \]
    shows that $\KK[\Sigma_P,\Sigma_{P,0}]$ is a maximal
    Cohen-Macaulay $\KK[\Sigma_P]$-module. The same argument applies to
    $\KK[\Sigma_Q,\Sigma_{Q,0}]$.
    Since $\Sigma_{P,0}=\Sigma_P\cap\Sigma_{Q,0}$, the graded
    ring projection
    $\rho:\KK[\Sigma_Q]\twoheadrightarrow\KK[\Sigma_P]$
    restricts to a surjection $\pi:\KK[\Sigma_Q,\Sigma_{Q,0}]
    \twoheadrightarrow\KK[\Sigma_P,\Sigma_{P,0}]$  and we can regard 
    $\KK[\Sigma_P,\Sigma_{P,0}]$ as a $\KK[\Sigma_Q]$-module. 
    Since the latter is module-finite over its degree-one
    subalgebra, so is $\KK[\Sigma_Q,\Sigma_{Q,0}]$ and we can choose a linear system of parameters $\Theta$
    for $\KK[\Sigma_Q,\Sigma_{Q,0}]$. Using that $\pi$ is surjective, it follows that $\rho(\Theta)$ is also a linear system of parameters for $\KK[\Sigma_P,\Sigma_{P,0}]$.
    Finally, Cohen-Macaulayness implies that $\Theta$ and $\rho(\Theta)$ are regular sequences. 
    In particular,  $\pi$ restricts to a  surjection between the respective quotients.
    Comparing dimensions of the graded pieces, the claim follows by the same
    arguments as in the proof of \Cref{thm:M}.
\end{proof}

\begin{remark}
    We want to remark that the strengthening of Theorem 2.8 in \cite{BajoDavis+2024} can also be derived  from Theorem 2.8 and Theorem 2.6 of the same paper. Indeed, using a telescoping sum, we have
    \[
    \omega_Q-\omega_P=\prod_{i=1}^m\ell_{Q,i}-\prod_{i=1}^m\ell_{P,i}=\sum_{i=1}^m\left(\prod_{j=1}^{i-1}\ell_{P,j}\right)(\ell_{Q,i}-\ell_{P,i})\left(\prod_{j=i+1}^m\ell_{Q,j}\right).
    \]
    It follows that $\omega_Q-\omega_P$ is non-negative on $P\times \{1\}$ (and hence on $C(P)$) since the factors of every summand above are all non-negative on $P\times \{1\}$. This implies that $\omega_Q-\omega_P\in R_P$. In particular, \cite[Theorem 2.6]{BajoDavis+2024} implies that 
    \[
    h^\ast_{P,\omega_Q}(z)-h^\ast_{P,\omega_P}(z)=h^\ast_{P,\omega_Q-\omega_P}\geq 0
    \]
    and combining this with \cite[Theorem 2.8]{BajoDavis+2024} yields
    \[
    h^\ast_{P,\omega_P}(z)\preceq h^\ast_{P,\omega_Q}(z)\preceq h^\ast_{Q,\omega_Q}(z)
    \]
    as desired. 
\end{remark}

As in \Cref{subs:monotonicity R_P}, one might wonder whether our algebraic approach enables us to provide another proof of the Monotonicity Theorem for weights in $S_P$ and $S_Q$ from \cite{BajoDavis+2024}. For equal weights  $\omega_P=\omega_Q$, this is possible using the same idea as in the proof of \Cref{thm:monotonicity} combined with the chamber decomposition. Using the same arrangement for both polytopes $P\subseteq Q$, the chamber of $C(P)$ with respect to a certain sign vector then is contained in the corresponding chamber of $C(Q)$. 

It gets more complicated though if $\omega_P\neq \omega_Q$ such that $\omega_P\leq \omega_Q$ on $P$. The problem which occurs is that the chamber decompositions of $C(P)$ and $C(Q)$ might use completely different hyperplanes and it is hard to compare chambers. Still, this approach might be feasible, if one considers a common refinement of the chamber decompositions. 
However, we will not pursue this approach further and instead will prove a more general Monotonicity Theorem using Brion-Vergne-Reciprocity (\Cref{th:BrionVergneReci}).

Using similar ideas, we are able to provide the following generalization of \cite[Theorem 2.9]{BajoDavis+2024}.
\begin{theorem}\label{thm:Monotonicity general weights}
    Let $P,Q\subseteq\RR^d$ be $d$-dimensional rational polytopes with $P\subseteq Q$ and let $g$ be a common multiple of the denominators $d_P$ and $d_Q$ of $P$ and $Q$, respectively. Then, for all homogeneous polynomials $\omega_P,\omega_Q\in \RR[x_1,\ldots,x_{d+1}]$ of degree $m$ such that $0\leq \omega_P\leq \omega_Q$ on $C(P)$ and $\omega_Q\geq 0$ on $C(Q)$, we have
    \begin{equation}\label{eq: mon}
        (1+z^{d_P}+\cdots +z^{g-d_P})^{d+m+1}h^\ast_{P,\omega_P}(z)\leq (1+z^{d_Q}+\cdots +z^{g-d_Q})^{d+m+1}h^\ast_{Q,\omega_Q}(z)
    \end{equation}
    for all $z\geq 0$. In particular, if $P$ and $Q$ have the same denominator, then 
    \[
    h^\ast_{P,\omega_P}(z)\leq h^\ast_{Q,\omega_Q}(z) \quad\text{for all }z\geq 0.
    \]
\end{theorem}

\begin{proof}
    We first observe that the assumptions on $\omega_P$ and $\omega_Q$ directly imply that $L_{P,\omega_P}(n)\leq L_{Q,\omega_Q}(n)$ for all $n\in \NN$ and $L_{P^\circ,\omega_P}(n)\leq L_{Q^\circ,\omega_Q}(n)$ for all $n\in \NN_{>0}$. 
    
    Using that $(1+z^{d_P}+\cdots +z^{g-d_P})(1-z^d_P)=1-z^g$, we have
    \[ 
    (1+z^{d_P}+\cdots +z^{g-d_P})^{d+m+1}h^\ast_{P,\omega_P}(z)=(1-z^g)^{d+m+1}\Ehr_{P,\omega_P}(z)
    \]
    and accordingly for $Q$. 
    This implies
    \begin{align*}
        &(1+z^{d_Q}+\cdots +z^{g-d_Q})^{d+m+1}h^\ast_{Q,\omega_Q}(z)- (1+z^{d_P}+\cdots +z^{g-d_P})^{d+m+1}h^\ast_{P,\omega_P}(z)\\
        =& (1-z^g)^{d+m+1}\left(\Ehr_{Q,\omega_Q}(z)-\Ehr_{P,\omega_P}(z)\right)=(1-z^g)^{d+m+1}\sum_{n\geq 0}(L_{Q,\omega}(n)-L_{P,\omega}(n))z^n.
    \end{align*}
    As in the proof of \Cref{th:homogeneousWeightsPositivity}, quasipolynomiality of $L_{P,\omega_P}(z)$ and  $L_{Q,\omega_Q}(z)$ implies that $\Ehr_{P,\omega_P}(z)$ and $\Ehr_{Q,\omega_Q}(z)$ are both absolutely convergent for $|z|<1$. Hence, we can evaluate the previous expression at $z$ for $0\leq z<1$. Since $L_{P,\omega_P}(n)\leq L_{Q,\omega_Q}(n)$, this yields \eqref{eq: mon} for $0\leq z<1$. 
    
    Now let $z>1$. By \Cref{th:BrionVergneReci} we have
    \begin{align*}
        &(1+z^{d_Q}+\cdots +z^{g-d_Q})^{d+m+1}h^\ast_{Q,\omega_Q}(z)- (1+z^{d_P}+\cdots +z^{g-d_P})^{d+m+1}h^\ast_{P,\omega_P}(z)\\
        =&(z^g-1)^{d+m+1}\left(\Ehr_{Q^\circ,\omega_Q}\left(\frac{1}{z}\right)-\Ehr_{P^\circ,\omega_P}\left(\frac{1}{z}\right)\right)\\
        =&(z^g-1)^{d+m+1}\sum_{n\geq 1}(L_{Q^\circ,\omega}(n)-L_{P^\circ,\omega}(n))z^{-n}.
    \end{align*}
    Since $\Ehr_{P^\circ,\omega_P}(z)$ and $\Ehr_{Q^\circ,\omega_Q}(z)$ are absolutely convergent for $|z|<1$, we can evaluate the previous expression at $z$ for $z>1$. Using that $L_{P^\circ,\omega}(n)\leq L_{Q^\circ,\omega}(n)$, this proves \eqref{eq: mon} for $z>1$. 
    For $z=1$, the claim follows by continuity.
    
    The last statement is an immediate consequence of the first by setting $g=d_P=d_Q$.
\end{proof}

%%%--------------------------------Subsection -------------------------------------%%%
\subsection{Weighted $h^\ast$-vectors and triangulations}\label{subsec: triang}

It is classical \cite[Theorem 1]{BetkeMcMullen1985} that the $h^\ast$-polynomial of a lattice polytope $P$ can be computed via a triangulation of $P$. In particular, if $P$ has a unimodular triangulation $\mathcal{T}$, then $h^\ast_P=h_\mathcal{T}$, where $h_\mathcal{T}$ is the  $h$-vector of $\mathcal{T}$ as a simplicial complex.
It is natural to ask, if an analogous statement exists for weighted $h^\ast$-vectors. 
In this direction, our first result is the following:
\begin{theorem}\label{thm:relativeBM}
    Let $P\subseteq \RR^d$ be a $d$-dimensional lattice polytope and let $\omega=\ell_1\cdots\ell_m\in R_P$ be a homogeneous degree $m$-weight such that each $\ell_i$ takes non-negative integral values on lattice points of $C(P)$. Let $\mathcal{T}$ be a regular unimodular triangulation of the chimney polytope $P_\omega$ and let $\mathcal{T}_0$ be its restriction to $P_\omega\cap\left(\bigcup_{i=1}^m\{\lambda_i=0\}\right)$. Then $h^\ast_{P,\omega}$ is equal to the $h$-vector $h_{\mathcal{T},\mathcal{T}_0}$ of the relative simplicial complex $(\mathcal{T},\mathcal{T}_0)$.
\end{theorem}

We want to note that the requirement that $P_\omega$ admits a regular unimodular triangulation is met if and only if  $P$ does \cite[Theorem 2.8]{HaasePaffenholzPiechnikSantos2021}.

\begin{proof}
    Throughout this proof, all ideals are considered over the polynomial ring $\KK[x_{\bs \alpha}~:~\bs{\alpha}\in P_\omega\cap\ZZ^{d+m+1}]$. In particular, $I_{C_0(P)}$ denotes the defining ideal
    of $\KK[C_0(P)]$ in this common polynomial ring.
    We have already seen that the Hilbert series of the relative toric face module $\KK_\omega[P]$ is equal to the weighted Ehrhart series $\Ehr_{P,\omega}(z)$ (\Cref{thm:M}). As $\mathcal T$ is regular and unimodular, it follows from \cite[Corollary~5.12, Proposition~5.13]{BrunRömer2005}
    that there exists a term order $\prec$ such that
    $\initial_\prec(I_{C_\omega(P)})=I_{\mathcal T}$ and
    $\initial_\prec(I_{C_0(P)})=I_{\mathcal T_0}$. (We can take the same term order as any height function inducing $\mathcal T$ restricts to a height function on $P_\omega\cap\left(\bigcup_{i=1}^m\{\lambda_i=0\}\right)$, see \cite[Corollary 5.7]{BrunRömer2005}).
    As Hilbert functions are preserved by taking initial ideals, the claim follows from the exact sequence 
    \[
    0\rightarrow \KK[\mathcal{T},\mathcal{T}_0] \rightarrow \KK[\mathcal{T}]\rightarrow \KK[\mathcal{T}_0]\rightarrow 0
    \]
    (see also the paragraph before \Cref{subse: lifted cones}).
\end{proof}
We note that, using \Cref{prop:chimney}, the previous result can also be deduced from \cite[Lemma 2.6]{HlavacekSolus2022}. However, we decided to include this very short proof, since it also tells us that one can use Gr\"obner deformations of the toric ideals of $C_\omega(P)$ and $C_0(P)$ to compute the weighted $h^\ast$-vector, adding to our algebraic interpretations.

Having in mind the interpretation of the weighted $h^\ast$-vector as the $h^\ast$-vector of a half-open polytope, it is natural to ask for a generalization of \cite[Theorem 1]{BetkeMcMullen1985} to such an even more general setting. This is what the next statement achieves.
\begin{lemma}\label{lem:relative BetkeMcMullen}
    Let $\mathcal T$ be a finite pure $r$-dimensional geometric simplicial complex in $\RR^d$ whose vertices are lattice points, and let $\mathcal T_0\subseteq\mathcal T$ be a
    pure $s$-dimensional subcomplex, where $0\leq s\leq r$. 
    Then
    \[
    h^\ast_{|\mathcal{T}|\setminus |\mathcal{T}_0|}(z)=\sum_{F\in \mathcal{T}} \ell^\ast_F(z)h_{(\link_\mathcal{T}(F),\link_{\mathcal{T}_0}(F))}(z).
    \]
\end{lemma}

\begin{proof}
    The statement is an almost immediate consequence of \cite[Theorem 1]{BetkeMcMullen1985}. Since this theorem holds not only for polytopes, but for any (geometric) pure simplicial complex in $\RR^d$ whose vertices are lattice points and the underlying topological space, we can apply it to both $\mathcal{T}$ and $\mathcal{T}_0$ and their underlying spaces, which are $|\mathcal{T}|$ and $|\mathcal{T}_0|$. Using that $\dim \mathcal{T}_0=s$, this yields
    \begin{align*}
        h^\ast_{|\mathcal{T}|\setminus |\mathcal{T}_0|}(z)=&h^\ast_{|\mathcal{T}|}(z)-(1-z)^{r-s}h^\ast_{|\mathcal{T}_0|}(z)\\
        =& \sum_{F\in \mathcal{T}} \ell^\ast_F(z)h_{\link_\mathcal{T}(F)}(z)-(1-z)^{r-s}  \sum_{F\in \mathcal{T}_0} \ell^\ast_F(z)h_{\link_{\mathcal{T}_0}(F)}(z)\\
        =& \sum_{F\in \mathcal{T}\setminus \mathcal{T}_0} \ell^\ast_F(z)h_{\link_\mathcal{T}(F)}(z)+\sum_{F\in\mathcal{T}_0}\ell^\ast_F(z)\left(h_{\link_{\mathcal{T}(F)}}(z)-(1-z)^{r-s}h_{\link_{\mathcal{T}_0(F)}}(z)\right).
    \end{align*}
    Finally, note that
    \[
    h_{(\link_\mathcal{T}(F),\link_{\mathcal{T}_0}(F))}(z)=\begin{cases}
        h_{\link_\mathcal{T}(F)}(z), \quad &\text{if }F\in \mathcal{T}\setminus \mathcal{T}_0\\
        h_{\link_{\mathcal{T}(F)}}(z)-(1-z)^{r-s}h_{\link_{\mathcal{T}_0(F)}}(z) \quad &\text{if } F\in \mathcal{T}_0
    \end{cases},
    \]
    where we define $\link_{\mathcal{T}_0}(F)$ to be the empty complex if $F\in \mathcal{T}\setminus \mathcal{T}_0$.
    Combining the previous arguments finishes the proof.
\end{proof}

We want to point out that  \Cref{lem:relative BetkeMcMullen} is really just a corollary of the original theorem by Betke and McMullen. However, we included it (and a short proof) as a service for the reader.

Translating \Cref{lem:relative BetkeMcMullen} to the setting of weighted $h^\ast$-polynomials, we immediately get the following statement.

\begin{proposition}\label{prop:relativeBMDecomposition}
    Let $P\subseteq \RR^d$ be a $d$-dimensional lattice polytope and let $\omega=\ell_1\cdots\ell_m\in R_P$ be a homogeneous degree $m$-weight such that each $\ell_i$ takes non-negative integral values on lattice points of $C(P)$. Let $\mathcal{T}$ be a lattice triangulation of the chimney polytope $P_\omega$ and let $\mathcal{T}_0$ be its restriction to $P_\omega\cap\left(\bigcup_{i=1}^m\{\lambda_i=0\}\right)$. 
    Then
    \[
    h^\ast_{P,\omega}(z)=\sum_{F\in\mathcal{T}}\ell_F^\ast(z)h_{(\link_{\mathcal{T}}(F),\link_{\mathcal{T}_0}(F)})(z).
    \]
\end{proposition}
We want to remark that for unimodular triangulations \Cref{prop:relativeBMDecomposition} recovers \Cref{thm:relativeBM}. 

One might wonder whether there is also a weighted version of \cite[Theorem 1]{BetkeMcMullen1985} including some kind of weighted local $h^\ast$-polynomial and only requiring a triangulation of $P$, instead of a triangulation of the chimney polytope. We will now provide such a statement for arbitrary homogeneous polynomial weights. This can be seen as a weighted Betke-McMullen Theorem (\cite[Theorem 1]{BetkeMcMullen1985}). 
To do so, we first introduce the \emph{$\omega$-weighted local $h^\ast$-polynomial} of a $k$-dimensional lattice simplex $F\subseteq \RR^d$. Namely, for a weight $\omega$, we set
\begin{equation*}
    \ell^\ast_{F,\omega}(z)=\sum_{G\subseteq F}(-1)^{|F|-|G|}h^\ast_{G,\omega}(z),
\end{equation*}
where $h^\ast_{\emptyset,\omega}(z)\coloneqq\omega(0)$. We call $\ell^\ast_{F,\omega}(z)$ the $\omega$-weighted local $h^\ast$-polynomial of $F$. Note that this specializes to the usual local $h^\ast$-polynomial if $\omega$ is the constant weight equal to $1$. However, it is not the same as summing over the lattice points of the open parallelepiped according to their weights. As for classical local $h^\ast$-polynomials, it follows via M\"obius inversion that
\begin{equation}\label{eq: ell to h}
    h^\ast_{F,\omega}(z)=\sum_{G\subseteq F}\ell_{G,\omega}^\ast(z).
\end{equation}
With this definition, we can show the following statement.

\begin{theorem}\label{thm:weighted Betke McMullen}
    Let $P\subseteq\RR^d$ be a $d$-dimensional lattice polytope and let $\mathcal{T}$ be a lattice triangulation of $P$. For every homogeneous polynomial $\omega\in \RR[x_1,\ldots,x_{d+1}]$ we have 
    \[
    h^\ast_{P,\omega}(z)=\sum_{F\in \mathcal{T}}\ell^\ast_{F,\omega}(z)h_{\link_{\mathcal{T}}(F)}(z),
    \]
    where we set $h^\ast_{\emptyset,\omega}(z)=\omega(\bs{0})$.
\end{theorem}

\begin{proof}
    The idea is to compute $h^\ast_{P,\omega}(z)$ by summing over the relative interiors of the cones over the faces of the triangulation $\mathcal{T}$. From this we get
    \begin{equation}\label{eq: interiors}
    h^\ast_{P,\omega}(z)=\sum_{F\in \mathcal{T}}(1-z)^{d+1-|F|}h^\ast_{F^\circ,\omega}(z).
    \end{equation}
    Let $F\in\mathcal{T}$. Inclusion-exclusion over the faces of $F$ yields
    \begin{align}
        h^\ast_{F^\circ,\omega}(z)=&\sum_{G\subseteq F} (-1)^{|F|-|G|}(1-z)^{|F|-|G|}h^\ast_{G,\omega}(z)\label{eq2}\\ \notag
        =&\sum_{H\subseteq G\subseteq F}(-1)^{|F|-|G|}(1-z)^{|F|-|G|}\ell_{H,\omega}^\ast(z),
    \end{align}
    where the last equality follows from \eqref{eq: ell to h}. For fixed $H$, we have
    \[
    \sum_{H\subseteq G\subseteq F}(-1)^{|F|-|G|}(1-z)^{|F|-|G|}=z^{|F|-|H|}.
    \]
    Combining this with \eqref{eq: interiors} and  \eqref{eq2}  yields
    \[
    h^\ast_{P,\omega}(z)=\sum_{H\in \mathcal{T}}\ell_{H,\omega}^\ast(z)\sum_{\substack{F\in \mathcal{T}\\ H\subseteq F}}z^{|F|-|H|}(1-z)^{d+1-|F|}=\sum_{H\in \mathcal{T}}\ell_{H,\omega}^\ast(z)h_{\link_{\mathcal{T}}(H)}(z),
    \]
    as desired.
\end{proof}
The next example shows that the naive definition of the weighted local $h^\ast$-polynomial as a weighted count of the lattice points in the open parallelepiped would not have worked.
\begin{example}
    Let $P=[0,1]$ and $\omega(x_1,x_2)=x_1\in R_P$. An easy computation shows that
    \[
    \Ehr_{P,\omega}(z)=\frac{z}{(1-z)^3} \text{ and hence } h^\ast_{P,\omega}(z)=z.
    \]
    The non-empty open-parallelepipeds of any face of the trivial unimodular triangulation do not contain any lattice point and since $\omega(0)=0$, evaluating the sum on the right-hand side of the formula in \Cref{thm:weighted Betke McMullen} would give $0$ using the naive weighted lattice point enumerator for the weighted local $h^\ast$-vector. With our definition above,  the $0$-dimensional simplex $\{1\}$ contributes $\ell^\ast_{\{1\},\omega}(z)=h^\ast_{\{1\},\omega}(z)-h^\ast_{\emptyset,\omega}(z)=z-\omega(0)=z$.
\end{example}

\begin{remark}\label{rem:weighted Betke McMullen}
    Similar to the classical theorem of Betke-McMullen \cite{BetkeMcMullen1985}, we want to remark that the proof of \Cref{thm:weighted Betke McMullen} applies to any finite pure $r$-dimensional geometric simplicial complex $\Delta\subseteq \RR^d$ whose vertices are lattice points. More precisely, denoting with $|\Delta|$ the geometric realization we have
    \[
    h^\ast_{|\Delta|,\omega}(z)
    =
    \sum_{F\in \Delta}
    \ell^\ast_{F,\omega}(z)
    h_{\link_{\Delta}(F)}(z),
    \]
    where the weighted Ehrhart numerator of $|\Delta|$ is defined  using the denominator $(1-z)^{r+m+1}$.
    As in the proof of \Cref{thm:weighted Betke McMullen}, one can partition $|\Delta|$ into the relative interiors of its faces and this yields
    \[
    h^\ast_{|\Delta|,\omega}(z)
    =
    \sum_{F\in\Delta}
    (1-z)^{r+1-|F|}
    h^\ast_{F^\circ,\omega}(z)
    \]
    and the remaining part is verbatim the same. 
\end{remark}

%%%--------------------------------------------------------------------------------%%%
%%%                           S E C T I O N     7                                  %%%
%%%--------------------------------------------------------------------------------%%%
\section{Algebraic interpretations of the weighted boundary polynomial}\label{sec:boundary}

In this section we extend the concepts of relative fans and relative toric face modules. Our goal is to obtain non-negativity results on the weighted boundary $h^\ast$-polynomial, which also appears in the symmetric decomposition as $a_w(z)$. To do so, we need to restrict a relative fan $(\Sigma,\Gamma)$ to another subfan. Suppose $\Gamma,\Lambda \subsetneq \Sigma$ are two subfans. Restricting $(\Sigma,\Gamma)$ to $\Lambda$ gives a relative fan $(\Lambda, \Gamma \cap \Lambda)$, whose support is $|\Lambda|\setminus |\Gamma|$. Further, it induces an exact sequence
\[
0 \longrightarrow \KK[\Sigma,\Gamma \cup \Lambda] \longrightarrow \KK[\Sigma,\Gamma] \longrightarrow \KK[\Lambda, \Gamma \cap \Lambda]\longrightarrow 0,
\]
which, using the notation for kernels from the subsections above, is equivalent to
\[
\KK[\Lambda,\Gamma\cap\Lambda] \cong \KK[\Sigma,\Gamma]/\KK[\Sigma,\Gamma \cup\Lambda] \cong I_\Gamma / I_{\Gamma \cup \Lambda}.
\]

As before, we consider full-dimensional rational polytopes $P \subseteq \RR^d$ with denominator $q$ and weight functions $\omega=\ell_1\cdots\ell_m \in R_P$, where the $\ell_i$ are non-zero integral linear forms non-negative on $C(P)$. Given the relative fan $(C_\omega(P),C_0(P))$, we introduce the \emph{lifted boundary fan} which is the subfan with support
\[
|C_\omega(\partial P)|\coloneqq \{(\bs{u},\bs{\lambda}) \in C_\omega(P)~:~ \bs{u} \in C(\partial P)\}.
\]
Restricting $(C_\omega(P),C_0(P))$ to $C_\omega(\partial P)$ gives the boundary module
\[
\KK_\omega[\partial P] \coloneqq \KK[C_\omega(\partial P), C_0(P) \cap C_\omega(\partial P)] = \bigoplus_{\substack{(\bs{u},\bs{\lambda})\in (C(P)\cap \ZZ^{d+1})\times \ZZ^m\\ \bs{u} \in \partial C(P) \\ 0<\lambda_i\leq \ell_i(\bs{u}) \text{ for }1\leq i\leq m}}\KK x^{(\bs{u},\bs{\lambda})}.
\]
In a similar manner one defines the auxiliary interior module $\KK_\omega[P^\circ] \coloneqq \KK[C_\omega(P),C_0(P) \cup C_\omega(\partial P)]$, whose underlying vector space is analogously defined as the boundary one, the condition $\bs{u}\in \partial C(P)$ simply being replaced by $\bs{u} \in C(P^\circ)$. All three modules are considered over $\KK[C_\omega(P)]$, carry the height grading $\deg x^{(\bs{u},\bs{\lambda})} = u_{d+1}$ and satisfy
\[
\KK_\omega[\partial P] \cong \KK_\omega[P]/\KK_\omega[P^\circ].
\]

\begin{theorem}\label{th:algebraic boundary module}
    Let $P \subseteq \RR^d$ be a $d$-dimensional rational polytope and let $\omega = \ell_1\cdots\ell_m \in R_P$ be a homogeneous degree $m$-weight such that $\ell_i$ takes non-negative integral values on the lattice points of $C(P)$ for $1\leq i\leq m$. Then:
    \begin{itemize}
        \item[(1)] The module $\KK_\omega[\partial P]$ is either zero or a maximal Cohen-Macaulay $\KK[C_\omega(\partial P)]$-module of dimension $d+m$.
        \item[(2)] $\operatorname{Hilb}(\KK_\omega[\partial P];z) = \operatorname{Ehr}_{\partial P,\omega}(z)$.
        \item[(3)] $h^\ast_{\partial P,\omega}$ is the Hilbert function of a finite-dimensional graded $\KK[C_\omega(\partial P)]$-module, where $\KK$ is assumed to be infinite. 
    \end{itemize}
    In particular, the weighted boundary $h^\ast$-vector $h^\ast_{\partial P,\omega}$ is non-negative. Moreover,  $h^\ast_{\partial P,\omega}$ is non-negative for any homogeneous weight function $\omega\in R_P$.
\end{theorem}

\begin{proof}
    Throughout this proof, all depths over the aforementioned positively graded rings are taken at their homogeneous maximal ideals in $\KK[C_\omega(P)]$.

    We first show (1). Suppose that $\KK_\omega[\partial P] \neq 0$. By \Cref{thm:M}, $\KK_\omega[P]$ is a maximal Cohen-Macaulay $\KK[C_\omega(P)]$-module, and hence $\depth \KK_\omega[P] = \dim \KK[C_\omega(P)] = d+m+1$. We also need the corresponding depth statement for the auxiliary interior module. Choose integral facet-defining forms $\alpha_1,\dots,\alpha_s$ for $C(P)$, and a rational point $\bs{v} \in C(P)^\circ$. For sufficiently small positive rational $\varepsilon$, put
    \[
    \bs{t}_\circ = \varepsilon(\bs{v},\ell_1(\bs{v})+1,\dots,\ell_m(\bs{v})+1).
    \]
    The lattice points in the translated cone $\bs{t}_\circ + |C_\omega(P)|$ are exactly those satisfying $\alpha_j(\bs{u}) > 0$ for all $j$ and $0<\lambda_i\leq \ell_i(\bs{u})$ for all $i$. Consequently,
    \[
    \KK_\omega[P^\circ] = \bigoplus_{\bs{a} \in (\bs{t}_\circ + |C_\omega(P))|\cap\ZZ^{d+m+1}} \KK x^{\bs{a}}.
    \]
    Thus, $\KK_\omega[P^\circ]$ is a conic module over the normal affine semigroup ring $\KK[C_\omega(P)]$, and as such it  is maximal Cohen-Macaulay \cite[Corollary 3.3]{BrunsGubeladze2003}. In particular, $\depth\KK_\omega[P^\circ] = d+m+1$. The quotient-module inequality in the Depth Lemma gives
    \begin{align*}
        \depth\KK_\omega[\partial P] &\geq \min( \depth\KK_\omega[P], \depth\KK_\omega[P^\circ]-1 ) \\ &= d+m+1-1 = d+m.
    \end{align*}
    The action of $\KK[C_\omega(P)]$ on $\KK_\omega[\partial P]$ factors through the quotient $\KK[C_\omega(\partial P)]$. Moreover, every cone in $C_\omega(\partial P)$ is a proper face of the full lifted cone. Hence, $\dim \KK[C_\omega(\partial P)] \leq d+m$, from which we obtain that
    \[
    d+m \leq \depth\KK_\omega[\partial P] \leq \dim\KK_\omega[\partial P] \leq \dim\KK[C_\omega(\partial P)] \leq d+m.
    \]
    Therefore $\depth \KK_\omega[\partial P] = \dim \KK_\omega[\partial P] = \dim \KK[C_\omega(\partial P)] = d+m$. Since depth and module dimension agree over $\KK[C_\omega(P)]$ and its quotient $\KK[C_\omega(\partial P)]$ for this module, $\KK_\omega[\partial P]$ is a maximal Cohen-Macaulay $\KK[C_\omega(\partial P)]$-module. This proves (1) in the nonzero case.

    We now show (2). Throughout, we assume that $\KK$ is an infinite field. By the direct-sum description -- which we already used in the proof of \Cref{thm:M} -- one obtains
    \[
    \Hilb(\KK_\omega[\partial P];z) = \sum_{\bs{u} \in \partial C(P) \cap \ZZ^{d+1}} \omega(\bs{u})z^{u_{d+1}} =\Ehr_{\partial P,\omega}(z)= \frac{h^\ast_{\partial P,\omega}(z)}{(1-z^q)^{d+m}},
    \]
    where the last equality is \Cref{prop:rationalityWeightedBoundaryES}.

    It remains to show (3). Assume first that the boundary module is non-zero. By \Cref{lem:hsop}, $\KK[C_\omega(P)]$ admits a homogeneous system of parameters of degree $q$. Consequently, the ideal generated by $\KK[C_\omega(P)]_q$ has radical $\KK[C_\omega(P)]_{>0}$. Passing to the quotient $\KK[C_\omega(\partial P)]$, the ideal generated by $\KK[C_\omega(\partial P)]_q$ has radical $\KK[C_\omega(\partial P)]_{>0}$. Since $\KK$ is infinite and $\dim \KK[C_\omega(\partial P)] = d+m$, we may therefore choose a homogeneous system of parameters $\Theta = (\theta_1,\dots,\theta_{d+m})$ with $\theta_i \in \KK[C_\omega(\partial P)]_q$, for $\KK[C_\omega(\partial P)]$. It is also a system of parameters for $\KK_\omega[\partial P]$, because this module is finitely generated over $\KK[C_\omega(\partial P)]$ and has dimension $d+m$. By (1), $\Theta$ is a regular sequence on $\KK_\omega[\partial P]$. Together with (2), this gives
    \begin{align*}
        \Hilb(\KK_\omega[\partial P]/\Theta \KK_\omega[\partial P];z) &= (1-z^q)^{d+m} \Hilb(\KK_\omega[\partial P];z) \\ &= h^\ast_{\partial P,\omega}(z).
    \end{align*}
    Thus $h^\ast_{\partial P,\omega}(z)$ is the Hilbert series of a finite-dimensional graded $\KK[C_\omega(\partial P)]$-module. In particular,
    \[
    h^\ast_{\partial P,\omega,j} = \dim (\KK_\omega[\partial P]/\Theta \KK_\omega[\partial P])_j \geq 0,
    \]
    which shows the non-negativity of the weighted boundary $h^\ast$-vector. If the boundary module is zero, (2) implies $h^\ast_{\partial P,\omega} = 0$, and the zero module gives the required realization.

    The last part of the theorem follows by the exact same argumentation as in the proof of \Cref{thm:M}.
\end{proof}

Given the characterization of this theorem, we now extend results from \Cref{subsect:weight in S_P} to $h^\ast_{\partial P,\omega}(z)$ and its coefficients. Let $P \subseteq \RR^d$ be a $d$-dimensional rational polytope and let $\omega = s_1\cdots s_m \in S_P$ be a product of rational linear forms taking integral values on the lattice points of $C(P)$. By \Cref{lem:easy properties of decomposition} (3), $\omega_{\bs{\epsilon}} = \prod_{i=1}^m (\epsilon_i s_i) \in R_{P_{\bs s}^{\bs{\epsilon}}}$. Applying \Cref{th:algebraic boundary module} proves the coefficientwise non-negativity of $h^\ast_{\partial P_{\bs s}^{\bs{\epsilon}},\omega_{\bs{\epsilon}}}(z)$. A point on the boundary of a chamber cone, which does not belong to $\partial C(P)$, lies on a  hyperplane of the arrangement $\mathcal{A}_{\bs s}$, where the weight vanishes. Conversely, every point of
$\partial C(P)$ with non-zero weight lies on the boundary of  a unique
full-dimensional chamber cone. This yields: 
\begin{align}\label{eq:bd chamber decomposition Ehrhart series}
    \Ehr_{\partial P,\omega}(z) = \sum_{\substack{{\bs{\epsilon}}\in \{-1,1\}^m: \\ \dim P_{\bs s}^{\bs{\epsilon}}=d}} \Ehr_{\partial P_{\bs s}^{\bs{\epsilon}},\omega_{\bs{\epsilon}}}(z).
\end{align}
The following theorem is an extension of \Cref{cor:weights in S_P properties of h} and \Cref{thm: non-negativity S_P}.

\begin{theorem}\label{thm:weights in S_P of boundary h}
    Let $P \subseteq\RR^d$ be a $d$-dimensional rational polytope of denominator $q$, and let $\omega=s_1\cdots s_m \in S_P$ satisfy the hypotheses above. For ${\bs{\epsilon}} \in \{-1,1\}^m$, let $q_{\bs{\epsilon}}$ be the denominator of $P_{\bs s}^{\bs{\epsilon}}$, and put $Q=\operatorname{lcm}(q,q_{\bs{\epsilon}} ~:~ {\bs{\epsilon}}\in \{-1,1\}^m \text{ such that } \dim P_{\bs s}^{\bs{\epsilon}} = d)$. Then
    \begin{align*}
        h^\ast_{\partial P,\omega}(z) &= \sum_{\substack{{\bs{\epsilon}}\in \{-1,1\}^m: \\ \dim P_{\bs s}^{\bs{\epsilon}}=d}} \left( \frac{(1-z^q)^{d+m}}{(1-z^{q_{\bs{\epsilon}}})^{d+m}}h^\ast_{\partial P_{\bs s}^{\bs{\epsilon}},\omega_{\bs{\epsilon}}}(z) \right) \\ &= \left( \sum_{j=0}^{Q/q-1} z^{qj} \right)^{-(d+m)} \left( \sum_{\substack{{\bs{\epsilon}}\in\{-1,1\}^m\\ \dim P_{\bs s}^{\bs{\epsilon}}=d}}h^\ast_{\partial P_{\bs s}^{\bs{\epsilon}},\omega_{\bs{\epsilon}}}(z)\left(\sum_{\ell=0}^{Q/q_{\bs{\epsilon}}-1}z^{q_\epsilon\ell}\right)^{d+m} \right).
    \end{align*}
    In particular,
    \[
    \left( \sum_{j=0}^{Q/q-1} z^{qj} \right)^{d+m}h^\ast_{\partial P,\omega}(z)
    \]
    has only non-negative coefficients. If $q_{\bs{\epsilon}}$ divides $q$ for every ${\bs{\epsilon}} \in \{-1,1\}^m$ with $\dim P_{\bs s}^{\bs{\epsilon}} = d$, then $h^\ast_{\partial P, \omega}(z)$ has non-negative coefficients. Moreover, $h^\ast_{\partial P,\omega}(t) \geq 0$ for any homogeneous degree $m$-weight $\omega \in S_P$, and all $t \geq 0$.
\end{theorem}

\begin{proof}
    By the boundary decomposition \eqref{eq:bd chamber decomposition Ehrhart series},
    \[
    \frac{h^\ast_{\partial P,\omega}(z)}{(1-z^q)^{d+m}} = \sum_{\substack{{\bs{\epsilon}}\in\{-1,1\}^m\\ \dim P_{\bs s}^{\bs{\epsilon}}=d}}\frac{h^\ast_{\partial P_{\bs s}^{\bs{\epsilon}},\omega_{\bs{\epsilon}}}(z)}{(1-z^{q_{\bs{\epsilon}}})^{d+m}}.
    \]
    Multiplication by $(1-z^q)^{d+m}$ proves the first identity. Multiplying the series by $(1-z^Q)^{d+m}$ instead therefore yields the second identity. Every chamber boundary numerator has non-negative coefficients by the above, and every geometric factor has non-negative coefficients. Hence, every part of the sum on the right-hand side is non-negative, and so are their evaluations at non-negative reals, showing the claim.

    The coefficientwise non-negativity of $h^\ast_{\partial P,\omega}(z)$ follows along the same lines as in the proof of \Cref{thm: non-negativity S_P}.
    The last statement concerning evaluations for general homogeneous weight follows by a similar approximation argument as in the proof of \Cref{cor:weights in S_P properties of h}.
\end{proof}

Already a $2$-dimensional example shows that the \emph{chamber-denominator condition} cannot be omitted.

\begin{example}
    Let $P=[0,1]^2$ and consider the homogeneous degree $6$-weight $\omega(x_1,x_2,x_3) = x_1(x_3-x_1)(13x_1-3x_3)^2 (13x_1-10x_3)^2$ in $S_P$. The three full-dimensional $\omega$-chamber polytopes are $P_\omega^{(+,+,-,-,-,-)} = \left[0,3/13\right]\times[0,1],\ P_\omega^{(+,+,+,+,-,-)} = \left[3/13,10/13\right]\times[0,1]\text{ and } P_\omega^{(+,+,+,+,+,+)} = \left[10/13,1\right]\times[0,1].$ Each has denominator $13$, while $P$ has denominator $1$, hence $q_{\bs{\epsilon}} \nmid q$. The weighted boundary $h^\ast$-polynomial is
    \[
    h^\ast_{\partial P,\omega}(z) = 4802z^2 - 1424z^3 + 154596z^4 - 1424z^5 + 4802z^6.
    \]
\end{example}

\subsection{Beyond positivity}
It is natural to ask again under which conditions the weighted boundary $h^\ast$-vector is not only non-negative but even a shifted sum of $M$-sequences. 

\subsubsection{Consequences for weights in $R_P$}\label{subsect:R_P boundary}
We first focus on weights in $R_P$. 
By the same reasoning as in the beginning of \Cref{subs:algebraicR_P}, we get the following analogue of \Cref{cor:Msequence}. 

\begin{corollary}\label{cor:m boundary}
    Let $P\subseteq \RR^d$ be a $d$-dimensional lattice polytope. Let $\omega=\ell_1\cdots\ell_m\in R_P$ be a degree $m$-weight such that $\ell_i$ takes  integral non-negative values on the lattice points of $C(P)$ for $1\leq i \leq m$. If $\KK_\omega[\partial P]$ is generated in a single degree $e$ as a $\KK[M_1]$-module, then $h^\ast_{\partial P,\omega}=(0,\ldots,0,h_{\partial P,\omega,e}^\ast,\ldots, h_{\partial P,\omega,d+m}^\ast)$ is a shifted sum of $M$-sequences. In particular, $(1,h_{\partial P,\omega,e+1}^\ast,\ldots, h_{\partial P,\omega,d+m}^\ast)$ is an $M$-sequence.    
\end{corollary}

Combined with the following lemma, this result allows us to transfer results for $\KK_\omega[P]$ for weights in $R_P$ directly to $\KK_\omega[\partial P]$ and weights in $R_P$. 

\begin{lemma}\label{lem:gens of boundary}
    Let $P\subseteq \RR^d$ be a $d$-dimensional lattice polytope and $\omega\in R_P$ be a homogeneous degree $m$-weight. If $\KK_\omega[P]$ is generated in a single degree over $\KK[M_1]$ (or $\KK[C_\omega(P)]$), then  $\KK_\omega[\partial P]$ is either $0$ or also generated in a single degree.
\end{lemma}

\begin{proof}
    The statement is immediate since $\KK_\omega[\partial P]
    \cong \KK_\omega[P]/\KK_\omega[P^\circ]$. In particular, generators of $\KK_\omega[\partial P]$ are the images of generators of $\KK_\omega[P]$.
\end{proof}

As a consequence, the following result is immediate:

\begin{corollary}\label{cor:MsequenceBoundary}
    Let $P$ be a $d$-dimensional lattice polytope and $\omega\in R_P$ be a homogeneous degree $m$-weight. The following statements hold with $h^\ast_{P,\omega}$  replaced by $h^\ast_{\partial P,\omega}$:
    \begin{itemize}
       % \item[(1)] \Cref{cor:Msequence},
        %\item[(2)] \Cref{cor:MsequenceIDP}, 
        \item[(1)] \Cref{lemma:IDPMaxGen}, 
         \item[(2)] \Cref{prop:common zero face}, 
        \item[(3)] \Cref{cor:IDP 1}, 
        \item[(4)] \Cref{prop:special point} for $U\neq [s]$ (for $U=[s]$ we have $h^\ast_{\partial P,\omega}=0$),
        \item[(5)] \Cref{cor:unimodular and Gorenstein} (1)  for $U\neq [d+1]$ (for $U=[d+1]$ we have $h^\ast_{\partial P,\omega}=0$),
    \item[(6)] \Cref{prop:unimodular}.
    \end{itemize}
    In all these cases, one can also replace $\KK_\omega[P]$ by $\KK_\omega[\partial P]$.
\end{corollary}

However, it is not surprising that for the weighted boundary $h^\ast$-vector, there are more situations in which it behaves particularly well. 
The reason is that in order for it to be a shifted sum of $M$-sequences, it is enough that $\KK_\omega[\partial P]$ is generated in a single degree over $\KK[M_1]$, which does not imply that the same holds for $\KK_\omega[P]$. One can indeed formulate direct analogues of the statements in \Cref{cor:MsequenceBoundary} by imposing the earlier conditions on $P$ only for the boundary facets on which the weight does not vanish. 
The next proposition achieves this for \Cref{lemma:IDPMaxGen},  \Cref{prop:common zero face}, \Cref{cor:IDP 1}, \Cref{prop:special point} and  \Cref{cor:unimodular and Gorenstein} (1).

\begin{proposition}\label{prop:boundaryIDP}
    Let $P\subseteq\RR^d$ be a $d$-dimensional lattice polytope. Let $\omega=\ell_1^{m_1}\cdots\ell_s^{m_s}\in R_P$ be a degree $m$-weight whose factors take integral non-negative values on the lattice points of $C(P)$ and assume that $\ell_i\neq \ell_j$ for $1\leq i<j\leq s$. Let $1\leq e_1\leq e_2\leq \cdots \leq e_N$ be the degrees of a minimal monomial generating set of $\KK_\omega[\partial P]$ as $\KK[C_\omega(P)]$-module. Assume that all facets in 
    \[
    \partial(P)_\omega\coloneqq \{F\text{ facet of } P~:~ \textnormal{there exists } \bs{x}\in F \textnormal{ with } \ell_i(\bs{x})\neq 0 \textnormal{ for all } i\}
    \]
    have  the integer decomposition property. Then, $e_j\leq s$ for all $1\leq j\leq N$. Moreover, $\KK_\omega[\partial P]$ is generated in a single degree $e$ in the following cases:
    \begin{itemize}
        \item[(1)] For all $F\in \partial (P)_\omega$ there exists $1\leq i\leq s$ such that $C(F)\cap \{\ell_j=0\}\subseteq C(F)\cap \{\ell_i=0\}$ for all $1\leq j\leq s$.  In this case, we have $e=1$.
        \item[(2)] $\ell_j>0$ on $C(P)\setminus \{\mathbf{0}\}$ for all but at most one $1\leq j\leq s$. In this case, we have, $e=1$.
        \item[(3)] $\omega=\prod_{i\in U}\alpha_i^{m_i}$, where $\{\alpha_i~:~i\in U\}$ is a proper subset of the  generators of $C(P)^\vee$ and $m_i\in \NN_{>0}$, and there exists $(\bs{p},e)\in C(P)\cap \ZZ^{d+1}$ with 
        \[
        \alpha_i(\bs{p},e)=\begin{cases}
           1, \quad &\text{if }i\in U\\
           0, \quad &\text{if }i\notin U.
        \end{cases} 
        \]
        In this situation, $x^{(\bs{p},e,1,\ldots,1)}$ is the unique generator.
        \item[(4)] $\omega=\prod_{i\in U}\alpha_i^{m_i}$, where  $\{\alpha_i~:~i\in U\}$ is a proper subset of the   generators of $C(P)^\vee$, $|U|=e$ and $m_i\in \NN_{>0}$, $P$ is a simplex and every $F\in\partial(P)_\omega$ is a unimodular simplex.
    \end{itemize}
    Moreover, in (1) and (2), $(1,h^\ast_{\partial P,\omega,2},\ldots,h^\ast_{\partial P,\omega,d+m})$ is an $M$-sequence. 
    In (3) and (4), $(1,h^\ast_{\partial P,\omega,e+1},\ldots,h^\ast_{\partial P,\omega,d+m})$ is an $M$-sequence.
\end{proposition}

\begin{proof}
    One first observes that every lattice point of $C_\omega(\partial P)\setminus \left(C_\omega(\partial P)\cap C_0(P)\right) $ lies in the cone over some facet $F$ of $P$. 
    The upper bound on the degree of the generators, as well as (1) now follow by applying \Cref{lemma:IDPMaxGen} and \Cref{prop:common zero face} to each facet in $\partial(P)_\omega$. (2) is a consequence of (1).
    
    To see (3), first note that the facets of $\partial(P)_\omega$ are precisely given by $P\cap \{\bs{x}\in \RR^d~:~\alpha(\bs{x},1)=0\}$ for $\alpha$ a generator of $C(P)^\vee$ that is not present in $\omega$. Proceeding as in the proof of \Cref{prop:special point}, the key point is to observe that if $(\bs{v},s)$ is a lattice point in the cone over a boundary facet $F$ in  $\partial( P)_\omega$, then $(\bs{v},s)-(\bs{p},e)$ lies in the same facet. The claim now follows by  the same proof as the one of \Cref{prop:special point}.
    
    To prove (4), we let $P=\conv(\bs{v}_1,\ldots,\bs{v}_{d+1})$ and we let $\alpha_i$ be the linear form corresponding to the primitive facet normal of the facet $F_i$, that is opposite $\bs{v}_i$.  Let $c_i\coloneqq \alpha_i(\bs{v}_i,1)$ for $i \in U$ and $\bs{p}=\sum_{i\in U} \bs{v}_i$. 
    We claim that $\KK_\omega[\partial P]$ is generated by
    \[
    x^{(\bs{p},e,(b_{i,r})_{i\in U,1\leq r\leq m_i})} \quad \text{ with } 1\leq b_{i,r}\leq c_i \text{ for }i\in U, 1\leq r\leq m_i
    \]
    as $\KK[M_1]$-module. To show this claim, let $\bs{u}\in (C(F_j)\cap \ZZ^{d+1})$ for $j\notin U$ with $\omega(\bs{u})\geq 1$.  Since $F_j$ is unimodular, there exist $n_i\in \NN$ such that $\bs{u}=\sum_{i\neq j}n_i(\bs{v}_i,1)$. As $\bs{v}_i$ is the only vertex with $\alpha_i(\bs{v}_i,1)\neq 0$, positivity of $\omega(\bs{u})$ implies that $n_i>0$ for all $i\in U$. We conclude that
    \[
    \bs{u}=\underbrace{\sum_{i\in U}\underbrace{(n_i-1)}_{\geq 0}(\bs{v}_i,1)+\sum_{i\notin U\cup\{j\}}n_i(\bs{v}_i,1)}_{=\bs{w}}+\underbrace{\sum_{i\in U}(\bs{v}_i,1)}_{=(\bs{p},e)}.
    \]
    Using $\alpha_i(\bs p,e)=c_i$ and the height-one decomposition of $\bs w$, a similar argument as in  \Cref{lem:transfer} shows that  every monomial in the  fiber over $\bs u$ is a product of one of the displayed generators above and an element in $\KK[M_1]$. Since the relevant facets are IDP, the quotient monomials factor into height $1$ chimney monomials. Thus, we obtain generation over $\KK[M_1]$. 
    The statements concerning the $M$-sequences follow by combining  \Cref{cor:m boundary} and \Cref{lem:gens of boundary}. 
\end{proof}

We now  provide examples showing that the conditions in \Cref{prop:boundaryIDP}, in general,  do not imply the corresponding statements for the weighted $h^\ast$-vector of the polytope.
\begin{example}
    For $r\geq 2$ we consider Reeve's tetrahedron 
    \[
    P_r \coloneqq \conv((0,0,0),(1,0,0),(0,1,0),(1,1,r)).
    \]
    We let $Q_r\coloneqq\mathrm{Pyr}(P_r)$ be the pyramid over $P_r$ with apex $\bs{e}_4$. 
    \begin{itemize}
        \item[(1)] The weight  $\omega_1=x_4(x_1+x_4)$ is non-negative on $C(Q_r)$  and it is easily checked that
        \[
        C(Q_r)\cap\{x_1+x_4=0\}\subseteq C(Q_r)\cap\{x_4=0\}=C(P_r\times\{0\}).
        \]
        Moreover, as the weight vanishes on the base $P_r$, all facets in $\partial(Q_r)_{\omega_1}$ are unimodular. Applying \Cref{prop:boundaryIDP} (1), we conclude that $(1,h^\ast_{\partial(Q_r),\omega_1,2},\ldots,h^\ast_{\partial(Q_r),\omega_1,6}) $ is an $M$-sequence. Indeed, a computation shows that
        $h^\ast_{\partial (Q_r),\omega_1}(z)=z(1+4z+4z^2+4z^3+z^4)$ and one can easily verify the conditions for being an $M$-sequence. 
        On the other hand, we compute
        \[
        h^\ast_{Q_r,\omega_1}(z)=z(1+3z+2(r-1)z^2+2(r-1)z^3).
        \]
        Since $2(r-1)> \binom{3+1}{2}=6$ for $r\geq 5$, the above shifted coefficient sequence can not form an $M$-sequence in this case.
        \item[(2)] Let $\omega_2=x_4x_5$, where $x_5$ is the height variable. We have $x_5>0$ on $C(Q_r)\setminus \{\mathbf{0}\}$ and $x_4\geq 0$ on $C(Q_r)$. Applying \Cref{prop:boundaryIDP} (2) it follows that $(1,h^\ast_{\partial(Q_r),\omega_2,2},\ldots,h^\ast_{\partial(Q_r),\omega_2,6})$ is an $M$-sequence. Indeed, one can easily verify that $h^\ast_{\partial(Q_r),\omega_2}(z)=z(1+6z+6z^2+6z^3+z^4)$, which, as predicted, is an $M$-sequence. On the other hand,
        \[
        h^\ast_{Q_r,\omega_2}(z)=z(1+5z+3(r-1)z^2+3(r-1)z^3).
        \]
        Since $3(r-1)>\binom{5+1}{2}=15$ for $r\geq 7$, the above coefficient sequence can not form an $M$-sequence in this case.
        \item[(3)] Let $\omega_3=x_4^2$. The point $(\bs{p},e)=(0,0,0,1,1)$ satisfies $x_4(\bs{p},e)=1$ and evaluates all other facet forms to $0$. Applying \Cref{prop:boundaryIDP} (3) it follows that $(h^\ast_{\partial(Q_r),\omega_3,1},\ldots,h^\ast_{\partial(Q_r),\omega_3,6})$ is an $M$-sequence. This can also be seen computationally since
        $h^\ast_{\partial(Q_r),\omega_3}(z)=z(1+z)(1+z+z^2+z^3)$. The weighted $h^\ast$-polynomial of $Q_r$ can be verified to be
        \[
        h^\ast_{Q_r,\omega_3}(z)=z(1+z+(r-1)z^2+(r-1)z^3).
        \]
        As $r-1>1$ for $r\geq 3$, the corresponding shifted coefficient vector can not be an $M$-sequence. We want to note that this example also satisfies the assumptions of \Cref{prop:boundaryIDP} (4).
    \end{itemize}
\end{example}
We want to remark that whereas \Cref{cor:unimodular and Gorenstein} (1) is a consequence of \Cref{prop:special point}, this is not true for  \Cref{prop:boundaryIDP} (4) and  \Cref{prop:boundaryIDP} (3) since the existence of the special point is not guaranteed anymore by the unimodularity of the facets in $\partial(P)_\omega$. 
In particular, while in  \Cref{prop:boundaryIDP} (3) the toric boundary  module is cyclic, i.e., it has a unique generator, this is not true in \Cref{prop:boundaryIDP} (4). The next example illustrates this.
\begin{example}
    Consider the Reeve's tetrahedron $P_r$ with weight $\omega=x_3$. Then $\{x_3=0\}$ is the only inactive facet of $P_r$ and all other facets are active. Since they are unimodular, we can apply \Cref{prop:boundaryIDP} (4). The proof of this statement implies (and this can be verified also manually) that $\KK_\omega[\partial P_r]$ is generated by the degree $1$ generators
    \[
    x^{(1,1,r,1,b)} \quad \text{ for } 1\leq b\leq r
    \]
    over $\KK[M_1]$. Moreover, a direct computation shows that \[
    h^\ast_{\partial P_r,x_3}(z)
    =r z(1+z+z^2).
    \]
    The vector $(r,r,r)$ is a sum of $r$ $M$-sequences, but not an $M$-sequence, if $r\geq 2$. 
    This example does not satisfy the conditions from \Cref{prop:boundaryIDP} (3).
\end{example}

The conclusions of \Cref{prop:Msequence not IDP} still continue to hold for the weighted boundary $h^\ast$-vector. However, the corresponding statement is a direct consequence of \Cref{prop:boundaryIDP} (4) above.

Since all $2$-dimensional lattice polytopes have the integer decomposition property,  the
assumption in \Cref{prop:boundaryIDP}  that the active facets are IDP can be omitted. 

\begin{corollary}\label{cor:dim 3 boundary}
    Let $d\leq 3$,  $P\subseteq\RR^d$ be a $d$-dimensional lattice polytope and let $\omega=\ell_1^{m_1}\cdots\ell_s^{m_s}\in R_P$ be a degree $m$-weight whose factors take non-negative integral values on the lattice points of $C(P)$. Then \Cref{prop:boundaryIDP} (1)--(4) hold.
\end{corollary}

Lastly, we adapt \Cref{prop:unimodular} to the boundary setting.
\begin{proposition}
    \label{prop:only boundary $M$-sequence}
    Let $P$ be a $d$-dimensional lattice polytope and $\omega=\ell_1\cdots\ell_m\in R_P$ be a homogeneous degree $m$-weight, whose factors take non-negative integral values on the lattice points of $C(P)$. Let $\mathcal{T}$ be a lattice triangulation of $\partial P$ and define
    \[
    \mathcal{T}_0\coloneqq \{F\in \mathcal{T}~:~\textnormal{ for all }i \textnormal{ there exists } \bs{x}\in F \textnormal{ with }\ell_i(\bs{x},1)\neq0\}.
    \]
    and let $\mathcal{T}_{0,\min}\coloneqq\{F\in \mathcal{T}_0~:~G\notin\mathcal{T}_0\textnormal{ for all } G\in \mathcal{T} \textnormal{ with } G\subsetneq F\}$ be the set of inclusion-minimal faces of $\mathcal{T}_0$. If there exists $e\in \NN$ such that $|F|=e$ for all $F\in \mathcal{T}_{0,\min}$ and all simplices in $\mathcal{T}_0$ are unimodular, then $\KK_\omega[\partial P]$ is generated in degree $e$ over $\KK[M_1]$. In particular, $(1,h^\ast_{\partial P,\omega,e+1},\ldots,h^\ast_{\partial P,\omega,d+m})$ is an $M$-sequence.
\end{proposition}
\begin{proof}
    We omit the proof, since it proceeds along the same lines as the one of \Cref{prop:unimodular}, applied to  each single boundary
    facet. The last assertion once more follows from \Cref{cor:m boundary}.
\end{proof}
We provide an example which shows that $h^\ast_{\partial P,\omega}$ being a shifted sum of $M$-sequences does not necessarily imply that so is $h^\ast_{P,\omega}$.

\begin{example}
    Once more, we consider Reeve's  tetrahedron
    \[
    P_r \coloneqq \conv((0,0,0),(1,0,0),(0,1,0),(1,1,r)).
    \]
    for $r \geq 2$. We let $Q_r\coloneqq\mathrm{Pyr}^k(P_r)$ be the $k$-fold pyramid over $P_r$, where the new coordinates are $x_{4},\ldots,x_{3+k}$. 
    Moreover, we set $\omega=x_4\cdots x_{3+k}$. We have $\omega\in R_{Q_r}$ and the facets of $\mathcal{T}_0$ (cf. \Cref{prop:only boundary $M$-sequence}) are joins of a facet of $P_r$ with the $k$ apex vertices. In particular, they are unimodular. Additionally, $\mathcal{T}_0$ has a unique inclusion-minimal face containing all $k$ apex vertices. \Cref{prop:only boundary $M$-sequence} implies that $\KK_\omega[\partial Q_r]$ is generated in degree $k$ and that $(h^\ast_{\partial Q_r,\omega,k+1},\ldots,h^\ast_{\partial Q_r,\omega,2k+3})$ is an $M$-sequence. Indeed, an easy computation shows that
    \[
    h^\ast_{\partial Q_r,\omega}(z)=z^k(1+z+z^2+z^3).
    \]
    On the other hand,
    \[
    h^\ast_{Q_r,\omega}(z)=z^k(1+(r-1)z^2)
    \]
    and, due to the internal $0$, the corresponding $h^\ast$-vector cannot be an $M$-sequence. On the level of relative toric face modules, the relative toric face  module $\KK_\omega[Q_r]$~--~ viewed as a $\KK[M_1]$-module~--~  has one minimal generator in degree $k$; namely, $x^{(0,0,0,\mathbf{1}_k,k,\mathbf{1}_k)}$, where $\mathbf{1}_k\coloneqq\underbrace{(1,\ldots,1)}_{k \text{ times}}$ and $r-1$ minimal generators in degree $k+2$, which are $x^{(1,1,j,\mathbf{1}_k,k+2,\mathbf{1}_k)}$ for $1\leq j\leq r-1$. The latter are removed when passing to the relative toric face module of the boundary.
\end{example}

\subsubsection{Consequences for weights in $S_P$}\label{subsect:S_P boundary}
Using the results from the previous subsubsection together with the chamber decomposition from \Cref{subsect:weight in S_P}, we can transfer results for $\KK_\omega[P]$ and weights in $S_P$ to results for $\KK_\omega[\partial P]$ and weights in $S_P$. 

The next result is a version of \Cref{thm:powers} for the weighted boundary $h^\ast$-vector.
\begin{theorem}
    Let $P\subseteq\RR^d$ be a $d$-dimensional lattice polytope and let  $\ell$ be an integral linear form. If the active facets of the two chamber polytopes $P_{\ell^2}^-$ and $P_{\ell^2}^+$ are lattice polytopes with the integer decomposition property, then $(1,h_{\partial P,\ell^{2k},2}^\ast,\ldots,h_{\partial P,\ell^{2k},d+2k})$ is an $M$-sequence for any $k\geq 1$. In particular, $h^\ast_{\partial P,\ell^{2k}}$ is non-negative.
    Moreover, the assumptions hold for any $2$-dimensional and $3$-dimensional lattice polytope, if  $P_{\ell^2}^-$ and $P_{\ell^2}^+$ are lattice polytopes.
\end{theorem}

\begin{proof}
    By construction, all but one facets of each chamber polytope are active with $\{\ell=0\}\cap P_{\ell^2}^+=\{\ell=0\}\cap P_{\ell^2}^-$ being the unique inactive facet. If $F$ is an active facet of $P_{\ell^2}^+$ (or $P_{\ell^2}^-$), then $F\cap \{\ell=0\}$ is a face of $F$ (which might be empty). Since all factors of the chamber weight have the same zero face, we can apply  \Cref{prop:boundaryIDP}~(1).
    It follows that their toric boundary  modules are generated in degree $1$ over their respective degree $1$ subalgebras and that their shifted boundary $h^\ast$-vectors are $M$-sequences. Finally, using \Cref{cor:m boundary} and \Cref{prop:gradedModule} we conclude that $(1,h_{\partial P,\ell^{2k},2}^\ast,\ldots,h_{\partial P,\ell^{2k},d+2k})$ is an $M$-sequence.
    
    Since for $2$- and $3$-dimensional lattice polytopes, the boundary facets are $1$- and $2$-dimensional lattice polytopes, the condition on the active facets being IDP is always satisfied in these cases. This finishes the proof.
\end{proof}

As pointed out in \Cref{rem:mixture S_P}, one can use the results for weights in $R_P$ to show results for weights in $S_P$, by imposing conditions that guarantee generation of the relative toric boundary face  modules in the same degree. However, this does not yield very enlightening new results, which is why we do not pursue this approach further.

\subsubsection{Weighted boundary $h^\ast$-vectors via triangulations}\label{subsubsec: triang}
In view of the results of \Cref{subsec: triang}, a natural question is whether we can also compute the weighted boundary $h^\ast$-vector via triangulations. As this is true for the unweighted boundary $h^\ast$-vector (see \cite{JuhnkeSchlie2025}), it seems reasonable to believe that this continues to hold in the weighted setting. The first ingredient is an analog of \Cref{prop:chimney}. 

\begin{proposition}\label{prop:Boundarychimney}
    Let $P\subseteq \RR^d$ be a $d$-dimensional rational polytope and let $\omega=\ell_1\cdots \ell_m\in R_P$ be  a homogeneous degree $m$-weight whose factors take non-negative integral values on the lattice points of $C(P)$.
    Let $L_i=P_\omega\cap\{\lambda_i=0\}$ and $U_i=P_\omega\cap\{\lambda_i=\ell_i(\bs{x},1)\}$ denote the lower and upper facets of $P_\omega$. %  and let $\mathcal D_\omega$ be the polytopal complex with facets the facets of $P_\omega$ that are neither upper nor lower facets.
    Then, $h^\ast_{\partial P,\omega}$ is equal to the $h^\ast$-vector of  $\partial( P_\omega)\setminus \left (\bigcup_{i=1}^mL_i \cup \textnormal{relint}\left(\bigcup_{i=1}^m U_i\right)\right) $,
    where the relative interior is taken inside $\partial(P_\omega)$.
    %Moreover, $(\partial P)_\omega$ is equal to the boundary of the chimney polytope $P_\omega$ with the relative interiors of all upper  %facets  $\{\ell_i(x)=\lambda_i\}$ removed.
\end{proposition}

%In the following, we will refer to $(\partial P)_\omega$ as \emph{(iterated) boundary chimney polytope} of $P$.

\begin{proof}
    First, note that $(\bs x,1,\bs \lambda_)\in P_\omega$ lies in the boundary of $P_\omega$ if and only if $\bs x\in \partial P$ or there exists $1\leq i\leq m$ such that $\lambda_i\in\{0,\ell_i(\bs{x})\}$. 
    It then follows that 
    \begin{align*}
        \partial( P_\omega)\setminus \left (\bigcup_{i=1}^mL_i \cup \reli\left(\bigcup_{i=1}^m U_i\right)\right)
        =\{(\bs{x},1,\bs \lambda):\bs{x}\in \partial P \text{ and }  0<\lambda_i\leq \ell_i(\bs{x},1) \text{ for all }i\}.
    \end{align*}
    The statement now follows in exactly the same way as \Cref{prop:chimney}, using the interpretation of the weighted boundary $h^\ast$-vector as the Hilbert function of an Artinian reduction of the relative toric face module $\KK_\omega[\partial P] $ (see \Cref{sec:boundary}).
\end{proof}
%In the following, we use $x_1,\ldots,x_d$ for the coordinates corresponding to $P$ and $a_1,\ldots,a_m$ for the additional chimney coordinates corresponding to $\ell_1,\ldots,\ell_m$. 

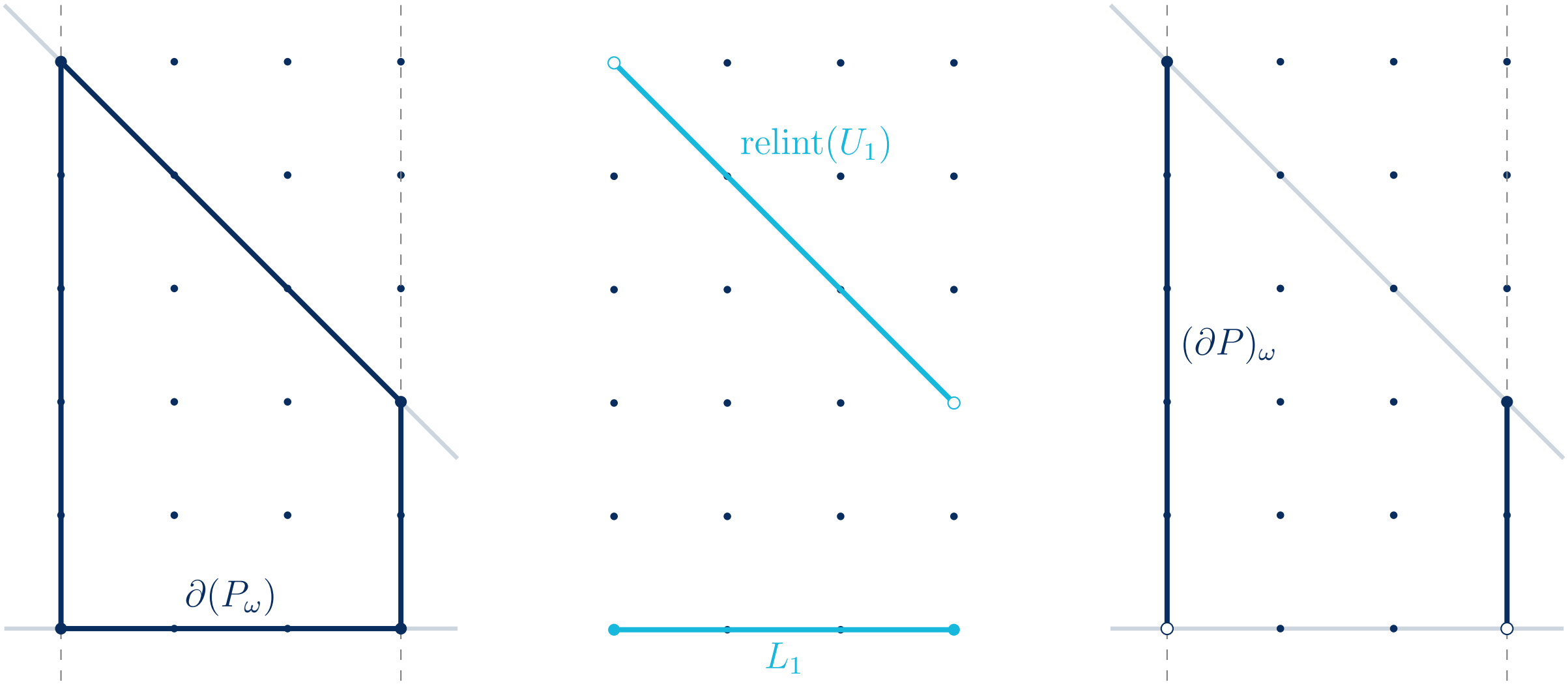
\begin{figure}[h]
    \centering
    \begin{subfigure}{0.32\textwidth}
        \centering
        \begin{tikzpicture}[scale=1.15,axis/.style={->,gray}]
            % draw lattice points
            \foreach \x in {0,1,2,3}
                \foreach \y in {-1,0,1,2,3,4}
                    {\node[pt,color=tcNavy,scale=0.7] at (\x,\y) {};}
            % draw affine linear functionals b and t
            \draw[color=tcNavy,very thick,opacity=0.2] (-0.5,-1)--(3.5,-1);
            \draw[color=tcNavy,very thick,opacity=0.2] (-0.5,4.5)--(3.5,0.5);
            % \node[right,scale=0.85,color=tcNavy] at (3.1,1) {$t_1$};
            % \node[above right,scale=0.85,color=tcNavy] at (3.1,-1) {$b_1$};
            % draw chimney over P
            \draw[dashed,color=gray] (0,4.5)--(0,-1.5);
            \draw[dashed,color=gray] (3,4.5)--(3,-1.5);
            % \node[left,scale=0.85,color=black] at (3,3.5) {$P \times \RR$};
            % chimney polytope
            % \fill[tcBlue,opacity=0.1] (0,-1)--(3,-1)--(3,1)--(0,4)--cycle;
            % \node[above,tcBlue,scale=0.9] at (1.5,1.25) {$P_\omega$};
            % \node[blue,right,scale=0.85] at (0,1.5) {$\operatorname{Chim}(P;b_1,t_1)$};
            % draw polytope P=[0,3]
            \node[pt,color=tcNavy,scale=1.1] at (0,-1){};
            \node[pt,color=tcNavy,scale=1.1] at (3,-1){};
            \draw[line width=1.5pt,tcNavy] (0,-1)--(3,-1);
            \node[above, scale=0.9,color=tcNavy] at (1.5,-1) {$\partial (P_\omega)$};
            % draw boundary of chimney polytope
            \node[pt,color=tcNavy,scale=1.1] at (0,4){};
            \node[pt,color=tcNavy,scale=1.1] at (3,1){};
            \draw[line width=1.5pt,tcNavy] (0,-1)--(0,4);
            \draw[line width=1.5pt,tcNavy] (0,4)--(3,1);
            \draw[line width=1.5pt,tcNavy] (3,-1)--(3,1);
        \end{tikzpicture}
        % \subcaption{$P_1=\operatorname{Chim}(P;b_1,t_1)$}
    \end{subfigure}
    \hfill%
    \begin{subfigure}{0.32\textwidth}
        \centering
        \begin{tikzpicture}[scale=1.15,axis/.style={->,gray}]
            % draw lattice points
            \foreach \x in {0,1,2,3}
                \foreach \y in {-1,0,1,2,3,4}
                    {\node[pt,color=tcNavy,scale=0.7] at (\x,\y) {};}
            % draw affine linear functionals b and t
            % \draw[color=tcNavy,very thick,opacity=0.4] (-0.5,-1)--(3.5,-1);
            % \draw[color=tcNavy,very thick,opacity=0.4] (-0.5,4.5)--(3.5,0.5);
            % % \node[right,scale=0.85,color=tcNavy] at (3.1,1) {$t_1$};
            % % \node[above right,scale=0.85,color=tcNavy] at (3.1,-1) {$b_1$};
            % % draw chimney over P
            % \draw[dashed,color=gray] (0,4.5)--(0,-1.5);
            % \draw[dashed,color=gray] (3,4.5)--(3,-1.5);
            % \node[left,scale=0.85,color=black] at (3,3.5) {$P \times \RR$};
            % chimney polytope
            % \fill[tcBlue,opacity=0.1] (0,-1)--(3,-1)--(3,1)--(0,4)--cycle;
            % \node[blue,right,scale=0.85] at (0,1.5) {$\operatorname{Chim}(P;b_1,t_1)$};
            % draw polytope P=[0,3]
            \node[pt,color=tcCyan,scale=1.1] at (0,-1){};
            \node[pt,color=tcCyan,scale=1.1] at (3,-1){};
            \draw[line width=1.5pt,tcCyan] (0,-1)--(3,-1);
            \node[below, scale=0.9,color=tcCyan] at (1.5,-1) {$L_1$};
            \draw[line width=1.5pt,tcCyan] (0,4)--(3,1);
            \node[circle,draw=tcCyan,fill=white,inner sep=1.1pt,scale=1.1] at (0,4){};
            \node[circle,draw=tcCyan,fill=white,inner sep=1.1pt,scale=1.1] at (3,1){};
            \node[above right, scale=0.9,color=tcCyan] at (1,3) {$\reli (U_1)$};
        \end{tikzpicture}
        % \subcaption{$P_2=\operatorname{Chim}(P_1;b_2,t_2)$}
    \end{subfigure}
    \hfill%
    \begin{subfigure}{0.32\textwidth}
        \centering
        \begin{tikzpicture}[scale=1.15,axis/.style={->,gray}]
            % draw lattice points
            \foreach \x in {0,1,2,3}
                \foreach \y in {-1,0,1,2,3,4}
                    {\node[pt,color=tcNavy,scale=0.7] at (\x,\y) {};}
            % draw affine linear functionals b and t
            \draw[color=tcNavy,very thick,opacity=0.2] (-0.5,-1)--(3.5,-1);
            \draw[color=tcNavy,very thick,opacity=0.2] (-0.5,4.5)--(3.5,0.5);
            % \node[right,scale=0.85,color=tcNavy] at (3.1,1) {$t_1$};
            % \node[above right,scale=0.85,color=tcNavy] at (3.1,-1) {$b_1$};
            % draw chimney over P
            \draw[dashed,color=gray] (0,4.5)--(0,-1.5);
            \draw[dashed,color=gray] (3,4.5)--(3,-1.5);
            % \node[left,scale=0.85,color=black] at (3,3.5) {$P \times \RR$};
            % chimney polytope
            % \fill[tcBlue,opacity=0.1] (0,-1)--(3,-1)--(3,1)--(0,4)--cycle;
            % \node[blue,right,scale=0.85] at (0,1.5) {$\operatorname{Chim}(P;b_1,t_1)$};
            % draw polytope P=[0,3]
            \node[pt,color=tcNavy,scale=1.1] at (0,4){};
            \node[pt,color=tcNavy,scale=1.1] at (3,1){};
            \draw[line width=1.5pt,tcNavy] (0,-1)--(0,4);
            % \node[below, scale=0.85,color=tcCyan] at (1.5,-1) {$L_1$};
            \draw[line width=1.5pt,tcNavy] (3,-1)--(3,1);
            \node[circle,draw=tcNavy,fill=white,inner sep=1.1pt,scale=1.1] at (0,-1){};
            \node[circle,draw=tcNavy,fill=white,inner sep=1.1pt,scale=1.1] at (3,-1){};
            % \node[above right, scale=0.85,color=tcCyan] at (1,3) {$\reli (U_1)$};
            \node[right, scale=0.9,color=tcNavy] at (0,1.5) {$(\partial P)_\omega$};
        \end{tikzpicture}
        % \subcaption{$P_2=\operatorname{Chim}(P_1;b_2,t_2)$}
    \end{subfigure}
    \caption{Construction of the chimney polytope over the boundary of $P$.}
    \label{fig:chimneyPolyBoundary}
\end{figure}

\begin{remark}
    As already pointed out in \Cref{subs:chimney}, the chimney construction does not only make sense for polytopes but general sets in $\RR^d$. In particular, one can apply it to the boundary of a polytope. For a lattice polytope $P$ and a weight $\omega=\ell_1\cdots \ell_m\in R_P$ such that each $\ell_i$ takes non-negative integral values on the lattice points of $C(P)$, we set
    \begin{align*}
        \operatorname{Chim}(\partial P,\omega)\coloneqq &\operatorname{Chim}^{(m)}(\partial P\times \{1\};\boldsymbol{0},\boldsymbol{\ell})\\
        =&\{(\bs{x},1,\bs{\lambda})~:~\bs{x}\in \partial(P), 0\leq \lambda_i\leq \ell_i(\bs{x},1)\}
    \end{align*}
   With this definition  $\partial( P_\omega)\setminus \left (\bigcup_{i=1}^mL_i \cup \reli\left(\bigcup_{i=1}^m U_i\right)\right) $ is equal to the $\operatorname{Chim}(\partial P,\omega)$ with the lower facets $\operatorname{Chim}(\partial P,\omega)\cap \{\lambda_i=0\}$ removed (see \Cref{fig:chimneyPolyBoundary}). This follows directly from the description of the relevant subcomplex of the boundary of $P_\omega$ in the proof of \Cref{prop:Boundarychimney}. We note that this relative complex cannot be described as a half-open polytope. 
\end{remark}

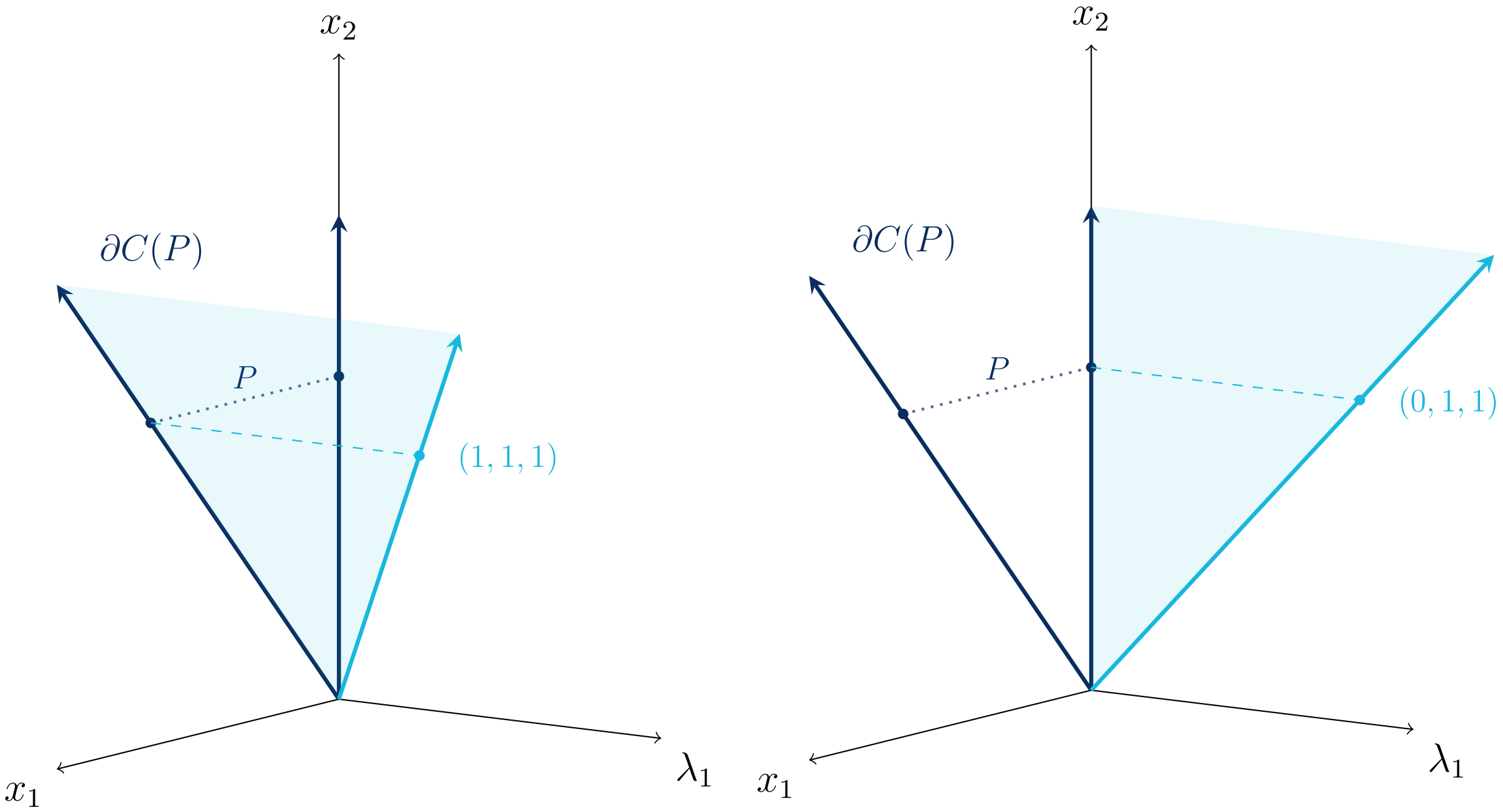
\begin{figure}[h]
    \centering
    \tdplotsetmaincoords{80}{125}
    \begin{tikzpicture}[scale=3.4, tdplot_main_coords, axis/.style={->,black}, 
                        vector/.style={-stealth,tcNavy,very thick}, 
                        vector guide/.style={dashed,tcNavy,thick}]
        \begin{scope}
            \coordinate (0) at (0,0,0);
            % draw axes
            \draw[axis] (0,0,0)--(1.5,0,0) node[anchor=north east]{$x_1$};
            \draw[axis] (0,0,0)--(0,1.2,0) node[anchor=north west]{$\lambda_1$};
            \draw[axis] (0,0,0)--(0,0,2) node[anchor=south]{$x_2$};
            % lifted cone
            \node[scale=0.9,tcNavy] at (0.85,-0.1,1.5) {$\partial C(P)$};
            % draw cone(P)
            \draw[vector] (0)--(1.5,0,1.5);
            \draw[vector] (0)--(0,0,1.5);
            % \fill[tcNavy, opacity=0.12] (0)--(1.5,0,1.5)--(0,0,1.5)--cycle;
            \node[pt,color=tcNavy] at (1,0,1) {};
            \node[pt,color=tcNavy] at (0,0,1) {};
            \draw[color=tcNavy,thick,opacity=0.7,dotted] (1,0,1)--(0,0,1);
            \node[above,scale=0.8,tcNavy] at (0.5,0,1) {$P$};
            % draw lift by lambda
            \draw[vector, color=tcCyan] (0)--(1.5,1.5,1.5);
            \fill[tcCyan, opacity=0.1] (0)--(1.5,0,1.5)--(1.5,1.5,1.5)--cycle;
            % \fill[tcCyan, opacity=0.1] (0)--(0,0,1.5)--(1.5,1.5,1.5)--cycle;
            \node[pt,tcCyan] at (1,1,1) {};
            \node[right,scale=0.8,tcCyan] at (1,1.1,1) {$(1,1,1)$};
            % draw fibres 
            \draw[tcCyan, dashed] (1,0,1)--(1,1,1);
            % \draw[tcCyan, dashed] (0.75,0,1)--(0.75,0.75,1);
            % \draw[tcCyan, dashed] (0.5,0,1)--(0.5,0.5,1);
            % \draw[tcCyan, dashed] (0.25,0,1)--(0.25,0.25,1);
        \end{scope}
        \begin{scope}[shift={(-4,0,-0.55)}]
            \coordinate (0) at (0,0,0);
            % draw axes
            \draw[axis] (0,0,0)--(1.5,0,0) node[anchor=north east]{$x_1$};
            \draw[axis] (0,0,0)--(0,1.2,0) node[anchor=north west]{$\lambda_1$};
            \draw[axis] (0,0,0)--(0,0,2) node[anchor=south]{$x_2$};
            % lifted cone
            \node[scale=0.9,tcNavy] at (0.85,-0.1,1.5) {$\partial C(P)$}; 
            % draw cone(P)
            \draw[vector] (0)--(1.5,0,1.5);
            \draw[vector] (0)--(0,0,1.5);
            % \fill[tcNavy, opacity=0.1] (0)--(1.5,0,1.5)--(0,0,1.5)--cycle;
            \node[pt,color=tcNavy] at (1,0,1) {};
            \node[pt,color=tcNavy] at (0,0,1) {};
            \draw[color=tcNavy,thick,opacity=0.7,dotted] (1,0,1)--(0,0,1);
            \node[above,scale=0.8,tcNavy] at (0.5,0,1) {$P$};
            % draw lift by lambda
            \draw[vector, color=tcCyan] (0)--(0,1.5,1.5);
            % \fill[tcCyan, opacity=0.1] (0)--(1.5,0,1.5)--(0,1.5,1.5)--cycle;
            \fill[tcCyan, opacity=0.1] (0)--(0,0,1.5)--(0,1.5,1.5)--cycle;
            \node[pt,color=tcCyan] at (0,1,1) {};
            \node[right,scale=0.8,tcCyan] at (0,1.1,1) {$(0,1,1)$};
            % draw fibres 
            \draw[color=tcCyan, dashed] (0,0,1)--(0,1,1);
            % \draw[color=tcCyan, dashed] (0.75,0,1)--(0.75,0.25,1);
            % \draw[color=tcCyan, dashed] (0.5,0,1)--(0.5,0.5,1);
            % \draw[color=tcCyan, dashed] (0.25,0,1)--(0.25,0.75,1);
        \end{scope}
    \end{tikzpicture}
    \caption{$\omega$-lifted boundary cone $C_\omega(\partial P)$ for $P=[0,1]$ and $\omega=x_1$ (left), respectively $\omega=x_2-x_1$ (right). In each picture, the shaded cone generates $C_b(P)$. The additional blue ray is the collapsed lift of the inactive endpoint and belongs to $C_0(P)$.}
    \label{fig:liftedBoundaryCone}
\end{figure}

\begin{remark}\label{rem: relative fan}
    At the beginning of \Cref{sec:boundary} we defined the toric boundary module as the relative toric face module of the relative fan 
    $(C_\omega(\partial P),C_0(P)\cap C_\omega(\partial P))$. 
    \Cref{prop:Boundarychimney} allows us to interpret the components of this relative fan via the chimney polytope, as follows: Let $C_b(P)$ be the fan generated by the cones over the facets of $P_\omega$ that are neither lower nor upper, i.e.,
    \[
    C_b(P)\coloneqq
    \left\langle
    C(\tau):
    \tau\text{ is a facet of }P_\omega:\,\tau\notin \{U_i,L_i~:~1\leq i\leq m
    \}\right\rangle.
    \]
    Here, for a collection of cones $C_1,\ldots,C_s$, we use  $\langle C_1,\ldots,C_s\rangle$ to denote the fan
    generated by these cones and all their faces. 
    The facets occurring in the definition of $C_b(P)$ are exactly the chimney lifts of the facets of $P$ on which  no $\ell_i$ vanishes identically. The chimney lifts of the remaining facets of $P$ are contained in lower facets of the chimney polytope, meaning that their  cones belong to $C_0(P)$. This shows
    \[
    |C_\omega(\partial P)|\setminus |C_0(P)\cap C_\omega(\partial P)|=|C_b(P)|\setminus |(C_0(P)\cap C_b(P))|.
    \]
    Since both relative fans $(C_\omega(\partial P),C_0(P)\cap C_\omega(\partial P))$ and $(C_b(P),C_0(P)\cap C_b(P))$ inherit their fan structure from $C_\omega(P)$, their relative toric face modules are isomorphic. Hence, 
    \[
    \KK_\omega[\partial P]=\KK[C_\omega(\partial P),C_0(P)\cap C_\omega(\partial P)]\cong \KK[C_b(P),C_0(P)\cap C_b(P)].
    \]
    This realizes the weighted boundary Ehrhart series as the Hilbert series of the relative  toric face module of  another, smaller relative fan. 
\end{remark}
We illustrate this remark with an example.
\begin{example}
    Let $P=[0,1]$ and $\omega=x_1$, see \Cref{fig:liftedBoundaryCone}. We have
    \[
    C_\omega(P)
    =\{(x_1,x_2,\lambda_1)~:~0\leq\lambda_1\leq x_1\leq x_2\}.
    \]
    Note that, in the chimney polytope $P_\omega$, the fiber over $0$ is just a point, whereas the fiber over $1$ is a segment. The fan $C_\omega(\partial P)$ hence has two maximal cones, one $1$-dimensional,  generated by $(0,1,0)$, and  one $2$-dimensional, generated by $(1,1,0)$ and $(1,1,1)$. The latter is the only maximal  cone, corresponding to a facet of $P_\omega$ that is neither upper nor lower and thus the only maximal cone in $C_b(P)$. 
    Thus $C_\omega(\partial P)$ has an additional
    one-dimensional maximal cone. 
    Computing the supports of the two relative fans, we get
    \[
    \begin{aligned}
    |C_\omega(\partial P)|
    \setminus|C_0(P)\cap C_\omega(\partial P)|
    &=
    |C_b(P)|\setminus|C_0(P)\cap C_b(P)|\\
    &=
    \{(t,t,\lambda_1)~:~0<\lambda_1\leq t\}.
    \end{aligned}
    \]
    The boundary chimney module is generated by
    $x^{(1,1,1)}$ in degree $1$, and
    \[
    \Hilb(\KK_\omega[\partial P];z)
    =\sum_{n\geq1}nz^n
    =\frac{z}{(1-z)^2}.
    \]
    Hence $h^\ast_{\partial P,\omega}(z)=z$.
    The case $\omega=x_2-x_1$ is obtained by exchanging
    the endpoints; its boundary module is generated by
    $x^{(0,1,1)}$ and has the same Hilbert series.
\end{example}

The next statement provides the analog of \Cref{thm:relativeBM}.

\begin{theorem}\label{th:boundaryBetke}
    Let $P\subseteq\RR^d$ be a $d$-dimensional lattice polytope and let $\omega=\ell_1\cdots\ell_m\in R_P$ be a degree $m$-weight whose factors take non-negative integral values on the lattice points of $C(P)$. Let $\mathcal D_\omega$ be the polytopal complex with the facets of $P_\omega$ that are neither upper nor lower facets. Moreover, set
    \[
    \mathcal E_\omega = \{G\in\mathcal D_\omega:G\subseteq\{\lambda_i=0\}\textnormal{ for some }i\}.
    \]
    Let $\mathcal T$ be a regular unimodular triangulation of $\mathcal D_\omega$, and let $\mathcal T_0$ be its restriction to $\mathcal E_\omega$. Then the weighted boundary $h^\ast$-vector equals the $h$-vector of the relative simplicial complex $(\mathcal T,\mathcal T_0)$, i.e.,
    \[
    h^\ast_{\partial P,\omega}(z) = h_{\mathcal T,\mathcal T_0}(z).
    \]
\end{theorem}

\begin{proof}
    We omit the proof since it follows by exactly the same arguments as the one of \Cref{thm:relativeBM}.
\end{proof}

It follows from the proof (see \Cref{thm:relativeBM}) that the toric boundary face module admits a Gr\"obner degeneration
to the relative toric face  module $\KK[\mathcal T,\mathcal T_0]$. In particular, we can once again use initial ideals to compute it.

Though we cannot apply \Cref{th:boundaryBetke} if the complex  $\mathcal D_\omega$ from the previous theorem does not admit a unimodular triangulation, it is nevertheless reasonable to believe that there is an analog of \Cref{prop:relativeBMDecomposition}. Indeed, \Cref{lem:relative BetkeMcMullen} immediately implies the following statement:
\begin{theorem} \label{thm:weightedBMbound}
    Let $P\subseteq\RR^d$ be a $d$-dimensional lattice polytope and
    let $\omega=\ell_1\cdots\ell_m\in R_P$ be a degree $m$-weight whose factors take non-negative integral values on the lattice points of $C(P)$. 
    Let $\mathcal T$ be a lattice triangulation of $\mathcal D_\omega$, and let $\mathcal T_0$ be its restriction
    to $\mathcal E_\omega$. 
    Then, 
    \[
    h^\ast_{\partial P,\omega}(z)
    =\sum_{F\in\mathcal{T}}\ell_F^\ast(z)h_{(\link_{\mathcal{T}}(F),\link_{\mathcal{T}_0}(F))}(z).
    \]
\end{theorem}

We conclude this section with an analog of \Cref{thm:weighted Betke McMullen} for weighted boundary $h^\ast$-vectors.
\begin{theorem}\label{thm: weighted Betke McMullen}
    Let $P\subseteq\RR^d$ be a $d$-dimensional lattice polytope and let $\mathcal{T}$ be a lattice triangulation of $\partial P$. For every homogeneous degree-$m$ weight, we have
    \[
    h^\ast_{\partial P,\omega}(z)=\sum_{F\in \mathcal{T}}\ell^\ast_{F,\omega}(z)h_{\link_{\mathcal{T}}(F)}(z),
    \]
    where we set $h^\ast_{\emptyset,\omega}(z)=\omega(\bs{0})$.
\end{theorem}

\begin{proof}
    This is a direct consequence of \Cref{rem:weighted Betke McMullen} since a lattice triangulation $\mathcal T$ of $\partial P $ is a pure $(d-1)$-dimensional geometric simplicial complex.
\end{proof}

%%%--------------------------------------------------------------------------------%%%
%%%                           S E C T I O N     8                                  %%%
%%%--------------------------------------------------------------------------------%%%
\section{Algebraic interpretations of the weighted interior polynomial}\label{sec:interior}

We now return to Conjecture \ref{conj:JS} at the end of \Cref{sec:combinatorial perspective} concerning the coefficientwise non-negativity of $b_\omega(z)$ for $\omega \in R_P$. Our algebraic perspective allows us to answer this conjecture in the affirmative. The geometric observation underlying our approach is that translation  of $C(P)$ by an interior lattice point  moves the entire cone into its interior.

Recall that $\ell \coloneq \min(m \in\NN~:~ (m P)^\circ \cap \ZZ^d \neq \emptyset)$ is the codegree of $P$. Fix such a lattice point $\bs{v} = (\bs{p},\ell) \in C(P)^\circ \cap \ZZ^{d+1}$. Since $\bs{v}+C(P) \subseteq C(P)^\circ$, translation by $\bs{v}$ induces an injection
\[
C(P) \cap \ZZ^{d+1} \longrightarrow C(P)^\circ \cap \ZZ^{d+1},\hspace{1em} \bs{u} \longmapsto \bs{u}+\bs{v},
\]
which increases the height of every lattice point by $\ell$. This geometric observation is particularly relevant in view of the expression defining the interior residual polynomial $b_\omega(z)$. Indeed, we have
\[
z^\ell(1-z^q)b_\omega(z) = h^\ast_{P^\circ,\omega}(z) - z^\ell h^\ast_{P,\omega}(z),
\]
where $q$ is the denominator of $P$. 
Thus, to interpret this difference algebraically, we seek to embed a copy of the full weighted module, shifted by $\ell$, into the interior weighted module.

Consider the lift $(\bs{v},0,\dots,0) \in C_\omega(P)\cap \ZZ^{d+m+1}$ of our chosen interior lattice point $\bs{v}$ and the corresponding monomial
\[
f \coloneq x^{(\bs{v},\bs{0})} \in \KK[C_\omega(P)].
\]
Multiplication by $f$ acts on monomials as $x^{(\bs{u},\bs{\lambda})} \longmapsto x^{(\bs{u}+\bs{v},\bs{\lambda})}$. Recall the toric description of the interior module to be
\begin{align*}
    \KK_\omega[P^\circ] \coloneqq \KK[C_\omega(P), C_0(P) \cup C_\omega(\partial P)] = \bigoplus_{\substack{(\bs{u},\bs{\lambda})\in (C(P)\cap \ZZ^{d+1})\times \ZZ^m\\ \bs{u} \in C(P)^\circ \\ 0<\lambda_i\leq \ell_i(\bs{u}) \text{ for }1\leq i\leq m}}\KK x^{(\bs{u},\bs{\lambda})}.
\end{align*}
Together with \eqref{eq: toric face ring}, this yields the inclusions
\[
\KK_\omega[P^\circ] \subseteq \KK_\omega[P] \subseteq \KK[C_\omega(P)].
\]
For every monomial $x^{(\bs{u},\bs{\lambda})} \in \KK_\omega[P]$, we have $\bs{u}+\bs{v} \in C(P)^\circ$ and 
\[
0< \lambda_i \leq \ell_i(\bs{u}) \leq \ell_i(\bs{u}) + \ell_i(\bs{v}) = \ell_i(\bs{u}+\bs{v})
\]
for all $1 \leq i \leq m$. Consequently, $f\KK_\omega[P] \subseteq \KK_\omega[P^\circ]$. Since $\KK[C_\omega(P)]$ is a domain and $\deg f = \ell$, multiplication by $f$ gives rise to the graded short exact sequence
\begin{align}\label{eq:exact sequence interior}
    0 \longrightarrow \KK_\omega[P](-\ell) \xrightarrow[]{\cdot f} \KK_\omega[P^\circ] \longrightarrow \frac{\KK_\omega[P^\circ]}{f\KK_\omega[P]} \longrightarrow 0.
\end{align}
Here, the degree shift ensures that multiplication by $f$ is degree-preserving, i.e.,
\[
(\KK_\omega[P](-\ell))_n = (\KK_\omega[P])_{n-\ell}.
\]
It captures precisely those monomials of the interior weighted module that remain after translating the full weighted module by $x^{(\bs{v},0,\ldots,0)}$.

We are now ready to formulate and prove the interior analogue of \Cref{thm:M}.

\begin{theorem}\label{th:algebraic interior module}
    Let $P \subseteq \RR^d$ be a $d$-dimensional rational polytope with denominator $q$ and  codegree $\ell$. Let $\omega=\ell_1\cdots\ell_m\in R_P$ be a homogeneous degree $m$-weight such that $\ell_i$ takes integral non-negative values on the lattice points of $C(P)$ for $1\leq i \leq m$. Choose $\bs{p} \in (\ell P)^\circ \cap \ZZ^d$, $\bs{v}=(\bs{p},\ell)$ and $f=x^{(\bs{v},0,\dots,0)} \in \KK[C_\omega(P)]$. Then:
    \begin{itemize}
        \item[(1)] The module $\KK_\omega[P^\circ]/f\KK_\omega[P]$ is either zero or a Cohen-Macaulay $\KK[C_\omega(P)]$-module of dimension $d+m$.
        \item[(2)] Its Hilbert series is given by 
        \[
        \operatorname{Hilb}\left( \frac{\KK_\omega[P^\circ]}{f\KK_\omega[P]};z \right) = \operatorname{Ehr}_{P^\circ,\omega}(z) - z^\ell \operatorname{Ehr}_{P,\omega}(z) = \frac{z^\ell b_\omega(z)}{(1-z^q)^{d+m}},
        \]
        where
        \[
        b_\omega(z) = \frac{z^{-\ell} h^\ast_{P^\circ,\omega}(z) - h^\ast_{P,\omega}(z)}{1-z^q}.
        \]
        \item[(3)] The polynomial $b_\omega(z)$ is the Hilbert function of a finite-dimensional non-negatively graded $\KK[C_\omega(P)]$-module,  where $\KK$ is assumed to be infinite.
    \end{itemize}
    In particular, $b_\omega(z)$ has non-negative coefficients. Moreover, this non-negativity holds for every homogeneous weight $\omega \in R_P$.
\end{theorem}

\begin{proof}
Throughout this proof we assume that $\KK$ is infinite field, since a field extension  will preserve the Hilbert series and Cohen-Macaulayness.

    We first prove (1). The full and interior modules are maximal Cohen-Macaulay, and hence
    \[
    \depth \KK_\omega[P] = \depth \KK_\omega[P^\circ] = d+m+1.
    \]
    Here and below, depths and module dimensions are taken over $\KK[C_\omega(P)]$, with depth computed at its homogeneous maximal ideal. The conic descriptions explain why both modules are conic modules over the normal semigroup ring, which implies their maximal Cohen-Macaulayness.

    Assume the quotient in \eqref{eq:exact sequence interior} is nonzero. Applying \Cref{depth lemma} gives 
    \begin{align*}
        \depth\left( \frac{\KK_\omega[P^\circ]}{f\KK_\omega[P]} \right) &\geq \min\left( \depth\KK_\omega[P^\circ], \depth \KK_\omega[P](-\ell) -1 \right) \\ &= d+m.
    \end{align*}
    This is a lower bound on depth. To conclude Cohen-Macaulayness, we also need an upper bound on the dimension. The inclusion
    \[
    \KK_\omega[P^\circ] \subseteq \KK_\omega[P]
    \]
    implies
    \[
    f\KK_\omega[P^\circ] \subseteq f\KK_\omega[P].
    \]
    Consequently, $f$ annihilates the quotient in \eqref{eq:exact sequence interior}. This means its support is contained in the hypersurface defined by $f$, so
    \[
    \dim\left( \frac{\KK_\omega[P^\circ]}{f\KK_\omega[P]} \right) \leq \dim \left( \frac{\KK[C_\omega(P)]}{(f)} \right) = d+m.
    \]
    The last equality holds because $f$ is a nonzero non-unit in the domain $\KK[C_\omega(P)]$, whose dimension is $d+m+1$. Thus
    \[
    d+m \leq \depth \left( \frac{\KK_\omega[P^\circ]}{f\KK_\omega[P]} \right) \leq \dim\left( \frac{\KK_\omega[P^\circ]}{f\KK_\omega[P]} \right) \leq d+m.
    \]
    All inequalities are equalities, proving (1).

    For (2), additivity of Hilbert series in \eqref{eq:exact sequence interior} gives
    \begin{align*}
        \operatorname{Hilb}\left( \frac{\KK_\omega[P^\circ]}{f\KK_\omega[P]};z \right) &= \operatorname{Hilb}(\KK_\omega[P^\circ];z) - z^\ell \operatorname{Hilb}(\KK_\omega[P];z) \\ &= \Ehr_{P^\circ,\omega}(z) - z^\ell \Ehr_{P,\omega}(z) \\ &= \frac{h^\ast_{P^\circ,\omega}(z) - z^\ell h^\ast_{P,\omega}(z)}{(1-z^q)^{d+m+1}} \\ &= \frac{z^\ell b_\omega(z)}{(1-z^q)^{d+m}}.
    \end{align*}
    If the quotient is zero, this identity gives $b_\omega(z) = 0$, so the remaining assertions follow immediately.

    To prove (3) for the nonzero quotient, we use its Cohen-Macaulay property to remove the denominator by a regular sequence. The degrees of that sequence matter, i.e., we need parameters of degree $q$ to obtain factors $1-z^q$.

    Such parameters exist here. Every vertex of the height-one slice of $|C_\omega(P)|$ lies over a vertex of $P$, and each auxiliary coordinate is either $0$ or the corresponding $\ell_i$-value. Since $qP$ is integral and the forms $\ell_i$ are integral, every extremal ray of $|C_\omega(P)|$ contains a lattice point of height $q$. It follows that the degree-$q$ elements of $\KK[C_\omega(P)]$ generate an ideal whose radical is the irrelevant ideal. We may therefore choose $\theta_1,\dots,\theta_{d+m} \in \KK[C_\omega(P)]_q$ forming a homogeneous system of parameters for
    \[
    \frac{\KK_\omega[P^\circ]}{f\KK_\omega[P]}.
    \]
    Since this module is Cohen-Macaulay, the parameters form a regular sequence. Quotienting by a homogeneous non-zero-divisor of degree $q$ multiplies the Hilbert series by $1-z^q$. Applying this successively to the $d+m$ parameters yields
    \begin{align*}
        \operatorname{Hilb}\left( \frac{\KK_\omega[P^\circ]}{f\KK_\omega[P]+\sum_{i=1}^{d+m} \theta_i \KK_\omega[P^\circ]};z \right) = (1-z^q)^{d+m}\operatorname{Hilb}\left( \frac{\KK_\omega[P^\circ]}{f\KK_\omega[P]};z \right) = z^\ell b_\omega(z).
    \end{align*}
    The module on the left is finite-dimensional because we have divided out a full system of parameters.

    Furthermore, $\KK_\omega[P^\circ]$ has no components in degrees below $\ell$. By the definition of $\ell$, there are no interior base lattice points at those heights. The same holds for its quotient. Therefore the shifted module
    \[
    \left( \KK_\omega[P^\circ] / \left( f\KK_\omega[P]+\sum_{i=1}^{d+m} \theta_i \KK_\omega[P^\circ] \right) \right)(\ell)
    \]
    is non-negatively graded and has Hilbert series $b_\omega(z)$. This proves (3).

    In particular, 
    \[
    b_{\omega,j} = \dim_\KK \left( \frac{\KK_\omega[P^\circ]}{f\KK_\omega[P]+\sum_{i=1}^{d+m} \theta_i \KK_\omega[P^\circ]} \right)_{j+\ell} \geq 0.
    \]
    Finally, let $\omega \in R_P$ be any homogeneous weight of degree $m$. The last part of the theorem follows by the exact same argumentation as in the proof of \Cref{thm:M}.
\end{proof}

We note that the Hilbert series of $\KK_\omega[P^\circ]/f\KK_\omega[P]$ is independent of the precise lattice point in the interior of $\ell P$ used to define $f$.

\subsection{Beyond positivity: Weights in $R_P$}
In the same spirit as in \Cref{sec:M sequence} and \Cref{sec:boundary}, it is natural to ask whether there are situations in which $b_\omega(z)$ is not only guaranteed to have non-negative coefficients but satisfies stronger conditions as e.g., being a shifted sum of $M$-sequences. In contrast to the toric boundary module, the interior module $\KK_\omega[P^\circ]$ is not in general a quotient of $\KK_\omega[P]$.  Thus the quotient argument used for the boundary does not directly apply to the interior module. This in particular means, that generation of $\KK_\omega[P]$ in a single degree over $\KK[M_1]$ does not necessarily imply generation of $\KK_\omega[P^\circ]$ in a single degree $e$ over $\KK[M_1]$.  However, if this latter condition is satisfied, then the shifted quotient $\left(\KK_\omega[P^\circ]/f\KK_\omega[P]\right)(\ell)$ is generated in  degree $e-\ell$ (since it is a quotient of $\KK_\omega[P^\circ]$ and the degree is shifted by $\ell$). In particular, when $e=\ell$,
\Cref{prop:gradedModule} shows that the coefficients
of $b_\omega(z)$ form a sum of $M$-sequences. Using this idea, we are able to identify at least some well-behaved situations.

\begin{proposition}\label{prop:levelbounda}
    Let $P\subseteq \RR^d$ be a $d$-dimensional lattice polytope of codegree $\ell$ and let $\omega=\ell_1\cdots\ell_m\in R_P$ be a degree $m$-weight whose factors take non-negative integral values on the lattice points of $C(P)$. If $P$ is IDP and level, then $\KK_\omega[P^\circ]$ is generated in degree $\ell$ over $\KK[M_1]$ and hence so is $\KK_\omega[P^\circ]/f\KK_\omega[P]$. In particular, the coefficients of $b_\omega(z)$ form a sum of $M$-sequences. 
\end{proposition}
\begin{proof}
    In view of the discussion preceding this proposition and \Cref{prop:gradedModule}, it is enough to show that $\KK_\omega[P^\circ]$ is generated in  degree $\ell$ as $\KK[M_1]$-module. 

    Consider a monomial $x^{(\bs{u},\bs{\lambda})}\in \KK_\omega[P^\circ]$, where $\bs{u}\in C(P)\cap \ZZ^{d+1}$ is an interior lattice point at height $s> \ell$. Since $P$ is level, there exists $\bs{u}_0\in \reli(C(P))\cap \ZZ^{d+1}$ at height $\ell$ and $\bs{v}\in C(P)\cap\ZZ^{d+1}$ at height $s-\ell$ with $\bs{u}=\bs{u}_0+\bs{v}$. As $P$ is IDP, there exists $\bs{v}_0\in C(P)\cap \ZZ^{d+1}$ at height $1$ and $\bs{v}_1\in C(P)\cap \ZZ^{d+1}$ such that $\bs{v}=\bs{v}_0+\bs{v}_1$. Note that $\bs{u}'=\bs{u}_0+\bs{v}_1\in \reli(C(P))$. Set $\mu_i=\max\{0,\lambda_i-\ell_i(\bs{u}')\}$ for $1\leq i\leq m$. It is easy to see that $0\leq \mu_i\leq \ell_i(\bs{v}_0)$ and $1\leq \lambda_i-\mu_i\leq \ell_i(\bs{u}')$.
    This implies
    \[
    x^{(\bs{u},\bs{\lambda})}=\underbrace{x^{(\bs{v}_0,\bs{\mu})}}_{\in\KK[M_1]}\underbrace{x^{(\bs{u}',\bs{\lambda}-\bs{\mu})}}_{\in \KK_\omega[P^\circ]_{s-1}}.
    \]
    The claim follows by induction on $s$.
\end{proof}

Since every Gorenstein polytope is level (having one unique lattice point at height equal to the codegree $\ell$), the next consequence of \Cref{prop:levelbounda} is immediate.

\begin{corollary}\label{cor:intGorenstein}
     Let $P\subseteq \RR^d$ be a $d$-dimensional lattice polytope of codegree $\ell$ and let $\omega=\ell_1\cdots\ell_m\in R_P$ be a degree $m$-weight whose factors take non-negative integral values on the lattice points of $C(P)$. If $P$ is IDP and Gorenstein, then $\KK_\omega[P^\circ]$ and hence  $\KK_\omega[P^\circ]/f\KK_\omega[P]$ are generated in degree $\ell$ over $\KK[M_1]$. In particular, the coefficients of $b_\omega(z)$ form a sum of $M$-sequences. 
\end{corollary}
A natural instance, in which \Cref{cor:intGorenstein} can be applied, is when $P$ is a unimodular simplex. If, additionally, the forms $\ell_i$ evaluate to one on the unique lattice point at height $d+1$, then $\KK_\omega[P^\circ]$ and hence $\KK\omega[P^\circ]/f\KK_\omega[P]$ is cyclic and the coefficients of $b_\omega(z)$ form an $M$-sequence themselves.

\subsection{Beyond positivity: Weights in $S_P$}
Once again, the obvious question arises: Are similar results also valid for weight functions defined on $S_P$? Is it at least true that the evaluation of $b_{\omega}(z)$ at $z\geq 0$ is non-negative, and thus an interior analogue of \cite[Theorem 2.6]{BajoDavis+2024} holds? The next example illustrates that this is not the case. Even more, the evaluations are highly negative.
\begin{example}
    Let $P = [-1,1]$ and choose $\omega(x_1,x_2) = (4x_1^2 - x_2^2)^2 = (2x_1-x_2)^2(2x_1+x_2)^2$. One can easily check that $\omega$ is a non-negative product of linear forms, so $\omega \in S_P$. Moreover, $(-1/2,1)$ and $(1/2,1)$ lie in the interior of $C(P) = \{(x_1,x_2)~:~ x_2 \geq 0,~-x_2 \leq x_1\leq x_2\}$ and $\omega$ vanishes there, showing $\omega \notin R_P$. A direct computation then gives
    \[
    b_\omega(z) = 1-8z-50z^2-8z^3+z^4 .
    \]
    In particular $b_\omega(1)=-64<0$.
\end{example}

However, it is still conceivable that in some more restricted settings, the behavior of $b_\omega(z)$ can be controlled. In order to understand better when this is the case, we first provide an analog of \Cref{cor:weights in S_P properties of h}.

\begin{proposition}\label{prop:interior-chambers}
    Let $P\subseteq \RR^{d}$ be a $d$-dimensional rational polytope with denominator $q$ and codegree $\ell$, and let $0\neq \omega=s_1\cdots s_m\in S_P$ be a product of rational linear forms $s_1,\ldots,s_m$  taking integral values on the lattice points of $C(P)$. For $\bs{\epsilon}\in \{-1,1\}^m$ with $\dim P_{\bs s}^{\bs{\epsilon}}=d$, let $q_{\bs{\epsilon}}$ and $\ell_{\bs{\epsilon}}$ denote the denominator and the codegree  of the chamber polytope $P_{\bs s}^{\bs{\epsilon}}$, respectively. Set
    \[
    \ell_\omega
    =\min_{\substack{\bs \epsilon\in\{-1,1\}^m\\
                     \dim P_{\bs s}^{\bs \epsilon}=d}}\ell_{\bs \epsilon},
    \qquad\text{and}\qquad 
    Q=\operatorname{lcm}
    \bigl(q,q_{\bs \epsilon}~:~\dim P_{\bs s}^{\bs \epsilon}=d\bigr).
    \]
    Then $\ell_\omega$ is the weighted codegree of $P$, i.e., $\ell_\omega
    =\min\{r\in\ZZ_{>0}~:~L_{P^\circ,\omega}(r)>0\}$.
    Moreover, the following statements hold:
    \begin{itemize}
        \item[(1)]
        \[\left(\sum_{k=0}^{Q/q-1}z^{kq}\right)^{d+m+1}
        h^\ast_{P^\circ,\omega}(z)
        =
        \sum_{\substack{\bs \epsilon\in\{-1,1\}^m\\
                        \dim P_{\bs s}^{\bs \epsilon}=d}}
        \left(\sum_{k=0}^{Q/q_{\bs\epsilon}-1}z^{kq_{\bs \epsilon}}\right)^{d+m+1}
        h^\ast_{(P_{\bs s}^{\bs \epsilon})^\circ,\omega_{\bs \epsilon}}(z).\]
        The right-hand side has non-negative coefficients. In particular, $h^\ast_{P^\circ,\omega}(t)\geq0$ for every $t\geq0$.
        
        \item[(2)] If $\ell_{\bs{\epsilon}}=\ell$ for every $\bs{\epsilon}\in\{-1,1\}^m$ with $\dim P_{\bs s}^{\bs \epsilon}=d$, then
        \[
        \left(\sum_{k=0}^{Q/q-1}z^{kq}\right)^{d+m} b_\omega(z) = \sum_{\substack{\bs \epsilon\in\{-1,1\}^m\\
                \dim P_{\bs s}^{\bs \epsilon}=d}} \left(\sum_{k=0}^{Q/q_{\bs{\epsilon}}-1}z^{kq_{\bs{\epsilon}}}\right)^{d+m} b_{\omega_{\bs{\epsilon}}}(z).
        \]
        Consequently, $\left(\sum_{k=0}^{Q/q-1}z^{kq}\right)^{d+m} b_\omega(z)$ has non-negative coefficients and $b_\omega(t)\geq0$ for every $t\geq0$. If, moreover, every $q_{\bs{\epsilon}}$ divides $q$, then $b_\omega(z)$ itself has non-negative coefficients.
    \end{itemize}
\end{proposition}

\begin{proof}
    Since every interior lattice point of $C(P)$ with positive weight lies in the interior of a unique full-dimensional chamber cone and since all interior lattice points of such a chamber  have positive weight with respect to the weight $\omega_{\bs{\epsilon}}$, it follows that $\ell_\omega$ equals the weighted codegree of $P$. Weighted reciprocity (see \Cref{th:BrionVergneReci}) yields $\ell_\omega=q(d+m+1)-\deg h^\ast_{P,\omega}(z)$.
    
    For (1), note that, as $\omega$ vanishes on the hyperplanes of the arrangement $\mathcal{A}_{\bs s}$, it follows from the chamber decomposition that 
    \begin{equation}\label{eq:int}
    \Ehr_{P^\circ,\omega}(z)=\frac{h^\ast_{P^\circ,\omega}(z)}{(1-z^q)^{d+m+1}} = \sum_{\substack{\bs{\epsilon}\in\{-1,1\}^m\\  \dim P_{\bs s}^{\bs{\epsilon}}=d}} \frac{h^\ast_{(P_{\bs s}^{\bs{\epsilon}})^\circ,\omega_{\bs{\epsilon}}}(z)}{(1-z^{q_{\bs{\epsilon}}})^{d+m+1}}.
    \end{equation}
    Using that 
    \[
    \frac{1-z^Q}{1-z^q} =\sum_{k=0}^{Q/q-1}z^{kq}, \qquad\frac{1-z^Q}{1-z^{q_{\bs{\epsilon}}}} =\sum_{k=0}^{Q/q_{\bs{\epsilon}}-1}z^{kq_{\bs{\epsilon}}}
    \]
    the identity in (1) follows after multiplication of \eqref{eq:int} by $(1-z^Q)^{d+m+1}$.
    
    Since $\omega_{\bs{\epsilon}}\in R_{P_{\bs s}^{\bs{\epsilon}}}$, \Cref{thm:M} implies that  $h^\ast_{P_{\bs s}^{\bs{\epsilon}},\omega_{\bs{\epsilon}}}(z)$ has non-negative coefficients and using \Cref{th:BrionVergneReci} we conclude that 
    \[
    h^\ast_{(P_{\bs s}^{\bs{\epsilon}})^\circ,\omega_{\bs{\epsilon}}}(z) = z^{q_{\bs{\epsilon}}(d+m+1)} h^\ast_{P_{\bs s}^{\bs{\epsilon}},\omega_{\bs{\epsilon}}}(z^{-1}),
    \]
    showing that also $h^\ast_{(P_{\bs s}^{\bs{\epsilon}})^\circ,\omega_{\bs{\epsilon}}}(z)$ has non-negative coefficients. 
    It follows that the same is true for the sum on the right-hand side of the identity  in (1). Moreover, using that $
    \left(\sum_{k=0}^{Q/q-1}t^{kq}\right)^{d+m+1}\geq 1$ for all $t\geq 0$, we obtain that $h^\ast_{P^\circ,\omega}(t)\geq 0$ for all $t\geq 0$.
    
    For (2), assume that $\ell_{\bs \epsilon}=\ell$ for every full-dimensional chamber. Using the identity in (1) and the corresponding identity for $h^\ast_{P,\omega}(z)$ from \Cref{cor:weights in S_P properties of h}, we obtain
    \begin{align*}
        \frac{b_\omega(z)}{(1-z^q)^{d+m}} =& \frac{z^{-\ell}h^\ast_{P^\circ,\omega}(z)-h^\ast_{P,\omega}(z)}{(1-z^q)^{d+m+1}}\\=
        &\sum_{\substack{\bs{\epsilon}\in\{-1,1\}^m\\ \dim P_{\bs s}^{\bs{\epsilon}}=d}}\frac{z^{-\ell}h^\ast_{(P_{\bs s}^{\bs{\epsilon}})^\circ,\omega_{\bs{\epsilon}}}(z)-h^\ast_{P_{\bs s}^{\bs{\epsilon}},\omega_{\bs{\epsilon}}}(z)}{(1-z^{q_{\bs{\epsilon}}})^{d+m+1}}=\sum_{\substack{\bs{\epsilon}\in\{-1,1\}^m\\ \dim P_{\bs s}^{\bs{\epsilon}}=d}}\frac{b_{\omega_{\bs{\epsilon}}}(z)}{(1-z^{q_{\bs{\epsilon}}})^{d+m}} 
    \end{align*}
    and the identity in (2) follows after multiplication by $(1-z^Q)^{d+m}$. Since $\omega_{\bs{\epsilon}}\in R_{P_{\bs s}^{\bs{\epsilon}}}$ for $\bs{\epsilon} \in\{-1,1\}^m$, \Cref{th:algebraic interior module} implies that the right-hand side has non-negative coefficients. Non-negativity of the evaluations $b_\omega(t)$ for $t\geq 0$ follows by similar arguments as the corresponding statement in (1).
    
    If every $q_{\bs{\epsilon}}$ divides $q$, then we have $Q=q$ and the left-hand side of the identity in (2) is equal to $b_\omega(z)$. 
\end{proof}

Using \Cref{prop:interior-chambers} we can show immediately that \Cref{prop:levelbounda} extends to weights in $S_P$ in a natural way.

\begin{corollary}\label{cor:intIDPlevel}
    Let $P\subseteq \RR^d$ be a $d$-dimensional lattice polytope  and assume that we are in the setting of \Cref{prop:interior-chambers}. If all chamber polytopes $P_{\bs s}^{\bs{\epsilon}}$ are lattice polytopes that are IDP and level
    of codegree $\ell$, then the coefficients of $b_\omega(z)$ form a sum of $ M$-sequences.
\end{corollary}

\begin{proof}
    By assumption, we have $q=q_{\bs{\epsilon}}=Q=1$. \Cref{prop:interior-chambers} (2) implies 
    \[
    b_\omega(z)=\sum_{\substack{\bs{\epsilon}\in\{-1,1\}^m\\\dim P_{\bs{\epsilon}}=d}} b_{\omega_{\bs{\epsilon}}}(z).
    \]
    It follows from \Cref{prop:levelbounda} that the coefficients of each $b_{\omega_{\bs{\epsilon}}}$ are a sum of $M$-sequences and consequently, so is their sum.
\end{proof}

\begin{remark}\label{rem: different normalizations}
    We could also have defined $b_\omega(z)$ using a different normalization (via the weighted codegree instead of the ordinary degree). Indeed, set
    \[
    \widetilde b_\omega(z)
    \coloneqq
    \frac{
    z^{-\ell_\omega}h^\ast_{P^\circ,\omega}(z)
    -h^\ast_{P,\omega}(z)}
    {1-z^q}.
    \]
    If $\ell_{\bs \epsilon}=\ell_\omega$ for every $\bs{\epsilon}\in\{-1,1\}^m$ with $\dim P_{\bs s}^{\bs \epsilon}=d$, then   \Cref{prop:interior-chambers}(2) holds with
    $b_\omega$ replaced by $\widetilde b_\omega$. If these chamber polytopes are additionally lattice polytopes, IDP and level with common codegree $\ell_\omega$ in place of $\ell$, then the coefficients of
    $\widetilde b_\omega(z)$ form a sum of $M$-sequences.
    
    Note that these two normalizations agree if $\ell_\omega=\ell$. This happens, e.g., for every non-zero $\omega\in R_P$. They  might be different for  weights in $S_P$, though, e.g., for $P=[-1,1]$ and $\omega=x_1^2$, the usual codegree equals $1$, while the weighted codegree is equal to $2$. This gives $b_\omega(z)=0$ and $\widetilde b_\omega(z)=2+2z$.
\end{remark}

The previous results allows us to show \emph{weighted} Stanley inequalities \cite[Proposition 4.1]{Stanley1991}. 

\begin{corollary}[Weighted Stanley inequalities]\label{cor:weightedStanley}
    Let $P\subseteq\RR^d$ be a $d$-dimensional rational polytope
    with denominator $q$ and codegree $\ell$, and let
    $0\neq\omega\in R_P$ be homogeneous degree $m$-weight .
    Set $s=\deg h^\ast_{P,\omega}(z)$. Then
    \[
    \sum_{j=0}^{\lfloor i/q\rfloor}
    h^\ast_{P,\omega,i-jq}
    \leq
    \sum_{j=0}^{\lfloor i/q\rfloor}
    h^\ast_{P,\omega,s-i+jq}
    \qquad (0\leq i\leq s).
    \]
    The same inequalities hold in the setting of
    \Cref{prop:interior-chambers}(2), provided that every
    full-dimensional chamber denominator divides $q$.
    
    For $q=1$, these inequalities become
    \[
    h^\ast_{P,\omega,0}+\cdots+h^\ast_{P,\omega,i}
    \leq
    h^\ast_{P,\omega,s}+\cdots+h^\ast_{P,\omega,s-i}.
    \]
    For $\omega=1$, this recovers Stanley's inequalities
    \cite[Proposition~4.1]{Stanley1991}.
\end{corollary}

\begin{proof}
    It follows from \Cref{th:algebraic interior module} and \Cref{prop:interior-chambers} (2) that the polynomial $b_\omega(z)$ has non-negative coefficients if $\omega\in R_P$ and under the conditions in \Cref{prop:interior-chambers}(2).
    In both settings, we have $\ell=\ell_\omega$ and the proof of \Cref{prop:interior-chambers} showed that $s=q(d+m+1)-\ell$. This implies 
    \[
    b_\omega(z)
    =
    \frac{
    z^s h^\ast_{P,\omega}(z^{-1})
    -h^\ast_{P,\omega}(z)}
    {1-z^q}.
    \]
    Comparing coefficients yields
    \[
    b_{\omega,i}
    =
    \sum_{j=0}^{\lfloor i/q\rfloor}
    \left(
    h^\ast_{P,\omega,s-i+jq}
    -h^\ast_{P,\omega,i-jq}
    \right)
    \geq0.
    \]
    For $q=1$, re-indexing gives the stated specialization.
\end{proof}

Additionally, \Cref{thm:Monotonicity general weights} together with weighted Ehrhart reciprocity (see \Cref{th:BrionVergneReci}) imply a monotonicity result for the weighted interior $h^\ast$-polynomial.

\begin{theorem}\label{thm:Interior monotonicity general weights}
    Let $P\subseteq Q\subseteq\RR^d$ be $d$-dimensional rational polytopes and let $g$ be a common multiple of the denominators $d_P$ and $d_Q$ of $P$ and $Q$, respectively. Then, for all homogeneous polynomials $\omega_P,\omega_Q\in \RR[x_1,\ldots,x_{d+1}]$ of degree $m$ such that $0\leq \omega_P\leq \omega_Q$ on $C(P)$ and $\omega_Q\geq 0$ on $C(Q)$, we have
    \begin{equation*}
        (1+z^{d_P}+\cdots +z^{g-d_P})^{d+m+1}h^\ast_{P^\circ,\omega_P}(z)\leq (1+z^{d_Q}+\cdots +z^{g-d_Q})^{d+m+1}h^\ast_{Q^\circ,\omega_Q}(z)
    \end{equation*}
    for all $z\geq 0$. In particular, if $P$ and $Q$ have the same denominator, then 
    \[
    h^\ast_{P^\circ,\omega_P}(z)\leq h^\ast_{Q^\circ,\omega_Q}(z) \quad\text{for all }z\geq 0.
    \]
\end{theorem}

\begin{proof}
    For $z>0$, \Cref{th:BrionVergneReci} gives
    \[
    h^\ast_{P^\circ,\omega_P}(z) = z^{d_P(d+m+1)}h^\ast_{P,\omega_P}(z^{-1})
    \]
    and 
    \[
    h^\ast_{Q^\circ,\omega_Q}(z) = z^{d_Q(d+m+1)}h^\ast_{Q,\omega_Q}(z^{-1}).
    \]
    Moreover, 
    \[
    1+z^{d_P}+\cdots + z^{g-d_P}= z^{g-d_P}\left( 1+z^{-d_P}+\cdots + z^{-(g-d_P)} \right),
    \]
    and the analogous identity holds with $d_Q$. Applying \Cref{thm:Monotonicity general weights} at $z^{-1} > 0$, we therefore obtain
    \begin{align*}
        (1&+z^{d_P}+\cdots + z^{g-d_P})^{d+m+1}h^\ast_{P^\circ,\omega_P}(z) \\ &= z^{g(d+m+1)} \left( 1+z^{-d_P}+\cdots + z^{-(g-d_P)} \right)^{d+m+1}h^\ast_{P,\omega_P}(z^{-1}) \\ &\leq z^{g(d+m+1)} \left( 1+z^{-d_Q}+\cdots + z^{-(g-d_Q)} \right)^{d+m+1}h^\ast_{Q,\omega_Q}(z^{-1}) \\ &= (1+z^{d_Q}+\cdots + z^{g-d_Q})^{d+m+1}h^\ast_{Q^\circ,\omega_Q}(z).
    \end{align*}
    This proves the inequality for every $z>0$. At $z=0$ both sides vanish because the interior weighted Ehrhart series, and hence their $h^\ast$-polynomials, have constant term zero.

    If $d_P=d_Q$, choosing $g=d_P=d_Q$ makes both geometric factors equal to $1$, yielding
    \[
    h^\ast_{P^\circ,\omega_P}(z) \leq h^\ast_{Q\circ,\omega_Q}(z) \hspace{2em} \text{for all } z\geq 0. 
    \]
\end{proof}

%%%--------------------------------------------------------------------------------%%%
%%%                           S E C T I O N     9                                  %%%
%%%--------------------------------------------------------------------------------%%%
\section{Non-negativity cones}\label{sect: cones}
Assume $P \subseteq \RR^d$ is a \emph{fixed} $d$-dimensional lattice polytope. Certainly, choosing a weight function $\omega\colon \RR^{d+1} \to \RR$ of degree $m$ results in a corresponding weighted $h^\ast$-polynomial as the numerator of the weighted Ehrhart series of $P$. In this section, we ask about the relationship between the set of degree-$m$ weights that satisfy $h^\ast_{P,\omega} \in \RR^{d+m+1}_{\geq 0}$ and the cone of weights that are non-negative on $C(P)$. In particular, we will show that they are equal only in the case $m=0$.
Fix $m \in \ZZ_{\geq 0}$ and let
\[
V_m \coloneq \RR[x_1,\dots,x_{d+1}]_m
\]
be the space of homogeneous degree-$m$ forms on $\RR^{d+1}$, restricted to $C(P)$ when used. It has dimension $\binom{d+m}{m}$. Let
\[
\Pos_m(P) \coloneq \{ \omega \in V_m~: ~\omega(\bs{x}) \geq 0 \text{ for all } \bs{x} \in C(P)\},
\]
to be the closed convex cone of homogeneous degree-$m$ weight functions that are non-negative on $C(P)$. In the following, we use the fixed normalization
\[
\Ehr_{P,\omega}(z)
=\frac{h^\ast_{P,\omega}(z)}{(1-z)^{d+m+1}},
\]
without canceling common factors.  We consider the map
\[
\Phi = \Phi_{P,m} \colon V_m \longrightarrow \RR^{d+m+1}, \; \Phi(\omega) = \left( h^\ast_0,\dots,h^\ast_{d+m} \right)
\]
and set $\mathcal{K}_{P,m} \coloneq \Phi^{-1}\left( \RR^{d+m+1}_{\geq 0} \right)$ to be the set of weight functions of degree $m$ for which the weighted $h^\ast$-vector has non-negative entries. Moreover, we recall an expression for the coefficients of $h^\ast_{P,\omega}(z)$ by comparing coefficients in $h^\ast_{P,\omega}(z) = (1-z)^{d+m+1} \Ehr_{P,\omega}(z)$ \cite[Proposition 2.4]{BajoDavis+2024}, which gives
\begin{align*}
    h^\ast_{P,\omega,j} = \sum_{i=0}^j (-1)^i \binom{d+m+1}{i} L_{P,\omega}(j-i) =\colon \nu_j(\omega), \hspace{2em} 0 \leq j \leq d+m.
\end{align*}
For fixed $P$ and $m$, each $\nu_j \in V_m^\vee$ is a linear functional given by an integer linear combination of point evaluations. Hence, $\Phi$ is linear. Furthermore, for $\bs{\alpha} \in \RR^{d+1}$, let $\ev_{\bs{\alpha}} \in V_m^\vee$ be $\ev_{\bs{\alpha}}(\omega) = \omega(\bs{\alpha})$.

Lastly, we recall some (well-known) convex-geometric preliminaries. Let $V$ be a finite-dimensional real vector space with dual vector space $V^\vee$. For a convex cone $C \subseteq V$, its dual cone is
\[
C^\vee := \{\varphi \in V^\vee~:~ \varphi(\bs{c}) \geq 0~\textnormal{ for all } \bs{c} \in C\}.
\]
The dual cone is closed and convex. More generally, for any subset $A \subseteq V$, we write
\begin{align}\label{eq:p0}
    A^\vee \coloneq (\cone(A))^\vee = \{\varphi \in V^\vee~:~ \varphi(\bs{a})\geq 0~\textnormal{ for all }  \bs{a} \in A\}.
\end{align}
We use the same convention for subsets of $V^\vee$, identifying $(V^\vee)^\vee$ canonically with $V$. Note that
\begin{align}\label{eq:p2}
    (C^\vee)^\vee = C
\end{align}
for a closed convex cone $C$. In particular, two closed convex cones are equal if and only if their duals are. Let $B \subseteq V$ be a  compact subset. If there is a linear functional $\ell$ satisfying $\ell(\bs{b}) = 1$ for every $\bs{b} \in B$, then $\cone(B)$ is closed.

In a next step, we introduce the dual cones of $\mathcal{K}_{P,m}$ and $\Pos_m(P)$. Set
\[
N \coloneq \cone(\nu_0,\nu_1,\dots,\nu_{d+m}) \subseteq V_m^\vee, \hspace{2em} \mathcal{M}_m(P) \coloneq \cone \{ \ev_{(\bs{y},1)}~:~ \bs{y} \in P \} \subseteq V_m^\vee,
\]
where the second one is called the \emph{moment cone}, i.e.\ the cone over the $m$-th Veronese image of $P$. The following lemma will be useful for proving our main result.

\begin{lemma}\label{lem:sec8-helping}
    With the notions above, the following statements hold:
    \begin{enumerate}
        \item $\mathcal{K}_{P,m} = N^\vee$ and $\mathcal{K}_{P,m}^\vee = N$.
        \item $\operatorname{Pos}_m(P) = \mathcal{M}_m(P)^\vee$ and $\operatorname{Pos}_m(P)^\vee = \mathcal{M}_m(P)$.
        \item $\mathcal{M}_m(P)$ is full-dimensional in $V_m^\vee$.
        \item Let $m \geq 1$. Then $\nu_0 = 0$ and $\nu_1 = \sum_{\bs{v} \in P \cap \ZZ^d} \ev_{(\bs{v},1)} \in \mathcal{M}_m(P)$.
        \item Let $m \geq 1$ and let $\bs{u} \neq \bs{v}$ be lattice points of $P$. Then $\ev_{(\bs{u},1)}$ and $\ev_{(\bs{v},1)}$ are nonzero and do not lie on a common ray.
    \end{enumerate}
\end{lemma}

\begin{proof}
    By \eqref{eq:p0}, $\mathcal{K}_{P,m} = \{ \omega~:~ \nu_j(w) \geq 0 \; \textnormal{ for all } j\} = \{ \nu_0,\nu_1,\dots,\nu_{d+m}\}^\vee = N^\vee$. Since $N$ is finitely generated, it is closed. Thus, \eqref{eq:p2} gives $\mathcal{K}_{P,m}^\vee = (N^\vee)^\vee = N$, proving (1).

    Every $\bs{x} \in C(P)$ can be expressed as $\bs{x}=\lambda(\bs{y},1)$ with $\lambda \geq 0, \bs{y} \in P$, and $\omega(\lambda(\bs{y},1)) = \lambda^m \omega(\bs{y},1)$. Hence, $\omega\geq 0$ on $C(P)$ if and only if $\ev_{(\bs{y},1)}(\omega) \geq 0$ for all $\bs{y} \in P$, i.e.\ $\Pos_m(P) = \{\ev_{(\bs{y},1)}~:~\bs{y} \in P\}^\vee = \mathcal{M}_m(P)^\vee$ by \eqref{eq:p0}. The set $B\coloneq \{\ev_{(\bs{y},1)}~:~\bs{y} \in P\}$ is compact (continuous image of $P$). Take $\ell:V_m^\vee \to \RR$ with $\ell(\varphi) = \varphi(x_{d+1}^m)$. Then $\ell(\ev_{(\bs{y},1)}) = 1$ for every $\bs{y} \in P$, implying that $\mathcal{M}_m(P)$ is closed. Applying \eqref{eq:p2} proves (2).

    If $\mathcal{M}_m(P)$ were contained in a hyperplane, there would be an $\omega \in V_m\setminus \{0\}$ with $\omega(\bs{y},1) = 0$ for all $\bs{y} \in P$. Since $\dim P = d$, the polynomial $\bs{y} \mapsto \omega(\bs{y},1)$ vanishes on a set with nonempty interior, hence $\omega=0$ by homogenization, proving (3).

    Next, we prove (4). Since $\omega$ is homogeneous of positive degree, $\nu_0(\omega) = L_{P,\omega}(0) = \omega(0) = 0$. Hence, $\nu_1(\omega) = L_{P,\omega}(1) - (d+m+1)L_{P,\omega}(0) = L_{P,\omega}(1)$. It lies in $\mathcal{M}_m(P)$ as a non-negative combination of generators.

    To prove (5), we observe that both $\ev_{(\bs{u},1)}$ and $\ev_{(\bs{v},1)}$ are nonzero since they take the value $1$ on $x_{d+1}^m$. If $\ev_{(\bs{u},1)} = c\cdot\ev_{(\bs{v},1)}$ with $c \geq 0$, testing $x_{d+1}^m$ gives $c=1$, and testing $x_i x_{d+1}^{m-1}$ gives $u_i = v_i$ for $1 \leq i \leq d$, so $\bs{u} = \bs{v}$. 
\end{proof}

Our main result is the following.
\begin{theorem}\label{thm:non-negative cones equality}
    Let $d\geq 1$. Let $P \subset \RR^d$ be a fixed $d$-dimensional lattice polytope and $m\geq 1$. Then
    \[
    \mathcal{K}_{P,m} \nsubseteq \operatorname{Pos}_m(P).
    \]
    Consequently, $\mathcal{K}_{P,m} = \operatorname{Pos}_m(P)$ if and only if $m = 0$. 
\end{theorem}

\begin{proof}
    The case $m=0$ is $V_0 = \RR$ and $\Pos_0(P) = \RR_{\geq 0}$. By Stanley's Non-Negativity Theorem, $h^\ast_{P,1}$ has non-negative coefficients, so $\RR_{\geq 0} \subseteq \mathcal{K}_{P,0}$ and $h^\ast_{P,1} \neq 0$, so $-1 \notin \mathcal{K}_{P,0}$. Hence $\mathcal{K}_{P,0} = \RR_{\geq 0} = \Pos_0(P)$.

    Let now $m \geq 1$ and assume, for contradiction, $\mathcal{K}_{P,m} \subseteq \Pos_m(P)$. Dualizing together with \Cref{lem:sec8-helping} (1) and (2) implies
    \begin{align}\label{eq:inclusion1}
        \mathcal{M}_m(P) = \Pos_m(P)^\vee \subseteq \mathcal{K}_{P,m}^\vee = N.
    \end{align}
    By \Cref{lem:sec8-helping} (3) and \eqref{eq:inclusion1}, $N$ is full-dimensional in $V_m^\vee$. By \Cref{lem:sec8-helping} (4), the generator $\nu_0$ vanishes, so $N$ is generated by the $d+m$ vectors $\nu_1,\dots,\nu_{d+m}$, whence
    \begin{align}\label{eq:dimUpperBound}
        \binom{d+m}{d} = \dim V_m \leq d+m.
    \end{align}
    This forces $m=1$ or $d=1$, and equality in \eqref{eq:dimUpperBound}. If $d\geq 2$ and $m\geq 2$, then $n \coloneq d+m \geq 4$ and $2 \leq d \leq n-2$, so $\binom{n}{d} \geq \binom{n}{2} = \frac{n(n-1)}{2} > n$, contradicting \eqref{eq:dimUpperBound}. Hence, $\dim V_m = d+m$. 

     By the above, $N$ is a full-dimensional cone in the $(d+m)$-dimensional space $V_m^\vee$ generated by $\nu_1,\dots,\nu_{d+m}$. These must therefore span $V_m^\vee$, hence are linearly independent. Therefore, $\RR_{\geq 0}\nu_1$ is an extreme ray of $N$. 

    By \Cref{lem:sec8-helping} (4), $\nu_1 = \sum_{\bs{v} \in P \cap \ZZ^d} \ev_{(\bs{v},1)}$, and by \eqref{eq:inclusion1} every summand lies in $\mathcal{M}_m(P) \subseteq N$. Since $\RR_{\geq 0}\nu_1$ is extreme in $N$, every summand lies on that ray. As $\dim P = d$, we have $|P \cap \ZZ^d| \geq d+1 \geq 2$, so two distinct lattice points $\bs{u} \neq \bs{v}$ of $P$ give $\ev_{(\bs{u},1)}, \ev_{(\bs{v},1)}$ on a common ray - contradicting \Cref{lem:sec8-helping} (5). Hence $\mathcal{K}_{P,m} \nsubseteq \Pos_m(P)$ for $m \geq 1$, and in particular the two cones are not equal.
\end{proof}

\begin{example}
    The smallest witnessing example can be given for $P=[0,1]$. For $\omega = ax_1 + bx_2$ one computes $L_{P,\omega}(n) = \frac{n(n+1)}{2}(a+2b)$, so $h^\ast_{P,\omega} = (0, a+2b, 0)$ and $\mathcal{K}_{P,1} = \{a+2b \geq 0\}$ is a half-plane, while $\Pos_1(P) = \{b \geq 0,~ a+b \geq 0\}$ is a $135^\circ$ wedge. The weight $\omega = 2x_2 - 3x_1$ has $h^\ast_{P,\omega} = (0,1,0) \geq 0$ but $\omega(1,1) = -1 < 0$. 
\end{example}

%%%--------------------------------------------------------------------------------%%%
%%%                           S E C T I O N     10                                 %%%
%%%--------------------------------------------------------------------------------%%%
\section{Examples}
In this section we want to discuss an open question the reader may have asked already in \Cref{sec:combinatorial perspective}: how does non-negativity of one or two of the components in the weighted decomposition (see \eqref{eq:weighted symm decomposition}) imply non-negativity of the third component for arbitrary weight functions $\omega : \RR^{d+1}\to \RR$. We give counterexamples to almost all implications when there are no further restrictions on $\omega$ than being a polynomial in $d+1$ variables. For the purpose of readability, we define the three conditions of interest as follows:
\begin{align*}
    A &\mathrel{\hat=} \{h^\ast_{P,\omega}(z) \text{ has non-negative coefficients}\}, \\ B &\mathrel{\hat=} \{h^\ast_{\partial P,\omega}(z) = a_\omega(z) \text{ has non-negative coefficients}\}, \\ C &\mathrel{\hat=} \{b_\omega(z) \text{ has non-negative coefficients}\}.
\end{align*}
From the symmetric decomposition in \eqref{eq:weighted symm decomposition} one can immediately deduce
\[
\ell | q \; \Longrightarrow (B \land C \Longrightarrow A).
\]
% Before laying out the counterexamples below, we briefly explain the calculations background. Set
% \[
% F(n) \coloneqq \sum_{x \in nP \cap \ZZ^d} \omega(x,n), \hspace{2em} G(n) \coloneqq \sum_{x \in \partial (nP) \cap \ZZ^d} \omega(x,n).
% \]
% Then, from the definitions of the weighted Ehrhart series of $P$ and $\partial P$ we deduce that the coefficients are obtained by finite differences given by
% \[
% [z^k]h^\ast_{P,\omega}(z) = \sum_{j=0}^{\min(k,d+m+1)} (-1)^j \binom{d+m+1}{j} F(k-j)
% \]
% and
% \[
% [z^k]a_\omega(z) = \sum_{j=0}^{\min(k,d+m)} (-1)^j \binom{d+m}{j} G(k-j).
% \]
Next, we give low-dimensional examples to show that, in general, non-negativity of two components does not imply non-negativity of the remaining component. 
\begin{example}[$A \land B \nRightarrow C$]
    Let $P = [-1,1]$, $\omega(x_1,x_2) = (4x_1^2 - x_2^2)^2$, hence $d=1,~m=4$, and $q=\ell=1$. Directly summing the weights gives
    \[
    \Ehr_{P,\omega}(z) = \sum_{x_2\geq 0}\sum_{x_1=-x_2}^{x_2} (4x_1^2 - x_2^2)^2 z^{x_2} = \frac{19z+190z^2+148z^3+10z^4+z^5}{(1-z)^6},
    \]
    showing that $A$ holds. At the two boundary points $x_1=\pm x_2$, the weight equals $9x_2^4$. Consequently,
    \[
    a_\omega(z) = 18z+198z^2+198z^3+18z^4,
    \]
    so $B$ holds as well. However, $C$ does not hold because
    \[
    b_\omega(z) = 1-8z-50z^2-8z^3+z^4.
    \]
\end{example}

\begin{example}[$B \land C \nRightarrow A$]
    Take $P=[0,1]$, $\omega(x_1,x_2) = (7x_1(x_2-x_1)-x_3^2)^2$, hence $d=1,~m=4,~q=1$ and $\ell=2$. The three polynomials are
    \begin{align*}
        h^\ast_{P,\omega}(z) &= 2z+29z^2-4z^3+9z^4, \\ a_\omega(z) &= 2z+22z^2+22z^3+2z^4, \\ b_\omega(z) &= 9+3z+3z^2+9z^3.
    \end{align*}
    Thus $B$ and $C$ hold, while $A$ fails to hold. This example shows that multiplication of $h^\ast_{P,\omega}(z)$ by the fraction $(1-z^\ell)/(1-z^q)$ may conceal negative coefficients.
\end{example}

\begin{example}[$A \land C \nRightarrow B$]
    Consider the unit square $P = [0,1]^2$ and the weight $\omega(x_1,x_2,x_3) = x_1(x_3-x_1)(11x_1(x_3-x_1)-2x_2^2)^2$. Here, $d=2,~m=6,~q=1$ and $\ell=2$. The resulting polynomials are
    \begin{align*}
        h^\ast_{P,\omega}(z) &= 27z^2+13z^3+1578z^4+918z^5+47z^6+9z^7, \\ a_\omega(z) &= 18z^2-16z^3+644z^4-16z^5+18z^6, \\ b_\omega(z) &= 9+56z+947z^2+2512z^3+947z^4+56z^5+9z^6,
    \end{align*}
    from which follows the claim.
\end{example}

\vspace{2em}

%----------------------- Acknowledgments -----------------------------------------%
\noindent \textbf{Acknowledgments.} We are very grateful to our dear former colleague Mieke Fink for fruitful discussions on possible approaches in the early stages of this work and for helping us compute examples that shaped our intuition about the results we could hope to obtain. This work was supported by the German Research Foundation (DFG) via SPP 2458 \emph{Combinatorial Synergies}, project number 539849618. \\

\noindent \textbf{Declaration of generative AI and AI-assisted technologies in the writing process.} During the preparation of this work, the authors used ChatGPT in order to assist with the presented figures, literature searches and proofreading. Beyond this, the authors did not use any further generative AI or AI-assisted technologies. All statements and proofs were found without the help of AI and all mistakes found by AI were corrected by the authors without further help of AI.

\bibliographystyle{plain}
\bibliography{references.bib}

@article{AdiprasitoSanyal2016,
    author   = {K.A. Adiprasito and R. Sanyal},
    title    = {Relative {Stanley}--{Reisner} theory and upper bound theorems for {Minkowski} sums},
    journal  = {Publications Math{\'e}matiques de l'{IH{\'E}S}},
    volume   = {124},
    pages    = {99--163},
    year     = {2016},
}

@article{AndrewsPauleRise2001,
    author  = {G.E. Andrews and P. Paule and A. Riese},
    title   = {Mac{M}ahon's partition analysis. {VIII}. {P}lane partition diamonds},
    note    = {Special issue in honor of Dominique Foata's 65th birthday (Philadelphia, PA, 2000)},    
    journal = {Adv. in Appl. Math.},
    volume  = {27},
    year    = {2001},
    number  = {2},
    pages   = {231--242}
}

@article{BajoBeck2023,
    author  = {E. Bajo and M. Beck},
    title   = {Boundary {$h^\ast$}-polynomials of rational polytopes},
    journal = {{SIAM} J. Discrete Math.},
    year    = {2023},
    volume  = {37},
    number  = {3},
    pages   = {1952--1969}
}

@article {BajoDavis+2024,
    author  = {E. Bajo and R. Davis and J.A. De Loera and A. Garber and S. Garz\'on Mora and K. Jochemko and J. Yu},
    title   = {Weighted {E}hrhart theory: extending {S}tanley's nonnegativity theorem},
    journal = {Adv. Math.},
    volume  = {444},
    year    = {2024},
    pages   = {Paper No. 109627, 30}
}

@article{BaldonieBerlineDeLoeraKloeppeVergne2011,
    author  = {V. Baldoni and N. Berline and J.A. de Loera and M. K\"oppe and M. Vergne},
    title   = {How to integrate a polynomial over a simplex},
    journal = {Math. Comp.},
    year    = {2011},
    volume  = {80},
    number  = {273},
    pages   = {297--325}
}

@article{BeckBraunVindasMelendez2022,
    author  = {M. Beck and B. Braun and A.R. Vindas-Mel\'endez},
    title   = {Decompositions of {E}hrhart {$h^\ast$}-polynomials for rational polytopes},
    journal = {Discrete Comput. Geom.},
    year    = {2022},
    volume  = {68},
    number  = {1},
    pages   = {50--71}
}

@book{Beck2015,
    author  = {M. Beck and S. Robins},
    title   = {Computing the continuous discretely},
    series  = {Undergraduate Texts in Mathematics},
    edition = {second},
    note    = {Integer-point enumeration in polyhedra, With illustrations by David Austin},
    publisher = {Springer, New York},
    year    = {2015},
    pages   = {xx+285}
}

@article{BetkeMcMullen1985,
    author  = {U. Betke and P. McMullen},
    title   = {Lattice points in lattice polytopes},
    journal = {Monatsh. Math.},
    year    = {1985},
    volume  = {99},
    number  = {4},
    pages   = {253--265}
}

@article{BlancafortElias2000,
    author  = {C. Blancafort and J. Elias},
    title   = {On the growth of the {Hilbert} function of a module},
    journal = {Mathematische Zeitschrift},
    volume  = {234},
    number  = {3},
    pages   = {507--517},
    year    = {2000},
}

@incollection{Braenden2015,
    author  = {P. Br\"anden},
    title   = {Unimodality, log-concavity, real-rootedness and beyond},
    booktitle = {Handbook of enumerative combinatorics},
    series  = {Discrete Math. Appl. (Boca Raton)},
    year    = {2015},
    publisher = {CRC Press, Boca Raton, FL},
    pages   = {437--483}
}

@article{BraendenSolus2021,
    author  = {P. Br\"anden and L. Solus},
    title   = {Symmetric decompositions and real-rootedness},
    journal = {Int. Math. Res. Not. IMRN},
    volume  = {2021},
    year    = {2021},
    number  = {10},
    pages   = {7764--7798}
}

@incollection{Braun2016,
    author  = {B. Braun},
    title   = {Unimodality problems in {E}hrhart theory},
    booktitle = {Recent trends in combinatorics},
    series  = {IMA Vol. Math. Appl.},
    publisher = {Springer, Cham},
    year    = {2016},
    pages   = {687--711},
    volume  = {159}
}

@article{BraunCorn,
  author  = {B. Braun and A. Cornejo},
  title   = {Equatorial Flow Triangulations of {Gorenstein} Flow Polytopes},
  journal = {The Electronic Journal of Combinatorics},
  volume  = {32},
  number  = {4},
  pages   = {P4.22},
  year    = {2025},
  doi     = {10.37236/13334}
}

@article{Brenti1989,
    author  = {F. Brenti},
    title   = {Unimodal, log-concave and {P}\'olya frequency sequences in combinatorics},
    journal = {Mem. Amer. Math. Soc.},
    year    = {1989},
    volume  = {81},
    number  = {413},
    pages   = {viii+106}
}

@article{BrionVergne1996,
    author  = {M. Brion and M. Vergne},
    title   = {Une formule d'{E}uler-{M}aclaurin pour les polytopes convexes rationnels},
    journal = {C. R. Acad. Sci. Paris S\'er. I Math.},
    year    = {1996},
    volume  = {322},
    number  = {4},
    pages   = {317--320}
}

@article{BrionVergne1997,
    author  = {M. Brion and M. Vergne},
    title   = {Residue formulae, vector partition functions and lattice points in rational polytopes},
    journal = {J. Amer. Math. Soc.},
    year    = {1997},
    volume  = {10},
    number  = {4},
    pages   = {797--833},
}

@article{BrunRömer2005,
    author  = {M. Brun and T. R\"omer},
    title   = {Subdivisions of toric complexes},
    journal = {J. Algebraic Combin.},
    year    = {2005},
    number  = {4},
    volume  = {21},
    pages   = {423--448}
}

@book{BrunsGubeladze2009,
  author    = {W. Bruns and J. Gubeladze},
  title     = {Polytopes, Rings, and {K}-Theory},
  series    = {Springer Monographs in Mathematics},
  publisher = {Springer},
  address   = {New York},
  year      = {2009},
  isbn      = {978-0-387-76355-2},
  doi       = {10.1007/b105283}
}

@article{BrunsGubeladze2003,
  author  = {W. Bruns and J. Gubeladze},
  title   = {Divisorial linear algebra of normal semigroup rings},
  journal = {Algebras and Representation Theory},
  year    = {2003},
  volume  = {6},
  number  = {2},
  pages   = {139--168},
  doi     = {10.1023/A:1023295114933}
}

@article{BrunsGubeladzeTrung1997,
    author  = {W. Bruns and J. Gubeladze and N. Viêt},
    title   = {Normal polytopes, triangulations, and {K}oszul algebras.},
    pages   = {123--160},
    volume  = {1997},
    number  = {485},
    journal = {Journal f\"ur die Reine und Angewandte Mathematik},
    year    = {1997},
}

@book{BrunsHerzog1998,
    author  = {W. Bruns and H.J. Herzog},
    title   = {Cohen-Macaulay rings},
    edition = {2nd},
    year    = {1998},
    publisher= {Cambridge University Press},
    series  = {Cambridge Studies in Advanced Mathematics},
    volume  = {39},
}

@article{Chapoton2016,
    author  = {F. Chapoton},
    title   = {{$q$}-analogues of {E}hrhart polynomials},
    journal = {Proc. Edinb. Math. Soc. (2)},
    year    = {2016},
    volume  = {59},
    number  = {2},
    pages   = {339--358}
}

@incollection{ChenDinwoodieDobraHuber2005,
    author  = {Y. Chen and I. Dinwoodie and A. Dobra and M. Huber},
    title   = {Lattice points, contingency tables, and sampling},
    booktitle = {Integer points in polyhedra--geometry, number theory, algebra, optimization},
    series  = {Contemp. Math.},
    publisher = {Amer. Math. Soc., Providence, RI},
    year    = {2005},
    volume  = {374}, 
    pages   = {65--78}
}

@book{CoxLittleOShea2025,
    author  = {D.A. Cox and J. Little and D. O'Shea},
    title   = {Ideals, varieties, and algorithms--an introduction to computational algebraic geometry and commutative                   algebra},
    series  = {Undergraduate Texts in Mathematics},
    edition = {Fifth},
    publisher = {Springer, Cham.},
    year    = {2025},
}

@article{Danilov1978,
    author  = {V. I. Danilov},
    title   = {The geometry of toric varieties},
    journal = {Uspekhi Mat. Nauk},
    volume  = {33},
    number  = {2(200)},
    pages   = {85--134,247},
    year    = {1978},
}

@article{DeLoeraEscobarKaplanWang2023,
    author  = {J.A. De Loera and L. Escobar and N. Kaplan and C. Wang},
    title   = {Sums of weighted lattice points of polytopes},
    journal = {S\'em. Lothar. Combin.},
    year    = {2023},  
    volume  = {89B},
    pages   = {Art. 17, 12}
}

@article{DeLoeraValenciaVillarrealWang2026,
    author  = {J.A. De Loera and C.E. Valencia and R.H. Villarreal and C. Wang},
    title   = {Ehrhart functions of weighted lattice points},
    journal = {Ann. Comb.},
    volume  = {30},
    year    = {2026},
    number  = {2},
    pages   = {467--500},
}

@article{DeLoeraHemmeckeKloeppeWeismantel2006,
    author  = {J.A. De Loera and R. Hemmecke and M. Kl\"oppe and R. Weismantel},
    title   = {Integer polynomial optimization in fixed dimension},
    journal = {Math. Oper. Res.},
    year    = {2006},
    volume  = {31},
    number  = {1},
    pages   = {147--153}
}

@book{DeLoeraRambauSantos2010,
    author  = {J.A. De Loera and J. Rambau and F. Santos},
    title   = {Triangulations},
    series  = {Algorithms and {C}omputation in {M}athematics},
    volume  = {25},
    note    = {Structures for algorithms and applications},
    publisher = {Springer-Verlag, Berlin},
    year    = {2010},
}

@incollection{DiaconisGangolli1995,
    author  = {P. Diaconis and A. Gangolli},
    title   = {Rectangular arrays with fixed margins},
    booktitle = {Discrete probabiltiy and algorithms ({M}inneapolis, {MN}, 1993)},
    publisher = {Springer, New York},
    series  = {IMA Vol. Math. Appl.},
    volume  = {72},
    year    = {1995},  
    pages   = {15--41},
}

@article{Ehrhart1962,
    author  = {E. Ehrhart},
    title   = {Sur les poly\`edres rationnels homoth\'etiques \`a{} $n$ dimensions},
    journal = {C. R. Acad. Sci. Paris},
    year    = {1962},
    volume  = {254},
    pages   = {616--618}
}

@article{EisenbudSturmfels1996,
    author   = {D. Eisenbud and B. Sturmfels},
    title    = {Binomial ideals},
    journal  = {Duke Mathematical Journal},
    volume   = {84},
    number   = {1},
    pages    = {1--45},
    year     = {1996},
}

@article{HaasePaffenholzPiechnikSantos2021,
    author  = {C. Haase and A. Paffenholz and L.C. Piechnik and F. Santos},
    title   = {Existence of unimodular triangulations -- positive results},
    journal = {Mem. Amer. Math. Soc.},
    year    = {2021},
    volume  = {270},
    number  = {1321},    
    pages   = {v+83}
}

@article{Hibi1990,
    author  = {T. Hibi},
    title   = {Some results of {E}hrhart polynomials of convex polytopes},
    journal = {Discrete Math.},
    volume  = {83},
    number  = {1},
    year    = {1990},
    pages   = {119--121}
}

@article{Hibi1994,
    author  = {T. Hibi},
    title   = {A lower bound theorem for {E}hrhart polynomials of convex polytopes},
    journal = {Adv. Math.},
    volume  = {105},
    number  = {2},
    pages   = {162--165},
    year    = {1994}
}

@article{HigashitaniMurai2025,
    author  = {A. Higashitani and S. Murai and M. Yoshinaga},
    title   = {Ehrhart quasi-polynomials and parallel translations},
    journal = {Comb. Theory},
    volume  = {5},
    year    = {2025},
    number  = {1},
    pages   = {Paper No. 13, 34},
}

@article{HlavacekSolus2022,
    author  = {M. Hlavacek and L. Solus},
    title   = {Subdivisions of shellable complexes},
    journal = {J. Combin. Theory Ser. A},
    volume  = {186},
    pages   = {105553, 46},
    year    = {2022},
}

@article{Hochster1972,
    author  = {M. Hochster},
    title   = {Rings of invariants of tori, {Cohen}-{Macaulay} rings generated by monomials, and polytopes},
    journal = {Ann. of Math. (2)},
    volume  = {96},
    year    = {1972},
    pages   = {318--337},
}

@article{Hulett1995,
    author   = {H.A. Hulett},
    title    = {A generalization of {Macaulay}'s theorem},
    journal  = {Communications in Algebra},
    volume   = {23},
    number   = {4},
    pages    = {1249--1263},
    year     = {1995},
}

@article{IchimRoemer2007,
    author   = {B. Ichim and T. R{\"o}mer},
    title    = {On toric face rings},
    journal  = {Journal of Pure and Applied Algebra},
    volume   = {210},
    number   = {1},
    pages    = {249--266},
    year     = {2007},
}

@article {JochemkoSanyal2018,
    author  = {K. Jochemko and R. Sanyal},
    title   = {Combinatorial positivity of translation-invariant valuations and a discrete {H}adwiger theorem},
    journal = {J. Eur. Math. Soc. (JEMS)},
    volume  = {20},
    year    = {2018},
    number  = {9},
    pages   = {2181--2208},
}

@article{JuhnkeSchlie2025,
    author  = {M. Juhnke and S. Schlie},
    title   = {Boundary {$h^\ast$}-vectors and unimodular triangulations},
    journal = {arxiv preprint, https://arxiv.org/abs/2604.24377},
    year    = {2025}
}

@article{KatthaenYanagawa2022,
    author  = {L. Katth{\"a}n and K. Yanagawa},
    title   = {Graded {Cohen--Macaulay} Domains and Lattice Polytopes with Short {$h$}-Vector},
    journal = {Discrete Comput. Geom.},
    volume  = {68},
    number  = {2},
    pages   = {608--617},
    year    = {2022},
}

@article{KoeppeVerdoolaege2008,
    author  = {M. K\"oppe and S. Verdoolaege},
    title   = {Computing parametric rational generating functions with a primal Barvinok algorithm},
    journal = {Electronic Journal of Combinatorics},
    year    = {2008},
    volume  = {15},
    number  = {1},
    pages   = {Research Paper 16, 19},
}

@article{LarsonStapledon2026,
    author  = {M. Larson and A. Stapledon},
    title   = {Complementary vectors of simplicial complexes},
    journal = {Forum Math. Sigma},
    volume  = {14},
    pages   = {Paper No. e133, 16},
    year    = {2026},
}

@article{Macaulay1927,
    author  = {F.S. Macaulay},
    title   = {Some properties of enumeration in the theory of modular systems},
    journal = {Proc. Lond. Math. Soc.},
    year    = {1927},
    volume  = {26},
    pages   = {531--555}
}

@book{Marshall2008,
    author  = {M. Marshall},
    title   = {Positive polynomials and sums of squares},
    series  = {Mathematical Surveys and Monographs},
    volume  = {146},
    publisher = {American Mathematical Society, Providence, RI},
    year    = {2008},
}

@article{Stanley1976,
    author  = {R.P. Stanley},
    title   = {Magic labelings of graphs, symmetric magic squares, systems of parameters, and {C}ohen-{M}acaulay rings},
    journal = {Duke Math. J.},
    year    = {1976},
    volume  = {43},
    number  = {3},
    pages   = {511--531}
}

@book{Stanley1983,
    author  = {R.P. Stanley},
    title   = {Combinatorics and commutative algebra},
    series  = {Progress in Mathematics},
    volume  = {41},
    publisher = {Birkh\"auser Boston, Inc., Boston, MA},
    year = {1983},
}

@incollection{Stanley1987,
    author    = {R.P. Stanley},
    title     = {Generalized {H}-vectors, intersection cohomology of toric varieties, and related results},
    booktitle = {Commutative Algebra and Combinatorics ({Kyoto}, 1985)},
    series    = {Advanced Studies in Pure Mathematics},
    volume    = {11},
    pages     = {187--213},
    year      = {1987},
    publisher = {Kinokuniya and North-Holland},
}

@incollection{Stanley1989,
    author  = {R.P. Stanley},
    title   = {Log-concave and unimodal sequences in algebra, combinatorics, and geometry},
    booktitle = {Graph theory and its applications: {E}ast and {W}est ({J}inan, 1986)},
    publisher = {New York Acad. Sci., New York},
    year    = {1989},
    series  = {Ann. New York Acad. Sci.},
    volume  = {576},
    pages   = {500-535},
}

@article{Stanley1991,
    author  = {R.P. Stanley},
    title   = {On the {H}ilbert function of a graded {C}ohen-{M}acaulay domain},
    journal = {J. Pure Appl. Algebra},
    volume  = {73},
    number  = {3},
    pages   = {307--314},
    year    = {1991},
}

@article{Stanley1993,
    author  = {R.P. Stanley},
    title   = {A monotonicity property of {$h$}-vectors and {$h^*$}-vectors},
    journal = {European Journal of Combinatorics},
    volume  = {14},
    number  = {3},
    pages   = {251--258},
    year    = {1993},
}

@article{Stanley2012,
    author  = {R.P. Stanley},
    title   = {Enumerative combinatorics. {V}olume 1},
    journal = {Cambridge Studies in Advanced Mathematics},
    year    = {Cambridge University Press, Cambridge, second edition, 2012},
    volume  = {49},
}

@article{Stapledon2009,
    author  = {A. Stapledon},
    title   = {Inequalities and {E}hrhart $\delta$-vectors},
    journal = {Trans. Amer. Math. Soc.},
    year    = {2009},
    volume  = {361},
    number  = {10},
    pages   = {5615--5626}
}

\end{document}